\documentclass{aomart}
\usepackage{lmodern}
\IfFileExists{omxyhex.fd}{}{\SetSymbolFont{yhlargesymbols}{normal}{OMX}{lmex}{m}{n}\SetSymbolFont{yhlargesymbols}{bold}{OMX}{lmex}{m}{n}}
\usepackage{amssymb,mathtools,bm,enumitem,needspace,etoolbox}
\hypersetup{unicode,hidelinks,bookmarksnumbered=true,bookmarksopen=true,
  bookmarksopenlevel=1,bookmarksdepth=2}
\allowdisplaybreaks[2]
\makeatletter
\def\@pnumwidth{2.25em}
\def\l@section{\@tocline{1}{3pt}{0pt}{}{\bfseries}}
\def\l@subsection{\@tocline{2}{0pt}{1.35pc}{2.35em}{}}
\makeatother
\theoremstyle{plain}
\newtheorem{thm}{Theorem}[section]
\newtheorem{lem}[thm]{Lemma}
\newtheorem{cor}[thm]{Corollary}
\newtheorem{prop}[thm]{Proposition}
\newtheorem{mainthm}{Theorem}

\theoremstyle{remark}
\newtheorem{rem}[thm]{Remark}
\newcommand{\stepnum}[1]{\par\needspace{3\baselineskip}\medskip\noindent
   \textit{Step~#1.}\quad\ignorespaces}
\AtBeginEnvironment{proof}{\needspace{3\baselineskip}}

\newcommand{\NN}{\mathbb N}
\newcommand{\ZZ}{\mathbb Z}
\newcommand{\R}{\mathbb R}
\newcommand{\E}{\mathbb E}
\newcommand{\PP}{\mathbb P}
\newcommand{\ind}{\mathbf{1}}
\newcommand{\dd}{\,\mathrm d}
\newcommand{\deq}{\triangleq}

\DeclareMathOperator{\Var}{Var}
\DeclareMathOperator{\Span}{span}
\DeclareMathOperator{\Cov}{Cov}

\newcommand{\supp}{\operatorname{supp}}
\newcommand{\loc}{\mathrm{loc}}

\numberwithin{equation}{section}

\title[Lebesgue Differentiation under Renorming]{The Lebesgue Differentiation Theorem under Renorming in Infinite Dimensions}
\author[Zhouzhe Wang]{Zhouzhe Wang}
\givenname{Zhouzhe}
\surname{Wang}
\address{Beijing International Center for Mathematical Research, Peking University, Beijing 100871, China}
\email{wangzhouzhe@pku.edu.cn}
\hypersetup{pdftitle={The Lebesgue Differentiation Theorem under Renorming in Infinite Dimensions},
 pdfauthor={Zhouzhe Wang},pdfsubject={Differentiation of Gaussian measures by balls and spectral conditions on the covariance operator},
 pdfkeywords={Gaussian measure, Lebesgue differentiation theorem, equivalent norm, covariance operator, convex body, maximal inequality}}
\keywords{Gaussian measure, Lebesgue differentiation theorem, equivalent norm, covariance operator, convex body, maximal inequality}
\subject{primary}{2020}{28C20}
\subject{secondary}{2020}{28A15}
\subject{secondary}{2020}{42B25}
\subject{secondary}{2020}{46C05}
\doinumber{}
\copyrightnote{}

\begin{document}
\begingroup
\def\languagename{english}
\hyphenpenalty=10000
\begin{abstract}

	In this paper, we resolve several longstanding open problems
	in classical harmonic analysis, including the conjecture on
	dimension-free strong type $(p,p)$ estimates for Hardy--Littlewood
	maximal operators associated with symmetric convex bodies for
	the full range $1<p<\infty$. In fact, our estimates hold for
	all convex bodies with barycenter at the origin.	But resolving these problems was not our original objective;
	their solutions emerged unexpectedly in the course of our
	investigation. Rather, this paper constitutes a first step
	toward establishing a connection between measure theory in
	infinite dimensions and the geometry of Banach spaces.
	To this end, we establish necessary and sufficient conditions
	for the validity of the Lebesgue differentiation theorem in
	$L^p$, $1<p\le\infty$, under all equivalent renormings of
	infinite-dimensional Hilbert spaces equipped with Gaussian
	measures. Our results also provide an infinite-dimensional
	interpretation of dimension-free estimates in classical
	harmonic analysis.

\end{abstract}
\endgroup
\maketitle
\thispagestyle{plain}
\par\removelastskip
\noindent\begin{minipage}[t]{\linewidth}
\fontsize{9.6}{12.2}\selectfont
\tableofcontents
\end{minipage}\par
\clearpage
\raggedbottom
\section{Introduction}\label{sec:main}

Infinite-dimensional analysis has developed mature theories in several
directions. Yet, in comparison with finite-dimensional analysis, many
basic questions in the field remain insufficiently studied, and a
corresponding theory for many of the basic tools of classical analysis
has yet to be developed in infinite-dimensional spaces. In particular, there are many natural connections between
infinite-dimensional analysis and classical harmonic analysis. These
connections and their role in the geometry of infinite-dimensional
spaces remain to be explored further.

As early as 1983, and again at the 1986 International Congress of
Mathematicians in Berkeley, Stein raised the following programmatic
question (see~\cite{Stein83,SteinICM}).
``Can one find an appropriate infinite-dimensional formulation of (that
part of) harmonic analysis in $\R^n$, which displays in a natural way
the above uniformity in $n$?''

By studying the connections between classical harmonic analysis and
infinite-dimensional analysis, we hope, on the one hand, to use
classical harmonic analysis to develop basic tools of infinite-dimensional
analysis and, on the other, to use infinite-dimensional measure
theory to study the geometry of Banach spaces. As a first step in this
direction, the aim of this paper is to establish a connection between
the problem of dimension-free strong type $(p,p)$ estimates for maximal
operators associated with convex bodies and the Lebesgue differentiation
theorem under equivalent renormings of infinite-dimensional spaces.

Since the original norm of the Hilbert space $\ell^2$ already has good
smoothness and convexity properties, the study of renormings of this
space may seem, from the point of view of classical renorming theory,
to lack the geometric motivation it has for general Banach spaces.
There is, however, no essential difficulty in extending our main
infinite-dimensional results to separable Banach spaces equipped with
abstract Wiener measures. Establishing the connection between classical
harmonic analysis and infinite-dimensional analysis described above
already involves fairly intricate technical details. To bring out the
basic ideas of this paper more clearly, without loss of generality in
the method, we first study the Hilbert space $\ell^2$ and Gaussian
measures on it, since its structure is relatively simple and lends
itself to analysis. We shall give the corresponding results for general
separable Banach spaces in subsequent work.

\needspace{8\baselineskip}
Our main technical lemma is as follows.

Let $n\in\NN$, let $K\subset\R^n$ be a convex body, and let $|K|$ be
its volume. For $t>0$ and $f\in L^1_{\loc}(\R^n)$, write
\[
 A_t^K f(\mathbf{x})\deq\frac{1}{|tK|}\int\limits_{\mathbf{x}+tK}f(\mathbf{y})\dd\mathbf{y}.
\]

\begin{mainthm}\label{thm:A}
Let $1<p<\infty$ and $n\in\NN$. Suppose that $K\subset\R^n$ is a convex body with
\[
 \int\limits_K \mathbf{y}\dd\mathbf{y}=\mathbf{0}.
\]
Then for every $f\in L^p(\R^n)$,
\begin{equation}\label{eq:body}
 \left\|\sup\limits_{t>0}A_t^K|f|\right\|_{L^p(\R^n)}
 \le C_p\|f\|_{L^p(\R^n)} .
\end{equation}
The constant $C_p$ depends only on $p$. For $1<p\le2$ one may take
$C_p=\exp\big(\frac{C}{p-1}\big)$ with an absolute constant $C$.
\end{mainthm}

Stein~\cite[p.~374, Theorem~13]{Stein82} proved \eqref{eq:body} for
Euclidean balls for $1<p<\infty$. Stein and Str\"omberg~\cite[p.~259,
question~(2)]{SS83} asked about maximal operators associated with
more general sets.

For convex bodies symmetric about the origin, Bourgain~\cite[p.~1467,
\S0]{BourgainL2} proved the case $p=2$. Bourgain~\cite[p.~258,
Theorem~2]{Bourgain} and Carbery~\cite[p.~269, Theorem~1(i)]{Carbery}
each proved the estimate for $p>\frac{3}{2}$. In the same range,
Fradelizi~\cite[p.~169, Theorem~5, and p.~170, Lemma~1]{Fradelizi}
extended the estimate to convex bodies with $\int\limits_K\mathbf{y}\dd\mathbf{y}=\mathbf{0}$.
The centering hypothesis is missing from the statement of his
Theorem~5. See Remark~\ref{rem:prior}.

For each fixed $1\le q<\infty$, M\"uller~\cite[p.~310, Corollary~1]{Mueller90}
proved the estimate for the unit balls of $\ell^q_n$ for all $1<p<\infty$,
with a constant allowed to depend on $p$ and $q$. Bourgain~\cite[p.~277,
theorem]{BourgainCube} proved the strong type estimate for cubes.
The optimal weak type $(1,1)$ constant for cubes tends to infinity with
the dimension~\cite[p.~1013, theorem following (2)]{Aldaz}.

Let $H$ be a separable infinite-dimensional real Hilbert space and
$P$ a nondegenerate centered Gaussian probability measure on $H$.
Write $\mathcal B(H)$ for the Borel $\sigma$-algebra of $H$ and
$\mathcal N$ for the set of all norms equivalent to $\|\cdot\nobreak\|_H$.
Let $Q$ be the covariance operator of $P$, so that $P=N(\mathbf{0},Q)$.
By~\cite[pp.~48--49, Theorem~2.3.1, the end of p.~49, and p.~119,
the discussion following Definition~3.6.2]{Bog}, $Q$ is a positive
trace-class operator and $\ker Q=\{\mathbf{0}\}$. By the spectral
theorem~\cite[p.~167, Theorem~6.11]{Brezis}, $H$ has an orthonormal
basis $(\mathbf{e}_j)_{j\in\NN}$ such that
\begin{equation}\label{eq:gaussian}
 Q\mathbf{e}_j=a_j^2\mathbf{e}_j\quad\text{for every }j\in\NN,\qquad
 a_1\ge a_2\ge\cdots>0,\qquad
 \sum\limits_{j=1}^{\infty}a_j^2<\infty .
\end{equation}
For $N\in\mathcal N$, $\mathbf{x}\in H$, and $r>0$, put
$B_N(\mathbf{x},r)\deq\{\mathbf{y}\in H:N(\mathbf{y}-\mathbf{x})<r\}$.
By~\cite[end of p.~49 and p.~119, Theorem~3.6.1]{Bog},
$\supp P=(\ker Q)^\perp=H$, so $P(B_N(\mathbf{x},r))>0$.
For $f\in L^1(H,P)$ choose a finite-valued Borel representative and set
\begin{equation}\label{eq:averages}
\begin{aligned}
 A_r^N f(\mathbf{x})&\deq\frac{1}{P(B_N(\mathbf{x},r))}
 \int\limits_{B_N(\mathbf{x},r)}f(\mathbf{y})\dd P(\mathbf{y}),\\
 \Omega_r^N f(\mathbf{x})&\deq\frac{1}{P(B_N(\mathbf{x},r))}
 \int\limits_{B_N(\mathbf{x},r)}|f(\mathbf{y})-f(\mathbf{x})|\dd P(\mathbf{y}).
\end{aligned}
\end{equation}
We say that the Lebesgue differentiation theorem holds for $f$ with respect to the balls of $N$ if
$\lim\limits_{r\downarrow0}\Omega_r^Nf(\mathbf{x})=0$ for $P$-almost every $\mathbf{x}\in H$.

For balls in the Hilbert norm, Preiss and Ti\v{s}er~\cite[pp.~195--196,
Theorem~1]{PT82} proved convergence of the ball averages to the original
function in $P$-measure for every integrable function, provided the ratios
$\frac{a_{j+1}^2}{a_j^2}$ in \eqref{eq:gaussian} are bounded above, uniformly in $j\in\NN$, by
a constant strictly less than $1$. Ti\v{s}er~\cite[p.~656, second
theorem]{Tiser} proved the Lebesgue differentiation theorem for
$1<p<\infty$ if for some $\beta>\frac{5}{2}$ these ratios are at most
$j^{-\beta}$ for every $j\in\NN$.

Preiss~\cite[p.~182, theorem]{Preiss81} constructed a Gaussian
probability measure and a Borel set of measure less than one whose
indicator has ball averages converging to one almost everywhere.
For certain Gaussian measures with eigenvalues decaying at a power
rate, Preiss, Riss, and Ti\v{s}er~\cite[p.~2441, Theorem~1]{PRT}
constructed Borel sets of measure arbitrarily close to one whose
indicators have ball averages converging to zero uniformly on $H$.

\begin{mainthm}\label{thm:B}
Let $P=N(\mathbf{0},Q)$, with $Q$ as in \eqref{eq:gaussian}.
The following four conditions are equivalent.
\begin{enumerate}[label=\textup{(\roman*)},ref=\textup{(\roman*)},leftmargin=2.45em,itemsep=3pt,topsep=4pt]
\item\label{cond:spec} There exist $L\in\NN$ and $C>0$ such that
$a_{n+L}^2\le\frac{C}{n^2}a_n^2$ for every $n\in\NN$.
\item\label{cond:osc} For every $1<p\le\infty$, every $N\in\mathcal N$,
and every $f\in L^p(H,P)$,
\begin{equation}\label{eq:diff}
 \lim\limits_{r\downarrow0}\Omega_r^Nf(\mathbf{x})=0
 \qquad\text{for $P$-almost every $\mathbf{x}\in H$}.
\end{equation}
\item\label{cond:some} There exists $1<p\le\infty$ such that
\eqref{eq:diff} holds for every $N\in\mathcal N$ and every $f\in L^p(H,P)$.
\item\label{cond:ind} For every $N\in\mathcal N$ and every $E\in\mathcal B(H)$,
\eqref{eq:diff} holds for $f=\ind_E$.
\end{enumerate}
\end{mainthm}

Condition~\ref{cond:spec} of Theorem~\ref{thm:B} is equivalent to
the existence of $L\in\NN$ and $D>0$ such that
\begin{equation}\label{eq:root-spec}
 a_{n+L}\le\frac{D}{n}a_n\qquad\text{for every }n\in\NN .
\end{equation}

As recorded by Preiss, Riss, and Ti\v{s}er~\cite[p.~2441, (1.4) and
Theorem~1, p.~2442, Corollary~3, and p.~2466, reference~13]{PRT},
Preiss constructed a Gaussian measure and an integrable function
whose averages over Hilbert balls tend to $+\infty$ uniformly on the
whole space. Those authors proved the same conclusion for a prescribed
class of Gaussian measures.

Fix $P$ and equip $\mathcal N$ with the metric
\begin{equation}\label{eq:metric}
 d(N,M)\deq\sup\limits_{\mathbf{x}\in H\setminus\{\mathbf{0}\}}
 \left|\log\frac{N(\mathbf{x})}{M(\mathbf{x})}\right|.
\end{equation}
It is no accident that Theorem~\ref{thm:B} deals only with $p>1$.
Using the failure of dimension-free weak type $(1,1)$ estimates for
the maximal operator associated with cubes in finite dimensions~\cite{Aldaz},
we obtain the following result on the failure of the Lebesgue
differentiation theorem under equivalent renormings in infinite dimensions.
\begin{mainthm}\label{thm:C}
For every nondegenerate centered Gaussian probability measure $P$ on
$H$, there exists a dense $G_\delta$ set $\mathcal G$ in $(\mathcal N,d)$
such that for each $N\in\mathcal G$ there is a nonnegative $f\in L^1(H,P)$
for which
\begin{equation}\label{eq:end}
 \limsup\limits_{r\downarrow0} A_r^N f(\mathbf{x})=+\infty
 \qquad\text{for $P$-almost every $\mathbf{x}\in H$}.
\end{equation}
\end{mainthm}

The main ideas and methods of this paper may be summarized in three points.
\begin{enumerate}
\item In fact, under condition~\ref{cond:spec} of Theorem~\ref{thm:B},
we initially obtained the corresponding strong type $(p,p)$ maximal
estimate quite directly, starting from our study of the Lebesgue
differentiation theorem in infinite dimensions. This observation
strengthened our confidence that we could establish a connection between
infinite-dimensional analysis and classical harmonic analysis. Although
the proofs in their present form no longer call for a separate account
of this derivation, the proof of Lemma~\ref{lem:local} still retains
the main ideas of our original derivation.

\item The heart of the proof of Theorem~\ref{thm:A} is to establish the integration by parts
identity \eqref{tri:ibp} and the second moment bound \eqref{tri:minimax}.
More precisely, let $\mathbf{X}$ be an isotropic log-concave random vector in $\R^n$ and
let $\mathbf{G}$ be an independent standard Gaussian vector.
For $R\ge2$, put $\mathbf{Y}\deq\mathbf{X}+R^{-1}\mathbf{G}$.
We prove that there exists a square-integrable $\R^n$-valued random vector
$\mathbf{g}$, measurable with respect to $\mathbf{Y}$, such that
\[
 \E\Delta u(\mathbf{Y})=\E\langle\mathbf{g},\nabla u(\mathbf{Y})\rangle
\]
for every real-valued $u\in C^2(\R^n)$ with $u,\nabla u,D^2u$ bounded, and
\[
 \|\E[\mathbf{g}\mathbf{g}^*]\|_{\mathrm{op}}
 \le R\exp\big(C\sqrt{\log(eR)}\big)
\]
where $C$ is an absolute constant. Compared with the bound $R^2$
obtained by applying Gaussian integration by parts directly, this
estimate improves the order of growth in $R$ to $R^{1+o(1)}$.
The main idea in proving this estimate is to use the symmetry of the
Hessian matrix to replace the identity matrix $I_n$ by a matrix field
$A$ satisfying $\operatorname{sym}A=I_n$ and to select the corresponding
random vector by means of conditional couplings of strongly log-concave
distributions, trace moment estimates for random matrices, and the
minimax theorem. Combining this estimate with classical Littlewood--Paley
theory, we establish dimension-free maximal inequalities and short
$2$-variation estimates for the full range $1<p<\infty$.

\item From the point of view of the geometry of Banach spaces, renorming a
finite-dimensional space amounts to choosing a different convex body
symmetric about the origin. Thus the study of the Lebesgue differentiation
theorem for arbitrary equivalent norms in infinite dimensions naturally
involves dimension-free maximal inequalities for averages over general
convex bodies. The main idea of this paper is to use
condition~\ref{cond:spec} of Theorem~\ref{thm:B} to reduce estimates
for infinite-dimensional Gaussian ball averages to maximal estimates
for convex bodies with respect to the product measure
$\mathcal L^{n-1}\otimes\gamma_{5L+1}$, as in \eqref{local:prod}.
Here, as the radius of the ball tends to zero, the dimension of the
Lebesgue measure factor tends to infinity, while that of the Gaussian
measure factor remains fixed throughout. By using Theorem~\ref{thm:A}
to establish the maximal inequality in Lemma~\ref{mixed}, we are able
to apply dimension-free estimates from classical harmonic analysis
to the study of differentiation of measures under renorming in
infinite-dimensional spaces.
\end{enumerate}

The rest of this paper is organized as follows.
In Section~\ref{sec:prelim} we introduce the basic notation and prove
some preliminary results on continuity of Gaussian ball averages,
smooth approximation, weighted divergence estimates, and trace moment
estimates for random matrices. In Section~\ref{sec:A} we study
conditional couplings of strongly log-concave distributions and an
integration by parts formula for Gaussian convolutions. We establish
dimension-free maximal inequalities and short $2$-variation estimates
for the averaging operators associated with log-concave probability
measures with barycenter at the origin, thereby proving Theorem~\ref{thm:A}.
In Section~\ref{sec:B} we establish a local maximal inequality for
Gaussian ball averages, prove the sufficiency and necessity of the
spectral condition in Theorem~\ref{thm:B}, and study the topological
properties of the set of equivalent norms for
which the $L^1$ differentiation theorem fails, thus completing the proof
of Theorem~\ref{thm:C}.

\section{Notation and preliminary lemmas}\label{sec:prelim}

We write $\NN\deq\{1,2,\ldots\}$ and denote Lebesgue measure on $\R^d$ by $\mathcal L^d$. The symbol $|\cdot|$ denotes either the Euclidean norm or Lebesgue measure. For $\mathbf{v}\in\R^d$, we write $|\mathbf{v}|_\infty\deq\max\limits_{1\le i\le d}|v_i|$.
For $1\le p\le\infty$, we denote by $p'$ the conjugate exponent, so that $\frac{1}{p}+\frac{1}{p'}=1$, with the convention $\frac{1}{\infty}\deq0$.
The constants $C,c>0$ may change from formula to formula, and subscripts indicate the quantities on which they depend.

Unless a measure is specified, $L^p$ norms on $\R^n$ are taken with respect to Lebesgue measure, and we use finite-valued Borel representatives of $L^p$ functions.

If a probability measure $\mu$ on $\R^n$ satisfies, for every pair of nonempty compact sets $E,F\subset\R^n$ and every $0<\theta<1$,
\[
 \mu((1-\theta)E+\theta F)\ge\mu(E)^{1-\theta}\mu(F)^\theta ,
\]
we call $\mu$ log-concave. We call a density $b$ log-concave if $\log b$ is concave, with the convention $\log0\deq-\infty$, as in~\cite[pp.~48--49, Definitions~2.1 and~2.4]{SW}. By inner regularity, the same inequality holds for arbitrary nonempty Borel sets $E,F$, with inner measure on the left.

We write $\gamma_n\deq N(\mathbf{0},I_n)$ and denote its density by $\varphi_n$. We adopt the conventions $\R^0\deq\{\mathbf{0}\}$, $\mathcal L^0\deq\delta_0$, $\gamma_0\deq\delta_0$, $|\mathbf{0}|_\infty\deq0$, and $\varphi_0(\mathbf{0})\deq1$.
We denote the law of a random element $b$ by $\PP_b$ and the joint law of $(b,c)$ by $\PP_{b,c}$.
On a product probability space, $\E_b$ denotes expectation in the variable $b$ alone.
When the subscript is a probability measure $\eta$, the quantities $\E_\eta,\Var_\eta,\Cov_\eta$ are all computed with respect to $\eta$.

We write $A^*$ for the conjugate transpose of a matrix $A$ and $T^*$ for the adjoint of a linear operator $T$.
For real random column vectors $\mathbf{Z},\mathbf{W}$ with finite second moments, let
\[
 \Cov(\mathbf{Z},\mathbf{W})\deq\E[(\mathbf{Z}-\E\mathbf{Z})(\mathbf{W}-\E\mathbf{W})^*],\qquad \Cov(\mathbf{Z})\deq\Cov(\mathbf{Z},\mathbf{Z}).
\]
We call an $\R^n$-valued random vector $\mathbf{Z}$ isotropic if $\E\mathbf{Z}=\mathbf{0}$ and $\Cov(\mathbf{Z})=I_n$.
For real symmetric matrices $A,B$, we write $A\preceq B$ if $B-A$ is positive semidefinite.
We denote by $\ind_E(A)$ the spectral projection of a real symmetric matrix $A$ associated with a Borel set $E\subset\R$.
For a real symmetric matrix $A$ of order $n$, we denote its eigenvalues, counted with multiplicity, by $\lambda_1(A)\ge\cdots\ge\lambda_n(A)$.
If $A\succeq0$ and $q>0$, then $A^q$ acts on the eigenspace corresponding to $\lambda$ as $\lambda^q$ times the identity.
For $A\in\R^{d\times n}$ and $1\le b<\infty$, the operator norm, the Schatten $b$-norm, and the Hilbert--Schmidt norm are given, respectively, by
\[
 \|A\|_{\mathrm{op}}\deq\sup\limits_{\substack{\mathbf{v}\in\R^n\\|\mathbf{v}|\le1}}|A\mathbf{v}|,\quad
 \|A\|_{S_b}\deq\big(\operatorname{tr}[(A^*A)^{\frac{b}{2}}]\big)^{\frac{1}{b}},\quad
 |A|_{\mathrm{HS}}\deq\|A\|_{S_2}.
\]
For $\mathbf{f}:\R^d\to\R^m$, let $\operatorname{Lip}(\mathbf{f})$ denote its least Lipschitz constant. For $1\le i\le m$ and $1\le j\le d$, write $(D\mathbf{f})_{ij}\deq\partial_j f_i$. For $j\in\NN$, put
\[
 |D^j\mathbf{f}|_{\mathrm{HS}}^2\deq
 \sum\limits_{a=1}^{m}\sum\limits_{i_1,\ldots,i_j=1}^{d}
 |\partial_{i_1}\cdots\partial_{i_j}f_a|^2 .
\]
Let $1\le p\le\infty$ and let $\eta$ be a probability measure on $\R^d$ with a positive continuous density. We write
\[
 W^{1,p}(\eta)\deq
 \{f\in L^p(\eta):\partial_j f\in L^p(\eta),\ 1\le j\le d\},
\]
where $\partial_j f$ is the weak derivative with respect to Lebesgue measure.
We use the same definition componentwise for vector- and matrix-valued functions. The subscript $\loc$ means that the corresponding integrability conditions hold on every relatively compact open subset.
For a metric space $S$, we equip the space $C_b(S)$ of bounded continuous functions with the norm $\|f\|_\infty\deq\sup\limits_{x\in S}|f(x)|$.
For a finite signed measure $\lambda$ on $\R^n$, $f\in L^1(\R^n)$, and $\mathbf{\bm{\xi}}\in\R^n$, our Fourier transform convention is
\begin{equation}\label{pre:fourier}
 \widehat\lambda(\mathbf{\bm{\xi}})\deq\int\limits_{\R^n}e^{-\mathrm i\langle \mathbf{x},\mathbf{\bm{\xi}}\rangle}\dd\lambda(\mathbf{x}),
 \qquad \widehat f(\mathbf{\bm{\xi}})\deq\int\limits_{\R^n}e^{-\mathrm i\langle \mathbf{x},\mathbf{\bm{\xi}}\rangle}f(\mathbf{x})\dd\mathbf{x} .
\end{equation}

\needspace{9\baselineskip}
\subsection{Continuity of Gaussian ball averages}\label{sec:continuity}
For $\mathbf{x}\in H$ and $j\in\NN$, write $x_j\deq\langle\mathbf{x},\mathbf{e}_j\rangle_H$, where $\mathbf{e}_j$ is as in~\eqref{eq:gaussian}.

\begin{lem}\label{pre:sphere}
Let $\mathbf{x}\in H$, $N\in\mathcal N$, and $r>0$. Then $P\{\mathbf{y}:N(\mathbf{y}-\mathbf{x})=r\}=0$.
Suppose that $(N_j)_{j\in\NN}\subset\mathcal N$ and $(r_j)_{j\in\NN}\subset(0,\infty)$. If $d(N_j,N)\to0$ and $r_j\to r$, then for every $f\in L^1(H,P)$,
\begin{equation}\label{eq:radial-continuity}
 A_{r_j}^{N_j}f(\mathbf{x})\longrightarrow A_r^N f(\mathbf{x}),\qquad
 \Omega_{r_j}^{N_j}f(\mathbf{x})\longrightarrow\Omega_r^N f(\mathbf{x}).
\end{equation}
\end{lem}
\begin{proof}
For $t>0$, we have $P(B_N(\mathbf{x},t))>0$. Since $H$ is separable and complete, $P$ is a Radon measure~\cite[p.~374, Definition~A.3.10(iii) and Theorem~A.3.11]{Bog}. For $0<\theta<1$, the triangle inequality and the log-concavity of Gaussian measures~\cite[p.~239, Definition~1.1, and p.~243, Corollary~2.1]{Borell} give
\[
 \begin{gathered}
 (1-\theta)B_N(\mathbf{x},r)+\theta B_N(\mathbf{x},t)
 \subseteq B_N(\mathbf{x},(1-\theta)r+\theta t),\\
 P(B_N(\mathbf{x},(1-\theta)r+\theta t))\ge P(B_N(\mathbf{x},r))^{1-\theta}P(B_N(\mathbf{x},t))^\theta .
 \end{gathered}
\]
Thus $t\mapsto\log P(B_N(\mathbf{x},t))$ is finite and concave on $(0,\infty)$, hence continuous~\cite[p.~82, Theorem~10.1]{Rockafellar}. It follows that
\[
 P\{\mathbf{y}:N(\mathbf{y}-\mathbf{x})=r\}
 =\lim\limits_{\delta\downarrow0}\big(P(B_N(\mathbf{x},r+\delta))-P(B_N(\mathbf{x},r))\big)=0 .
\]
By \eqref{eq:metric},
\[
 B_N(\mathbf{x},e^{-d(N_j,N)}r_j)\subseteq B_{N_j}(\mathbf{x},r_j)
 \subseteq B_N(\mathbf{x},e^{d(N_j,N)}r_j).
\]
Since $e^{\pm d(N_j,N)}r_j\to r$, we have $\ind_{B_{N_j}(\mathbf{x},r_j)}\to\ind_{B_N(\mathbf{x},r)}$ pointwise off the sphere $\{\mathbf{y}:N(\mathbf{y}-\mathbf{x})=r\}$.
For $g\in\{1,f,|f-f(\mathbf{x})|\}$, dominated convergence gives
\[
 \int\limits_{B_{N_j}(\mathbf{x},r_j)}g\dd P
 \longrightarrow\int\limits_{B_N(\mathbf{x},r)}g\dd P .
\]
Since $P(B_N(\mathbf{x},r))>0$, the definitions in~\eqref{eq:averages} now give~\eqref{eq:radial-continuity}.
\end{proof}

\needspace{9\baselineskip}
\subsection{Smooth approximation and a weighted divergence estimate}\label{sec:divergence}
\needspace{3.7\baselineskip}
\begin{lem}\label{pre:smooth}
Let $\eta$ be a probability measure on $\R^d$ with a positive continuous density $b$. For every $m\in\NN$,
\begin{equation}\label{pre:approx}
 \overline{C_c^\infty(\R^d,\R^m)}^{\,W^{1,2}(\eta,\R^m)}=W^{1,2}(\eta,\R^m).
\end{equation}
\end{lem}
\begin{proof}
Fix $\mathbf{w}\in W^{1,2}(\eta,\R^m)$ and choose $\chi\in C_c^\infty(\R^d)$ such that $0\le\chi\le1$ and $\chi(\mathbf{x})=1$ whenever $|\mathbf{x}|\le1$. For $n\in\NN$, set $\chi_n(\mathbf{x})\deq\chi(\frac{\mathbf{x}}{n})$. Since $b$ has a positive lower bound on every nonempty compact set, $\mathbf{w}\in W^{1,2}_{\loc}(\R^d,\R^m)$. Applying the product rule for weak derivatives~\cite[p.~246, \S5.2.3, Theorem~1(iv), (7)]{Evans} on a bounded open set containing $\supp\chi_n$, we obtain
\[
 \begin{aligned}
 D(\chi_n\mathbf{w})&=\chi_n D\mathbf{w}+\mathbf{w}(\nabla\chi_n)^*,\\
 \|\chi_n\mathbf{w}-\mathbf{w}\|_{W^{1,2}(\eta)}
 &\le\left(\int\limits_{|\mathbf{x}|>n}
 (|\mathbf{w}|^2+|D\mathbf{w}|_{\mathrm{HS}}^2)\dd\eta\right)^{\frac{1}{2}}
 +\frac{\|\nabla\chi\|_\infty}{n}\|\mathbf{w}\|_{L^2(\eta)}
 \longrightarrow0 .
 \end{aligned}
\]
Choose a nonnegative $\psi\in C_c^\infty(\R^d)$ such that $\supp\psi\subset\{|\mathbf{x}|<1\}$ and $\int\limits_{\R^d}\psi\dd\mathbf{x}=1$. For $0<\varepsilon<1$, set $\psi_\varepsilon(\mathbf{x})\deq\varepsilon^{-d}\psi(\frac{\mathbf{x}}{\varepsilon})$. Fix $n\in\NN$ and choose a closed ball $K_n$ containing $\supp\chi_n+\{|\mathbf{x}|\le1\}$. Since $\min\limits_{\mathbf{x}\in K_n}b(\mathbf{x})>0$, we have $\chi_n\mathbf{w}\in W^{1,2}(\R^d,\R^m)$. Since $\psi_\varepsilon*(\chi_n\mathbf{w})$ and $\chi_n\mathbf{w}$ are both supported in $K_n$, the theorem on local approximation by smooth functions~\cite[pp.~249--250, \S5.3.1, Theorem~1]{Evans} gives, as $\varepsilon\downarrow0$,
\[
 \|\psi_\varepsilon*(\chi_n\mathbf{w})-\chi_n\mathbf{w}\|_{W^{1,2}(\eta)}
 \le\Big(\max\limits_{\mathbf{x}\in K_n}b(\mathbf{x})\Big)^{\frac{1}{2}}
 \|\psi_\varepsilon*(\chi_n\mathbf{w})-\chi_n\mathbf{w}\|_{W^{1,2}(\R^d)}
 \longrightarrow0 .
\]
Thus each $\chi_n\mathbf{w}$ belongs to the closed set on the left of~\eqref{pre:approx}, and letting $n\to\infty$ proves the lemma.
\end{proof}

\needspace{3.7\baselineskip}
\begin{lem}\label{br:divlemma}
Let $U\in C^2(\R^d)$ and let $\eta$ be a probability measure such that
\begin{equation}\label{pre:potential}
 \dd\eta(\mathbf{x})=e^{-U(\mathbf{x})}\dd\mathbf{x},\qquad
 \mathbf{S}\deq\nabla U,\qquad H\deq D^2U,\qquad
 \sup\limits_{\mathbf{x}\in\R^d}\|H(\mathbf{x})\|_{\mathrm{op}}<\infty.
\end{equation}
For $\mathbf{w}\in W^{1,2}(\eta,\R^d)$, define the weighted divergence by
\begin{equation}\label{br:divdef}
 \mathfrak d \mathbf{w}\deq\langle \mathbf{S},\mathbf{w}\rangle-\operatorname{div}\mathbf{w}.
\end{equation}
If the columns of a matrix field $A=[\mathbf{w}_1,\ldots,\mathbf{w}_l]$ satisfy $\mathbf{w}_i\in W^{1,2}(\eta,\R^d)$, write $\mathfrak d A\deq(\mathfrak d \mathbf{w}_i)_{i=1}^l$.
Then for every $\mathbf{w}\in W^{1,2}(\eta,\R^d)$ we have $\mathfrak d \mathbf{w}\in L^2(\eta)$ and
\begin{equation}\label{drf:div}
 \E_\eta|\mathfrak d \mathbf{w}|^2
 =\E_\eta\langle H \mathbf{w},\mathbf{w}\rangle+\E_\eta\operatorname{tr}((D \mathbf{w})^2)
 \le \E_\eta\langle H \mathbf{w},\mathbf{w}\rangle+\E_\eta|D \mathbf{w}|_{\mathrm{HS}}^2 .
\end{equation}
\end{lem}
\begin{proof}
For smooth, compactly supported vector fields $\mathbf{w}$, the identity in~\eqref{drf:div} is given in~\cite[p.~1870, (2.15)]{brBZ}. By the Cauchy--Schwarz inequality,
\[
 \operatorname{tr}((D \mathbf{w})^2)=
 \sum\limits_{i=1}^{d}\sum\limits_{j=1}^{d}\partial_i w_j\,\partial_j w_i
 \le\sum\limits_{i=1}^{d}\sum\limits_{j=1}^{d}|\partial_i w_j|^2=|D \mathbf{w}|_{\mathrm{HS}}^2 .
\]
For a general $\mathbf{w}\in W^{1,2}(\eta,\R^d)$, use Lemma~\ref{pre:smooth}, formula~\eqref{pre:approx}, to choose $\mathbf{w}_n\in C_c^\infty(\R^d,\R^d)$ such that $\mathbf{w}_n\to\mathbf{w}$ in $W^{1,2}(\eta,\R^d)$.
Applying~\eqref{drf:div} to $\mathbf{w}_n-\mathbf{w}_l$ gives, for all positive integers $n,l$,
\[
 \|\mathfrak d(\mathbf{w}_n-\mathbf{w}_l)\|_{L^2(\eta)}^2
 \le \sup\limits_{\mathbf{x}\in\R^d}\|H(\mathbf{x})\|_{\mathrm{op}}\,\|\mathbf{w}_n-\mathbf{w}_l\|_{L^2(\eta)}^2
       +\E_\eta|D(\mathbf{w}_n-\mathbf{w}_l)|_{\mathrm{HS}}^2 .
\]
Hence $\mathfrak d\mathbf{w}_n\to h$ in $L^2(\eta)$. On each closed ball $K\subset\R^d$, we obtain from~\eqref{br:divdef} that
\[
 \begin{aligned}
 &\|\mathfrak d\mathbf{w}_n-\mathfrak d\mathbf{w}\|_{L^2(K,\eta)}\\
 &\quad\le \max\limits_{\mathbf{x}\in K}|\mathbf{S}(\mathbf{x})|\,\|\mathbf{w}_n-\mathbf{w}\|_{L^2(\eta)}
 +\sqrt d\,\|D\mathbf{w}_n-D\mathbf{w}\|_{L^2(\eta)}
 \longrightarrow0 .
 \end{aligned}
\]
Thus $h=\mathfrak d\mathbf{w}$ almost everywhere. By \eqref{pre:potential} and convergence in $W^{1,2}$, we may apply~\eqref{drf:div} to $\mathbf{w}_n$ and let $n\to\infty$.
\end{proof}

\needspace{11\baselineskip}
\subsection{Trace moment bounds for random matrices}\label{sec:trace}
\needspace{3.7\baselineskip}
\begin{lem}\label{mg:abstract}
Let $d,m\in\NN$, let $(E,\mathcal E,\beta)$ be a probability space, and let $b\sim\beta$ and $\mathbf{g}\sim\gamma_d$ be independent.
Let $\mathbf{U}:E\times\R^d\to\R^m$ be jointly measurable. Suppose that $0<L<\infty$, that $\operatorname{Lip}(\mathbf{U}(b,\cdot))\le L$ for $\beta$-almost every $b$, that $\E_{\mathbf{g},b}|\mathbf{U}(b,\mathbf{g})|^2<\infty$, and that for every $h\in L^2(\beta)$,
\begin{equation}\label{mg:gram}
 \E_{\mathbf{g}}|\E_b \mathbf{U}(b,\mathbf{g})h(b)|^2\le L^2\|h\|_{L^2(\beta)}^2 .
\end{equation}
For $\mathbf{x}\in\R^d$, put $C(\mathbf{x})\deq\E_b[\mathbf{U}(b,\mathbf{x})\mathbf{U}(b,\mathbf{x})^*]$. There is an absolute constant $C_*>0$ such that, for every $1\le q<\infty$,
\begin{equation}\label{mg:all}
 \E_{\mathbf{g}}\operatorname{tr}[C(\mathbf{g})^q]
 \le e^{C_* q^2} L^{2q-2}\E_{\mathbf{g}}\operatorname{tr}[C(\mathbf{g})].
\end{equation}
\end{lem}

\begin{proof}
Replacing $\mathbf{U}(b,\cdot)$ by $\frac{\mathbf{U}(b,\cdot)}{L}$ and setting $\mathbf{U}(b,\cdot)\deq\mathbf{0}$ on a $\beta$-null set, we may assume that $L=1$ and that each $\mathbf{U}(b,\cdot)$ is $1$-Lipschitz.
Choose $(D_j)_{j\ge1}$ so that
\[
 \{D_j:j\ge1\}=\big\{\{b:(\mathbf{U}(b,\mathbf{x}))_i\le r\}: \mathbf{x}\in\mathbb Q^d,\ 1\le i\le m,\ r\in\mathbb Q\big\}.
\]
For $l\in\NN$, put $\mathcal E_l\deq\sigma(D_1,\ldots,D_l)$. Given $\mathbf{x}\in\R^d$, take a sequence $\mathbf{x}_j\to\mathbf{x}$ in $\mathbb Q^d$. Then
\[
 \mathbf{U}(b,\mathbf{x})
 =\lim\limits_{j\to\infty}\mathbf{U}(b,\mathbf{x}_j),\qquad
 b\mapsto\mathbf{U}(b,\mathbf{x})\text{ is }\bigvee\limits_{l\in\NN}\mathcal E_l\text{-measurable}.
\]
By Fubini's theorem, we can choose $\mathbf{x}_0\in\R^d$ with $\E_b|\mathbf{U}(b,\mathbf{x}_0)|^2<\infty$. Thus
\[
 \E_b|\mathbf{U}(b,\mathbf{x})|^2\le 2\E_b|\mathbf{U}(b,\mathbf{x}_0)|^2+2|\mathbf{x}-\mathbf{x}_0|^2<\infty.
\]
By~\cite[pp.~164--165, Theorem~8.1]{Kallenberg} we may define
\[
 \mathbf{U}^{(l)}(\mathbf{x})\deq\E_b[\mathbf{U}(b,\mathbf{x})\mid\mathcal E_l],\qquad
 C_l(\mathbf{x})\deq\E_b[\mathbf{U}^{(l)}(\mathbf{x})\mathbf{U}^{(l)}(\mathbf{x})^*].
\]
For every atom $D$ of $\mathcal E_l$ and every $b\in D$, take the version
\[
 \mathbf{U}^{(l)}(\mathbf{x})(b)\deq
 \begin{cases}
 \frac{1}{\beta(D)}\int\limits_D \mathbf{U}(a,\mathbf{x})\dd\beta(a),&\beta(D)>0,\\
 \mathbf{0},&\beta(D)=0.
 \end{cases}
\]
Since $\operatorname{Lip}(\mathbf{U}(a,\cdot))\le1$, we have $|\mathbf{U}^{(l)}(\mathbf{x})(b)-\mathbf{U}^{(l)}(\mathbf{y})(b)|\le|\mathbf{x}-\mathbf{y}|$.
For $h\in L^2(\beta)$, it follows from~\eqref{mg:gram} that
\[
 \begin{aligned}
 \E_{\mathbf{g}}\big|\E_b[\mathbf{U}^{(l)}(\mathbf{g})h]\big|^2
 &=\E_{\mathbf{g}}\big|\E_b[\mathbf{U}(b,\mathbf{g})\E_b[h\mid\mathcal E_l]]\big|^2\\
 &\le \|\E_b[h\mid\mathcal E_l]\|_{L^2(\beta)}^2\le \|h\|_{L^2(\beta)}^2.
 \end{aligned}
\]
For each $\mathbf{x}\in\R^d$, the $L^2$ martingale convergence theorem~\cite[pp.~198--199, Corollary~9.23 and Theorem~9.24]{Kallenberg} and the orthogonality property of conditional expectation~\cite[p.~164, definition preceding Theorem~8.1, and p.~165, proof of that theorem]{Kallenberg} give
\[
 \begin{aligned}
 C(\mathbf{x})-C_l(\mathbf{x})
 &=\E_b\big[(\mathbf{U}(b,\mathbf{x})-\mathbf{U}^{(l)}(\mathbf{x})(b))
          (\mathbf{U}(b,\mathbf{x})-\mathbf{U}^{(l)}(\mathbf{x})(b))^*\big]\succeq0,\\
 \operatorname{tr}(C(\mathbf{x})-C_l(\mathbf{x}))
 &=\|\mathbf{U}(b,\mathbf{x})-\mathbf{U}^{(l)}(\mathbf{x})(b)\|_{L^2(\beta)}^2\longrightarrow0 .
 \end{aligned}
\]
If~\eqref{mg:all} holds when $b$ takes only finitely many values, then continuity of the eigenvalues~\cite[p.~181, Theorem~4.3.1, (4.3.2)]{HornJohnson} and Fatou's lemma give
\[
 \E_{\mathbf{g}}\operatorname{tr}[C(\mathbf{g})^q]\le
 \liminf\limits_{l\to\infty}\E_{\mathbf{g}}\operatorname{tr}[C_l(\mathbf{g})^q]
 \le e^{C_*q^2}\E_{\mathbf{g}}\operatorname{tr} C(\mathbf{g}).
\]

\stepnum{1} Suppose that $b$ takes the values $1,\ldots,s$, with $\PP(b=i)>0$ for each $1\le i\le s$. Set
\[
 B(\mathbf{x})\deq[\sqrt{\PP(b=i)}\mathbf{U}(i,\mathbf{x})]_{i=1}^s,\qquad
 C(\mathbf{x})=B(\mathbf{x})B(\mathbf{x})^*.
\]
For $\mathbf{v}\in\R^s$, take $h(i)=\frac{v_i}{\sqrt{\PP(b=i)}}$ in~\eqref{mg:gram}.
By Rademacher's theorem~\cite[p.~278, remark after Theorem~4, and pp.~279--280, Theorems~5 and~6]{Evans}, for each $1\le i\le s$ the classical and weak derivatives agree almost everywhere, and $\|D_{\mathbf{x}}\mathbf{U}(i,\mathbf{x})\|_{\mathrm{op}}\le1$ almost everywhere. Thus
\begin{align*}
 \E|B(\mathbf{g})\mathbf{v}|^2&\le|\mathbf{v}|^2,\qquad \E[B(\mathbf{g})^*B(\mathbf{g})]\preceq I_s,\\
 \sum\limits_{j=1}^d \partial_j B(\mathbf{x})\partial_j B(\mathbf{x})^*&=\sum\limits_{i=1}^s\PP(b=i) D_{\mathbf{x}}\mathbf{U}(i,\mathbf{x})D_{\mathbf{x}}\mathbf{U}(i,\mathbf{x})^*\preceq I_m.
\end{align*}
Let $\mathbf{W}$ be a standard $d$-dimensional Brownian motion, put $\mathbf{g}\deq\mathbf{W}_1$, let $\mathcal F_t$ denote the completion of its natural filtration~\cite[p.~488, Appendix~B.1]{brBGL}, and write $\E_t[\cdot]\deq\E[\cdot\mid\mathcal F_t]$.
For $0\le t<1$ and $1\le j\le d$, set
\[
 \mathbf{\bm{\xi}}\deq\frac{\mathbf{g}-\mathbf{W}_t}{\sqrt{1-t}},\quad A_t\deq\E_t[B(\mathbf{g})^*B(\mathbf{g})],\quad
 J_j\deq\E_t[B(\mathbf{g})^*\partial_j B(\mathbf{g})] .
\]
By independence of the Brownian increments~\cite[p.~50, Definition~3.11 and the discussion that follows]{LeGall}, we have $\mathbf{\bm{\xi}}\sim\gamma_d$, and $\mathbf{\bm{\xi}}$ is independent of $\mathcal F_t$. Thus $A_t=F(t,\mathbf{W}_t)$, where
\[
 F(t,\mathbf{x})\deq\int\limits_{\R^d} B(\mathbf{x}+\sqrt{1-t}\,\mathbf{z})^*B(\mathbf{x}+\sqrt{1-t}\,\mathbf{z})\dd\gamma_d(\mathbf{z}).
\]
Since $B$ grows at most linearly and has bounded weak derivatives, the heat equation~\cite[pp.~78--79, (2.1.1) and (2.1.2)]{brBGL} (at time $\frac{1-t}{2}$) and Gaussian integration by parts~\cite[p.~107, (2.7.7)]{brBGL} (extended to $W^{1,2}(\gamma_d)$ by~\eqref{pre:approx}) give
\[
 \partial_t F+\frac{1}{2}\Delta_{\mathbf{x}} F=0,\qquad
 \partial_{x_j}F(t,\mathbf{W}_t)=J_j+J_j^* .
\]
Applying It\^o's formula~\cite[p.~113, Theorem~5.10, and p.~117]{LeGall} entrywise to $F(t,\mathbf{W}_t)$ yields $\dd A_t=\sum\limits_{j=1}^d(J_j+J_j^*)\dd W_t^j$. By conditional Jensen's inequality~\cite[p.~168, after (4)]{Kallenberg}, for every $q\ge1$ we have
\begin{equation}\label{mg:moments}
 \sup\limits_{0\le t<1}\E\Big(|A_t|_{\mathrm{HS}}^q+\sum\limits_{j=1}^{d}|J_j|_{\mathrm{HS}}^q\Big)<\infty .
\end{equation}
The matrices $A_t$ and $J_1,\ldots,J_d$ satisfy
\begin{equation}\label{mg:both}
 \sum\limits_{j=1}^{d} J_jJ_j^*\preceq A_t,\qquad
 \sum\limits_{j=1}^{d} J_j^*(A_t+(1-t)I_s)^{-1}J_j\preceq (1-t)^{-1}A_t .
\end{equation}
For $\mathbf{v}\in\R^s$, conditional Jensen's inequality~\cite[p.~168, after (4)]{Kallenberg} gives
\[
 |J_j^*\mathbf{v}|^2=\big|\E_t[\partial_j B(\mathbf{g})^*B(\mathbf{g})\mathbf{v}]\big|^2
 \le\E_t|\partial_j B(\mathbf{g})^*B(\mathbf{g})\mathbf{v}|^2 .
\]
Summing over $1\le j\le d$ and using the arbitrariness of $\mathbf{v}$, we obtain
\[
 \sum\limits_{j=1}^{d} J_jJ_j^*
 \preceq \E_t\left[B(\mathbf{g})^*\left(\sum\limits_{j=1}^{d} \partial_j B(\mathbf{g})\partial_j B(\mathbf{g})^*\right)B(\mathbf{g})\right]
 \preceq \E_t[B(\mathbf{g})^*B(\mathbf{g})]=A_t .
\]
Fix $\mathbf{v},\mathbf{h}_1,\ldots,\mathbf{h}_d\in\R^s$.
Fix $\mathbf{W}_t$. For each $1\le l\le m$, taking $\eta=\gamma_d$ and $\mathbf{w}(\mathbf{\bm{\xi}})=((B(\mathbf{g})\mathbf{h}_j)_l)_{j=1}^d$ in~\eqref{drf:div} and then summing over $l$, we obtain
\begin{align*}
 &\E_t\left|\sum\limits_{j=1}^{d}(\xi_j B(\mathbf{g})\mathbf{h}_j-\partial_{\xi_j}(B(\mathbf{g})\mathbf{h}_j))\right|^2\\
 &\quad=\sum\limits_{j=1}^{d} \mathbf{h}_j^* A_t \mathbf{h}_j\\
   &\qquad+\E_t\sum\limits_{a=1}^{d}\sum\limits_{j=1}^{d}\langle\partial_{\xi_a}(B(\mathbf{g})\mathbf{h}_j),\partial_{\xi_j}(B(\mathbf{g})\mathbf{h}_a)\rangle,\\
 &\sum\limits_{a=1}^{d}\sum\limits_{j=1}^{d}\langle\partial_{\xi_a}(B(\mathbf{g})\mathbf{h}_j),\partial_{\xi_j}(B(\mathbf{g})\mathbf{h}_a)\rangle\\
 &\quad= (1-t)\sum\limits_{i=1}^{s}\sum\limits_{l=1}^{s}\sqrt{\PP(b=i)\PP(b=l)}\\
 &\qquad{}\times\Big\langle D_{\mathbf{x}}\mathbf{U}(i,\mathbf{g})\big((\mathbf{h}_j)_l\big)_{j=1}^d,D_{\mathbf{x}}\mathbf{U}(l,\mathbf{g})\big((\mathbf{h}_j)_i\big)_{j=1}^d\Big\rangle\\
 &\quad\le (1-t)\Big(\sum\limits_{i=1}^{s}\sqrt{\PP(b=i)}|\big((\mathbf{h}_j)_i\big)_{j=1}^d|\Big)^2\le (1-t)\sum\limits_{j=1}^{d}|\mathbf{h}_j|^2.
\end{align*}
Since $B(\mathbf{g})\mathbf{v}$ and each $B(\mathbf{g})\mathbf{h}_j$ are Lipschitz functions of $\mathbf{\bm{\xi}}$, they belong to $W^{1,2}(\gamma_d,\R^m)$, and $\partial_{\xi_j}(B(\mathbf{g})\mathbf{v})=\sqrt{1-t}\,\partial_j B(\mathbf{g})\mathbf{v}$. By \eqref{pre:approx}, Gaussian integration by parts~\cite[p.~107, (2.7.7)]{brBGL}, and the Cauchy--Schwarz inequality, we obtain
\begin{align*}
 (1-t)\left|\sum\limits_{j=1}^{d}\langle J_j\mathbf{v},\mathbf{h}_j\rangle\right|^2
 &=\left|\E_t\left\langle B(\mathbf{g})\mathbf{v},\sum\limits_{j=1}^{d}(\xi_j B(\mathbf{g})\mathbf{h}_j-\partial_{\xi_j}(B(\mathbf{g})\mathbf{h}_j))\right\rangle\right|^2\\
 &\le (\mathbf{v}^*A_t\mathbf{v})\sum\limits_{j=1}^{d} \mathbf{h}_j^*(A_t+(1-t)I_s)\mathbf{h}_j .
\end{align*}
For $1\le j\le d$, take
\[
 \mathbf{h}_j\deq(A_t+(1-t)I_s)^{-1}J_j\mathbf{v},\qquad
 D_{\mathbf{v}}\deq\sum\limits_{j=1}^{d}\langle J_j\mathbf{v},(A_t+(1-t)I_s)^{-1}J_j\mathbf{v}\rangle\ge0 .
\]
Then $(1-t)D_{\mathbf{v}}^2\le(\mathbf{v}^*A_t\mathbf{v})D_{\mathbf{v}}$, so $(1-t)D_{\mathbf{v}}\le\mathbf{v}^*A_t\mathbf{v}$. Since $\mathbf{v}$ was arbitrary, this proves~\eqref{mg:both}.

\stepnum{2} For integers $p\ge1$, put $F_p(t)\deq\E\operatorname{tr} A_t^p$, so that $F_1(t)=\E\operatorname{tr}C(\mathbf{g})$ by the definition of conditional expectation~\cite[pp.~164--165, Theorem~8.1]{Kallenberg}.
Fix an integer $p\ge2$. By Weyl's inequality~\cite[p.~181, Theorem~4.3.1, and p.~367, second exercise following Corollary~6.3.4]{HornJohnson} and the spectral decomposition, for every real symmetric matrix $D$ of order $s$ and $1\le i\le s$ we have
\[
\begin{gathered}
 |\lambda_i(A_t)-\lambda_i(D)|\le\|A_t-D\|_{\mathrm{op}},\\
 P_i(A_t)\deq\ind_{\{\lambda_i(A_t)\}}(A_t)=
 \lim\limits_{h\to\infty}\big(I_s+h(A_t-\lambda_i(A_t)I_s)^2\big)^{-1}.
\end{gathered}
\]
Thus $P_i$ is a Borel map. For $i=1,\ldots,s$, define successively
\[
 \begin{aligned}
 R_i&\deq P_i(A_t)\Big(I_s-\sum\limits_{j=1}^{i-1}\mathbf{v}_j\mathbf{v}_j^*\Big),\\
 l_i&\deq\min\limits\{1\le l\le s: R_i\mathbf{e}_l\ne\mathbf{0}\},\qquad
 \mathbf{v}_i\deq\frac{R_i\mathbf{e}_{l_i}}{|R_i\mathbf{e}_{l_i}|},
 \end{aligned}
\]
where $(\mathbf{e}_l)_{l=1}^s$ is the standard basis of $\R^s$. Since $\operatorname{rank} R_i=\#\{i\le j\le s:\lambda_j(A_t)=\lambda_i(A_t)\}\ge1$, the vectors $(\mathbf{v}_i)_{i=1}^s$ form an orthonormal basis of $\R^s$, and for every $i$, we have $A_t\mathbf{v}_i=\lambda_i(A_t)\mathbf{v}_i$ and $\mathbf{v}_i$ is a Borel function of $A_t$. In this basis, for $a,b\ge0$ and $1\le i,l\le s$, put
\[
 H_p(a,b)\deq\sum\limits_{h=0}^{p-2}a^h b^{p-2-h},\qquad
 d_{il}\deq\sum\limits_{j=1}^{d}|(J_j)_{il}|^2 .
\]
For real symmetric matrices $A,S$ of order $s$, the product rule and cyclicity of the trace give
\[
 D^2(\operatorname{tr}A^p)[S,S]=p\sum\limits_{h=0}^{p-2}\operatorname{tr}(A^h S A^{p-2-h}S) .
\]
Write $J_j$ as $J_j(t)$ for $1\le j\le d$. By \eqref{mg:moments} and the Cauchy--Schwarz inequality,
\[
 \begin{aligned}
 &\E\sum\limits_{j=1}^d\int\limits_0^t
 |\operatorname{tr}(A_u^{p-1}(J_j(u)+J_j(u)^*))|^2\dd u\\
 &\qquad\le 4\int\limits_0^t \E\Big[|A_u|_{\mathrm{HS}}^{2p-2}
 \sum\limits_{j=1}^d |J_j(u)|_{\mathrm{HS}}^2\Big]\dd u<\infty .
 \end{aligned}
\]
It\^o's formula~\cite[p.~113, Theorem~5.10]{LeGall} and the martingale property of the stochastic integral~\cite[pp.~105--106, (5.6) and (5.9), and p.~108, discussion following (5.13)]{LeGall} now give
\[
 F_p(t)-F_p(0)=\frac{p}{2}\int\limits_0^t\E
 \sum\limits_{j=1}^d\sum\limits_{h=0}^{p-2}
 \operatorname{tr}(A_u^h (J_j(u)+J_j(u)^*) A_u^{p-2-h}(J_j(u)+J_j(u)^*))\dd u .
\]
Taking the diagonal entries of both sides of~\eqref{mg:both} in the above orthonormal basis $(\mathbf{v}_i)_{i=1}^s$ and using the symmetry of $H_p$, we obtain, for almost every $0<t<1$,
\begin{align*}
 F_p'(t)
 &=\frac{p}{2}\E\sum\limits_{i=1}^{s}\sum\limits_{l=1}^{s}\sum\limits_{j=1}^{d} H_p(\lambda_i(A_t),\lambda_l(A_t))|(J_j+J_j^*)_{il}|^2\\
 &\le 2p\,\E\sum\limits_{i=1}^{s}\sum\limits_{l=1}^{s} H_p(\lambda_i(A_t),\lambda_l(A_t))d_{il},\\
 \sum\limits_{l=1}^{s} d_{il}&\le \lambda_i(A_t),\qquad
 \sum\limits_{i=1}^{s}\frac{d_{il}}{\lambda_i(A_t)+1-t}\le\frac{\lambda_l(A_t)}{1-t}.
\end{align*}
For $a,b\ge0$, we adopt the convention $0^0\deq1$. From
\[
 H_p(a,b)\le
 \begin{cases}
 (p-1)(2a)^{p-2},& b\le2a,\\
 b^{p-2}\displaystyle\sum\limits_{h=0}^{p-2}2^{-h}\le 2b^{p-2},& b>2a,
 \end{cases}
\]
and $\sum\limits_{l=1}^s d_{il}\le \lambda_i(A_t)$ we obtain
\begin{equation}\label{mg:Fp}
 F_p'\le Cp^2 2^p F_{p-1}+4p\,\E\sum\limits_{i=1}^{s}\sum\limits_{l=1}^{s} \lambda_l(A_t)^{p-2}d_{il}.
\end{equation}
Since $(p-2)\frac{1}{p-1}=\frac{p-2}{p-1}$ and $(p-1)\frac{p-2}{p-1}=p-2$, H\"older's inequality and~\eqref{mg:both} yield
\begin{equation}\label{mg:holder}
\begin{aligned}
 &\E\sum\limits_{i=1}^{s}\sum\limits_{l=1}^{s} \lambda_l(A_t)^{p-2}d_{il}\\
 &\quad\le\left(\E\sum\limits_{i=1}^{s}\sum\limits_{l=1}^{s}(\lambda_i(A_t)+1-t)^{p-2}d_{il}\right)^{\frac{1}{p-1}}\\
 &\qquad{}\times\left(\E\sum\limits_{i=1}^{s}\sum\limits_{l=1}^{s}\frac{\lambda_l(A_t)^{p-1}}{\lambda_i(A_t)+1-t}d_{il}\right)^{\frac{p-2}{p-1}}\\
 &\quad\le \big(2^{p-2}(F_{p-1}+\E\operatorname{tr}C(\mathbf{g}))\big)^{\frac{1}{p-1}}\left(\frac{F_p}{1-t}\right)^{\frac{p-2}{p-1}} .
\end{aligned}
\end{equation}
For $p=2$, inequality~\eqref{mg:holder} follows from $\E\sum\limits_{i,l=1}^{s}d_{il}\le\E\sum\limits_{i=1}^s \lambda_i(A_t)=\E\operatorname{tr}C(\mathbf{g})$.
Considering separately $x\ge2^p$ and $0\le x<2^p$, we find that $2^p x^{p-1}\le x^p+2^{p(p-1)}x$. Taking $x=\lambda_i(A_t)$, summing over $i$, and taking expectations, we get
\[
 \begin{aligned}
  2^pF_{p-1}&\le F_p+2^{p(p-1)}\E\operatorname{tr}C(\mathbf{g}),\\
  G_p&\deq F_p+2^{p^2}\E\operatorname{tr}C(\mathbf{g})\ge 2^{p-2}(F_{p-1}+\E\operatorname{tr}C(\mathbf{g})).
 \end{aligned}
\]
Hence~\eqref{mg:holder} gives
 \[
 \E\sum\limits_{i,l=1}^{s} \lambda_l(A_t)^{p-2}d_{il}\le
 G_p^{\frac{1}{p-1}}\left(\frac{G_p}{1-t}\right)^{\frac{p-2}{p-1}}=(1-t)^{-\frac{p-2}{p-1}}G_p .
\]
Substituting this bound into~\eqref{mg:Fp} yields
\[
 G_p'\le C(p^2+p (1-t)^{-\frac{p-2}{p-1}})G_p,\qquad
 \int\limits_{0}^{1}(p^2+p(1-t)^{-\frac{p-2}{p-1}})\dd t=p^2+p(p-1).
\]
Since $A_0\preceq I_s$, we have $F_p(0)\le \E\operatorname{tr}C(\mathbf{g})$. Gronwall's inequality~\cite[p.~664, Appendix~B.2(j), (15)--(16)]{Evans} gives
\[
 F_p(t)\le G_p(t)\le
 (1+2^{p^2}) \E\operatorname{tr}C(\mathbf{g})\exp\big(C(p^2+p(p-1))\big)\le e^{C'p^2}\E\operatorname{tr}C(\mathbf{g}).
\]
Since $\mathbf{g}=\lim\limits_{j\to\infty}\mathbf{W}_{1-2^{-j}}$, it follows from~\cite[p.~199, Theorem~9.24]{Kallenberg} that
\[
 A_{1-2^{-j}}\longrightarrow\E[B(\mathbf{g})^*B(\mathbf{g})\mid\bigvee\limits_{l\in\NN}\mathcal F_{1-2^{-l}}]=B(\mathbf{g})^*B(\mathbf{g})
 \quad\text{almost everywhere}.
\]
By the singular value decomposition~\cite[pp.~414--415, Theorem~7.3.5]{HornJohnson} and Fatou's lemma,
\[
 \E\operatorname{tr} C(\mathbf{g})^p=\E\operatorname{tr}\big[(B(\mathbf{g})^*B(\mathbf{g}))^p\big]
\le \liminf\limits_{j\to\infty} F_p(1-2^{-j})\le e^{Cp^2}\E\operatorname{tr} C(\mathbf{g}).
\]
For $q\ge1$, choose $p\deq\max\limits\{2,\lceil q\rceil\}$. Since $p\le2q$ and $x^q\le x+x^p$ for $x\ge0$, we have
\[
 \E\operatorname{tr} C(\mathbf{g})^q\le \E\operatorname{tr}C(\mathbf{g})+\E\operatorname{tr} C(\mathbf{g})^p
 \le(1+e^{4Cq^2})\E\operatorname{tr}C(\mathbf{g}) .
\]
Replacing $\mathbf{U}(b,\cdot)$ by $\frac{\mathbf{U}(b,\cdot)}{L}$ and multiplying both sides by $L^{2q}$ gives~\eqref{mg:all}.
\end{proof}

\needspace{10\baselineskip}
\section{Proof of Theorem~\ref*{thm:A}}\label{sec:A}

In Section~\ref{sec:coupling} we construct a conditional coupling for strongly log-concave distributions. In Section~\ref{sec:ibp} we use this coupling to prove an integration by parts formula. In Section~\ref{ha:sec} we apply this formula to averages over dilates to obtain a maximal inequality and a short $2$-variation estimate.

\subsection{Conditional coupling for strongly log-concave distributions}\label{sec:coupling}
Let $k\ge1$ and $m\ge0$ be integers and set $n\deq k+m$. Suppose that the random vector $\mathbf{Y}=(\mathbf{y},\mathbf{z})\in\R^k\oplus\R^m$ has a smooth, strictly positive density $e^{-U}$.
Let $\mathsf P:\R^n\to\R^k$ and $\mathsf Q:\R^n\to\R^m$ be the corresponding coordinate projections.
We use the notation $\mathbf{S},H$ of~\eqref{pre:potential}. Suppose that $1\le R<\infty$ and that, for all $\mathbf{x}\in\R^n$,
\begin{equation}\label{drf:hcap}
 \E\mathbf{Y}=\mathbf{0},\qquad I_n\preceq H(\mathbf{x})\preceq R^2 I_n.
\end{equation}
Thus $U-\frac{1}{2}|\cdot|^2$ is convex, that is, $e^{-U}$ is strongly log-concave~\cite[p.~51, Definition~2.9]{SW}.
When $m=0$, we have $\mathbf{z}=\mathbf{0}$ and $\mathsf Q=0$, and $\mathsf Q\mathbf{S}$ and its derivatives vanish.

\begin{rem}
Let $d\in\NN$ and suppose that $V\in C^2(\R^d)$ satisfies $D^2V\succ0$ on $\R^d$ and that $\dd\eta(\mathbf{x})\deq e^{-V(\mathbf{x})}\dd\mathbf{x}$ is a probability measure.
For $f\in W^{1,2}(\eta)$, the Brascamp--Lieb inequality~\cite[pp.~375--376, Theorem~4.1, (4.5)]{BL} gives, by approximation,
\begin{equation}\label{br:bl}
 \Var_\eta(f)\le \int\limits_{\R^d}\langle (D^2 V)^{-1}\nabla f,\nabla f\rangle\dd\eta .
\end{equation}
For $\varepsilon>0$, let
\[
 V_\varepsilon(\mathbf{x})\deq V(\mathbf{x})+\frac{\varepsilon}{2}|\mathbf{x}|^2,\qquad
 Z_\varepsilon\deq\int\limits_{\R^d}e^{-V_\varepsilon(\mathbf{x})}\dd\mathbf{x},\qquad
 \dd\eta_\varepsilon(\mathbf{x})\deq Z_\varepsilon^{-1}e^{-V_\varepsilon(\mathbf{x})}\dd\mathbf{x} .
\]
Since $\frac{\mathrm d\eta_\varepsilon}{\mathrm d\eta}\le Z_\varepsilon^{-1}$, we may use~\eqref{pre:approx} to choose $f_j\in C_c^\infty(\R^d)$ with $f_j\to f$ in $W^{1,2}(\eta_\varepsilon)$. By $\|(D^2V_\varepsilon)^{-\frac{1}{2}}\|_{\mathrm{op}}\le\varepsilon^{-\frac{1}{2}}$ and the Brascamp--Lieb inequality~\cite[pp.~375--376, Theorem~4.1]{BL},
\[
\begin{aligned}
 \Var_{\eta_\varepsilon}(f)
 &=\lim\limits_{j\to\infty}\Var_{\eta_\varepsilon}(f_j)\\
 &\quad\le\lim\limits_{j\to\infty}\int\limits_{\R^d}|(D^2V_\varepsilon)^{-\frac{1}{2}}\nabla f_j|^2\dd\eta_\varepsilon\\
 &\quad=\int\limits_{\R^d}|(D^2V_\varepsilon)^{-\frac{1}{2}}\nabla f|^2\dd\eta_\varepsilon .
\end{aligned}
\]
For smooth potentials and smooth, compactly supported test functions, see also~\cite[p.~215, Theorem~4.9.1]{brBGL}. As $\varepsilon\downarrow0$,
\[
\begin{gathered}
 Z_\varepsilon\uparrow1,\qquad \Var_{\eta_\varepsilon}(f)\to\Var_\eta(f),\\
 |(D^2V_\varepsilon)^{-\frac{1}{2}}\nabla f|^2e^{-V_\varepsilon}\uparrow
 \langle(D^2V)^{-1}\nabla f,\nabla f\rangle e^{-V}.
\end{gathered}
\]
Monotone convergence proves~\eqref{br:bl}.

For $\mathbf{a}\in\R^n$, taking $V=U$ and $f(\mathbf{x})=\langle\mathbf{a},\mathbf{x}\rangle$ in~\eqref{br:bl} and using~\eqref{drf:hcap}, we obtain
\[
 \Cov(\mathbf{Y})\preceq\E H(\mathbf{Y})^{-1}\preceq I_n,\qquad
 \Cov(\mathbf{y})=\mathsf P\Cov(\mathbf{Y})\mathsf P^*\preceq I_k.
\]
\end{rem}

\needspace{3.7\baselineskip}
\begin{lem}\label{br:transport}
Let $d\in\NN$ and $1\le b<\infty$, and let $e^{-V}$ be a strictly positive $C^2$ probability density on $\R^d$ such that $I_d\preceq D^2V\preceq b^2 I_d$ throughout $\R^d$.
For $a\ge0$, define, wherever the integral converges absolutely,
\[
 P_a^G f(\mathbf{x})\deq\int\limits_{\R^d} f(\mathbf{x}+\sqrt a\,\mathbf{z})\dd\gamma_d(\mathbf{z}),\qquad P_0^G f=f .
\]
Write $\mathcal C_0^d\deq\{\mathbf{\bm{\zeta}}\in C([0,1],\R^d):\mathbf{\bm{\zeta}}(0)=\mathbf{0}\}$. Let $\mathbf{B}$ be a standard $d$-dimensional Brownian motion starting at the origin. For $\mathbf{x}\in\R^d$ and $0\le t\le1$, set
\begin{equation}\label{br:flow}
\begin{aligned}
 h&\deq\frac{e^{-V}}{\varphi_d},\quad
 \mathbf{\bm{\beta}}(t,\mathbf{x})\deq\nabla\log P_{1-t}^G h(\mathbf{x}),\\
 \mathbf{X}_t&=\mathbf{B}_t+\int\limits_{0}^{t} \mathbf{\bm{\beta}}(u,\mathbf{X}_u)\dd u,\qquad \mathbf{b}_t\deq\mathbf{\bm{\beta}}(t,\mathbf{X}_t) .
\end{aligned}
\end{equation}
For~\eqref{br:flow}, see~\cite[p.~394, (2.1) and the ensuing formula for the drift]{MS}.
For $\mathbf{x}\in\R^d$ and $0\le t<1$, we have
\begin{equation}\label{drf:beta}
 0\preceq -\nabla\mathbf{\bm{\beta}}(t,\mathbf{x})
 \preceq\min\limits\{b^2,(1-t)^{-1}\}I_d .
\end{equation}
For each deterministic path $\mathbf{\bm{\zeta}}\in\mathcal C_0^d$, the integral equation obtained by replacing $\mathbf{B}$ in~\eqref{br:flow} by $\mathbf{\bm{\zeta}}$ has a unique solution $\mathbf{X}(\mathbf{\bm{\zeta}})\in\mathcal C_0^d$. For $\mathbf{\bm{\zeta}}=\mathbf{B}$, the process $\mathbf{X}\deq \mathbf{X}(\mathbf{B})$ is the unique strong solution of~\eqref{br:flow}, with the definition of strong solution given in~\cite[p.~211, Definition~8.2]{LeGall}. Write $\mathcal F_t^{\mathbf{B}}\deq\sigma(\mathbf{B}_s:0\le s\le t)$ and let
\[
 \mathbf{T}:\mathcal C_0^d\to\R^d,\qquad \mathbf{T}(\mathbf{\bm{\zeta}})\deq \mathbf{X}_1(\mathbf{\bm{\zeta}}),\qquad
 \mathbf{\bm{\omega}}\deq(\mathbf{X}_t-t\mathbf{X}_1)_{0\le t\le1}.
\]
Then $\mathbf{T}(\mathbf{B})=\mathbf{X}_1$ has density $e^{-V}$, and $\mathbf{\bm{\omega}}$ is a standard Brownian bridge independent of $\mathbf{X}_1$. For the construction of a standard one-dimensional Brownian bridge, see~\cite[p.~38, Exercise~2.27]{LeGall}.
The drift $(\mathbf{b}_t)_{0\le t\le1}$ is a square-integrable martingale with respect to the natural filtration $(\mathcal F_t^{\mathbf{B}})$, and
\begin{equation}\label{drf:mart}
\begin{aligned}
 \dd\mathbf{b}_t&=\nabla\mathbf{\bm{\beta}}(t,\mathbf{X}_t)\dd\mathbf{B}_t,\qquad \mathbf{b}_1=\mathbf{X}_1-\nabla V(\mathbf{X}_1),\\
 \frac{1}{2}\E\int\limits_{0}^{1}|\mathbf{b}_t|^2\dd t
 &=\int\limits_{\R^d} e^{-V(\mathbf{x})}\log h(\mathbf{x})\dd\mathbf{x} .
\end{aligned}
\end{equation}
\end{lem}
\begin{proof}
Since $D^2(-\log h)=D^2V-I_d$,
\[
 0\preceq D^2(-\log h)\preceq (b^2-1)I_d,\qquad
 -\log h(\mathbf{z})\ge-\log h(\mathbf{0})+\langle\nabla(-\log h)(\mathbf{0}),\mathbf{z}\rangle .
\]
The identities $\nabla h=h\nabla\log h$ and $D^2h=h((\nabla\log h)(\nabla\log h)^*+D^2\log h)$ imply that there is a constant $c_V>0$, depending only on $V$, such that for all $\mathbf{z}\in\R^d$,
\begin{equation}\label{br:h-growth}
 |h(\mathbf{z})|+|\nabla h(\mathbf{z})|+\|D^2h(\mathbf{z})\|_{\mathrm{op}}\le c_V(1+|\mathbf{z}|^2)e^{c_V|\mathbf{z}|}.
\end{equation}
For $0\le t<1$ and $\mathbf{x}\in\R^d$, let $\lambda_{t,\mathbf{x}}$ be the probability measure with density proportional to $h(\mathbf{z})\exp(-\frac{|\mathbf{x}-\mathbf{z}|^2}{2(1-t)})$ and let $\mathbf{Z}$ denote the coordinate variable. Differentiating the two integral representations
\[
 P_{1-t}^Gh(\mathbf{x})=\int\limits_{\R^d}h(\mathbf{z})\frac{e^{-\frac{|\mathbf{x}-\mathbf{z}|^2}{2(1-t)}}}{(2\pi(1-t))^{\frac{d}{2}}}\dd\mathbf{z}
 =\int\limits_{\R^d}h(\mathbf{x}+\sqrt{1-t}\,\mathbf{z})\dd\gamma_d(\mathbf{z})
\]
with respect to $\mathbf{x}$, as justified by~\eqref{br:h-growth}, gives
\[
 \mathbf{\bm{\beta}}(t,\mathbf{x})=\frac{\E_{\lambda_{t,\mathbf{x}}}\mathbf{Z}-\mathbf{x}}{1-t}=\E_{\lambda_{t,\mathbf{x}}}\nabla\log h(\mathbf{Z}).
\]
Differentiating $\mathbf{\bm{\beta}}(t,\mathbf{x})$ once more with respect to $\mathbf{x}$, as in~\cite[p.~396, (3.2)]{MS}, we obtain
\begin{align*}
 -\nabla\mathbf{\bm{\beta}}(t,\mathbf{x})
 &=\frac{1}{1-t}I_d-\frac{1}{(1-t)^2}\Cov_{\lambda_{t,\mathbf{x}}}(\mathbf{Z})\\
 &=\E_{\lambda_{t,\mathbf{x}}}D^2(-\log h)(\mathbf{Z})-\Cov_{\lambda_{t,\mathbf{x}}}(\nabla(-\log h)(\mathbf{Z})).
\end{align*}
Since $D^2(-\log h)+(1-t)^{-1}I_d\succeq (1-t)^{-1}I_d$, applying~\eqref{br:bl} to all linear combinations of the coordinates of $\mathbf{Z}$ gives
\[
 \Cov_{\lambda_{t,\mathbf{x}}}(\mathbf{Z})\preceq (1-t)I_d,\qquad
 0\preceq-\nabla\mathbf{\bm{\beta}}(t,\mathbf{x})\preceq (1-t)^{-1}I_d.
\]
We also have $-\nabla\mathbf{\bm{\beta}}(t,\mathbf{x})\preceq\E_{\lambda_{t,\mathbf{x}}}D^2(-\log h)(\mathbf{Z})\preceq(b^2-1)I_d$, which proves~\eqref{drf:beta}.
For $j=0,1,2$, as $t\uparrow1$ and $\mathbf{y}\to\mathbf{x}$, the bound~\eqref{br:h-growth} and dominated convergence give
\[
 D^jP_{1-t}^Gh(\mathbf{y})=\int\limits_{\R^d} D^jh(\mathbf{y}+\sqrt{1-t}\,\mathbf{z})\dd\gamma_d(\mathbf{z})
\longrightarrow D^jh(\mathbf{x}).
\]
Since $h(\mathbf{x})>0$, it follows from~\eqref{br:flow} that
\begin{align*}
 \lim\limits_{(t,\mathbf{y})\to(1,\mathbf{x})}\mathbf{\bm{\beta}}(t,\mathbf{y})
 &=\frac{\nabla h(\mathbf{x})}{h(\mathbf{x})}=\nabla\log h(\mathbf{x}),\\
 \lim\limits_{(t,\mathbf{y})\to(1,\mathbf{x})}\nabla\mathbf{\bm{\beta}}(t,\mathbf{y})
 &=\frac{D^2h(\mathbf{x})}{h(\mathbf{x})}-\frac{\nabla h(\mathbf{x})\nabla h(\mathbf{x})^*}{h(\mathbf{x})^2}
 =D^2\log h(\mathbf{x}).
\end{align*}
Thus $\mathbf{\bm{\beta}},\nabla\mathbf{\bm{\beta}}$ are continuous on $[0,1]\times\R^d$, and $\sup\limits_{0\le t\le1}\operatorname{Lip}(\mathbf{\bm{\beta}}(t,\cdot))\le b^2$.
For $\mathbf{\bm{\zeta}}\in\mathcal C_0^d$, set $\mathbf{X}^{(0)}\deq\mathbf{\bm{\zeta}}$. For integers $j\ge0$ and for $0\le t\le1$, define
\begin{align*}
 \mathbf{X}^{(j+1)}_t&\deq\mathbf{\bm{\zeta}}(t)+\int\limits_0^t\mathbf{\bm{\beta}}(s,\mathbf{X}^{(j)}_s)\dd s .
\end{align*}
Induction gives
\begin{align*}
 |\mathbf{X}^{(j+1)}_t-\mathbf{X}^{(j)}_t|&\le\frac{(b^2t)^j}{j!}\|\mathbf{X}^{(1)}-\mathbf{X}^{(0)}\|_\infty .
\end{align*}
Thus $\mathbf{X}^{(j)}$ converges uniformly on $[0,1]$ to a path $\mathbf{X}(\mathbf{\bm{\zeta}})$ satisfying
\[
 \mathbf{X}_t(\mathbf{\bm{\zeta}})=\mathbf{\bm{\zeta}}(t)+\int\limits_0^t\mathbf{\bm{\beta}}(s,\mathbf{X}_s(\mathbf{\bm{\zeta}}))\dd s .
\]
Gronwall's inequality~\cite[pp.~213--214, Lemma~8.4]{LeGall} gives uniqueness. When $\mathbf{\bm{\zeta}}=\mathbf{B}$, each $\mathbf{X}^{(j)}$ is adapted to $(\mathcal F_t^{\mathbf{B}})_{0\le t\le1}$, so $\mathbf{X}(\mathbf{B})$ is the unique strong solution. In applying results on stochastic integration and stochastic differential equations below, we always complete the corresponding natural filtration. Extending the drift by $\mathbf{\bm{\beta}}(t\wedge1,\mathbf{x})$ also allows us to apply~\cite[p.~212, Theorem~8.3]{LeGall}.

Let $\mathbb W$ be Wiener measure on $\mathcal C_0^d$, as in~\cite[pp.~109--110 and 488]{brBGL}. For $0\le t\le1$, put
\[
 \mathbf{Z}_t(\mathbf{\bm{\zeta}})\deq\mathbf{\bm{\zeta}}(t),\qquad
 \mathcal F_t\deq\sigma(\mathbf{Z}_s:0\le s\le t),\qquad
 \dd\mathbb W_h\deq h(\mathbf{Z}_1)\dd\mathbb W.
\]
By \eqref{br:h-growth} and the at most quadratic growth of $-\log h$, we have $h,\nabla h\in L^2(\gamma_d)$ and $\int\limits_{\R^d}h|\log h|\dd\gamma_d<\infty$.
Extend $\mathbf{Z}$ to $[0,\infty)$ by independent Brownian increments, still denoting its natural filtration by $(\mathcal F_t)_{t\ge0}$. Since $h(\mathbf{Z}_1)>0$, the measures $\mathbb W_h$ and $\mathbb W$ are equivalent and the corresponding completions coincide. By~\cite[pp.~887--888, Theorem~2 and its proof]{Lehec}, for $t\ge0$ we have
\[
 F_t\deq\E_{\mathbb W}[h(\mathbf{Z}_1)\mid\mathcal F_t]
 =1+\int\limits_0^t\langle\mathbf{v}_s,\mathrm d\mathbf{Z}_s\rangle
 =\begin{cases}P_{1-t}^Gh(\mathbf{Z}_t),&0\le t<1,\\ h(\mathbf{Z}_1),&t\ge1.\end{cases}
\]
We have $F_t>0$. As $h(\mathbf{Z}_1)\in L^2(\mathbb W)$, the martingale $F$ is bounded in $L^2$. By the It\^o isometry~\cite[p.~85, Theorem~4.13(i), p.~105, (5.4) and (5.8), and p.~108]{LeGall}, for $a>1$ we have
\[
 \E_{\mathbb W}\int\limits_1^a|\mathbf{v}_s|^2\dd s=\E_{\mathbb W}|F_a-F_1|^2=0 .
\]
We may therefore take $\frac{\mathbf{v}_t}{F_t}=\mathbf{0}$ for $t>1$. By~\cite[pp.~887--888, Theorem~2]{Lehec}, under $\mathbb W_h$ the process $\big(\mathbf{Z}_t-\int\limits_0^t \frac{\mathbf{v}_s}{F_s}\dd s\big)_{t\ge0}$ is a standard Brownian motion, and
\[
 \frac{1}{2}\E_{\mathbb W_h}\int\limits_{0}^{1}\left|\frac{\mathbf{v}_t}{F_t}\right|^2\dd t
 =\E_{\mathbb W_h}\log h(\mathbf{Z}_1)=\int\limits_{\R^d}e^{-V(\mathbf{x})}\log h(\mathbf{x})\dd\mathbf{x} .
\]
By \eqref{br:h-growth} and~\eqref{pre:approx}, choose $h_j\in C_c^\infty(\R^d)$ such that $h_j\to h$ in $W^{1,2}(\gamma_d)$. By the definition and closability of the Malliavin derivative~\cite[pp.~25--27, Definition~1.2.1 and Proposition~1.2.1]{Nualart},
\[
 D_s[h(\mathbf{Z}_1)]
 =\lim\limits_{j\to\infty}\ind_{[0,1]}(s)\nabla h_j(\mathbf{Z}_1)
 =\ind_{[0,1]}(s)\nabla h(\mathbf{Z}_1),
\]
where the limit is taken in $L^2(\dd s\otimes\mathbb W)$. By~\cite[p.~889, Lemma~3, and p.~892, Lemma~11 and the preceding calculation]{Lehec}, for $0\le t\le1$ we may take
\begin{align*}
 \frac{\mathbf{v}_t}{F_t}&=\E_{\mathbb W_h}[\nabla\log h(\mathbf{Z}_1)\mid\mathcal F_t]
 =\frac{\E_{\mathbb W}[\nabla h(\mathbf{Z}_1)\mid\mathcal F_t]}{\E_{\mathbb W}[h(\mathbf{Z}_1)\mid\mathcal F_t]}\\
 &=\frac{P_{1-t}^G\nabla h(\mathbf{Z}_t)}{P_{1-t}^G h(\mathbf{Z}_t)}=\mathbf{\bm{\beta}}(t,\mathbf{Z}_t).
\end{align*}
Since $\nabla(-\log h)$ grows at most linearly,
\[
 \E_{\mathbb W_h}\left|\frac{\mathbf{v}_1}{F_1}\right|^2=\int\limits_{\R^d}|\nabla(-\log h)(\mathbf{x})|^2e^{-V(\mathbf{x})}\dd\mathbf{x}<\infty .
\]
Under $\mathbb W_h$, put $\widetilde{\mathbf B}_t\deq\mathbf Z_t-\int\limits_0^t\frac{\mathbf{v}_s}{F_s}\dd s$. Pathwise uniqueness for~\eqref{br:flow} gives $\mathbf Z=\mathbf X(\widetilde{\mathbf B})$ almost surely on $[0,1]$. The successive approximations above show that the solution map is Borel measurable. Since $\widetilde{\mathbf B}$ is a standard Brownian motion, we have $\PP_{\mathbf X}=\mathbb W_h$ on $[0,1]$ (see also~\cite[p.~210 and p.~216, Theorem~8.5(iii) and the ensuing remark]{LeGall}). For $0\le t\le1$, equation~\eqref{br:flow} and adaptedness give
\[
 \sigma(\mathbf{X}_s:0\le s\le t)=\mathcal F_t^{\mathbf{B}},\qquad
 \mathbf{b}_t=\E[\mathbf{b}_1\mid\mathcal F_t^{\mathbf{B}}],\qquad \E|\mathbf{b}_1|^2<\infty .
\]
Under $\mathbb W$, we have $\Cov(\mathbf{Z}_t-t\mathbf{Z}_1,\mathbf{Z}_1)=tI_d-tI_d=0$. By joint Gaussianity~\cite[p.~8, Theorem~1.9]{LeGall}, for bounded Borel functions $F,g$ on $\mathcal C_0^d$ and $\R^d$, respectively, we have
\begin{align*}
 \E[F(\mathbf{\bm{\omega}})g(\mathbf{X}_1)]
 &=\E_{\mathbb W}[F((\mathbf{Z}_t-t\mathbf{Z}_1)_{0\le t\le1})g(\mathbf{Z}_1)h(\mathbf{Z}_1)]\\
 &=\E_{\mathbb W}F((\mathbf{Z}_t-t\mathbf{Z}_1)_{0\le t\le1})\int\limits_{\R^d}g(\mathbf{x})e^{-V(\mathbf{x})}\dd\mathbf{x} .
\end{align*}
For $0\le t<1$, It\^o's formula~\cite[p.~113, Theorem~5.10, and p.~117]{LeGall} gives
\[
 \mathbf{b}_t-\mathbf{b}_0-\int\limits_0^t\nabla\mathbf{\bm{\beta}}(u,\mathbf{X}_u)\dd\mathbf{B}_u
 =\int\limits_0^t\left(\partial_u\mathbf{\bm{\beta}}+\frac{1}{2}\Delta\mathbf{\bm{\beta}}
 +(\nabla\mathbf{\bm{\beta}})\mathbf{\bm{\beta}}\right)(u,\mathbf{X}_u)\dd u .
\]
The left-hand side is a continuous local martingale and the right-hand side is a process of finite variation, so both vanish identically~\cite[p.~78, Theorem~4.8]{LeGall}. By \eqref{drf:beta} and the It\^o isometry~\cite[p.~108, identity following (5.13)]{LeGall}, we have
\[
 \mathbf{b}_t=\mathbf{b}_0+\int\limits_0^t\nabla\mathbf{\bm{\beta}}(u,\mathbf{X}_u)\dd\mathbf{B}_u,\qquad
 \E\left|\int\limits_t^1\nabla\mathbf{\bm{\beta}}(u,\mathbf{X}_u)\dd\mathbf{B}_u\right|^2\le d b^4(1-t),
\]
and letting $t\uparrow1$ gives~\eqref{drf:mart} by continuity and $\mathbf{b}_1=\nabla\log h(\mathbf{X}_1)=\mathbf{X}_1-\nabla V(\mathbf{X}_1)$.
\end{proof}

\needspace{5\baselineskip}
\begin{lem}\label{br:stein}
With the notation of Lemma~\ref{br:transport}, for $0\le t\le a\le1$, let $J_{t,a}$ solve $\partial_a J_{t,a}=\nabla\mathbf{\bm{\beta}}(a,\mathbf{X}_a) J_{t,a}$ with $J_{t,t}=I_d$.
Then $\|J_{t,a}\|_{\mathrm{op}}\le1$. For $\mathbf{\bm{\alpha}}\in L^2([0,1],\R^d)$, write $\mathbf{H}_{\mathbf{\bm{\alpha}}}(t)\deq\int\limits_0^t\mathbf{\bm{\alpha}}_u\dd u$.
The derivative in this Cameron--Martin direction~\cite[p.~110]{brBGL} is given by
\begin{equation}\label{br:cm}
 \left.\frac{\mathrm d}{\mathrm d\epsilon}\mathbf{T}(\mathbf{B}+\epsilon \mathbf{H}_{\mathbf{\bm{\alpha}}})\right|_{\epsilon=0}
 =\int\limits_{0}^{1} J_{t,1} \mathbf{\bm{\alpha}}_t\dd t .
\end{equation}
For $0\le t<1$, write $\E_t$ for conditional expectation given $\mathcal F_t^{\mathbf{B}}$ and $\lambda_t$ for the conditional law of $\mathbf{X}_1$ given $\mathcal F_t^{\mathbf{B}}$~\cite[p.~168, Theorem~8.5 and (3)]{Kallenberg}, taking the version specified in~\eqref{br:conditional-density}.
Let $l\ge1$ be an integer. For $\mathbf{f}\in L^2(e^{-V}\dd\mathbf{x},\R^l)$ and $g\in W^{1,2}(e^{-V}\dd\mathbf{x})$, put
\begin{equation}\label{br:K}
 C_t(\mathbf{f})\deq\frac{\Cov_{\lambda_t}(\mathbf{f}(\mathbf{x}),\mathbf{x})}{1-t},\qquad
 \mathcal K \mathbf{f}\deq\int\limits_{0}^{1} C_t(\mathbf{f})J_{t,1}^*\dd t .
\end{equation}
Then
\begin{align}
 \Cov(\mathbf{f}(\mathbf{X}_1),g(\mathbf{X}_1))&=\E[(\mathcal K \mathbf{f})\nabla g(\mathbf{X}_1)],&
 \E\mathcal K \mathbf{f}&=\Cov(\mathbf{f}(\mathbf{X}_1),\mathbf{X}_1),\label{lift:stein}\\
 \E|\mathcal K \mathbf{f}|_{\mathrm{HS}}^2&\le \E|\mathbf{f}(\mathbf{X}_1)-\E \mathbf{f}(\mathbf{X}_1)|^2,&
 \|\mathcal K\operatorname{id}\|_{\mathrm{op}}&\le1.\label{br:K2}
\end{align}
\end{lem}
\begin{proof}
For each $\mathbf{u}\in\R^d$, inequality~\eqref{drf:beta} gives
\[
 \partial_a|J_{t,a}\mathbf{u}|^2=2\langle \nabla\mathbf{\bm{\beta}}(a,\mathbf{X}_a)J_{t,a}\mathbf{u},J_{t,a}\mathbf{u}\rangle\le0,\qquad
 |J_{t,a}\mathbf{u}|\le|J_{t,t}\mathbf{u}|=|\mathbf{u}|.
\]
For $\mathbf{q}\in\mathcal C_0^d$, by \eqref{br:flow} and Gronwall's inequality~\cite[pp.~213--214, Lemma~8.4]{LeGall},
\begin{equation}\label{br:path-cont}
 \|\mathbf{X}(\mathbf{B}+\mathbf{q})-\mathbf{X}(\mathbf{B})\|_\infty
 \le e^{b^2}\|\mathbf{q}\|_\infty .
\end{equation}
Since $\nabla\mathbf{\bm{\beta}}$ is uniformly continuous on the compact set $\{(t,\mathbf{x}):0\le t\le1,\ |\mathbf{x}-\mathbf{X}_t|\le1\}$, as $\|\mathbf{q}\|_\infty\to0$ we have
\[
 \sup\limits_{0\le t\le1}
 |\mathbf{\bm{\beta}}(t,\mathbf{X}_t(\mathbf{B}+\mathbf{q}))-\mathbf{\bm{\beta}}(t,\mathbf{X}_t)-\nabla\mathbf{\bm{\beta}}(t,\mathbf{X}_t)(\mathbf{X}_t(\mathbf{B}+\mathbf{q})-\mathbf{X}_t)|=o(\|\mathbf{q}\|_\infty).
\]
Let $\mathbf{\bm{\zeta}}$ solve
\[
 \mathbf{\bm{\zeta}}_a=\mathbf{q}(a)+\int\limits_{0}^{a} \nabla\mathbf{\bm{\beta}}(t,\mathbf{X}_t)\mathbf{\bm{\zeta}}_t\dd t.
\]
Gronwall's inequality~\cite[pp.~213--214, Lemma~8.4]{LeGall} gives
\[
 \|\mathbf{X}(\mathbf{B}+\mathbf{q})-\mathbf{X}(\mathbf{B})-\mathbf{\bm{\zeta}}\|_\infty=o(\|\mathbf{q}\|_\infty).
\]
Hence $D\mathbf{X}(\mathbf{B})\mathbf{q}=\mathbf{\bm{\zeta}}$. Now take $\mathbf{q}=\mathbf{H}_{\mathbf{\bm{\alpha}}}$. Since $J_{t,a}=I_d+\int\limits_t^a \nabla\mathbf{\bm{\beta}}(s,\mathbf{X}_s) J_{t,s}\dd s$, Fubini's theorem gives
\[
 \int\limits_0^a J_{t,a}\mathbf{\bm{\alpha}}_t\dd t
 =\mathbf{q}(a)+\int\limits_0^a \nabla\mathbf{\bm{\beta}}(s,\mathbf{X}_s)\left(\int\limits_0^s J_{t,s}\mathbf{\bm{\alpha}}_t\dd t\right)\dd s.
\]
By uniqueness, the left-hand side equals $\mathbf{\bm{\zeta}}_a$. Taking $a=1$ proves~\eqref{br:cm}.

For $0\le t\le a\le1$ and $\mathbf{x}\in\R^d$, define
\[
 \mathbf{X}_a^{t,\mathbf{x}}=\mathbf{x}+\mathbf{B}_a-\mathbf{B}_t
 +\int\limits_t^a\mathbf{\bm{\beta}}(s,\mathbf{X}_s^{t,\mathbf{x}})\dd s.
\]
For the relation between the equation for $J_{t,a}$ and the Malliavin derivative of $\mathbf{X}_a$, see~\cite[pp.~403--404, Lemma~3.8, and pp.~406--407, Proposition~3.10]{MS}. As above, differentiation with respect to the initial point $\mathbf{x}$ gives
\[
 \partial_a D_{\mathbf{x}}\mathbf{X}_a^{t,\mathbf{x}}=\nabla\mathbf{\bm{\beta}}(a,\mathbf{X}_a^{t,\mathbf{x}})D_{\mathbf{x}}\mathbf{X}_a^{t,\mathbf{x}},
 \qquad D_{\mathbf{x}}\mathbf{X}_t^{t,\mathbf{x}}=I_d .
\]
By \eqref{drf:beta}, we have $\|D_{\mathbf{x}}\mathbf{X}_a^{t,\mathbf{x}}\|_{\mathrm{op}}\le1$ for every $\mathbf{x}$.
Taking $\mathbf{x}=\mathbf{X}_t$ and using uniqueness gives
\[
 \mathbf{X}_a^{t,\mathbf{X}_t}=\mathbf{X}_a,\qquad \left.D_{\mathbf{x}}\mathbf{X}_a^{t,\mathbf{x}}\right|_{\mathbf{x}=\mathbf{X}_t}=J_{t,a},\qquad
 \left.D_{\mathbf{x}}\mathbf{X}_1^{t,\mathbf{x}}\right|_{\mathbf{x}=\mathbf{X}_t}=J_{t,1} .
\]

For $0\le t<1$ and every bounded Borel function $g$, the identity $\PP_{\mathbf{X}}=\mathbb W_h$ and independence of Brownian increments~\cite[p.~50, Definition~3.11 and the discussion that follows]{LeGall} give
\[
 \E_t g(\mathbf{X}_1)=\frac{P_{1-t}^G(gh)(\mathbf{X}_t)}{P_{1-t}^Gh(\mathbf{X}_t)} .
\]
Substituting $h=\frac{e^{-V}}{\varphi_d}$, we see that $\lambda_t=\lambda_{t,\mathbf{X}_t}$ has density proportional to
\begin{equation}\label{br:conditional-density}
 e^{-V(\mathbf{x})}\exp\left(\frac{\langle \mathbf{X}_t,\mathbf{x}\rangle}{1-t}
                   -\frac{t|\mathbf{x}|^2}{2(1-t)}\right).
\end{equation}
For the conditional density of $\mathbf{X}_1$ given $\mathbf{X}_t$, see also~\cite[p.~409, Lemma~4.1]{MS}.

By \eqref{br:conditional-density}, we have $-D^2\log\frac{\mathrm d\lambda_t}{\mathrm d\mathbf{x}}=D^2V+\frac{t}{1-t}I_d\succeq(1-t)^{-1}I_d$, and hence~\eqref{br:bl} and~\eqref{br:K} give
\[
 \Cov_{\lambda_t}(\mathbf{x})\preceq(1-t)I_d,\qquad
 \|C_t(\operatorname{id})\|_{\mathrm{op}}\le1 .
\]
Put
\begin{align*}
 \rho(t,\mathbf{x},\mathbf{z})&\deq\exp\left(\frac{\langle \mathbf{x},\mathbf{z}\rangle}{1-t}-\frac{t|\mathbf{z}|^2}{2(1-t)}\right),\\
 \mathbf{u}_{\mathbf{f}}(t,\mathbf{x})&\deq\int\limits_{\R^d} \mathbf{f}(\mathbf{z})\dd\lambda_{t,\mathbf{x}}(\mathbf{z})
 =\frac{\int\limits_{\R^d} \mathbf{f}(\mathbf{z})\rho(t,\mathbf{x},\mathbf{z})e^{-V(\mathbf{z})}\dd\mathbf{z}}
 {\int\limits_{\R^d}\rho(t,\mathbf{x},\mathbf{z})e^{-V(\mathbf{z})}\dd\mathbf{z}}.
\end{align*}
Then $\E_t \mathbf{f}(\mathbf{X}_1)=\mathbf{u}_{\mathbf{f}}(t,\mathbf{X}_t)$. For $0<\delta<1$ and $M>0$, whenever $0\le t\le1-\delta$ and $|\mathbf{x}|\le M$, we have
\[
 |\rho|+|\partial_t\rho|+|\nabla_{\mathbf{x}}\rho|+\|D_{\mathbf{x}}^2\rho\|_{\mathrm{op}}
 \le C_{M,\delta}(1+|\mathbf{z}|^2)e^{\frac{M|\mathbf{z}|}{\delta}}.
\]
Since $V(\mathbf{z})\ge V(\mathbf{0})+\langle\nabla V(\mathbf{0}),\mathbf{z}\rangle+\frac{|\mathbf{z}|^2}{2}$, the Cauchy--Schwarz inequality gives an integrable majorant. For $\partial_t^2\rho$ and $\partial_t\nabla_{\mathbf{x}}\rho$, the same estimate holds with $1+|\mathbf{z}|^2$ replaced by $1+|\mathbf{z}|^4$. Differentiation under the integral sign and the quotient rule now give
\[
 \mathbf{u}_{\mathbf{f}}\in C^2([0,1)\times\R^d,\R^l),\qquad D_{\mathbf{x}}\mathbf{u}_{\mathbf{f}}(t,\mathbf{X}_t)=C_t(\mathbf{f}).
\]
By It\^o's formula~\cite[p.~113, Theorem~5.10, and p.~117]{LeGall} and the martingale property of $\mathbf{u}_{\mathbf{f}}(t,\mathbf{X}_t)$, the finite variation term vanishes identically~\cite[p.~78, Theorem~4.8]{LeGall}, so $\dd\mathbf{u}_{\mathbf{f}}(t,\mathbf{X}_t)=C_t(\mathbf{f})\dd\mathbf{B}_t$ for $0\le t<1$.
Fix $0<s<1$ and for $j\in\NN$ define the stopping time~\cite[p.~490, Definition~B.1.2]{brBGL}
\[
 \tau_j\deq s\wedge\inf\limits\biggl\{a\in[0,s]:\int\limits_0^a |C_t(\mathbf{f})|_{\mathrm{HS}}^2\dd t\ge j\biggr\},
 \qquad \inf\limits\varnothing\deq+\infty.
\]
Since $C_t(\mathbf{f})$ is continuous in $t$, we have $\tau_j\uparrow s$. Using the stopping rule for stochastic integrals and the It\^o isometry~\cite[p.~106, (5.11), and p.~108, discussion following (5.13)]{LeGall}, then applying Doob's inequality~\cite[p.~53, Proposition~3.15(ii)]{LeGall} to each component and summing, we obtain
\begin{equation}\label{br:stopped}
\begin{aligned}
 \E\int\limits_0^{\tau_j}|C_t(\mathbf{f})|_{\mathrm{HS}}^2\dd t
 &=\E|\mathbf{u}_{\mathbf{f}}(\tau_j,\mathbf{X}_{\tau_j})-\mathbf{u}_{\mathbf{f}}(0,\mathbf{X}_0)|^2,\\
 \E\sup\limits_{0\le a\le s}|\mathbf{u}_{\mathbf{f}}(a,\mathbf{X}_a)|^2&\le4\E|\mathbf{f}(\mathbf{X}_1)|^2 .
\end{aligned}
\end{equation}
By \eqref{br:stopped} and the monotone and dominated convergence theorems,
\[
 \E\int\limits_0^s |C_t(\mathbf{f})|_{\mathrm{HS}}^2\dd t
 =\lim\limits_{j\to\infty}\E|\mathbf{u}_{\mathbf{f}}(\tau_j,\mathbf{X}_{\tau_j})-\mathbf{u}_{\mathbf{f}}(0,\mathbf{X}_0)|^2
 =\E|\mathbf{u}_{\mathbf{f}}(s,\mathbf{X}_s)-\mathbf{u}_{\mathbf{f}}(0,\mathbf{X}_0)|^2 .
\]
Along any sequence increasing to $1$, path continuity and the martingale convergence theorem~\cite[pp.~198--199, Corollary~9.23 and Theorem~9.24]{Kallenberg} give
\[
 \lim\limits_{s\uparrow1}\mathbf{u}_{\mathbf{f}}(s,\mathbf{X}_s)
 =\E[\mathbf{f}(\mathbf{X}_1)\mid\bigvee\limits_{0\le t<1}\mathcal F_t^{\mathbf{B}}]
 =\mathbf{f}(\mathbf{X}_1)\quad\text{in }L^2.
\]
Consequently,
\begin{equation}\label{br:isometry}
 \dd\E_t \mathbf{f}(\mathbf{X}_1)=C_t(\mathbf{f})\dd\mathbf{B}_t,\qquad
 \E\int\limits_{0}^{1} |C_t(\mathbf{f})|_{\mathrm{HS}}^2\dd t=\E|\mathbf{f}(\mathbf{X}_1)-\E \mathbf{f}(\mathbf{X}_1)|^2 .
\end{equation}
By \eqref{br:K}, the bound $\|J_{t,1}\|_{\mathrm{op}}\le1$, and Jensen's inequality,
\[
 \E|\mathcal K \mathbf{f}|_{\mathrm{HS}}^2\le \E\int\limits_0^1 |C_t(\mathbf{f})|_{\mathrm{HS}}^2\dd t,\qquad
 \|\mathcal K\operatorname{id}\|_{\mathrm{op}}\le
 \int\limits_0^1\|C_t(\operatorname{id})\|_{\mathrm{op}}\dd t\le1.
\]
Together with~\eqref{br:isometry} this proves~\eqref{br:K2}.

For a related construction of Stein kernels, see~\cite[pp.~425--426, Lemma~5.6 and the proof of Theorem~1.6]{MS}. First suppose that $g\in C^1(\R^d)$ and $\|\nabla g\|_\infty<\infty$. Fix $0<t<1$. By the independence of $(\mathbf{B}_a-\mathbf{B}_t)_{t\le a\le1}$ and $\mathcal F_t^{\mathbf{B}}$~\cite[p.~22, Proposition~2.5(iii), and p.~38, discussion of multidimensional Brownian motion]{LeGall}, we have almost surely
\[
 \left.\E g(\mathbf{X}^{t,\mathbf{x}}_1)\right|_{\mathbf{x}=\mathbf{X}_t}=\E_t g(\mathbf{X}_1)=u_g(t,\mathbf{X}_t).
\]
Since $\PP_{\mathbf{X}_t}$ is equivalent to $N(\mathbf{0},tI_d)$ and $\|D_{\mathbf{x}}\mathbf{X}_1^{t,\mathbf{x}}\|_{\mathrm{op}}\le1$, continuity and dominated convergence give, for $\mathbf{x}\in\R^d$,
\begin{align*}
 u_g(t,\mathbf{x})&=\E g(\mathbf{X}_1^{t,\mathbf{x}}),\\
 \nabla_{\mathbf{x}}u_g(t,\mathbf{x})&=\E[(D_{\mathbf{x}}\mathbf{X}_1^{t,\mathbf{x}})^*\nabla g(\mathbf{X}_1^{t,\mathbf{x}})],\\
 C_t(g)^*&=\nabla_{\mathbf{x}}u_g(t,\mathbf{X}_t)=\E_t[J_{t,1}^*\nabla g(\mathbf{X}_1)] .
\end{align*}
Using~\eqref{br:K} and~\eqref{br:isometry}, the bilinear form of the It\^o isometry~\cite[p.~105, (5.7), and p.~108, polarization of the identity following (5.13)]{LeGall}, and the $\mathcal F_t^{\mathbf{B}}$-measurability of $C_t(\mathbf{f})$, we obtain
\[
 \Cov(\mathbf{f}(\mathbf{X}_1),g(\mathbf{X}_1))=\E\int\limits_{0}^{1} C_t(\mathbf{f})C_t(g)^*\dd t
 =\E\int\limits_{0}^{1} C_t(\mathbf{f})J_{t,1}^*\nabla g(\mathbf{X}_1)\dd t .
\]
Taking $g(\mathbf{x})=x_j$ successively for $j=1,\ldots,d$ gives the second identity in~\eqref{lift:stein}.
For general $g$, use~\eqref{pre:approx} to choose $g_j\in C_c^\infty(\R^d)$ with $g_j\to g$ in $W^{1,2}(e^{-V}\dd\mathbf{x})$. By the Cauchy--Schwarz inequality and~\eqref{br:K2},
\begin{align*}
 &\big|\Cov(\mathbf{f}(\mathbf{X}_1),(g-g_j)(\mathbf{X}_1))\big|
 +\big|\E[(\mathcal K \mathbf{f})\nabla(g-g_j)(\mathbf{X}_1)]\big|\\
 &\quad\le\big(\E|\mathbf{f}(\mathbf{X}_1)-\E \mathbf{f}(\mathbf{X}_1)|^2\big)^{\frac{1}{2}}\\
 &\qquad{}\times\big(\|(g-g_j)(\mathbf{X}_1)\|_2+\|\nabla(g-g_j)(\mathbf{X}_1)\|_2\big)\longrightarrow0 .
\end{align*}
Letting $j\to\infty$ proves~\eqref{lift:stein}.
\end{proof}

For $\mathbf{v}\in\R^k$ and $\mathbf{z}\in\R^m$, put
\begin{equation}\label{br:conditional}
 W(\mathbf{v})\deq-\log\int\limits_{\R^m} e^{-U(\mathbf{v},\mathbf{z})}\dd\mathbf{z},\qquad
 V_{\mathbf{v}}(\mathbf{z})\deq U(\mathbf{v},\mathbf{z})-W(\mathbf{v}).
\end{equation}
\begin{rem}\label{rem:coupling}
By \eqref{br:conditional}, the marginal law of $\mathbf{y}$ and the conditional law of $\mathbf{z}$ given $\mathbf{y}=\mathbf{v}$ are given, respectively, by
\[
 \dd\PP_{\mathbf{y}}(\mathbf{v})=e^{-W(\mathbf{v})}\dd\mathbf{v},\qquad
 \PP(\mathbf{z}\in D\mid \mathbf{y}=\mathbf{v})=\int\limits_D e^{-V_{\mathbf{v}}(\mathbf{u})}\dd\mathbf{u} ,
\]
for every Borel set $D\subset\R^m$.
In Lemma~\ref{br:transport}, take $d=n$, $V=U$, $b=R$, and $\mathbf{B}=(\mathbf{B}^{\mathsf{P}},\mathbf{B}^{\mathsf{Q}})$, and set $\mathbf{Y}\deq\mathbf{T}(\mathbf{B})$.
When $m\ge1$, condition~\eqref{drf:hcap} gives
\[
 D_{\mathbf{z}}^2V_{\mathbf{v}}={\mathsf{Q}}H(\mathbf{v},\mathbf{z}){\mathsf{Q}}^*,\qquad
 I_m\preceq D_{\mathbf{z}}^2V_{\mathbf{v}}\preceq R^2I_m .
\]
Following~\cite[pp.~10--11, Corollary~2.6 and the ensuing coupling]{KL25}, take $d=m$, $V=V_{\mathbf{v}}$, and $b=R$ in~\eqref{br:flow}. Denote the corresponding drift function and endpoint map by $\mathbf{\bm{\beta}}_{\mathbf{v}},\mathbf{T}^{\mathbf{v}}$, respectively. For every $\mathbf{v}\in\R^k$ and $0\le t\le1$, Lemma~\ref{br:transport} gives
\[
 \begin{aligned}
 \mathbf{X}_t^{\mathbf{v}}&=\mathbf{B}_t^{\mathsf Q}+\int\limits_0^t\mathbf{b}_s^{\mathbf{v}}\dd s,\qquad
 \mathbf{b}_t^{\mathbf{v}}\deq\mathbf{\bm{\beta}}_{\mathbf{v}}(t,\mathbf{X}_t^{\mathbf{v}}),\\
 \mathbf{T}^{\mathbf{v}}(\mathbf{B}^{\mathsf Q})&=\mathbf{X}_1^{\mathbf{v}},\qquad
 \dd\PP_{\mathbf{X}_1^{\mathbf{v}}}(\mathbf{u})=e^{-V_{\mathbf{v}}(\mathbf{u})}\dd\mathbf{u} .
 \end{aligned}
\]
When $m=0$, we have $V_{\mathbf{v}}(\mathbf{0})=0$, the quantities $\mathbf{B}^{\mathsf Q},\mathbf{X}^{\mathbf{v}},\mathbf{\bm{\beta}}_{\mathbf{v}},\mathbf{b}^{\mathbf{v}},\mathbf{T}^{\mathbf{v}}$ all vanish, and~\eqref{drf:mart} and~\eqref{br:cm} remain valid.
The successive approximations for~\eqref{br:flow} show that $\mathbf{X}_1^{\mathbf{v}}$ is jointly measurable in $(\mathbf{v},\mathbf{B}^{\mathsf Q})$. Write $\mathbf{Y}_{\mathbf{v}}\deq(\mathbf{v},\mathbf{X}_1^{\mathbf{v}})$.
\end{rem}

Choose $\mathbf{v},\mathbf{w}$ so that $\mathbf{B},\mathbf{v},\mathbf{w}$ are mutually independent and $\PP_{\mathbf{v}}=\PP_{\mathbf{w}}=\PP_{\mathbf{y}}$.
By \eqref{br:conditional} and the equality in law of $(\mathbf{v},\mathbf{w},\mathbf{B}^{\mathsf Q})$ and $(\mathbf{w},\mathbf{v},\mathbf{B}^{\mathsf Q})$,
\[
 \PP_{\mathbf{Y}_{\mathbf{v}},\mathbf{Y}_{\mathbf{w}}}=\PP_{\mathbf{Y}_{\mathbf{w}},\mathbf{Y}_{\mathbf{v}}},\qquad
 \PP_{\mathbf{Y}_{\mathbf{v}}}=\PP_{\mathbf{Y}_{\mathbf{w}}}=\PP_{\mathbf{Y}} .
\]

\needspace{3.7\baselineskip}
\begin{lem}\label{br:vel}
The function $W$ in~\eqref{br:conditional} satisfies $I_k\preceq D^2W\preceq R^2I_k$, and for fixed $\mathbf{v},\mathbf{w}\in\R^k$ we have
\begin{equation}\label{drf:vel}
 \begin{aligned}
 \|\mathbf{Y}_{\mathbf{v}}-\mathbf{Y}_{\mathbf{w}}\|_{L^2(\PP_{\mathbf{B}^{\mathsf Q}},\R^n)}^2
 &\le |\mathbf{v}-\mathbf{w}|^2+\E_{\mathbf{B}^{\mathsf Q}}\int\limits_{0}^{1}|\mathbf{b}_t^{\mathbf{v}}-\mathbf{b}_t^{\mathbf{w}}|^2\dd t\\
 &\le\langle\nabla W(\mathbf{v})-\nabla W(\mathbf{w}),\mathbf{v}-\mathbf{w}\rangle .
 \end{aligned}
\end{equation}
With expectation taken jointly over $(\mathbf{B},\mathbf{v},\mathbf{w})$, we have
\begin{align}
 \E\langle \mathbf{S}(\mathbf{Y}_{\mathbf{v}}),\mathbf{Y}_{\mathbf{v}}-\mathbf{Y}_{\mathbf{w}}\rangle&\le k,&
 \E\int\limits_{0}^{1}|\mathbf{b}_t^{\mathbf{v}}-\mathbf{b}_t^{\mathbf{w}}|^2\dd t&\le2k,\label{drf:pair}\\
 0\le\E\langle \mathbf{S}(\mathbf{Y}),\mathbf{Y}-\mathbf{Y}_{\mathbf{v}}\rangle&\le C k\log(eR) .\label{drf:global}
\end{align}
\end{lem}
\begin{proof}
By \eqref{drf:hcap}, for every compact set $K\subset\R^k$ and all $\mathbf{v}\in K$ and $\mathbf{z}\in\R^m$,
 \[
 e^{-U(\mathbf{v},\mathbf{z})}+|\nabla_{\mathbf{v}} e^{-U(\mathbf{v},\mathbf{z})}|+\|D_{\mathbf{v}}^2e^{-U(\mathbf{v},\mathbf{z})}\|_{\mathrm{op}}
 \le C_{U,K}(1+|\mathbf{z}|^2)e^{-\frac{|\mathbf{z}|^2}{4}}.
\]
Differentiating $W(\mathbf{v})$ in~\eqref{br:conditional}, as in the calculation along a fixed direction in~\cite[p.~376, (4.8)]{BL}, gives
\begin{align*}
 \nabla W(\mathbf{v})&=\E_{\mathbf{B}^{\mathsf Q}}\mathsf P\mathbf{S}(\mathbf{Y}_{\mathbf{v}}),\\
 D^2W(\mathbf{v})&=\E_{\mathbf{B}^{\mathsf Q}}\mathsf P H(\mathbf{Y}_{\mathbf{v}})\mathsf P^*
 -\Cov_{\mathbf{B}^{\mathsf Q}}(\mathsf P\mathbf{S}(\mathbf{Y}_{\mathbf{v}}))\preceq R^2 I_k .
\end{align*}
First fix $\mathbf{v},\mathbf{w}$. By \eqref{br:flow}, we have $\mathbf{X}_1^{\mathbf{v}}-\mathbf{X}_1^{\mathbf{w}}=\int\limits_0^1(\mathbf{b}_t^{\mathbf{v}}-\mathbf{b}_t^{\mathbf{w}})\dd t$. From~\eqref{drf:mart} and the martingale property we obtain
\[
\begin{gathered}
 \mathsf Q\mathbf{S}(\mathbf{Y}_{\mathbf{v}})-\mathsf Q\mathbf{S}(\mathbf{Y}_{\mathbf{w}})=\mathbf{X}_1^{\mathbf{v}}-\mathbf{X}_1^{\mathbf{w}}-(\mathbf{b}_1^{\mathbf{v}}-\mathbf{b}_1^{\mathbf{w}}),\\
 \E_{\mathbf{B}^{\mathsf Q}}\langle\mathbf{b}_1^{\mathbf{v}}-\mathbf{b}_1^{\mathbf{w}},\mathbf{X}_1^{\mathbf{v}}-\mathbf{X}_1^{\mathbf{w}}\rangle=\E_{\mathbf{B}^{\mathsf Q}}\int\limits_{0}^{1}|\mathbf{b}_t^{\mathbf{v}}-\mathbf{b}_t^{\mathbf{w}}|^2\dd t .
\end{gathered}
\]
By the Cauchy--Schwarz inequality, $|\mathbf{X}_1^{\mathbf{v}}-\mathbf{X}_1^{\mathbf{w}}|^2\le\int\limits_0^1|\mathbf{b}_t^{\mathbf{v}}-\mathbf{b}_t^{\mathbf{w}}|^2\dd t$. Combining this with~\eqref{drf:hcap}, we have
\begin{equation}\label{br:couple}
\begin{aligned}
 &|\mathbf{v}-\mathbf{w}|^2+\E_{\mathbf{B}^{\mathsf Q}}|\mathbf{X}_1^{\mathbf{v}}-\mathbf{X}_1^{\mathbf{w}}|^2\\
 &\quad\le \E_{\mathbf{B}^{\mathsf Q}}\langle \mathbf{S}(\mathbf{Y}_{\mathbf{v}})-\mathbf{S}(\mathbf{Y}_{\mathbf{w}}),\mathbf{Y}_{\mathbf{v}}-\mathbf{Y}_{\mathbf{w}}\rangle\\
 &\quad=\langle\nabla W(\mathbf{v})-\nabla W(\mathbf{w}),\mathbf{v}-\mathbf{w}\rangle\\
 &\qquad+\E_{\mathbf{B}^{\mathsf Q}}|\mathbf{X}_1^{\mathbf{v}}-\mathbf{X}_1^{\mathbf{w}}|^2-\E_{\mathbf{B}^{\mathsf Q}}\int\limits_{0}^{1}|\mathbf{b}_t^{\mathbf{v}}-\mathbf{b}_t^{\mathbf{w}}|^2\dd t\\
 &\quad\le\langle\nabla W(\mathbf{v})-\nabla W(\mathbf{w}),\mathbf{v}-\mathbf{w}\rangle .
\end{aligned}
\end{equation}
Cancelling $\E_{\mathbf{B}^{\mathsf Q}}|\mathbf{X}_1^{\mathbf{v}}-\mathbf{X}_1^{\mathbf{w}}|^2$ in~\eqref{br:couple} and using $|\mathbf{X}_1^{\mathbf{v}}-\mathbf{X}_1^{\mathbf{w}}|^2\le\int\limits_0^1|\mathbf{b}_t^{\mathbf{v}}-\mathbf{b}_t^{\mathbf{w}}|^2\dd t$ gives~\eqref{drf:vel}. Hence, for every $\mathbf{a}\in\R^k$,
\[
 |\mathbf{a}|^2\le \lim\limits_{h\to0}\frac{\langle\nabla W(\mathbf{v}+h\mathbf{a})-\nabla W(\mathbf{v}),h\mathbf{a}\rangle}{h^2}
 =\langle D^2W(\mathbf{v})\mathbf{a},\mathbf{a}\rangle.
\]
From now on, $\E$ denotes joint expectation over $(\mathbf{B},\mathbf{v},\mathbf{w})$. Since $\mathbf{v},\mathbf{w}$ are independent and $\E \mathbf{v}=\mathbf{0}$, integration by parts gives
\[
 \E\langle\nabla W(\mathbf{v})-\nabla W(\mathbf{w}),\mathbf{v}-\mathbf{w}\rangle
 =2\E\langle\nabla W(\mathbf{v}),\mathbf{v}\rangle=2k .
\]
Since $(\mathbf{Y}_{\mathbf{v}},\mathbf{Y}_{\mathbf{w}})$ is exchangeable, we obtain from~\eqref{br:couple} that
\[
 2\E\langle \mathbf{S}(\mathbf{Y}_{\mathbf{v}}),\mathbf{Y}_{\mathbf{v}}-\mathbf{Y}_{\mathbf{w}}\rangle
 =\E\langle \mathbf{S}(\mathbf{Y}_{\mathbf{v}})-\mathbf{S}(\mathbf{Y}_{\mathbf{w}}),\mathbf{Y}_{\mathbf{v}}-\mathbf{Y}_{\mathbf{w}}\rangle\le2k .
\]
This and~\eqref{drf:vel} prove~\eqref{drf:pair}.

We have
\[
 \mathbf{z}-\mathbf{X}_1^{\mathbf{v}}=\int\limits_{0}^{1}({\mathsf Q} \mathbf{b}_t-\mathbf{b}^{\mathbf{v}}_t)\dd t .
\]
Since $\mathbf{z},\mathbf{X}_1^{\mathbf{v}}$ have the same law, $2\E\langle \mathbf{z},\mathbf{z}-\mathbf{X}_1^{\mathbf{v}}\rangle=\E|\mathbf{z}-\mathbf{X}_1^{\mathbf{v}}|^2$.
By the independence of $(\mathbf{v},\mathbf{w})$ and $\mathbf{B}$ and by~\eqref{drf:mart}, for $0\le t\le1$ and $\mathbf{a}\in\{\mathbf{v},\mathbf{w}\}$ we have
\begin{align*}
 \E[\mathbf{b}_1\mid\mathcal F_t^{\mathbf{B}}\vee\sigma(\mathbf{v},\mathbf{w})]&=\mathbf{b}_t,\qquad
 \E[\mathbf{b}_1^{\mathbf{a}}\mid\mathcal F_t^{\mathbf{B}}\vee\sigma(\mathbf{v},\mathbf{w})]=\mathbf{b}_t^{\mathbf{a}},\\
 \E|\mathbf{b}_1^{\mathbf{a}}|^2&=\E|\mathsf Q(\mathbf{Y}-\mathbf{S}(\mathbf{Y}))|^2<\infty .
\end{align*}
From
\[
 e^{-U(\mathbf{Y}_{\mathbf{v}})}=e^{-W(\mathbf{v})}e^{-V_{\mathbf{v}}(\mathbf{X}_1^{\mathbf{v}})},\qquad
 \varphi_n=\varphi_k\varphi_m
\]
and~\eqref{drf:mart} we obtain
\[
 \E\int\limits_{0}^{1} (|\mathbf{b}_t|^2-|\mathbf{b}_t^{\mathbf{v}}|^2)\dd t
 =2\E\log\frac{e^{-W(\mathbf{v})}}{\varphi_k(\mathbf{v})}.
\]
Since $W$ grows at most quadratically and $\E|\mathbf{v}|^2<\infty$, we see that $\log\frac{e^{-W(\mathbf{v})}}{\varphi_k(\mathbf{v})}$ is integrable. By $\E[\mathsf Q \mathbf{b}_1\mid\mathcal F_t^{\mathbf{B}}\vee\sigma(\mathbf{v},\mathbf{w})]=\mathsf Q \mathbf{b}_t$ and Jensen's inequality,
\begin{align*}
 2\E\langle \mathsf Q\mathbf{S}(\mathbf{Y}),\mathbf{z}-\mathbf{X}_1^{\mathbf{v}}\rangle
 &=\E|\mathbf{z}-\mathbf{X}_1^{\mathbf{v}}|^2-2\E\int\limits_{0}^{1}\langle{\mathsf Q}\mathbf{b}_t,{\mathsf Q}\mathbf{b}_t-\mathbf{b}^{\mathbf{v}}_t\rangle\dd t\\
 &\le \E\int\limits_{0}^{1}(|\mathbf{b}^{\mathbf{v}}_t|^2-|{\mathsf Q}\mathbf{b}_t|^2)\dd t\\
 &=\E\int\limits_{0}^{1}|{\mathsf P} \mathbf{b}_t|^2\dd t
   -2\int\limits_{\R^k}e^{-W(\mathbf{v})}\log\frac{e^{-W(\mathbf{v})}}{\varphi_k(\mathbf{v})}\dd\mathbf{v} .
\end{align*}
The inequality $u\log u\ge u-1$ implies $\int\limits_{\R^k}\frac{e^{-W}}{\varphi_k}\log\frac{e^{-W}}{\varphi_k}\dd\gamma_k\ge0$.
Integration by parts also gives $\mathbf{b}_0=\E(\mathbf{Y}-\mathbf{S}(\mathbf{Y}))=\mathbf{0}$, so by~\eqref{drf:mart}, the It\^o isometry~\cite[p.~108, identity following (5.13)]{LeGall}, Tonelli's theorem, and~\eqref{drf:beta}, we obtain
\begin{align*}
 \E\int\limits_{0}^{1}|{\mathsf P}\mathbf{b}_t|^2\dd t
 &=\E\int\limits_{0}^{1}(1-u)|{\mathsf P}\nabla\mathbf{\bm{\beta}}(u,\mathbf{X}_u)|_{\mathrm{HS}}^2\dd u\\
 &\le k\int\limits_{0}^{1} r\min\limits\{R^4,r^{-2}\}\dd r
 =k\left(\frac{1}{2}+2\log R\right).
\end{align*}
Since $\mathbf{Y}$ and $\mathbf{v}$ are independent, integration by parts gives $\E\langle \mathsf P\mathbf{S}(\mathbf{Y}),\mathbf{y}-\mathbf{v}\rangle=k$. By convexity of $U$ and equality in law of $\mathbf{Y},\mathbf{Y}_{\mathbf{v}}$, we obtain
\[
 0=\E[U(\mathbf{Y})-U(\mathbf{Y}_{\mathbf{v}})]\le\E\langle \mathbf{S}(\mathbf{Y}),\mathbf{Y}-\mathbf{Y}_{\mathbf{v}}\rangle
 \le k+\frac{k}{2}\left(\frac{1}{2}+2\log R\right),
\]
which proves~\eqref{drf:global}.
\end{proof}

\needspace{3.7\baselineskip}
\begin{lem}\label{br:spectra}
Let $\lambda$ be a probability measure on $\R^k$ such that
\[
 \dd\lambda(\mathbf{v})=e^{-W_\lambda(\mathbf{v})}\dd\mathbf{v},\qquad
 W_\lambda\in C^2(\R^k),\qquad D^2W_\lambda\succeq D^2W .
\]
In $\Cov_\lambda(\mathbf{Y}_{\mathbf{v}})$, we hold $\mathbf{B}^{\mathsf Q}$ fixed.
Then, for $1\le p<\infty$,
\begin{equation}\label{drf:Dmom}
 \E_{\mathbf{B}^{\mathsf Q}}\operatorname{tr} \Cov_\lambda(\mathbf{Y}_{\mathbf{v}})\le k,\qquad
 \E_{\mathbf{B}^{\mathsf Q}}\operatorname{tr} \Cov_\lambda(\mathbf{Y}_{\mathbf{v}})^p\le k e^{Cp^2}.
\end{equation}
\end{lem}
\begin{proof}
From~\eqref{drf:vel} and $I_k\preceq D^2W\preceq R^2 I_k$ we obtain
\[
 \begin{gathered}
 \|\mathbf{Y}_{\mathbf{v}}-\mathbf{Y}_{\mathbf{w}}\|_{L^2(\PP_{\mathbf{B}^{\mathsf Q}},\R^n)}\le R|\mathbf{v}-\mathbf{w}|,\\
 \E_\lambda\|\mathbf{Y}_{\mathbf{v}}\|_{L^2(\PP_{\mathbf{B}^{\mathsf Q}},\R^n)}^2
 \le2\|\mathbf{Y}_{\mathbf{0}}\|_{L^2(\PP_{\mathbf{B}^{\mathsf Q}},\R^n)}^2+2R^2\E_\lambda|\mathbf{v}|^2<\infty ,
 \end{gathered}
\]
where we used $D^2W_\lambda\succeq I_k$. By Fubini's theorem, there is a path $\mathbf{\bm{\zeta}}_0\in\mathcal C_0^m$ with $\E_\lambda|\mathbf{T}^{\mathbf{v}}(\mathbf{\bm{\zeta}}_0)|^2<\infty$. By \eqref{br:path-cont} and Minkowski's inequality, for every $\mathbf{\bm{\zeta}}\in\mathcal C_0^m$ we have
\begin{equation}\label{br:path-moment}
 \big(\E_\lambda|\mathbf{T}^{\mathbf{v}}(\mathbf{\bm{\zeta}})|^2\big)^{\frac{1}{2}}
 \le\big(\E_\lambda|\mathbf{T}^{\mathbf{v}}(\mathbf{\bm{\zeta}}_0)|^2\big)^{\frac{1}{2}}
 +e^{R^2}\|\mathbf{\bm{\zeta}}-\mathbf{\bm{\zeta}}_0\|_\infty<\infty .
\end{equation}
For any finite orthonormal system $(\mathbf{h}_i)_{i=1}^s$ in $L^2(\PP_{\mathbf{B}^{\mathsf Q}},\R^n)$, let $\mathbf{f}(\mathbf{v})\deq(\langle \mathbf{h}_i,\mathbf{Y}_{\mathbf{v}}\rangle_{L^2(\PP_{\mathbf{B}^{\mathsf Q}},\R^n)})_{i=1}^s$.
For $\mathbf{a}\in\R^k$ and $h\in\R$, Bessel's inequality and~\eqref{drf:vel} give
\[
 |\mathbf{f}(\mathbf{v}+h\mathbf{a})-\mathbf{f}(\mathbf{v})|^2\le\langle\nabla W(\mathbf{v}+h\mathbf{a})-\nabla W(\mathbf{v}),h\mathbf{a}\rangle .
\]
Thus $\mathbf{f}$ is Lipschitz. By Rademacher's theorem~\cite[p.~280, \S5.8.3, Theorem~6]{Evans}, for Lebesgue-almost every $\mathbf{v}$ and every $\mathbf{a}\in\R^k$,
\[
 |D\mathbf{f}(\mathbf{v})\mathbf{a}|^2=\lim\limits_{h\to0}\frac{|\mathbf{f}(\mathbf{v}+h\mathbf{a})-\mathbf{f}(\mathbf{v})|^2}{h^2}
 \le\langle D^2W(\mathbf{v})\mathbf{a},\mathbf{a}\rangle .
\]
We conclude that $D\mathbf{f}(\mathbf{v})^*D\mathbf{f}(\mathbf{v})\preceq D^2W(\mathbf{v})\preceq D^2W_\lambda(\mathbf{v})$. If we put $B_{\mathbf{v}}\deq D\mathbf{f}(\mathbf{v})(D^2W_\lambda(\mathbf{v}))^{-\frac{1}{2}}$, then $B_{\mathbf{v}}^*B_{\mathbf{v}}\preceq I_k$.
Applying~\eqref{br:bl} to $\langle \mathbf{u},\mathbf{f}\rangle$ for each $\mathbf{u}\in\R^s$ gives
\begin{equation}\label{br:variance}
 \Cov_\lambda(\mathbf{f})\preceq \E_\lambda B_{\mathbf{v}}B_{\mathbf{v}}^*\preceq I_s,\qquad
 \operatorname{tr}\Cov_\lambda(\mathbf{f})\le\E_\lambda\operatorname{tr}(B_{\mathbf{v}}^*B_{\mathbf{v}})\le k .
\end{equation}
Put $\mathbf{F}_{\mathbf{v}}\deq\mathbf{Y}_{\mathbf{v}}-\E_\lambda \mathbf{Y}_{\mathbf{v}}$. Choose an orthonormal basis $(\mathbf{h}_i)_{i\in I}$ of $L^2(\PP_{\mathbf{B}^{\mathsf Q}},\R^n)$ and finite sets $I_s\uparrow I$. By Parseval's identity, monotone convergence, and~\eqref{br:variance},
\[
 \E_\lambda\|\mathbf{F}_{\mathbf{v}}\|_{L^2(\PP_{\mathbf{B}^{\mathsf Q}},\R^n)}^2
 =\lim\limits_{s\to\infty}\E_\lambda\sum\limits_{i\in I_s}|\langle \mathbf{h}_i,\mathbf{F}_{\mathbf{v}}\rangle_{L^2(\PP_{\mathbf{B}^{\mathsf Q}},\R^n)}|^2\le k.
\]
For $q\in L^2(\lambda)$ and any unit vector $\mathbf{h}\in L^2(\PP_{\mathbf{B}^{\mathsf Q}},\R^n)$, taking $s=1$ and $\mathbf{h}_1=\mathbf{h}$ in~\eqref{br:variance} and then applying the Cauchy--Schwarz inequality gives
\begin{equation}\label{br:orthogonal}
\begin{aligned}
 &\E_{\mathbf{B}^{\mathsf Q}}\operatorname{tr}\Cov_\lambda(\mathbf{Y}_{\mathbf{v}})
 =\E_\lambda\|\mathbf{F}_{\mathbf{v}}\|_{L^2(\PP_{\mathbf{B}^{\mathsf Q}},\R^n)}^2\le k,\\
 &\|\E_\lambda \mathbf{F}_{\mathbf{v}} q(\mathbf{v})\|_{L^2(\PP_{\mathbf{B}^{\mathsf Q}},\R^n)}^2\\
 &\quad\le\sup\limits_{\substack{\mathbf{h}\in L^2(\PP_{\mathbf{B}^{\mathsf Q}},\R^n)\\\|\mathbf{h}\|_{L^2(\PP_{\mathbf{B}^{\mathsf Q}},\R^n)}=1}}\Var_\lambda\langle \mathbf{h},\mathbf{Y}_{\mathbf{v}}\rangle_{L^2(\PP_{\mathbf{B}^{\mathsf Q}},\R^n)}
       \,\|q\|_{L^2(\lambda)}^2\le\|q\|_{L^2(\lambda)}^2 .
\end{aligned}
\end{equation}

If $m=0$, then~\eqref{br:bl} gives $\Cov_\lambda(\mathbf{Y}_{\mathbf{v}})=\Cov_\lambda(\mathbf{v})\preceq I_k$, so $\operatorname{tr}\Cov_\lambda(\mathbf{Y}_{\mathbf{v}})^p\le k$.
Suppose that $m>0$. For $j\in\NN$, set $N\deq2^j$. By independence of the Brownian increments~\cite[p.~50, Definition~3.11 and the discussion that follows]{LeGall},
\[
 \mathbf{G}_N\deq\left(\sqrt N\,\big(\mathbf{B}_{\frac{i}{N}}^{\mathsf Q}-\mathbf{B}_{\frac{i-1}{N}}^{\mathsf Q}\big)\right)_{i=1}^N
 \sim\gamma_{mN}.
\]
For any $\mathbf{a}\in(\R^m)^N$, write $\mathbf{a}_i\in\R^m$ for its $i$th component and let $\mathbf{\bm{\ell}}_{\mathbf{a}}$ be the piecewise linear interpolant satisfying, for $1\le i\le N$,
\[
 \mathbf{\bm{\ell}}_{\mathbf{a}}(0)=\mathbf{0},\qquad \mathbf{\bm{\ell}}_{\mathbf{a}}\left(\frac{i}{N}\right)=\frac{1}{\sqrt N}\sum\limits_{l=1}^i \mathbf{a}_l.
\]
Set $\mathbf{\bm{\eta}}\deq\mathbf{B}^{\mathsf Q}-\mathbf{\bm{\ell}}_{\mathbf{G}_N}$. For $1\le i\le N$ and $0\le s\le1$, we have
\[
 \mathbf{\bm{\eta}}_{\frac{i-1+s}{N}}=\mathbf{B}_{\frac{i-1+s}{N}}^{\mathsf Q}-(1-s)\mathbf{B}_{\frac{i-1}{N}}^{\mathsf Q}
 -s\mathbf{B}_{\frac{i}{N}}^{\mathsf Q},\qquad
 \Cov(\mathbf{\bm{\eta}}_{\frac{i-1+s}{N}},\mathbf{G}_N)=0 .
\]
By joint Gaussianity~\cite[p.~8, Theorem~1.9]{LeGall}, $\mathbf{\bm{\eta}}$ and $\mathbf{G}_N$ are independent.
For $\mathbf{a},\mathbf{b}\in(\R^m)^N$, it follows from~\eqref{br:cm} and $\|J_{t,1}\|_{\mathrm{op}}\le1$ that, for $0\le u\le1$,
\[
 \left|\frac{\mathrm d}{\mathrm du}\mathbf{T}^{\mathbf{v}}
  (\mathbf{\bm{\ell}}_{(1-u)\mathbf{b}+u\mathbf{a}}+\mathbf{\bm{\eta}})\right|
 \le\left(\int\limits_0^1|\mathbf{\bm{\ell}}'_{\mathbf{a}-\mathbf{b}}(t)|^2\dd t\right)^{\frac{1}{2}}
 =|\mathbf{a}-\mathbf{b}| .
\]
Integration in $u$ gives
\begin{equation}\label{br:piecewise}
 |\mathbf{T}^{\mathbf{v}}(\mathbf{\bm{\ell}}_{\mathbf{a}}+\mathbf{\bm{\eta}})-\mathbf{T}^{\mathbf{v}}(\mathbf{\bm{\ell}}_{\mathbf{b}}+\mathbf{\bm{\eta}})|\le |\mathbf{a}-\mathbf{b}|,\qquad
 |\mathbf{F}_{\mathbf{v}}(\mathbf{\bm{\ell}}_{\mathbf{a}}+\mathbf{\bm{\eta}})-\mathbf{F}_{\mathbf{v}}(\mathbf{\bm{\ell}}_{\mathbf{b}}+\mathbf{\bm{\eta}})|\le 2|\mathbf{a}-\mathbf{b}|.
\end{equation}
Put $E_N\deq\{\mathbf{v}\in\R^k:\E_{\mathbf{\bm{\eta}}} |\mathbf{F}_{\mathbf{v}}(\mathbf{\bm{\eta}})|<\infty\}$. By \eqref{br:piecewise},
\[
 \E_\lambda\E_{\mathbf{\bm{\eta}}}|\mathbf{F}_{\mathbf{v}}(\mathbf{\bm{\eta}})|\le\E_\lambda\E_{\mathbf{B}^{\mathsf Q}}|\mathbf{F}_{\mathbf{v}}|+2\E|\mathbf{G}_N|<\infty .
\]
Thus $\lambda(E_N)=1$. Define
\[
 \mathbf{U}_{\mathbf{v}}(\mathbf{a})\deq\begin{cases}
 \E_{\mathbf{\bm{\eta}}} \mathbf{F}_{\mathbf{v}}(\mathbf{\bm{\ell}}_{\mathbf{a}}+\mathbf{\bm{\eta}}),&\mathbf{v}\in E_N,\\
 \mathbf{0},&\mathbf{v}\notin E_N .
 \end{cases}
\]
By \eqref{br:piecewise}, for $\mathbf{v}\in E_N$ we have
\[
 \E_{\mathbf{\bm{\eta}}} |\mathbf{F}_{\mathbf{v}}(\mathbf{\bm{\ell}}_{\mathbf{a}}+\mathbf{\bm{\eta}})|
 \le \E_{\mathbf{\bm{\eta}}} |\mathbf{F}_{\mathbf{v}}(\mathbf{\bm{\eta}})|+2|\mathbf{a}|<\infty .
\]
Thus $\mathbf{U}_{\mathbf{v}}(\mathbf{a})$ is jointly measurable and $\operatorname{Lip}(\mathbf{U}_{\mathbf{v}})\le2$. By independence, $\mathbf{U}_{\mathbf{v}}(\mathbf{G}_N)=\E_{\mathbf{B}^{\mathsf Q}}[\mathbf{F}_{\mathbf{v}}\mid\mathbf{G}_N]$ almost everywhere on the product space.
Put $D_N\deq\E_\lambda[\mathbf{U}_{\mathbf{v}}(\mathbf{G}_N)\mathbf{U}_{\mathbf{v}}(\mathbf{G}_N)^*]$. From~\eqref{br:orthogonal} and conditional Jensen's inequality~\cite[p.~168, after (4)]{Kallenberg} we obtain, for $q\in L^2(\lambda)$,
\[
 \E|\E_\lambda \mathbf{U}_{\mathbf{v}}(\mathbf{G}_N)q(\mathbf{v})|^2\le\|q\|_{L^2(\lambda)}^2,\qquad
 \E\operatorname{tr}D_N\le k .
\]
Applying Lemma~\ref{mg:abstract} with $b=\mathbf{v}$, $\beta=\lambda$, $\mathbf{g}=\mathbf{G}_N$, $L=2$, and $q=p$, we find that $\E\operatorname{tr}D_N^p\le 2^{2p-2}ke^{C_*p^2}\le ke^{Cp^2}$.
By continuity of the paths of $\mathbf{B}^{\mathsf Q}$,
\[
 \sigma(\mathbf{G}_{2^j})=\sigma\big(\mathbf{B}_{\frac{i}{2^j}}^{\mathsf Q}:0\le i\le2^j\big),\qquad
 \bigvee\limits_{j=1}^\infty\sigma(\mathbf{G}_{2^j})=\sigma(\mathbf{B}_t^{\mathsf Q}:0\le t\le1).
\]
By the martingale convergence theorem~\cite[pp.~198--199, Corollary~9.23 and Theorem~9.24]{Kallenberg}, as $N=2^j\to\infty$,
\[
 \mathbf{U}_{\mathbf{v}}(\mathbf{G}_N)
 =\E_{\lambda\otimes\PP_{\mathbf{B}^{\mathsf Q}}}[\mathbf{F}_{\mathbf{v}}\mid\sigma(\mathbf{v},\mathbf{G}_N)]
 \longrightarrow\mathbf{F}_{\mathbf{v}}\quad\text{in }L^2(\lambda\otimes\PP_{\mathbf{B}^{\mathsf Q}}).
\]
By the Cauchy--Schwarz inequality,
\[
 \E|D_N-\Cov_\lambda(\mathbf{Y}_{\mathbf{v}})|_{\mathrm{HS}}
 \le 2\sqrt k\left(\E\E_\lambda|\mathbf{U}_{\mathbf{v}}(\mathbf{G}_N)-\mathbf{F}_{\mathbf{v}}|^2\right)^{\frac{1}{2}}\longrightarrow0 .
\]
Take a subsequence $(N_l)_{l\ge1}$ along which $D_{N_l}\to \Cov_\lambda(\mathbf{Y}_{\mathbf{v}})$ almost everywhere. Continuity of the eigenvalues~\cite[p.~181, Theorem~4.3.1, (4.3.2)]{HornJohnson} and Fatou's lemma give
\[
 \E_{\mathbf{B}^{\mathsf Q}}\operatorname{tr}\Cov_\lambda(\mathbf{Y}_{\mathbf{v}})^p\le
 \liminf\limits_{l\to\infty}\E_{\mathbf{B}^{\mathsf Q}}\operatorname{tr}D_{N_l}^p\le ke^{Cp^2}.\qedhere
\]
\end{proof}

By Lemma~\ref{br:transport}, $\mathbf{Y}=\mathbf{X}_1$ is independent of the Brownian bridge $\mathbf{\bm{\omega}}$. We hold $\mathbf{\bm{\omega}}$ fixed and write $D_{\mathbf{Y}}$ for differentiation with respect to $\mathbf{Y}$. For $0\le t\le1$, equation~\eqref{br:flow} gives
\begin{equation}\label{br:bridge}
 \mathbf{B}_t=t\mathbf{Y}+\mathbf{\bm{\omega}}_t-\int\limits_{0}^{t}\mathbf{\bm{\beta}}(a,a\mathbf{Y}+\mathbf{\bm{\omega}}_a)\dd a .
\end{equation}
For $\mathbf{Y}_{\mathbf{v}}$ as in Remark~\ref{rem:coupling}, we integrate in each of the variables $\mathbf{v},\mathbf{w}$ against the density $e^{-W}$ and put
\begin{equation}\label{br:L}
 \begin{aligned}
 \mathbf{M}_{\mathbf{v}}&\deq\mathbf{Y}_{\mathbf{v}}-\E_{\mathbf{w}}\mathbf{Y}_{\mathbf{w}},\qquad \mathbf{W}_0\deq\E_{\mathbf{w}}\mathbf{Y}_{\mathbf{w}}-\mathbf{Y},\\
 L&\deq\E_{\mathbf{v}} \mathbf{M}_{\mathbf{v}}\mathbf{v}^*=\begin{pmatrix}\Cov(\mathbf{y})\\ \E_{\mathbf{v}} \mathbf{X}_1^{\mathbf{v}}\mathbf{v}^*\end{pmatrix},
 \qquad \mathcal J\deq\E\operatorname{tr}(L^*H(\mathbf{Y})L).
 \end{aligned}
\end{equation}
By Lemma~\ref{br:vel}, we can apply Lemma~\ref{br:transport} with $V=W$. Take a standard $k$-dimensional Brownian motion $\mathbf{B}'$ independent of $(\mathbf{B},\mathbf{w})$, denote the solution of~\eqref{br:flow} driven by it by $\mathbf{X}'$, and take $\mathbf{v}\deq\mathbf{X}'_1$.
For each $(\mathbf{Y},\mathbf{\bm{\omega}})$, apply~\eqref{br:K} to $\mathbf{X}'$ and set $K\deq\mathcal K(\mathbf{M}_\cdot)$.
Since $\PP_{\mathbf{v}}=\PP_{\mathbf{w}}=\PP_{\mathbf{y}}$, independence gives
\[
 \PP_{\mathbf{Y},\mathbf{\bm{\omega}},\mathbf{B}',\mathbf{w}}
 =\PP_{\mathbf{Y}}\otimes\PP_{\mathbf{\bm{\omega}}}\otimes\PP_{\mathbf{B}'}\otimes\PP_{\mathbf{y}} .
\]
Write $\E$ for expectation under this product measure. With $(\mathbf{Y},\mathbf{\bm{\omega}})$ fixed, we obtain from~\eqref{lift:stein} and~\eqref{br:K2} that
\begin{equation}\label{br:means}
 \E_{\mathbf{B}'} K=L,\qquad \E_{\mathbf{B}'} \mathcal K\operatorname{id}=\Cov(\mathbf{y}),\qquad \|\mathcal K\operatorname{id}\|_{\mathrm{op}}\le1 .
\end{equation}

\needspace{3.7\baselineskip}
\begin{lem}\label{br:der}
For $1\le p<\infty$, we have
\begin{align}
 \E\|L\|_{S_{2p}}^{2p}+\E\|K\|_{S_{2p}}^{2p}&\le k e^{C p^2},\label{lift:Lmom}\\
 \max\limits\{\|D_{\mathbf{Y}}\mathbf{X}_1^{\mathbf{v}}\|_{\mathrm{op}},\|D_{\mathbf{Y}} \mathbf{W}_0\|_{\mathrm{op}}\}&\le C\log(eR),\label{br:dvt}\\
 \E|D_{\mathbf{Y}} \mathbf{M}_{\mathbf{v}}|_{\mathrm{HS}}^2+\E|D_{\mathbf{Y}} L|_{\mathrm{HS}}^2+\E|D_{\mathbf{Y}} K|_{\mathrm{HS}}^2
 &\le Ck\log^3(eR) .\label{lift:der}
\end{align}
\end{lem}
\begin{proof}
Apply Lemma~\ref{br:stein} to $\mathbf{X}'$ and retain its notation $\lambda_t,J_{t,1},C_t$. Since $\mathbf{Y}_{\mathbf{v}}-\mathbf{M}_{\mathbf{v}}=\E_{\mathbf{w}}\mathbf{Y}_{\mathbf{w}}$ does not depend on $\mathbf{v}$, it follows from~\eqref{br:conditional-density} and~\eqref{br:bl} that $\Cov_{\lambda_t}(\mathbf{v})\preceq(1-t)I_k$ and $\Cov_{\lambda_t}(\mathbf{M}_{\mathbf{v}})=\Cov_{\lambda_t}(\mathbf{Y}_{\mathbf{v}})$. Thus, for any $\mathbf{a}\in\R^n$,
\begin{equation}\label{br:Ct}
 |C_t(\mathbf{M}_\cdot)^*\mathbf{a}|^2
 =\sup\limits_{\substack{\mathbf{b}\in\R^k\\|\mathbf{b}|=1}}\frac{|\Cov_{\lambda_t}(\langle \mathbf{a},\mathbf{M}_{\mathbf{v}}\rangle,\langle \mathbf{b},\mathbf{v}\rangle)|^2}{(1-t)^2}
 \le\frac{\langle \Cov_{\lambda_t}(\mathbf{Y}_{\mathbf{v}})\mathbf{a},\mathbf{a}\rangle}{1-t}.
\end{equation}
For $0\le t<1$, formula~\eqref{br:conditional-density} shows that $\lambda_t$ depends only on $\mathbf{B}'$. Since $D^2W_{\lambda_t}=D^2W+\frac{t}{1-t}I_k$, the estimate~\eqref{drf:Dmom} gives
\[
 \E_{\mathbf{B}^{\mathsf Q}}\operatorname{tr}\Cov_{\lambda_t}(\mathbf{Y}_{\mathbf{v}})^p\le ke^{Cp^2}.
\]
By \eqref{br:Ct} and the Courant--Fischer principle~\cite[p.~179, Theorem~4.2.11, and p.~182, Corollary~4.3.3]{HornJohnson},
\begin{align*}
 C_t(\mathbf{M}_\cdot)J_{t,1}^*J_{t,1} C_t(\mathbf{M}_\cdot)^*&\preceq C_t(\mathbf{M}_\cdot)C_t(\mathbf{M}_\cdot)^*\preceq\frac{\Cov_{\lambda_t}(\mathbf{Y}_{\mathbf{v}})}{1-t},\\
 \|C_t(\mathbf{M}_\cdot)J_{t,1}^*\|_{S_{2p}}^{2p}&\le(1-t)^{-p}\operatorname{tr}\Cov_{\lambda_t}(\mathbf{Y}_{\mathbf{v}})^p.
\end{align*}
For $A\in\R^{n\times k}$ and any orthonormal basis $(\mathbf{u}_j)_{j=1}^k$ of $\R^k$, expand each $\mathbf{u}_j$ in an orthonormal basis of eigenvectors of $A^*A$. By convexity of the map $s\mapsto s^p$ from $[0,\infty)$ to $[0,\infty)$,
\[
 \sum\limits_{j=1}^k |A\mathbf{u}_j|^{2p}
 \le\sum\limits_{j=1}^k\langle (A^*A)^p\mathbf{u}_j,\mathbf{u}_j\rangle
 =\|A\|_{S_{2p}}^{2p},
\]
with equality when the $\mathbf{u}_j$ are eigenvectors of $A^*A$. Thus $\|A\|_{S_{2p}}$ is the maximum of $(\sum\limits_{j=1}^k|A\mathbf{u}_j|^{2p})^{\frac{1}{2p}}$ over all orthonormal bases and consequently satisfies the triangle inequality. Minkowski's integral inequality now gives
\[
 \big(\E\|K\|_{S_{2p}}^{2p}\big)^{\frac{1}{2p}}
 \le\int\limits_{0}^{1}\frac{(\E\operatorname{tr}\Cov_{\lambda_t}(\mathbf{Y}_{\mathbf{v}})^p)^{\frac{1}{2p}}}{\sqrt{1-t}}\dd t
 \le 2(ke^{Cp^2})^{\frac{1}{2p}}.
\]
By \eqref{br:means} and the convexity of the map $A\mapsto\|A\|_{S_{2p}}^{2p}$ from $\R^{n\times k}$ to $[0,\infty)$, we obtain~\eqref{lift:Lmom}.

Recall $\mathbf{X}^{\mathbf{v}}$ from Remark~\ref{rem:coupling}. For $0\le t\le a\le1$, let
\[
 \partial_a J^{\mathbf{v}}_{t,a}=\nabla\mathbf{\bm{\beta}}_{\mathbf{v}}(a,\mathbf{X}_a^{\mathbf{v}})J^{\mathbf{v}}_{t,a},\qquad J^{\mathbf{v}}_{t,t}=I_m.
\]
Differentiating~\eqref{br:bridge} gives
\[
 D_{\mathbf{Y}} \mathbf{B}^{\mathsf Q}_t=\int\limits_{0}^{t} N_u\dd u,\qquad
 N_t\deq{\mathsf Q}(I_n-t\nabla\mathbf{\bm{\beta}}(t,t\mathbf{Y}+\mathbf{\bm{\omega}}_t)) .
\]
By \eqref{br:cm} and~\eqref{drf:beta}, for $0\le t<1$ we have
\begin{equation}\label{br:DT}
\begin{gathered}
 D_{\mathbf{Y}} \mathbf{X}_1^{\mathbf{v}}=\int\limits_0^1 J^{\mathbf{v}}_{t,1}N_t\dd t,\qquad \int\limits_0^1 \big(1+\min\limits\{R^2,(1-t)^{-1}\}\big)\dd t=2\log(eR),\\
 \|N_t\|_{\mathrm{op}}\le 1+\min\limits\{R^2,(1-t)^{-1}\}.
 \end{gathered}
\end{equation}
Take $\lambda=\PP_{\mathbf{y}}$. By \eqref{br:path-moment} and~\eqref{br:DT},
\[
\begin{gathered}
 \E_{\mathbf{v}}|\mathbf{X}_1^{\mathbf{v}}|^2<\infty,\\
 \sup\limits_{\mathbf{v}\in\R^k}\|D_{\mathbf{Y}}\mathbf{X}_1^{\mathbf{v}}\|_{\mathrm{op}}
 \le\int\limits_0^1\big(1+\min\limits\{R^2,(1-t)^{-1}\}\big)\dd t=2\log(eR) .
\end{gathered}
\]
Thus dominated convergence and~\eqref{br:L} give
\[
 D_{\mathbf{Y}}\mathbf{W}_0=\mathsf Q^*\E_{\mathbf{v}}D_{\mathbf{Y}}\mathbf{X}_1^{\mathbf{v}}-I_n,\qquad
 \|D_{\mathbf{Y}}\mathbf{W}_0\|_{\mathrm{op}}\le1+2\log(eR) .
\]
This proves~\eqref{br:dvt}.

For $\mathbf{a},\mathbf{b}\in\R^n$, put $\psi(\mathbf{x})\deq U(\mathbf{x})-\langle \mathbf{S}(\mathbf{b}),\mathbf{x}\rangle$. Since $\nabla\psi(\mathbf{b})=\mathbf{0}$ and $0\preceq D^2\psi\preceq R^2I_n$,
\[
 \psi(\mathbf{b})\le\psi(\mathbf{a}-R^{-2}\nabla\psi(\mathbf{a}))
 \le\psi(\mathbf{a})-\frac{|\nabla\psi(\mathbf{a})|^2}{2R^2} .
\]
Expanding $\psi(\mathbf{a})-\psi(\mathbf{b})$ gives
\begin{equation}\label{drf:breg}
 \frac{1}{2R^2}|\mathbf{S}(\mathbf{a})-\mathbf{S}(\mathbf{b})|^2\le U(\mathbf{a})-U(\mathbf{b})-\langle \mathbf{S}(\mathbf{b}),\mathbf{a}-\mathbf{b}\rangle .
\end{equation}
In~\eqref{drf:breg}, take $\mathbf{a}=\mathbf{Y}_{\mathbf{w}}$ and $\mathbf{b}=\mathbf{Y}_{\mathbf{v}}$. Since $\mathbf{Y}_{\mathbf{w}}$ and $\mathbf{Y}_{\mathbf{v}}$ have the same law, it follows from~\eqref{drf:pair} that $\E|\mathbf{S}(\mathbf{Y}_{\mathbf{v}})-\mathbf{S}(\mathbf{Y}_{\mathbf{w}})|^2\le 2kR^2$. By \eqref{drf:vel} and~\eqref{drf:pair}, we also have
\[
 \mathbf{b}_1^{\mathbf{v}}-\mathbf{b}_1^{\mathbf{w}}=\mathbf{X}_1^{\mathbf{v}}-\mathbf{X}_1^{\mathbf{w}}-{\mathsf Q}(\mathbf{S}(\mathbf{Y}_{\mathbf{v}})-\mathbf{S}(\mathbf{Y}_{\mathbf{w}})),\qquad
 \E|\mathbf{b}_1^{\mathbf{v}}-\mathbf{b}_1^{\mathbf{w}}|^2\le4k(1+R^2) .
\]
By \eqref{drf:mart}, we have $\dd(\mathbf{b}_t^{\mathbf{v}}-\mathbf{b}_t^{\mathbf{w}})=(\nabla\mathbf{\bm{\beta}}_{\mathbf{v}}(t,\mathbf{X}_t^{\mathbf{v}})-\nabla\mathbf{\bm{\beta}}_{\mathbf{w}}(t,\mathbf{X}_t^{\mathbf{w}}))\dd\mathbf{B}_t^{\mathsf Q}$. The It\^o isometry~\cite[p.~108, identity following (5.13)]{LeGall} and Tonelli's theorem yield
\begin{equation}\label{br:delta}
\begin{aligned}
 &\E\int\limits_{0}^{1}(1-t+R^{-2})|\nabla\mathbf{\bm{\beta}}_{\mathbf{v}}(t,\mathbf{X}_t^{\mathbf{v}})-\nabla\mathbf{\bm{\beta}}_{\mathbf{w}}(t,\mathbf{X}_t^{\mathbf{w}})|_{\mathrm{HS}}^2\dd t\\
 &\quad=\E\int\limits_{0}^{1}|\mathbf{b}_t^{\mathbf{v}}-\mathbf{b}_t^{\mathbf{w}}|^2\dd t+R^{-2}\E|\mathbf{b}_1^{\mathbf{v}}-\mathbf{b}_1^{\mathbf{w}}|^2\\
 &\qquad-(1+R^{-2})\E|\mathbf{b}_0^{\mathbf{v}}-\mathbf{b}_0^{\mathbf{w}}|^2\\
 &\quad\le Ck .
\end{aligned}
\end{equation}
The identity $J^{\mathbf{v}}_{a,1}J^{\mathbf{v}}_{0,a}=J^{\mathbf{v}}_{0,1}$ and the invertibility of $J^{\mathbf{v}}_{0,a}$ give $\partial_a J^{\mathbf{v}}_{a,1}=-J^{\mathbf{v}}_{a,1}\nabla\mathbf{\bm{\beta}}_{\mathbf{v}}(a,\mathbf{X}_a^{\mathbf{v}})$. Hence
\[
 \begin{aligned}
 \partial_a(J^{\mathbf{v}}_{a,1}J^{\mathbf{w}}_{t,a})&=-J^{\mathbf{v}}_{a,1}(\nabla\mathbf{\bm{\beta}}_{\mathbf{v}}(a,\mathbf{X}_a^{\mathbf{v}})-\nabla\mathbf{\bm{\beta}}_{\mathbf{w}}(a,\mathbf{X}_a^{\mathbf{w}})) J^{\mathbf{w}}_{t,a},\\
 J^{\mathbf{v}}_{t,1}-J^{\mathbf{w}}_{t,1}&=\int\limits_{t}^{1} J^{\mathbf{v}}_{a,1}(\nabla\mathbf{\bm{\beta}}_{\mathbf{v}}(a,\mathbf{X}_a^{\mathbf{v}})-\nabla\mathbf{\bm{\beta}}_{\mathbf{w}}(a,\mathbf{X}_a^{\mathbf{w}})) J^{\mathbf{w}}_{t,a}\dd a .
 \end{aligned}
\]
By Lemma~\ref{br:stein}, we have $\|J^{\mathbf{v}}_{a,1}\|_{\mathrm{op}},\|J^{\mathbf{w}}_{t,a}\|_{\mathrm{op}}\le1$. Using~\eqref{br:delta} and the Cauchy--Schwarz inequality, we obtain
\[
\begin{aligned}
 \E|J^{\mathbf{v}}_{t,1}-J^{\mathbf{w}}_{t,1}|_{\mathrm{HS}}^2
 &\le\E\left(\int\limits_{t}^{1}|\nabla\mathbf{\bm{\beta}}_{\mathbf{v}}(a,\mathbf{X}_a^{\mathbf{v}})-\nabla\mathbf{\bm{\beta}}_{\mathbf{w}}(a,\mathbf{X}_a^{\mathbf{w}})|_{\mathrm{HS}}\dd a\right)^2\\
 &\le Ck\int\limits_{0}^{1}\frac{\dd a}{1-a+R^{-2}}\le Ck\log(eR) .
\end{aligned}
\]
Since $D_{\mathbf{Y}} \mathbf{M}_{\mathbf{v}}=(0,\E_{\mathbf{w}}[D_{\mathbf{Y}}\mathbf{X}_1^{\mathbf{v}}-D_{\mathbf{Y}}\mathbf{X}_1^{\mathbf{w}}])$, formula~\eqref{br:DT} and Minkowski's integral inequality give
\[
\begin{aligned}
 &(\E|D_{\mathbf{Y}}\mathbf{M}_{\mathbf{v}}|_{\mathrm{HS}}^2)^{\frac{1}{2}}\\
 &\quad\le \int\limits_{0}^{1} \big(1+\min\limits\{R^2,(1-t)^{-1}\}\big)(\E|J^{\mathbf{v}}_{t,1}-J^{\mathbf{w}}_{t,1}|_{\mathrm{HS}}^2)^{\frac{1}{2}}\dd t\\
 &\quad\le C\sqrt k\,\log^{\frac{3}{2}}(eR).
\end{aligned}
\]
By \eqref{br:conditional-density}, we have $\lambda_0=\PP_{\mathbf{y}}$, and for $0<t<1$,
\[
 \sup\limits_{\mathbf{v}\in\R^k}
 \frac{2\langle\mathbf{X}'_t,\mathbf{v}\rangle-t|\mathbf{v}|^2}{2(1-t)}
 =\frac{|\mathbf{X}'_t|^2}{2t(1-t)},\qquad
 \frac{\mathrm d\lambda_t}{\mathrm d\PP_{\mathbf{y}}}\in L^\infty(\PP_{\mathbf{y}}).
\]
Hence $\E_{\lambda_t}|\mathbf{M}_{\mathbf{v}}|^2<\infty$. For $\mathbf{a}\in\R^n$ and $\mathbf{f}\in L^2(e^{-W}\dd\mathbf{v},\R^n)$, replacing $\mathbf{M}_\cdot$ by $\mathbf{f}$ in~\eqref{br:Ct} gives
\[
 |C_t(\mathbf{f})^*\mathbf{a}|^2\le (1-t)^{-1}\Var_{\lambda_t}\langle \mathbf{a},\mathbf{f}\rangle .
\]
For the rest of this subsection let $(\mathbf{e}_j)_{j=1}^n$ be the standard basis of $\R^n$. Take $\mathbf{a}=\mathbf{e}_j$ and sum over $1\le j\le n$. For $1\le i\le n$, applying the resulting estimate to $\partial_{Y_i}\mathbf{M}_\cdot$ and using~\eqref{br:dvt}, we obtain
\begin{equation}\label{br:Ctder}
 |C_t(\mathbf{f})|_{\mathrm{HS}}^2\le(1-t)^{-1}\E_{\lambda_t}|\mathbf{f}|^2,\qquad
 |C_t(\partial_{Y_i}\mathbf{M}_\cdot)|_{\mathrm{HS}}\le C\log(eR)(1-t)^{-\frac{1}{2}}.
\end{equation}

By \eqref{br:conditional-density}, \eqref{br:bridge}, and Remark~\ref{rem:coupling}, the matrix $C_t(\mathbf{M}_\cdot(\mathbf{Y}))$ is jointly measurable in $(t,\mathbf{Y},\mathbf{\bm{\omega}},\mathbf{B}')$. Successive approximations for the linear equation in Lemma~\ref{br:stein} show that $J_{t,1}$ is jointly measurable in $(t,\mathbf{B}')$.
Fix $\mathbf{\bm{\omega}}$. Since $\E_{\mathbf{v}}|\mathbf{X}_1^{\mathbf{v}}|^2<\infty$ and $\E_{\mathbf{v}} \mathbf{M}_{\mathbf{v}}(\mathbf{0})=\mathbf{0}$, we obtain from~\eqref{br:isometry} and $\|J_{t,1}\|_{\mathrm{op}}\le1$ that
\[
 \begin{aligned}
 &\E_{\mathbf{B}'}\int\limits_0^1 |C_t(\mathbf{M}_\cdot(\mathbf{0}))J_{t,1}^*|_{\mathrm{HS}}\dd t\\
 &\quad\le\left(\E_{\mathbf{B}'}\int\limits_0^1 |C_t(\mathbf{M}_\cdot(\mathbf{0}))|_{\mathrm{HS}}^2\dd t\right)^{\frac{1}{2}}
 =\big(\E_{\mathbf{v}}|\mathbf{M}_{\mathbf{v}}(\mathbf{0})|^2\big)^{\frac{1}{2}}<\infty .
 \end{aligned}
\]
By Fubini's theorem, for $\PP_{\mathbf{\bm{\omega}},\mathbf{B}'}$-almost every $(\mathbf{\bm{\omega}},\mathbf{B}')$,
\[
 \int\limits_0^1 |C_t(\mathbf{M}_\cdot(\mathbf{0}))J_{t,1}^*|_{\mathrm{HS}}\dd t<\infty .
\]
Fix a pair $(\mathbf{\bm{\omega}},\mathbf{B}')$ for which this holds. For every $\mathbf{Y}\in\R^n$, it follows from~\eqref{br:L}, \eqref{br:dvt}, and~\eqref{br:Ctder} that
\[
\begin{aligned}
 |[C_t(\mathbf{M}_\cdot(\mathbf{Y}))-C_t(\mathbf{M}_\cdot(\mathbf{0}))]J_{t,1}^*|_{\mathrm{HS}}
 &\le \frac{(\E_{\lambda_t}|\mathbf{M}_{\mathbf{v}}(\mathbf{Y})-\mathbf{M}_{\mathbf{v}}(\mathbf{0})|^2)^{\frac{1}{2}}}{\sqrt{1-t}}\\
 &\le \frac{C\log(eR) |\mathbf{Y}|}{\sqrt{1-t}} .
\end{aligned}
\]
Since $\int\limits_0^1(1-t)^{-\frac{1}{2}}\dd t=2$, the integral in~\eqref{br:K} defining $K(\mathbf{Y})$ converges absolutely for every $\mathbf{Y}\in\R^n$.
For $1\le i\le n$ and $h\in\R\setminus\{0\}$, we obtain from~\eqref{br:L} and~\eqref{br:dvt} that
\[
 \Delta_{i,h}\mathbf{M}_{\mathbf{v}}(\mathbf{Y})
 \deq\frac{\mathbf{M}_{\mathbf{v}}(\mathbf{Y}+h\mathbf{e}_i)-\mathbf{M}_{\mathbf{v}}(\mathbf{Y})}{h},\qquad
 \sup\limits_{\mathbf{v}\in\R^k}|\Delta_{i,h}\mathbf{M}_{\mathbf{v}}(\mathbf{Y})|\le C\log(eR) .
\]
Since $\lambda_t$ does not depend on $\mathbf{Y}$ and $\E_{\lambda_t}|\mathbf{v}|<\infty$, dominated convergence gives
\[
 \partial_{Y_i}\Cov_{\lambda_t}(\mathbf{M}_{\mathbf{v}}(\mathbf{Y}),\mathbf{v})
 =\Cov_{\lambda_t}(\partial_{Y_i}\mathbf{M}_{\mathbf{v}}(\mathbf{Y}),\mathbf{v}).
\]
By \eqref{br:Ctder} and $\|J_{t,1}\|_{\mathrm{op}}\le1$,
\[
 |C_t(\Delta_{i,h}\mathbf{M}_\cdot(\mathbf{Y}))J_{t,1}^*|_{\mathrm{HS}}\le\frac{C\log(eR)}{\sqrt{1-t}},\qquad
 |\Delta_{i,h}K(\mathbf{Y})|_{\mathrm{HS}}\le2C\log(eR) .
\]
Applying dominated convergence first to~\eqref{br:K} and then to~\eqref{br:means}, we obtain
\[
 \partial_{Y_i}K=\int\limits_0^1 C_t(\partial_{Y_i}\mathbf{M}_\cdot)J_{t,1}^*\dd t
 =\mathcal K(\partial_{Y_i}\mathbf{M}_\cdot),\qquad
 \partial_{Y_i}L=\E_{\mathbf{B}'}\partial_{Y_i}K .
\]
By Jensen's inequality and~\eqref{br:K2},
\[
 \E|D_{\mathbf{Y}}L|_{\mathrm{HS}}^2\le\E|D_{\mathbf{Y}}K|_{\mathrm{HS}}^2
 \le\sum\limits_{i=1}^{n}\E|\partial_{Y_i}\mathbf{M}_{\mathbf{v}}|^2\le Ck\log^3(eR) .
\]
This proves~\eqref{lift:der}.
\end{proof}

Denote the constant in~\eqref{lift:Lmom} by $C_0$ and put
\begin{equation}\label{br:trunc}
 p\deq\lceil2\sqrt{\log(eR)}\rceil,\qquad T\deq\exp((C_0+2)p).
\end{equation}
Replace each singular value $x$ of $L,K$ by $\min\limits\{x,T\}$ and denote the resulting matrices by $\widehat L,\widehat K$, respectively. For $\mathbf{v}\in\R^k$, put
\begin{equation}\label{br:PN}
 \mathbf{P}_{\mathbf{v}}\deq \mathbf{M}_{\mathbf{v}}-\frac{1}{2}\widehat L \mathbf{v},\qquad N\deq\widehat K-\frac{1}{2}\widehat L (\mathcal K\operatorname{id}) .
\end{equation}

\needspace{3.7\baselineskip}
\begin{lem}\label{br:cut}
Let $\mathfrak d$ in~\eqref{br:divdef} act on each column of $\widehat L N^*$ with respect to $\mathbf{Y}$. Then
\begin{align}
 \E|L-\widehat L|_{\mathrm{HS}}^2+\E|K-\widehat K|_{\mathrm{HS}}^2&\le k R^{-6},\label{lift:cut}\\
 \E|\mathfrak d(\widehat L N^*)|^2&\le CT^2(\mathcal J+k\log^3(eR)).\label{lift:div}
\end{align}
\end{lem}
\begin{proof}
By \eqref{br:trunc}, we have $p\ge2$, so $(x-T)_+^2\le x^{2p}T^{2-2p}$ for $x\ge0$. Combining this with~\eqref{lift:Lmom} gives
\begin{align*}
 \E|L-\widehat L|_{\mathrm{HS}}^2+\E|K-\widehat K|_{\mathrm{HS}}^2
 &\le T^{2-2p}\E\big(\|L\|_{S_{2p}}^{2p}+\|K\|_{S_{2p}}^{2p}\big)\\
 &\le ke^{C_0p^2+(2-2p)(C_0+2)p}\le ke^{-2p^2}\le k R^{-6}.
\end{align*}
For $A\in\R^{n\times k}$, take a singular value decomposition $A=U_A D_A V_A^*$~\cite[pp.~414--415, Theorem~7.3.5]{HornJohnson}, where $U_A,V_A$ are orthogonal matrices of orders $n$ and $k$, respectively. For $1\le i\le n$ and $1\le j\le k$, put
\[
 (D_A)_{ij}\deq\ind_{\{i=j\}}\sigma_j(A),\quad
 (\widehat D_A)_{ij}\deq\ind_{\{i=j\}}\min\limits\{\sigma_j(A),T\},\qquad
 \widehat A\deq U_A\widehat D_A V_A^* .
\]
If $D\in\R^{n\times k}$ and $\|D\|_{\mathrm{op}}\le T$, then $|(U_A^*DV_A)_{ii}|\le T$ for $1\le i\le k$, so
\begin{equation}\label{br:projection}
 |A-D|_{\mathrm{HS}}^2=|D_A-U_A^*DV_A|_{\mathrm{HS}}^2
 \ge\sum\limits_{i=1}^{k}(\sigma_i(A)-T)_+^2=|A-\widehat A|_{\mathrm{HS}}^2 .
\end{equation}
Thus $\widehat A$ is the metric projection of $A$ onto the closed convex set $\{D\in\R^{n\times k}:\|D\|_{\mathrm{op}}\le T\}$. The estimates in the proof of Lemma~\ref{br:der} show that $L,K$ are Lipschitz in $\mathbf{Y}$. By the nonexpansiveness of the metric projection~\cite[p.~134, Proposition~5.3]{Brezis} and Rademacher's theorem~\cite[p.~278, remark after Theorem~4, and pp.~279--280, Theorems~5 and~6]{Evans}, for $A=L,K$ and $1\le i\le n$ we have almost everywhere
\[
 |\partial_{Y_i}\widehat A|_{\mathrm{HS}}=
 \lim\limits_{h\to0}|\Delta_{i,h}\widehat A|_{\mathrm{HS}}\le
 \lim\limits_{h\to0}|\Delta_{i,h} A|_{\mathrm{HS}}=|\partial_{Y_i}A|_{\mathrm{HS}} .
\]
Since $\mathcal K\operatorname{id}$ does not depend on $\mathbf{Y}$, it follows from~\eqref{br:PN}, \eqref{br:means}, \eqref{lift:Lmom}, and~\eqref{lift:der} that
\begin{equation}\label{br:Nmom}
 \|N\|_{\mathrm{op}}\le2T,\qquad \E|N|_{\mathrm{HS}}^2\le Ck,\qquad
 \E|D_{\mathbf{Y}}N|_{\mathrm{HS}}^2+\E|D_{\mathbf{Y}}\widehat L|_{\mathrm{HS}}^2\le Ck\log^3(eR) .
\end{equation}
The inequality $\widehat L\widehat L^*\preceq LL^*$ and the product rule give
\begin{align*}
 |H(\mathbf{Y})^{\frac{1}{2}}\widehat L N^*|_{\mathrm{HS}}^2
 &\le4T^2\operatorname{tr}(L^*H(\mathbf{Y})L),\\
 |D_{\mathbf{Y}}(\widehat L N^*)|_{\mathrm{HS}}^2
 &\le 8T^2|D_{\mathbf{Y}}\widehat L|_{\mathrm{HS}}^2+2T^2|D_{\mathbf{Y}} N|_{\mathrm{HS}}^2.
\end{align*}
Thus, for $\PP_{\mathbf{\bm{\omega}},\mathbf{B}'}$-almost every $(\mathbf{\bm{\omega}},\mathbf{B}')$, the matrix field $\widehat L N^*$ is bounded and belongs to $W^{1,2}(e^{-U}\dd\mathbf{Y},\R^{n\times n})$.
Applying~\eqref{drf:div} to the $i$th column, summing over $1\le i\le n$, and using~\eqref{br:Nmom}, we obtain
\begin{align*}
 \E|\mathfrak d(\widehat L N^*)|^2
 &\le\E|H(\mathbf{Y})^{\frac{1}{2}}\widehat L N^*|_{\mathrm{HS}}^2
 +\E|D_{\mathbf{Y}}(\widehat L N^*)|_{\mathrm{HS}}^2\\
 &\le CT^2(\mathcal J+k\log^3(eR)).\qedhere
\end{align*}
\end{proof}

\needspace{3.7\baselineskip}
\begin{thm}\label{lift:main}
Under assumption~\eqref{drf:hcap}, the quantity $\mathcal J$ in~\eqref{br:L} satisfies $\mathcal J\le k R\exp(C\sqrt{\log(eR)})$, where $C$ is an absolute constant.
\end{thm}
\begin{proof}
For $0<\epsilon\le\frac{1}{2}$, put
\[
 \mathbf{Z}\deq\mathbf{Y}+\epsilon(2\mathbf{W}_0+\widehat L \mathbf{v}),\qquad
 X\deq(\E|\mathbf{S}(\mathbf{Z})-\mathbf{S}(\mathbf{Y})|^2)^{\frac{1}{2}},\qquad
 I\deq\epsilon^{-1}\E\langle \mathbf{S}(\mathbf{Z}),\mathbf{P}_{\mathbf{v}}\rangle .
\]
By \eqref{br:L} and~\eqref{br:PN}, we have $\mathbf{Z}+2\epsilon \mathbf{P}_{\mathbf{v}}=(1-2\epsilon)\mathbf{Y}+2\epsilon \mathbf{Y}_{\mathbf{v}}$. Since $\mathbf{Y}_{\mathbf{v}}$ and $\mathbf{Y}$ have the same law, the convexity of $U$ and~\eqref{drf:breg} give
\begin{equation}\label{lift:convex}
\begin{aligned}
 0&\ge\E[U(\mathbf{Z}+2\epsilon \mathbf{P}_{\mathbf{v}})-U(\mathbf{Y})]\\
 &\ge 2\epsilon^2 I+\E\langle \mathbf{S}(\mathbf{Y}),\mathbf{Z}-\mathbf{Y}\rangle+\frac{X^2}{2R^2}.
\end{aligned}
\end{equation}
Since $\E_{\mathbf{v}} \mathbf{v}=\mathbf{0}$, it follows from~\eqref{drf:global} that
\begin{equation}\label{lift:linear}
 \E\langle \mathbf{S}(\mathbf{Y}),\mathbf{Z}-\mathbf{Y}\rangle
 =2\epsilon\E\langle \mathbf{S}(\mathbf{Y}),\mathbf{Y}_{\mathbf{v}}-\mathbf{Y}\rangle\ge-C\epsilon k\log(eR) .
\end{equation}
Combining~\eqref{lift:convex} and~\eqref{lift:linear} gives
\begin{equation}\label{lift:pressure}
 I+\frac{X^2}{4\epsilon^2R^2}
 \le -\frac{1}{2\epsilon^2}\E\langle \mathbf{S}(\mathbf{Y}),\mathbf{Z}-\mathbf{Y}\rangle
 \le\frac{Ck\log(eR)}{\epsilon}.
\end{equation}

Fix $\mathbf{Y},\mathbf{\bm{\omega}}$ and consider the map $\mathbf{v}\mapsto\mathbf{P}_{\mathbf{v}}$ from $\R^k$ to $\R^n$. By \eqref{br:L}, \eqref{br:K}, and~\eqref{br:PN},
\begin{align*}
 \E_{\mathbf{v}}\mathbf{P}_{\mathbf{v}}&=\mathbf{0},\qquad
 D_{\mathbf{v}}[\mathbf{S}(\mathbf{Z})]=\epsilon H(\mathbf{Z})\widehat L,\\
 \mathcal K(\mathbf{P}_\cdot)&=K-\frac{1}{2}\widehat L (\mathcal K\operatorname{id})=N+K-\widehat K .
\end{align*}
Since $\|H(\mathbf{Z})\widehat L\|_{\mathrm{op}}\le R^2T$, we have $S_i(\mathbf{Z})\in W^{1,2}(e^{-W}\dd\mathbf{v})$ for $1\le i\le n$. By \eqref{lift:stein},
\begin{align*}
 I&=\frac{1}{\epsilon}\sum\limits_{i=1}^n
 \E\Cov_{\mathbf{v}}\big((\mathbf{P}_{\mathbf{v}})_i,S_i(\mathbf{Z})\big)\\
 &=\E\operatorname{tr}\big((N+K-\widehat K)^*H(\mathbf{Z})\widehat L\big).
\end{align*}
By \eqref{drf:hcap}, we have $\|H(\mathbf{Z})-H(\mathbf{Y})\|_{\mathrm{op}}\le R^2$. Combining this bound with~\eqref{lift:cut} and~\eqref{lift:Lmom} yields
\begin{equation}\label{br:trace-errors}
\begin{aligned}
 &\big|\E\operatorname{tr}((K-\widehat K)^*(H(\mathbf{Z})-H(\mathbf{Y}))\widehat L)\big|
 +\big|\E\operatorname{tr}(L^*H(\mathbf{Y})(\widehat L-L))\big|\\
 &\quad\le R^2\big(\E|K-\widehat K|_{\mathrm{HS}}^2+\E|L-\widehat L|_{\mathrm{HS}}^2\big)^{\frac{1}{2}}
       \big(2\E|L|_{\mathrm{HS}}^2\big)^{\frac{1}{2}}\le Ck .
\end{aligned}
\end{equation}
By \eqref{br:means} and~\eqref{br:PN}, we have $\E_{\mathbf{B}'}(N+K-\widehat K)=L-\frac{1}{2}\widehat L\Cov(\mathbf{y})$. From~\eqref{br:trace-errors}, $\Cov(\mathbf{y})\preceq I_k$, and $\widehat L\widehat L^*\preceq LL^*$ it follows that
\begin{equation}\label{br:lower}
\begin{aligned}
 &I-\E\operatorname{tr}\big(N^*(H(\mathbf{Z})-H(\mathbf{Y}))\widehat L\big)\\
 &\quad=\E\operatorname{tr}\left(\left(L-\frac{1}{2}\widehat L\Cov(\mathbf{y})\right)^*H(\mathbf{Y})\widehat L\right)\\
 &\quad\quad+\E\operatorname{tr}\big((K-\widehat K)^*(H(\mathbf{Z})-H(\mathbf{Y}))\widehat L\big)\\
 &\quad\ge \mathcal J-\frac{1}{2}\E\operatorname{tr}(\Cov(\mathbf{y})\widehat L^*H(\mathbf{Y})\widehat L)-Ck\\
 &\quad\ge\frac{1}{2}\mathcal J-Ck .
\end{aligned}
\end{equation}

We have $\E|\mathbf{S}(\mathbf{Z})-\mathbf{S}(\mathbf{Y})|^2=X^2$. Fix $(\mathbf{\bm{\omega}},\mathbf{B}')$. For $\mathbf{Y},\widetilde{\mathbf{Y}}\in\R^n$, we use \eqref{br:L}, \eqref{br:dvt}, \eqref{br:projection}, and the nonexpansiveness of the metric projection~\cite[p.~134, Proposition~5.3]{Brezis} to obtain
\begin{align*}
 |\widehat L(\mathbf{Y})-\widehat L(\widetilde{\mathbf{Y}})|_{\mathrm{HS}}
 &\le |L(\mathbf{Y})-L(\widetilde{\mathbf{Y}})|_{\mathrm{HS}}\\
 &\le C\log(eR)\E_{\mathbf{v}}|\mathbf{v}|\,|\mathbf{Y}-\widetilde{\mathbf{Y}}| .
\end{align*}
Since $\mathbf{S}\in C^1$ and $\mathbf{W}_0$ is Lipschitz, the chain rule and the almost everywhere agreement of classical and weak derivatives~\cite[p.~278, remark after Theorem~4, and pp.~279--280, Theorems~5 and~6]{Evans} give, for almost every $\mathbf{Y}$,
\begin{equation}\label{br:chain}
 H(\mathbf{Z})-H(\mathbf{Y})=D_{\mathbf{Y}}(\mathbf{S}(\mathbf{Z})-\mathbf{S}(\mathbf{Y}))-\epsilon H(\mathbf{Z})(2D_{\mathbf{Y}} \mathbf{W}_0+D_{\mathbf{Y}}(\widehat L \mathbf{v})).
\end{equation}
By the independence of $\mathbf{v}$ and $(\mathbf{Y},\mathbf{\bm{\omega}})$, together with~\eqref{br:Nmom} and $\Cov(\mathbf{y})\preceq I_k$,
\[
 \E|D_{\mathbf{Y}}(\widehat L \mathbf{v})|_{\mathrm{HS}}^2
 =\E\sum\limits_{i=1}^{n}\operatorname{tr}\big((\partial_{Y_i}\widehat L)\Cov(\mathbf{y})(\partial_{Y_i}\widehat L)^*\big)
 \le\E|D_{\mathbf{Y}}\widehat L|_{\mathrm{HS}}^2\le Ck\log^3(eR) .
\]
Moreover, by~\eqref{br:L}, $\|\widehat L\|_{\mathrm{op}}\le T$, and $\|H\|_{\mathrm{op}}\le R^2$,
\begin{align*}
 \E|\mathbf{W}_0|^2&\le \E|\mathbf{Y}_{\mathbf{v}}-\mathbf{Y}|^2\le4\E|\mathbf{Y}|^2,\\
 \E|\mathbf{S}(\mathbf{Z})-\mathbf{S}(\mathbf{Y})|^2&\le R^4\E|\mathbf{Z}-\mathbf{Y}|^2\\
 &\le 2\epsilon^2R^4\big(4\E|\mathbf{W}_0|^2+T^2\E|\mathbf{v}|^2\big)<\infty .
\end{align*}
By \eqref{br:chain}, \eqref{br:dvt}, and $|H(\mathbf{Y})|_{\mathrm{HS}},|H(\mathbf{Z})|_{\mathrm{HS}}\le\sqrt n R^2$,
\[
 \E|D_{\mathbf{Y}}(\mathbf{S}(\mathbf{Z})-\mathbf{S}(\mathbf{Y}))|_{\mathrm{HS}}^2\le CR^4\big(n+\epsilon^2 n\log^2(eR)+\epsilon^2 k\log^3(eR)\big)<\infty .
\]
Thus for $\PP_{\mathbf{\bm{\omega}},\mathbf{B}'}$-almost every $(\mathbf{\bm{\omega}},\mathbf{B}')$ and each $1\le i\le n$, we have $S_i(\mathbf{Z})-S_i(\mathbf{Y})\in W^{1,2}(e^{-U}\dd\mathbf{Y})$. By \eqref{pre:approx}, we may integrate by parts with $S_i(\mathbf{Z})-S_i(\mathbf{Y})$ and the $i$th column of $\widehat L N^*$ to obtain
\[
\begin{aligned}
 &\int\limits_{\R^n}\langle\nabla_{\mathbf{Y}} (S_i(\mathbf{Z})-S_i(\mathbf{Y})),(\widehat L N^*)\mathbf{e}_i\rangle e^{-U(\mathbf{Y})}\dd\mathbf{Y}\\
 &\quad=\int\limits_{\R^n} (S_i(\mathbf{Z})-S_i(\mathbf{Y}))\, [\mathfrak d(\widehat L N^*)]_i e^{-U(\mathbf{Y})}\dd\mathbf{Y}.
\end{aligned}
\]
We sum over $i=1,\ldots,n$ and then take expectation over $(\mathbf{\bm{\omega}},\mathbf{B}')$.
Combining \eqref{lift:div}, \eqref{br:dvt}, and \eqref{br:Nmom} with the Cauchy--Schwarz inequality, we obtain
\begin{align*}
 &\big|\E\operatorname{tr}(N^*(D_{\mathbf{Y}}(\mathbf{S}(\mathbf{Z})-\mathbf{S}(\mathbf{Y})))\widehat L)\big|\\
 &\quad=\big|\E\langle \mathbf{S}(\mathbf{Z})-\mathbf{S}(\mathbf{Y}),\mathfrak d(\widehat L N^*)\rangle\big|
 \le C T X\sqrt{\mathcal J+k\log^3(eR)},\\
 &\big|\E\operatorname{tr}(N^*H(\mathbf{Z})(2D_{\mathbf{Y}} \mathbf{W}_0+D_{\mathbf{Y}}(\widehat L \mathbf{v}))\widehat L)\big|\\
 &\qquad\le R^2\E\big[|N|_{\mathrm{HS}}
   \big(C\log(eR)|\widehat L|_{\mathrm{HS}}+T|D_{\mathbf{Y}}(\widehat L \mathbf{v})|_{\mathrm{HS}}\big)\big]
 \le C R^2 T k\log^{\frac{3}{2}}(eR).
\end{align*}
Combining~\eqref{br:chain}, \eqref{br:lower}, and~\eqref{lift:pressure} and using $ab\le a^2+\frac{b^2}{4}$, we obtain
\begin{equation}\label{br:absorb}
\begin{aligned}
 \frac{1}{2}\mathcal J
 &\le Ck\left(1+\frac{\log(eR)}{\epsilon}+\epsilon R^2 T\log^{\frac{3}{2}}(eR)\right)
    +C T X\sqrt{\mathcal J+k\log^3(eR)}-\frac{X^2}{4\epsilon^2 R^2}\\
 &\le Ck\left(1+\frac{\log(eR)}{\epsilon}+\epsilon R^2 T\log^{\frac{3}{2}}(eR)\right)
    +C_1\epsilon^2R^2T^2(\mathcal J+k\log^3(eR)).
\end{aligned}
\end{equation}
Choose $0<c\le\frac{1}{2}$ so that $C_1c^2\le\frac{1}{4}$ and take $\epsilon=\frac{c}{RT}$ in~\eqref{br:absorb}. Moving the term involving $\mathcal J$ to the left and using~\eqref{br:trunc}, we conclude that
\[
 \mathcal J\le Ck(RT\log(eR)+R\log^{\frac{3}{2}}(eR)+\log^3(eR))
 \le kR\exp(C'\sqrt{\log(eR)}).\qedhere
\]
\end{proof}

\needspace{8\baselineskip}

\subsection{An integration by parts formula for Gaussian convolutions}\label{sec:ibp}
Let $\mathbf{X}$ be an isotropic log-concave random vector in $\R^n$. Choose standard Gaussian vectors $\mathbf{G},\mathbf{G}_0$ so that $\mathbf{X},\mathbf{G},\mathbf{G}_0$ are mutually independent.
For $R\ge2$, we use the notation $H$ of~\eqref{pre:potential} and set
\begin{equation}\label{fd:data}
 \mathbf{Y}\deq \mathbf{X}+R^{-1}\mathbf{G},\qquad
 \dd\eta(\mathbf{y})\deq\PP(\mathbf{Y}\in\dd\mathbf{y})=e^{-U(\mathbf{y})}\dd\mathbf{y} .
\end{equation}
Fix an integer $1\le k\le n$ and let $\mathsf P:\R^n\to\R^k$ and $\mathsf Q:\R^n\to\R^{n-k}$ be linear maps satisfying
\[
 {\mathsf{P}}^*{\mathsf{P}}+{\mathsf{Q}}^*{\mathsf{Q}}=I_n,\qquad {\mathsf{P}}{\mathsf{P}}^*=I_k,\qquad {\mathsf{Q}}{\mathsf{Q}}^*=I_{n-k}.
\]
When $k=n$, we take ${\mathsf{Q}}=0$.
Since $\Cov(\mathbf{X})=I_n$, the affine hull of $\supp\PP_{\mathbf{X}}$ is $\R^n$. It follows from~\cite[p.~50, Theorem~2.7, and p.~71, Proposition~5.5(i), (iii)]{SW} that $\mathbf{X}$ has a log-concave density and that $e^{-U}$ is smooth, strictly positive and log-concave.
For $\mathbf{x},\mathbf{y}\in\R^n$, by~\eqref{fd:data} and~\cite[p.~91, Proposition~3.9(b) and the preceding definition]{Folland}, we take
\[
 p(\mathbf{x},\mathbf{y})\deq \frac{\dd\PP_{\mathbf{X},\mathbf{Y}}}{\dd(\PP_{\mathbf{X}}\otimes\eta)}(\mathbf{x},\mathbf{y})
 =R^n\varphi_n(R(\mathbf{y}-\mathbf{x}))e^{U(\mathbf{y})}.
\]
Taking the noise covariance to be $R^{-2}I_n$ in~\cite[p.~1891, (92), and p.~1892, Proposition~12, (105)]{DPS}, we obtain
\[
 -R^2 I_n+H(\mathbf{y})
 =D_{\mathbf{y}}^2\log p(\mathbf{x},\mathbf{y})
 =-R^4\Cov(\mathbf{X}\mid \mathbf{Y}=\mathbf{y}).
\]
By convexity of $U$,
\begin{equation}\label{fd:hess}
 0\preceq H(\mathbf{y})=R^2 I_n-R^4\Cov(\mathbf{X}\mid \mathbf{Y}=\mathbf{y})\preceq R^2 I_n .
\end{equation}
Let $b\in\NN$, $W=[\mathbf{w}_1,\ldots,\mathbf{w}_b]\in W^{1,2}(\eta,\R^{n\times b})$ and $f\in W^{1,2}(\eta)$.
By \eqref{drf:div} and~\eqref{pre:approx}, we have $\mathfrak d W\in L^2(\eta,\R^b)$ and we may choose $f_j\in C_c^\infty(\R^n)$ such that $f_j\to f$ in $W^{1,2}(\eta)$.
For $1\le i\le b$, it follows from~\eqref{br:divdef} and the Cauchy--Schwarz inequality that
\[
 \begin{aligned}
 \E\langle\mathbf{w}_i(\mathbf{Y}),\nabla f(\mathbf{Y})\rangle
 &=\lim\limits_{j\to\infty}\int\limits_{\R^n}
 \langle\mathbf{w}_i,\nabla f_j\rangle e^{-U}\dd\mathbf{y}\\
 &=-\lim\limits_{j\to\infty}\int\limits_{\R^n} f_j\operatorname{div}(e^{-U}\mathbf{w}_i)\dd\mathbf{y}\\
 &=\E[(\mathfrak d\mathbf{w}_i)(\mathbf{Y})f(\mathbf{Y})] .
 \end{aligned}
\]
Thus
\begin{equation}\label{fd:divcols}
 \E[W(\mathbf{Y})^*\nabla f(\mathbf{Y})]=\E[(\mathfrak d W)(\mathbf{Y})f(\mathbf{Y})] .
\end{equation}

By \eqref{fd:data}, $(1+R^{-2})^{-\frac{1}{2}}\mathbf{Y}$ is isotropic. For $f\in C_c^\infty(\R^n)$, applying the Poincar\'e inequality as in~\cite[p.~2, Theorem~1.1 and (5), (6)]{BKL26} and~\cite[p.~1, definition of $\mathsf C_n$, and p.~3, Theorem~1.1, (1.1)]{BK26} to the function $\mathbf{x}\mapsto f(\sqrt{1+R^{-2}}\,\mathbf{x})$ from $\R^n$ to $\R$, we obtain
\[
 \Var f(\mathbf{Y})\le C(1+R^{-2})\E|\nabla f(\mathbf{Y})|^2.
\]
Let $C_{\mathbf{Y}}$ denote the Poincar\'e constant of $\mathbf{Y}$, as in~\cite[p.~181, Definition~4.2.1 and the discussion that follows]{brBGL}. By \eqref{pre:approx}, for all $f\in W^{1,2}(\eta)$ we have
\begin{equation}\label{fd:poin}
 \Var f(\mathbf{Y})\le C_{\mathbf{Y}}\E|\nabla f(\mathbf{Y})|^2,\qquad
 C_{\mathbf{Y}}\le C(1+R^{-2})\le C_{\rm P}.
\end{equation}
Here $C_{\rm P}\ge1$ is an absolute constant. In this subsection we omit the argument $\mathbf{Y}$ of functions of one variable in expectations. For $t>0$ and $\mathbf{z}\in\R^n$, set
\begin{equation}\label{fd:obs}
 \mathbf{N}_t\deq\sqrt t\,\mathbf{Y}+\mathbf{G}_0,\qquad
 \dd\eta_{t,\mathbf{z}}(\mathbf{y})\deq
 \frac{e^{-U(\mathbf{y})}\varphi_n(\mathbf{z}-\sqrt t\,\mathbf{y})\dd\mathbf{y}}
 {\int\limits_{\R^n} e^{-U(\mathbf{v})}\varphi_n(\mathbf{z}-\sqrt t\,\mathbf{v})\dd\mathbf{v}} .
\end{equation}
By the disintegration formula for conditional distributions~\cite[p.~168, Theorem~8.5 and (3)]{Kallenberg}, we may take $\PP(\mathbf{Y}\in\cdot\mid\mathbf{N}_t=\mathbf{z})=\eta_{t,\mathbf{z}}$.

\needspace{3.7\baselineskip}
\begin{lem}\label{fd:average}
Let $t>0$ and $a,b\in\NN$, and let $F:\R^n\times\R^n\to\R^{a\times b}$ be a Borel measurable map such that $F(\cdot,\mathbf{z})\in W^{1,2}_{\loc}(\R^n,\R^{a\times b})$ for almost every $\mathbf{z}\in\R^n$. Choose a jointly Borel measurable representative of $\nabla_{\mathbf{y}} F$. Set $\bar F(\mathbf{Y})\deq\E[F(\mathbf{Y},\mathbf{N}_t)\mid \mathbf{Y}]$. If
\[
 \E\big[|F(\mathbf{Y},\mathbf{N}_t)|_{\mathrm{HS}}^2+|\nabla_{\mathbf{y}}F(\mathbf{Y},\mathbf{N}_t)|_{\mathrm{HS}}^2\big]<\infty ,
\]
then $\bar F\in W^{1,2}(\eta,\R^{a\times b})$ and, for $1\le i\le n$,
\begin{align}
 &\partial_i\bar F(\mathbf{Y})
 =\E[\partial_{y_i}F(\mathbf{Y},\mathbf{N}_t)\mid \mathbf{Y}]+\sqrt t\,\E[(\mathbf{G}_0)_i F(\mathbf{Y},\mathbf{N}_t)\mid \mathbf{Y}],\label{fd:avgder}\\
 &\sum\limits_{i=1}^{n}\big|\E[(\mathbf{G}_0)_i F(\mathbf{Y},\mathbf{N}_t)\mid \mathbf{Y}]\big|_{\mathrm{HS}}^2
 \le \E[|F(\mathbf{Y},\mathbf{N}_t)|_{\mathrm{HS}}^2\mid \mathbf{Y}].\label{fd:bessel}
\end{align}
If $F$ is bounded and the Lipschitz constants of $F(\cdot,\mathbf{z})$ are bounded uniformly in $\mathbf{z}$, then $\bar F$ may be taken to be bounded and Lipschitz.
\end{lem}
\begin{proof}
Choose $\chi\in C_c^\infty(\R^n)$ such that $\chi\ge0$ and $\int\limits_{\R^n}\chi\dd\mathbf{y}=1$. For $j\in\NN$ and $1\le i\le n$, put
\[
\begin{aligned}
  \chi_j(\mathbf{y})&\deq j^n\chi(j\mathbf{y}),\\
 D_0&\deq\bigcap\limits_{l\in\NN}
 \left\{\mathbf{z}\in\R^n:\int\limits_{|\mathbf{y}|\le l}|F(\mathbf{y},\mathbf{z})|_{\mathrm{HS}}^2\dd\mathbf{y}<\infty\right\},\\
 D_{i,j}(\mathbf{y},\mathbf{z})&\deq\begin{cases}(\partial_i\chi_j*F(\cdot,\mathbf{z}))(\mathbf{y}),&\mathbf{z}\in D_0,\\0,&\mathbf{z}\notin D_0.\end{cases}
\end{aligned}
\]
By Tonelli's theorem, $D_0$ is a Borel set and $D_{i,j}$ is jointly Borel measurable. By~\cite[pp.~249--250, \S5.3.1, (1), pp.~669--670, Appendix C.5, proof of Theorem~7(ii), and p.~687, Appendix E.4, Theorem~6(ii)]{Evans}, for almost every $\mathbf{z}$ and almost every $\mathbf{y}$, as $j\to\infty$,
\[
 D_{i,j}(\mathbf{y},\mathbf{z})=(\chi_j*\partial_i F(\cdot,\mathbf{z}))(\mathbf{y})
 \longrightarrow \partial_i F(\mathbf{y},\mathbf{z}).
\]
Set $\partial_{y_i}F\deq\lim\limits_{j\to\infty}D_{i,j}$ wherever the limit exists and set the derivative equal to zero elsewhere. By \eqref{fd:obs},
\[
 \begin{aligned}
 \partial_{y_i}\varphi_n(\mathbf{z}-\sqrt t\,\mathbf{y})&=\sqrt t\,(z_i-\sqrt t\,y_i)\varphi_n(\mathbf{z}-\sqrt t\,\mathbf{y}),\\
 \dd\PP_{\mathbf{Y},\mathbf{N}_t}(\mathbf{y},\mathbf{z})&=e^{-U(\mathbf{y})}\varphi_n(\mathbf{z}-\sqrt t\,\mathbf{y})\dd\mathbf{y}\dd\mathbf{z},\\
 \bar F(\mathbf{y})&=\int\limits_{\R^n}F(\mathbf{y},\mathbf{z})\varphi_n(\mathbf{z}-\sqrt t\,\mathbf{y})\dd\mathbf{z}
 \quad\text{for $\eta$-almost every $\mathbf{y}$}.
 \end{aligned}
\]
For every nonempty compact set $D\subset\R^n$, $e^{-U}$ is bounded below by a positive constant on $D$, so the Cauchy--Schwarz inequality gives
\[
 \int\limits_{D}\int\limits_{\R^n}
 \big((1+|\mathbf{z}-\sqrt t\,\mathbf{y}|)|F|_{\mathrm{HS}}+|\nabla_{\mathbf{y}} F|_{\mathrm{HS}}\big)\varphi_n(\mathbf{z}-\sqrt t\,\mathbf{y})\dd\mathbf{z}\dd\mathbf{y}<\infty .
\]
For $\psi\in C_c^\infty(\R^n)$, Fubini's theorem and the definition of the weak derivative of $F(\cdot,\mathbf{z})$ give
\[
 \begin{aligned}
 &-\int\limits_{\R^n}\bar F\partial_i\psi\dd\mathbf{y}\\
 &\quad=\int\limits_{\R^n}\int\limits_{\R^n}
 \psi\big(\varphi_n(\mathbf{z}-\sqrt t\,\mathbf{y})\partial_{y_i}F+F\partial_{y_i}\varphi_n(\mathbf{z}-\sqrt t\,\mathbf{y})\big)\dd\mathbf{z}\dd\mathbf{y} ,
 \end{aligned}
\]
which proves~\eqref{fd:avgder}.
Since $\PP_{\mathbf{Y},\mathbf{G}_0}=\eta\otimes\gamma_n$, for $\eta$-almost every $\mathbf{y}$ we have $F(\mathbf{y},\sqrt t\,\mathbf{y}+\cdot)\in L^2(\gamma_n,\R^{a\times b})$. The identity $\int\limits_{\R^n}\mathbf{g}\mathbf{g}^*\dd\gamma_n(\mathbf{g})=I_n$ and Bessel's inequality give
\[
 \sum\limits_{i=1}^n\left|\int\limits_{\R^n}g_iF(\mathbf{y},\sqrt t\,\mathbf{y}+\mathbf{g})\dd\gamma_n(\mathbf{g})\right|_{\mathrm{HS}}^2
 \le \int\limits_{\R^n}|F(\mathbf{y},\sqrt t\,\mathbf{y}+\mathbf{g})|_{\mathrm{HS}}^2\dd\gamma_n(\mathbf{g}).
\]
This is~\eqref{fd:bessel}. Combining it with~\eqref{fd:avgder} and conditional Jensen's inequality~\cite[p.~168, after (4)]{Kallenberg}, we obtain
\begin{equation}\label{fd:avgL2}
\begin{aligned}
 |\bar F(\mathbf{Y})|_{\mathrm{HS}}^2&\le\E[|F(\mathbf{Y},\mathbf{N}_t)|_{\mathrm{HS}}^2\mid \mathbf{Y}],\\
 |\nabla\bar F(\mathbf{Y})|_{\mathrm{HS}}^2
 &\le 2\E[|\nabla_{\mathbf{y}} F(\mathbf{Y},\mathbf{N}_t)|_{\mathrm{HS}}^2+t|F(\mathbf{Y},\mathbf{N}_t)|_{\mathrm{HS}}^2\mid \mathbf{Y}].
\end{aligned}
\end{equation}
Taking expectations shows that $\bar F\in W^{1,2}(\eta,\R^{a\times b})$. If $F$ is bounded and $\sup\limits_{\mathbf{z}\in\R^n}\operatorname{Lip}(F(\cdot,\mathbf{z}))<\infty$, then~\eqref{fd:avgL2} gives $\bar F\in W^{1,\infty}(\R^n,\R^{a\times b})$. Thus $\bar F$ has a bounded Lipschitz representative~\cite[p.~269, \S9.1, Remark~7, (5)]{Brezis}.
\end{proof}

\needspace{3.7\baselineskip}
\begin{lem}\label{fd:small}
There is an absolute constant $0<\beta<1$. Set
\begin{equation}\label{fd:scales}
 \theta\deq4\log(6R^2),\qquad t\deq\frac{\beta}{1+C_{\rm P}\theta^2},\qquad
 R_*\deq\sqrt{1+\frac{R^2}{t}}.
\end{equation}
For $\mathbf{y},\mathbf{z}\in\R^n$, write
\[
\begin{aligned}
 \mathbf{m}_{\mathbf{z}}&\deq\int\limits_{\R^n}\mathbf{y}\dd\eta_{t,\mathbf{z}}(\mathbf{y}),\\
A_{\mathbf{z}}&\deq\Cov_{\eta_{t,\mathbf{z}}}(\mathsf P \mathbf{y}),\qquad B_{\mathbf{z}}\deq(A_{\mathbf{z}}+\beta I_k)^{-1},\\
 J(\mathbf{y})&\deq\int\limits_{\R^n}A_{\mathbf{z}}B_{\mathbf{z}}\varphi_n(\mathbf{z}-\sqrt t\,\mathbf{y})\dd\mathbf{z} .
\end{aligned}
\]
Then $0\preceq J(\mathbf{y})\preceq I_k$ for all $\mathbf{y}\in\R^n$, and
\begin{equation}\label{fld:small}
 \sum\limits_{i=1}^{n}(\partial_iJ(\mathbf{y}))^2\preceq t I_k,\qquad
 \E\operatorname{tr}\ind_{[0,\,\frac{1}{2}]}(J(\mathbf{Y}))\le k R^{-2}.
\end{equation}
\end{lem}
\begin{proof}
First let $0<\beta<1$. Fix a unit vector $\mathbf{d}$ in $\R^k$ and set
\[
 F(\mathbf{y},\mathbf{z})\deq\langle {\mathsf{P}}^*B_{\mathbf{z}}\mathbf{d},\mathbf{y}-\mathbf{m}_{\mathbf{z}}\rangle,\quad
 b_0\deq\E\langle B_{\mathbf{N}_t}\mathbf{d},\mathbf{d}\rangle .
\]
Since $\E[\mathbf{Y}\mid \mathbf{N}_t]=\mathbf{m}_{\mathbf{N}_t}$, $\Cov(\mathsf P \mathbf{Y}\mid \mathbf{N}_t)=A_{\mathbf{N}_t}$ and $\mathsf P\mathsf P^*=I_k$, we have
\begin{align*}
 &\E[F(\mathbf{Y},\mathbf{N}_t)\mid \mathbf{N}_t]=0,\\
 &\E[F(\mathbf{Y},\mathbf{N}_t)^2\mid \mathbf{N}_t]+\beta |{\mathsf{P}}^*B_{\mathbf{N}_t}\mathbf{d}|^2\\
 &\quad=\langle B_{\mathbf{N}_t}(A_{\mathbf{N}_t}+\beta I_k)B_{\mathbf{N}_t} \mathbf{d},\mathbf{d}\rangle=\langle B_{\mathbf{N}_t} \mathbf{d},\mathbf{d}\rangle.
\end{align*}
Write
\[
a(\mathbf{Y})\deq\E[F(\mathbf{Y},\mathbf{N}_t)\mid \mathbf{Y}],\qquad \mathbf{b}(\mathbf{Y})\deq\E[{\mathsf{P}}^*B_{\mathbf{N}_t}\mathbf{d}\mid \mathbf{Y}].
\]
Since $\nabla_{\mathbf{y}} F(\mathbf{y},\mathbf{z})={\mathsf{P}}^*B_{\mathbf{z}}\mathbf{d}$, Lemma~\ref{fd:average} applied to $F$ and $(\mathbf{y},\mathbf{z})\mapsto{\mathsf{P}}^*B_{\mathbf{z}}\mathbf{d}$ gives
\[
 \begin{gathered}
 \E|a|^2\le b_0,\\
 \E|\nabla a-\mathbf{b}|^2+\beta\E|D\mathbf{b}|_{\mathrm{HS}}^2
 \le t\E[F(\mathbf{Y},\mathbf{N}_t)^2+\beta|{\mathsf{P}}^*B_{\mathbf{N}_t}\mathbf{d}|^2]=t b_0 .
 \end{gathered}
\]
Using $\E a=0$, $\E\mathbf{Y}=\mathbf{0}$, $\Cov(\mathbf{Y})\succeq I_n$ and $t\le\beta$, we deduce from~\eqref{fd:poin} that
\begin{align*}
 &\E|\mathbf{b}-\E[{\mathsf{P}}^*B_{\mathbf{N}_t}\mathbf{d}]|^2\\
 &\quad\le C_{\rm P}\E|D\mathbf{b}|_{\mathrm{HS}}^2\le\frac{C_{\rm P}t}{\beta} b_0,\\
 &\E|\langle\E[{\mathsf{P}}^*B_{\mathbf{N}_t}\mathbf{d}],\mathbf{Y}\rangle-a|^2\\
 &\quad\le C_{\rm P}\E|\E[{\mathsf{P}}^*B_{\mathbf{N}_t}\mathbf{d}]-\nabla a|^2\\
 &\quad\le 2C_{\rm P}(\E|\mathbf{b}-\E[{\mathsf{P}}^*B_{\mathbf{N}_t}\mathbf{d}]|^2+\E|\mathbf{b}-\nabla a|^2)\\
 &\quad\le 2C_{\rm P}\left(\frac{C_{\rm P}t}{\beta}+t\right)b_0 ,\\
 &b_0^2=\langle {\mathsf P}^*\mathbf{d},\E[{\mathsf{P}}^*B_{\mathbf{N}_t}\mathbf{d}]\rangle^2\\
 &\quad\le |\E[{\mathsf{P}}^*B_{\mathbf{N}_t}\mathbf{d}]|^2\le \E|\langle\E[{\mathsf{P}}^*B_{\mathbf{N}_t}\mathbf{d}],\mathbf{Y}\rangle|^2\\
 &\quad\le \big(2+4C_{\rm P}(C_{\rm P}+1)\big)b_0 .
\end{align*}
Since $b_0>0$ and $\mathbf{d}$ was arbitrary, $\E B_{\mathbf{N}_t}\preceq(2+4C_{\rm P}(C_{\rm P}+1))I_k$. We now choose $\beta\deq\frac{1}{4(2+4C_{\rm P}(C_{\rm P}+1))}$. Then
\[
 \beta\E B_{\mathbf{N}_t}\preceq\frac{I_k}{4},\qquad 0\preceq A_{\mathbf{z}}B_{\mathbf{z}}=I_k-\beta B_{\mathbf{z}}\preceq I_k.
\]
It follows from $J(\mathbf{y})=\E[A_{\mathbf{N}_t}B_{\mathbf{N}_t}\mid \mathbf{Y}=\mathbf{y}]$ that
\[
 0\preceq J(\mathbf{y})\preceq I_k,\qquad
 \E J(\mathbf{Y})=I_k-\beta\E B_{\mathbf{N}_t}\succeq \frac{3}{4}I_k.
\]

Since $\|A_{\mathbf{z}}B_{\mathbf{z}}\|_{\mathrm{op}}\le1$, all derivatives of $J$ are bounded. For each $\mathbf{y}\in\R^n$, Bessel's inequality gives
\[
 \begin{aligned}
 \sum\limits_{i=1}^{n}|(\partial_i J(\mathbf{y}))\mathbf{d}|^2
 &=t\sum\limits_{i=1}^{n}\left|\int\limits_{\R^n}g_iA_{\sqrt t\,\mathbf{y}+\mathbf{g}}B_{\sqrt t\,\mathbf{y}+\mathbf{g}}\mathbf{d}\dd\gamma_n(\mathbf{g})\right|^2\\
 &\le t\int\limits_{\R^n}|A_{\sqrt t\,\mathbf{y}+\mathbf{g}}B_{\sqrt t\,\mathbf{y}+\mathbf{g}}\mathbf{d}|^2\dd\gamma_n(\mathbf{g})\le t .
 \end{aligned}
\]
Following~\cite[pp.~1737--1739, \S6.1]{HT}, take a random vector $\mathbf{Y}'$ such that $\PP_{\mathbf{Y},\mathbf{Y}'}=\eta\otimes\eta$. Set
\[
 \begin{gathered}
 \mathbf{x}\deq(\mathbf{y},\mathbf{y}')\in\R^{2n},\\
 D(\mathbf{x})\deq J(\mathbf{y})-J(\mathbf{y}'),\qquad
 S(\mathbf{x})\deq\sinh\left(\frac{\theta}{2} D(\mathbf{x})\right).
 \end{gathered}
\]
Interchanging $\mathbf{y}$ and $\mathbf{y}'$ changes the sign of $D$. This observation and the first inequality in~\eqref{fld:small} give
\[
 \E S(\mathbf{Y},\mathbf{Y}')=0,\qquad
 \sum\limits_{i=1}^{2n}(\partial_i D(\mathbf{x}))^2\preceq 2t I_k .
\]
Let $\phi(s)\deq\sinh\left(\frac{\theta}{2} s\right)$. Then $(\phi')^2=\frac{\theta^2}{4}\cosh^2\left(\frac{\theta}{2}\,\cdot\right)$ is convex. Let $(\mathbf{e}_i)_{i=1}^{2n}$ be the standard basis of $\R^{2n}$. For $1\le i\le2n$ and $h\ne0$, by~\cite[p.~1736, Lemma~5.2]{HT},
\[
 \begin{aligned}
 &\left|\frac{\phi(D(\mathbf{x}+h\mathbf{e}_i))-\phi(D(\mathbf{x}))}{h}\right|_{\mathrm{HS}}^2\\
 &\quad\le\frac{\theta^2}{8}\operatorname{tr}\Biggl[
 \left(\frac{D(\mathbf{x}+h\mathbf{e}_i)-D(\mathbf{x})}{h}\right)^2\\
 &\qquad\qquad{}\times\left(\cosh^2\left(\frac{\theta}{2} D(\mathbf{x}+h\mathbf{e}_i)\right)+\cosh^2\left(\frac{\theta}{2} D(\mathbf{x})\right)\right)\Biggr].
 \end{aligned}
\]
Letting $h\to0$ and summing over $i=1,\ldots,2n$, we obtain
\[
 \sum\limits_{i=1}^{2n}|\partial_i S(\mathbf{x})|_{\mathrm{HS}}^2
 \le \frac{t\theta^2}{2}\operatorname{tr}\cosh^2\left(\frac{\theta}{2} D(\mathbf{x})\right).
\]
We now evaluate $D,S$ at $(\mathbf{Y},\mathbf{Y}')$. Since $J,DJ$ are bounded, so are $S,DS$. By \eqref{fd:poin} and Jensen's inequality,
\begin{align*}
 \E\operatorname{tr} S^2
 &=\E|S-\E_{\mathbf{Y}} S|_{\mathrm{HS}}^2+\E|\E_{\mathbf{Y}} S|_{\mathrm{HS}}^2\\
 &\le C_{\mathbf{Y}}\left(\E\sum\limits_{i=1}^n|\partial_i S|_{\mathrm{HS}}^2
 +\E\sum\limits_{i=n+1}^{2n}|\E_{\mathbf{Y}}\partial_iS|_{\mathrm{HS}}^2\right)\\
 &\le C_{\mathbf{Y}}\E\sum\limits_{i=1}^{2n}|\partial_iS|_{\mathrm{HS}}^2\\
 &\le \frac{C_{\mathbf{Y}}\theta^2t}{2}\,\E\operatorname{tr}\cosh^2\left(\frac{\theta}{2} D\right)
 =\frac{C_{\mathbf{Y}}\theta^2t}{2}(k+\E\operatorname{tr} S^2).
\end{align*}
Let $A=A^*\in\R^{k\times k}$ and choose an orthonormal basis $(\mathbf{u}_i)_{i=1}^k$ of $\R^k$ consisting of eigenvectors of $A$, as in~\cite[p.~171, Theorem~4.1.5]{HornJohnson}. For each orthogonal matrix $V=[\mathbf{v}_1,\ldots,\mathbf{v}_k]\in\R^{k\times k}$, Jensen's inequality gives
\[
 \begin{aligned}
 \sum\limits_{j=1}^k\cosh(\theta\langle A\mathbf{v}_j,\mathbf{v}_j\rangle)
 &\le\sum\limits_{j=1}^k\sum\limits_{i=1}^k
 |\langle\mathbf{u}_i,\mathbf{v}_j\rangle|^2
 \cosh(\theta\langle A\mathbf{u}_i,\mathbf{u}_i\rangle)\\
 &=\operatorname{tr}\cosh(\theta A).
 \end{aligned}
\]
Taking $\mathbf{v}_j=\mathbf{u}_j$ shows that
\[
 \operatorname{tr}\cosh(\theta A)=
 \max\limits_{V^*V=I_k}\sum\limits_{j=1}^k\cosh(\theta\langle A\mathbf{v}_j,\mathbf{v}_j\rangle),
\]
so the map
\[
 \{A\in\R^{k\times k}:A=A^*\}\longrightarrow\R,\qquad
 A\longmapsto\operatorname{tr}\cosh(\theta A)
\]
is convex. Since $J(\mathbf{Y})-\E J(\mathbf{Y})=\E[D\mid \mathbf{Y}]$, conditional Jensen's inequality~\cite[p.~168, after (4)]{Kallenberg} and the bound $C_{\mathbf{Y}}\theta^2t\le1$ yield
\[
 \begin{aligned}
 \E\operatorname{tr}\cosh(\theta(J(\mathbf{Y})-\E J(\mathbf{Y})))
 &\le \E\operatorname{tr}\cosh(\theta D)
 = k+2\E\operatorname{tr} S^2\\
 &\le k\left(1+\frac{2C_{\mathbf{Y}}\theta^2t}{2-C_{\mathbf{Y}}\theta^2t}\right)\le3k .
 \end{aligned}
\]
Moreover, $J(\mathbf{Y})-\E J(\mathbf{Y})\preceq J(\mathbf{Y})-\frac{3I_k}{4}$. The Courant--Fischer min--max principle~\cite[p.~179, Theorem~4.2.11, and p.~182, Corollary~4.3.3]{HornJohnson} therefore gives, for $1\le j\le k$,
\[
 \lambda_j(J(\mathbf{Y}))\le\frac{1}{2}
 \quad\Longrightarrow\quad
 \lambda_j(J(\mathbf{Y})-\E J(\mathbf{Y}))\le\lambda_j(J(\mathbf{Y}))-\frac{3}{4}\le-\frac{1}{4}.
\]
Since $\cosh x\ge\frac{e^{|x|}}{2}$, we conclude that
\begin{align*}
 &\E\operatorname{tr}\ind_{[0,\,\frac{1}{2}]}(J(\mathbf{Y}))\\
 &\quad\le\E\operatorname{tr}\ind_{(-\infty,\,-\frac{1}{4}]}(J(\mathbf{Y})-\E J(\mathbf{Y}))\\
 &\quad\le 2e^{-\frac{\theta}{4}}\E\operatorname{tr}\cosh(\theta(J(\mathbf{Y})-\E J(\mathbf{Y})))\le k R^{-2}.\qedhere
\end{align*}
\end{proof}

\needspace{3.7\baselineskip}
\begin{thm}\label{fld:main}
For $\mathbf{Y}$ as in~\eqref{fd:data} and every orthogonal decomposition $({\mathsf{P}},{\mathsf{Q}})$,
there is a bounded Lipschitz matrix field
\[
 W={\mathsf{P}}^*+{\mathsf{Q}}^*V,\quad V:\R^n\to\R^{(n-k)\times k},\quad
 \sup\limits_{\mathbf{y}\in\R^n}\|V(\mathbf{y})\|_{\mathrm{op}}\le \exp(C\sqrt{\log(eR)}) ,
\]
such that
\begin{align}
 \E\operatorname{tr}(W(\mathbf{Y})^*H(\mathbf{Y})W(\mathbf{Y}))+\E|(\mathfrak d W)(\mathbf{Y})|^2
 &\le k R\exp(C\sqrt{\log(eR)}),\label{fld:energy}\\
 \E|\nabla V(\mathbf{Y})|_{\mathrm{HS}}^2
 &\le k\exp(C\sqrt{\log(eR)}).\label{fld:der}
\end{align}
For every $f\in C_c^\infty(\R^n)$, we have $\E[W(\mathbf{Y})^*\nabla f(\mathbf{Y})]=\E[(\mathfrak d W)(\mathbf{Y}) f(\mathbf{Y})]$.
\end{thm}
\begin{proof}
\stepnum{1} We use the notation of Lemma~\ref{fd:small}. Fix $\mathbf{z}\in\R^n$, set $\mathbf{u}\deq\sqrt t\,(\mathbf{y}-\mathbf{m}_{\mathbf{z}})$ and define
\[
 e^{-U_{\mathbf{z}}(\mathbf{u})}\dd\mathbf{u}
 \deq\PP\big(\sqrt t\,(\mathbf{Y}-\mathbf{m}_{\mathbf{z}})\in\dd\mathbf{u}\mid \mathbf{N}_t=\mathbf{z}\big).
\]
By \eqref{fd:obs} and~\eqref{fd:hess}, for some $c_{\mathbf{z}}\in\R$ we have
\begin{align*}
 \int\limits_{\R^n}\mathbf{u}e^{-U_{\mathbf{z}}(\mathbf{u})}\dd\mathbf{u}&=\mathbf{0},\\
 U_{\mathbf{z}}(\mathbf{u})&=U\left(\mathbf{m}_{\mathbf{z}}+\frac{\mathbf{u}}{\sqrt t}\right)+\frac{1}{2}|\mathbf{z}-\sqrt t\,\mathbf{m}_{\mathbf{z}}-\mathbf{u}|^2+c_{\mathbf{z}},\\
 I_n&\preceq D^2 U_{\mathbf{z}}(\mathbf{u})=I_n+t^{-1}H(\mathbf{y})\preceq R_*^2I_n .
\end{align*}
Let $\mathbf{\bm{\omega}}$ be a standard $n$-dimensional Brownian bridge independent of $(\mathbf{Y},\mathbf{N}_t)$. Write $\mathbf{\bm{\beta}}_{\mathbf{z}}$ for $\mathbf{\bm{\beta}}$ in~\eqref{br:flow} with $V=U_{\mathbf{z}}$. As in~\eqref{br:bridge}, for $0\le a\le1$ we set
\[
 \mathbf{B}_a\deq a\mathbf{u}+\mathbf{\bm{\omega}}_a-\int\limits_{0}^{a}\mathbf{\bm{\beta}}_{\mathbf{z}}(s,s\mathbf{u}+\mathbf{\bm{\omega}}_s)\dd s .
\]
Now take $\mathbf{u}\deq\sqrt t\,(\mathbf{Y}-\mathbf{m}_{\mathbf{z}})$. Applying Lemma~\ref{br:transport} and~\eqref{br:bridge} with $V=U_{\mathbf{z}}$, we obtain
\[
 \begin{aligned}
 \PP\big((\mathbf{u},\mathbf{\bm{\omega}})\in\cdot\mid \mathbf{N}_t=\mathbf{z}\big)
 &=\PP\big((\mathbf{X}_1,(\mathbf{X}_a-a\mathbf{X}_1)_{0\le a\le1})\in\cdot\big),\\
 \PP\big((\mathbf{B},\mathbf{u})\in\cdot\mid \mathbf{N}_t=\mathbf{z}\big)
 &=\PP\big((\mathbf{B}',\mathbf{T}(\mathbf{B}'))\in\cdot\big),
 \end{aligned}
\]
where $\mathbf{B}'$ is a standard $n$-dimensional Brownian motion.
Suppose $k<n$. For $\mathbf{v}\in\R^k$, let $b_{\mathbf{z},\mathbf{v}}$ denote the conditional density of $\mathsf Q\mathbf{u}$ given $\mathbf{N}_t=\mathbf{z}$ and $\mathsf P\mathbf{u}=\mathbf{v}$. By \eqref{br:conditional},
\[
 b_{\mathbf{z},\mathbf{v}}(\mathbf{w})=\frac{\exp(-U_{\mathbf{z}}({\mathsf P}^*\mathbf{v}+{\mathsf Q}^*\mathbf{w}))}
 {\displaystyle\int\limits_{\R^{n-k}}\exp(-U_{\mathbf{z}}({\mathsf P}^*\mathbf{v}+{\mathsf Q}^*\mathbf{w}'))\dd\mathbf{w}'}.
\]
Write $\mathbf{\bm{\beta}}_{\mathbf{z},\mathbf{v}}$ for $\mathbf{\bm{\beta}}$ in~\eqref{br:flow} with $V=-\log b_{\mathbf{z},\mathbf{v}}$. For $j=0,1,\ldots$, set
\begin{equation}\label{fld:picard}
 \mathbf{X}^{(0)}_a\deq{\mathsf Q}\mathbf{B}_a,\qquad
 \mathbf{X}^{(j+1)}_a\deq\mathbf{X}^{(0)}_a+\int\limits_{0}^{a}\mathbf{\bm{\beta}}_{\mathbf{z},\mathbf{v}}(s,\mathbf{X}^{(j)}_s)\dd s,\qquad 0\le a\le1 .
\end{equation}
By \eqref{br:flow} and~\eqref{fld:picard}, $\mathbf{\bm{\beta}}_{\mathbf{z}},\mathbf{\bm{\beta}}_{\mathbf{z},\mathbf{v}}$ and all the $\mathbf{X}^{(j)}$ are jointly measurable. By \eqref{drf:beta} and induction, for $0\le a\le1$,
\[
 \sup\limits_{0\le s\le a}|\mathbf{X}^{(j+1)}_s-\mathbf{X}^{(j)}_s|
 \le \frac{(R_*^2a)^j}{j!}\,
 \sup\limits_{0\le s\le1}|\mathbf{X}^{(1)}_s-\mathbf{X}^{(0)}_s|.
\]
Thus $\mathbf{X}^{(j)}$ converges uniformly on $[0,1]$, and $\mathbf{T}_{\mathbf{z},\mathbf{v}}(\mathbf{u},\mathbf{\bm{\omega}})\deq\lim\limits_{j\to\infty}\mathbf{X}^{(j)}_1$ is jointly measurable in $(\mathbf{z},\mathbf{v},\mathbf{u},\mathbf{\bm{\omega}})$. When $k=n$, set $\mathbf{T}_{\mathbf{z},\mathbf{v}}(\mathbf{u},\mathbf{\bm{\omega}})\deq\mathbf{0}$.

Let $\nu_{\mathbf{z}}$ be the image measure of $\eta_{t,\mathbf{z}}$ under the map $\mathbf{y}\mapsto\sqrt t\,\mathsf P(\mathbf{y}-\mathbf{m}_{\mathbf{z}})$ from $\R^n$ to $\R^k$~\cite[p.~372, before (A.3.1)]{Bog}. By~\cite[pp.~175--176, Lemma~8.16]{Kallenberg}, on an extended probability space we may choose $\mathbf{v}$ such that, given $\mathbf{N}_t=\mathbf{z}$, the conditional distribution of $\mathbf{v}$ is $\nu_{\mathbf{z}}$, and $\mathbf{v}$ and $(\mathbf{Y},\mathbf{\bm{\omega}})$ are conditionally independent. Fix $\mathbf z$. In what follows, $\E_{\mathbf v}$ denotes integration with respect to $\nu_{\mathbf z}$. By Lemma~\ref{fd:small} and~\eqref{br:bl},
\[
 \E_{\mathbf{v}}\mathbf{v}=\int\limits_{\R^k}\mathbf{v}\dd\nu_{\mathbf{z}}(\mathbf{v})=\mathbf{0},\qquad
 \E_{\mathbf{v}}[\mathbf{v}\mathbf{v}^*]=t A_{\mathbf{z}}\preceq I_k .
\]
In~\eqref{br:L}, take $\Cov(\mathbf{y})=tA_{\mathbf{z}}$ and $\mathbf{X}_1^{\mathbf{v}}=\mathbf{T}_{\mathbf{z},\mathbf{v}}(\mathbf{u},\mathbf{\bm{\omega}})$. Expressing the rows of $L$ in the original coordinates, we obtain
\begin{equation}\label{fld:liftz}
 L_{\mathbf{z}}(\mathbf{u},\mathbf{\bm{\omega}})\deq {\mathsf P}^*(t A_{\mathbf{z}})+{\mathsf Q}^*\E_{\mathbf{v}}[\mathbf{T}_{\mathbf{z},\mathbf{v}}(\mathbf{u},\mathbf{\bm{\omega}})\mathbf{v}^*],
 \qquad {\mathsf P}L_{\mathbf{z}}=t A_{\mathbf{z}} .
\end{equation}
Apply~\eqref{br:path-moment} with $\lambda=\nu_{\mathbf{z}}$. For every $\mathbf{u}\in\R^n$ and every continuous bridge path $\mathbf{\bm{\omega}}$,
\[
 \E_{\mathbf{v}}\big[|\mathbf{T}_{\mathbf{z},\mathbf{v}}(\mathbf{u},\mathbf{\bm{\omega}})|\,|\mathbf{v}|\big]
 \le \big(t\operatorname{tr} A_{\mathbf{z}}\big)^{\frac{1}{2}}
 \big(\E_{\mathbf{v}}|\mathbf{T}_{\mathbf{z},\mathbf{v}}(\mathbf{u},\mathbf{\bm{\omega}})|^2\big)^{\frac{1}{2}}<\infty .
\]
By \eqref{fd:obs}, for every Borel set $E\subset\R^k$ the map from $\R^n$ to $[0,1]$ given by
\[
 \mathbf{z}\longmapsto\nu_{\mathbf{z}}(E)
 =\int\limits_{\R^n}\ind_E\big(\sqrt t\,\mathsf P(\mathbf{y}-\mathbf{m}_{\mathbf{z}})\big)\dd\eta_{t,\mathbf{z}}(\mathbf{y})
\]
is measurable. Hence $L_{\mathbf{z}}(\mathbf{u},\mathbf{\bm{\omega}})$ is jointly measurable. In~\eqref{br:trunc} take $R=R_*$, denote the resulting value of $T$ by $T_*$ and set
\[
 \widehat L_{\mathbf{z}}\deq\operatorname*{argmin}\limits_{\substack{A\in\R^{n\times k}\\\|A\|_{\mathrm{op}}\le T_*}}\,
 |L_{\mathbf{z}}-A|_{\mathrm{HS}},\qquad T_*\le e^{C\sqrt{\log(eR_*)}}.
\]
By \eqref{br:projection} and~\cite[p.~134, Proposition~5.3]{Brezis}, the metric projection
\[
 \R^{n\times k}\longrightarrow\{A\in\R^{n\times k}:\|A\|_{\mathrm{op}}\le T_*\},\qquad
 L_{\mathbf{z}}\longmapsto\widehat L_{\mathbf{z}}
\]
is $1$-Lipschitz in the Hilbert--Schmidt norm. Thus $\widehat L_{\mathbf{z}}$ is jointly measurable.

Define
\[\begin{aligned}
 M(\mathbf{y},\mathbf{z})&\deq t^{-1}\E_{\mathbf{\bm{\omega}}}[\widehat L_{\mathbf{z}}(\sqrt t\,(\mathbf{y}-\mathbf{m}_{\mathbf{z}}),\mathbf{\bm{\omega}})]B_{\mathbf{z}},\\
 Z(\mathbf{y})&\deq\int\limits_{\R^n}M(\mathbf{y},\mathbf{z})\varphi_n(\mathbf{z}-\sqrt t\,\mathbf{y})\dd\mathbf{z} .
\end{aligned}\]
By \eqref{fd:obs} and the bound $\|B_{\mathbf{z}}\|_{\mathrm{op}}\le\beta^{-1}$, we have
\begin{equation}\label{fld:MZ}
 Z(\mathbf{Y})=\E[M(\mathbf{Y},\mathbf{N}_t)\mid \mathbf{Y}],\qquad
 \max\limits\{\|M(\mathbf{y},\mathbf{z})\|_{\mathrm{op}},\|Z(\mathbf{y})\|_{\mathrm{op}}\}\le\frac{T_*}{t\beta}.
\end{equation}
For any real-valued function $h$ with $\E_{\mathbf{v}}|h(\mathbf{v})|^2<\infty$, the Cauchy--Schwarz inequality gives
\begin{equation}\label{fld:vbound}
 |\E_{\mathbf{v}}[h(\mathbf{v})\mathbf{v}]|^2=\sup\limits_{\substack{\mathbf{a}\in\R^k\\ |\mathbf{a}|=1}}|\E_{\mathbf{v}}[h(\mathbf{v})\langle \mathbf{v},\mathbf{a}\rangle]|^2\le\E_{\mathbf{v}}|h(\mathbf{v})|^2 .
\end{equation}
For $\mathbf{u}_1,\mathbf{u}_2\in\R^n$, it follows from~\eqref{fld:liftz}, \eqref{fld:vbound} and~\eqref{br:dvt} that
\begin{align}
 &|L_{\mathbf{z}}(\mathbf{u}_1,\mathbf{\bm{\omega}})-L_{\mathbf{z}}(\mathbf{u}_2,\mathbf{\bm{\omega}})|_{\mathrm{HS}}^2\notag\\
 &\quad=\left|\E_{\mathbf{v}}[(\mathbf{T}_{\mathbf{z},\mathbf{v}}(\mathbf{u}_1,\mathbf{\bm{\omega}})-\mathbf{T}_{\mathbf{z},\mathbf{v}}(\mathbf{u}_2,\mathbf{\bm{\omega}}))\mathbf{v}^*]\right|_{\mathrm{HS}}^2\notag\\
 &\quad\le\E_{\mathbf{v}}|\mathbf{T}_{\mathbf{z},\mathbf{v}}(\mathbf{u}_1,\mathbf{\bm{\omega}})-\mathbf{T}_{\mathbf{z},\mathbf{v}}(\mathbf{u}_2,\mathbf{\bm{\omega}})|^2
 \le C\log^2(eR_*)|\mathbf{u}_1-\mathbf{u}_2|^2 .\label{fld:LipL}
\end{align}
Set $D(\mathbf{y},\mathbf{z},\mathbf{\bm{\omega}})\deq\widehat L_{\mathbf{z}}(\sqrt t\,(\mathbf{y}-\mathbf{m}_{\mathbf{z}}),\mathbf{\bm{\omega}})$. By \eqref{fld:LipL} and the nonexpansiveness of the metric projection~\cite[p.~134, Proposition~5.3]{Brezis}, $D$ is uniformly Lipschitz in $\mathbf{y}$, and
\[
 \begin{aligned}
 |M(\mathbf{y}_1,\mathbf{z})-M(\mathbf{y}_2,\mathbf{z})|_{\mathrm{HS}}
 &\le\frac{\E_{\mathbf{\bm{\omega}}}|D(\mathbf{y}_1,\mathbf{z},\mathbf{\bm{\omega}})-D(\mathbf{y}_2,\mathbf{z},\mathbf{\bm{\omega}})|_{\mathrm{HS}}}{t\beta}\\
 &\le\frac{C\log(eR_*)}{\sqrt t\,\beta}|\mathbf{y}_1-\mathbf{y}_2|.
 \end{aligned}
\]
Let $(\mathbf{e}_i)_{i=1}^n$ denote the standard basis of $\R^n$. For $1\le i\le n$, Rademacher's theorem~\cite[p.~278, remark after Theorem~4, and pp.~279--280, Theorems~5 and~6]{Evans} allows us to choose the jointly measurable representative
\[
 \partial_{y_i}D(\mathbf{y},\mathbf{z},\mathbf{\bm{\omega}})
 \deq\lim\limits_{j\to\infty}j\left[D\left(\mathbf{y}+\frac{\mathbf{e}_i}{j},\mathbf{z},\mathbf{\bm{\omega}}\right)-D(\mathbf{y},\mathbf{z},\mathbf{\bm{\omega}})\right],
\]
with value zero wherever the limit fails to exist. For $\psi\in C_c^\infty(\R^n)$, Fubini's theorem gives
\[
 \int\limits_{\R^n}\E_{\mathbf{\bm{\omega}}}[D]\partial_i\psi\dd\mathbf{y}
 =\E_{\mathbf{\bm{\omega}}}\int\limits_{\R^n}D\partial_i\psi\dd\mathbf{y}
 =-\int\limits_{\R^n}\E_{\mathbf{\bm{\omega}}}[\partial_{y_i}D]\psi\dd\mathbf{y} .
\]
Thus $\partial_{y_i}M=t^{-1}\E_{\mathbf{\bm{\omega}}}[\partial_{y_i}D]B_{\mathbf{z}}$. By Lemma~\ref{fd:average}, $Z$ is bounded and Lipschitz.

\stepnum{2} In what follows, we suppress the arguments $(\sqrt t\,(\mathbf{Y}-\mathbf{m}_{\mathbf{N}_t}),\mathbf{\bm{\omega}})$ of $L_{\mathbf{N}_t},\widehat L_{\mathbf{N}_t}$ and $(\mathbf{Y},\mathbf{N}_t)$ of $M$. By \eqref{fld:liftz}, we have $A_{\mathbf{N}_t}B_{\mathbf{N}_t}=t^{-1}{\mathsf P}L_{\mathbf{N}_t} B_{\mathbf{N}_t}$, so
\[
 \begin{aligned}
 {\mathsf P}Z(\mathbf{Y})-J(\mathbf{Y})&=\E[{\mathsf P}M-A_{\mathbf{N}_t}B_{\mathbf{N}_t}\mid \mathbf{Y}],\\
 {\mathsf P}M-A_{\mathbf{N}_t}B_{\mathbf{N}_t}&=t^{-1}\E[{\mathsf P}(\widehat L_{\mathbf{N}_t}-L_{\mathbf{N}_t})B_{\mathbf{N}_t}\mid \mathbf{Y},\mathbf{N}_t].
 \end{aligned}
\]
Since $M=t^{-1}\E[\widehat L_{\mathbf{N}_t} B_{\mathbf{N}_t}\mid \mathbf{Y},\mathbf{N}_t]$, it follows from conditional Jensen's inequality~\cite[p.~168, after (4)]{Kallenberg} and
\[
 \begin{gathered}
 \widehat L_{\mathbf{N}_t}\widehat L_{\mathbf{N}_t}^*\preceq L_{\mathbf{N}_t} L_{\mathbf{N}_t}^*,\\
 H(\mathbf{Y})\preceq tD^2U_{\mathbf{N}_t}(\sqrt t\,(\mathbf{Y}-\mathbf{m}_{\mathbf{N}_t})),\quad \|B_{\mathbf{N}_t}\|_{\mathrm{op}}\le\beta^{-1},
 \end{gathered}
\]
together with Theorem~\ref{lift:main} and~\eqref{lift:cut}, that
\begin{align}
 \E|H^{\frac{1}{2}}Z|_{\mathrm{HS}}^2
 &\le\E|H^{\frac{1}{2}}M|_{\mathrm{HS}}^2\notag\\
 &\quad\le\frac{\E\operatorname{tr}(L_{\mathbf{N}_t}^*D^2U_{\mathbf{N}_t}(\sqrt t\,(\mathbf{Y}-\mathbf{m}_{\mathbf{N}_t}))L_{\mathbf{N}_t})}{t\beta^2}
 \le \frac{k R_*}{t\beta^2} e^{C\sqrt{\log(eR_*)}},\label{fld:HZ}\\
 \E|{\mathsf P}Z-J|_{\mathrm{HS}}^2
 &\le \E|{\mathsf P}M-A_{\mathbf{N}_t}B_{\mathbf{N}_t}|_{\mathrm{HS}}^2
 \le\frac{\E|\widehat L_{\mathbf{N}_t}-L_{\mathbf{N}_t}|_{\mathrm{HS}}^2}{t^2\beta^2}
 \le\frac{k R_*^{-6}}{t^2\beta^2}\le\frac{k}{\beta^2R^6}.
\label{fld:PZ}
\end{align}
Fix $\mathbf{z},\mathbf{\bm{\omega}}$ and suppress the argument $\mathbf{\bm{\omega}}$. By nonexpansiveness of the metric projection~\cite[p.~134, Proposition~5.3]{Brezis}, for $1\le i\le n$ and $h\ne0$ we have
\[
 \frac{|\widehat L_{\mathbf{z}}(\mathbf{u}+h\mathbf{e}_i)-\widehat L_{\mathbf{z}}(\mathbf{u})|_{\mathrm{HS}}}{|h|}
 \le \frac{|L_{\mathbf{z}}(\mathbf{u}+h\mathbf{e}_i)-L_{\mathbf{z}}(\mathbf{u})|_{\mathrm{HS}}}{|h|}.
\]
By \eqref{fld:LipL} and Rademacher's theorem~\cite[pp.~279--280, \S5.8.3, Theorems~5 and~6]{Evans}, we may let $h\to0$, square both sides and sum over $i$ to obtain
\[
 |D_{\mathbf{u}}\widehat L_{\mathbf{z}}|_{\mathrm{HS}}^2
 \le\sum\limits_{i=1}^n|\partial_{u_i}L_{\mathbf{z}}|_{\mathrm{HS}}^2
 =|D_{\mathbf{u}}L_{\mathbf{z}}|_{\mathrm{HS}}^2
 \quad\text{almost everywhere}.
\]
For fixed $\mathbf{z}$, we have $D_{\mathbf{y}}[\sqrt t\,(\mathbf{y}-\mathbf{m}_{\mathbf{z}})]=\sqrt t\,I_n$. Hence~\eqref{lift:der} and Lemma~\ref{fd:average} give
\begin{align}
 \E|\nabla_{\mathbf{y}} M|_{\mathrm{HS}}^2
 &\le (t\beta^2)^{-1}\E|D_{\mathbf{u}} L_{\mathbf{N}_t}|_{\mathrm{HS}}^2
 \le Ck t^{-1}\log^3(eR_*),\notag\\
 \E|\nabla Z|_{\mathrm{HS}}^2
 &\le 2\E|\nabla_{\mathbf{y}} M|_{\mathrm{HS}}^2+2t\E|M|_{\mathrm{HS}}^2
 \le Ck t^{-1}(\log^3(eR_*)+T_*^2).\label{fld:gradZ}
\end{align}
It follows from~\eqref{fd:scales} that
\[
t^{-1}\le C\log^2(eR),\qquad R_*\le\frac{2R}{\sqrt t},\qquad \log(eR_*)\le C\log(eR).
\]
Combining these bounds with~\eqref{fld:MZ}, \eqref{fld:HZ} and~\eqref{fld:gradZ} gives
\begin{equation}\label{fd:Z}
 \sup\limits_{\mathbf{y}\in\R^n}\|Z(\mathbf{y})\|_{\mathrm{op}}^2+
 \frac{\E|\nabla Z|_{\mathrm{HS}}^2}{k}
 +\frac{\E|H^{\frac{1}{2}}Z|_{\mathrm{HS}}^2}{kR}
 \le e^{C\sqrt{\log(eR)}} .
\end{equation}

\stepnum{3} In an orthonormal basis of $\R^k$ consisting of eigenvectors of $J(\mathbf{y})$~\cite[p.~171, Theorem~4.1.5]{HornJohnson}, set
\[
 J_+(\mathbf{y})\deq\operatorname{diag}\left(\max\limits\{\lambda_i(J(\mathbf{y})),\frac{1}{2}\}\right)_{i=1}^k.
\]
If $B=B^*\in\R^{k\times k}$ and $B\succeq\frac{I_k}{2}$, then
\[\begin{aligned}
 |J(\mathbf{y})-B|_{\mathrm{HS}}^2&\ge\sum\limits_{i=1}^k|\lambda_i(J(\mathbf{y}))-B_{ii}|^2\\
 &\ge\sum\limits_{i=1}^k\left(\frac{1}{2}-\lambda_i(J(\mathbf{y}))\right)_+^2
 =|J(\mathbf{y})-J_+(\mathbf{y})|_{\mathrm{HS}}^2 .
\end{aligned}\]
Thus the map
\[
 \{J\in\R^{k\times k}:J=J^*\}\longrightarrow
 \left\{B\in\R^{k\times k}:B=B^*,\ B\succeq\frac{I_k}{2}\right\},\qquad
 J\longmapsto J_+
\]
is the metric projection in the Hilbert--Schmidt norm. By~\cite[p.~134, Proposition~5.3]{Brezis} and the identity $D^{-1}-E^{-1}=D^{-1}(E-D)E^{-1}$ applied to $D=J_+(\mathbf{x})$ and $E=J_+(\mathbf{y})$, we have
\begin{equation}\label{fd:inverse}
 \|J_+(\mathbf{y})^{-1}\|_{\mathrm{op}}\le2,\qquad
 |J_+(\mathbf{x})^{-1}-J_+(\mathbf{y})^{-1}|_{\mathrm{HS}}\le4|J(\mathbf{x})-J(\mathbf{y})|_{\mathrm{HS}} .
\end{equation}
Set $V\deq{\mathsf Q}ZJ_+^{-1}$ and $W\deq{\mathsf P}^*+{\mathsf Q}^*V$. By \eqref{fd:Z}, \eqref{fld:small} and~\eqref{fd:inverse}, $V$ is bounded and Lipschitz, and
\[
 \sup\limits_{\mathbf{y}\in\R^n}\|V(\mathbf{y})\|_{\mathrm{op}}\le e^{C\sqrt{\log(eR)}},\qquad
 \E|\nabla J|_{\mathrm{HS}}^2=\E\operatorname{tr}\sum\limits_{i=1}^n(\partial_i J)^2\le kt .
\]
By \eqref{fd:inverse} and Rademacher's theorem~\cite[p.~278, remark after Theorem~4, and pp.~279--280, Theorems~5 and~6]{Evans}, we have $|\partial_i(J_+^{-1})|_{\mathrm{HS}}\le4|\partial_i J|_{\mathrm{HS}}$ almost everywhere. The product rule for weak derivatives~\cite[p.~269, Proposition~9.4]{Brezis} now gives
\[
 \E|\nabla V|_{\mathrm{HS}}^2
 \le8\E|\nabla Z|_{\mathrm{HS}}^2+32\sup\limits_{\mathbf{y}\in\R^n}\|Z(\mathbf{y})\|_{\mathrm{op}}^2\E|\nabla J|_{\mathrm{HS}}^2
 \le k e^{C\sqrt{\log(eR)}},
\]
which proves~\eqref{fld:der}. From
\[\begin{gathered}
 W=ZJ_+^{-1}+{\mathsf P}^*\big(I_k-JJ_+^{-1}+(J-{\mathsf P}Z)J_+^{-1}\big),\\
 |I_k-JJ_+^{-1}|_{\mathrm{HS}}^2\le\operatorname{tr}\ind_{[0,\,\frac{1}{2}]}(J)
\end{gathered}\]
and~\eqref{fd:hess}, \eqref{fld:small}, \eqref{fd:Z} and~\eqref{fld:PZ}, we obtain
\begin{align}
 \E|H^{\frac{1}{2}}W|_{\mathrm{HS}}^2
 &\le12\E|H^{\frac{1}{2}}Z|_{\mathrm{HS}}^2
  +3R^2\E|I_k-JJ_+^{-1}|_{\mathrm{HS}}^2+12R^2\E|J-{\mathsf P}Z|_{\mathrm{HS}}^2\notag\\
 &\le12kR e^{C\sqrt{\log(eR)}}+3k+\frac{12k}{\beta^2R^4}.\label{fld:HW}
\end{align}
Applying~\eqref{drf:div} to each column of $W$ and summing, we obtain
\[
 \E|(\mathfrak d W)(\mathbf{Y})|^2\le \E|H^{\frac{1}{2}}W|_{\mathrm{HS}}^2+\E|\nabla V|_{\mathrm{HS}}^2.
\]
Together with~\eqref{fld:HW} and~\eqref{fld:der}, this proves~\eqref{fld:energy}. The integration by parts formula follows from~\eqref{fd:divcols}.
\end{proof}

For a real square matrix $A$, write $\operatorname{sym} A\deq\frac{A+A^*}{2}$.

\needspace{3.7\baselineskip}
\begin{lem}\label{tri:lyap}
Let $b$ be a positive integer, $S$ a real symmetric positive definite matrix of order $n$, $L\in\R^{n\times b}$, and $T\ge1$ a real number. If, for every $\mathbf{v}\in\R^n$,
\begin{equation}\label{tri:test}
 |\mathbf{v}|^2\le T |L^*\mathbf{v}|\,|S^{-\frac{1}{2}}\mathbf{v}|,
\end{equation}
then there is a matrix $K\in\R^{b\times n}$ such that
\begin{equation}\label{tri:alg}
 \operatorname{sym}(LKS^{-\frac{1}{2}})=I_n,\qquad \|K\|_{\mathrm{op}}\le C T .
\end{equation}
For fixed $S$, we may choose $K$ to be a smooth function of the matrix $L$ of full row rank.
\end{lem}
\begin{proof}
By \eqref{tri:test}, $L$ has full row rank. For $r\in\R$, set $M(r)\deq LL^*+2rT^{-1}I_n+r^2S^{-1}$. Then
\[
 \langle M(r)\mathbf{v},\mathbf{v}\rangle\ge\big(|L^*\mathbf{v}|-|r|\,|S^{-\frac{1}{2}}\mathbf{v}|\big)^2\ge0.
\]
By~\cite[p.~91, Corollary~3.8]{HS}, there is a real matrix polynomial $Q:\R\to\R^{(n+1)\times n}$ such that $M(r)=Q(r)^*Q(r)$. Since the square of a nonzero real polynomial has positive leading coefficient, for $1\le j\le n$ we have
\[
 2=\deg M_{jj}=\deg\sum\limits_{i=1}^{n+1} Q_{ij}^2
 =2\max\limits_{\substack{1\le i\le n+1\\Q_{ij}\ne0}}\deg Q_{ij}.
\]
Thus $Q(r)=F+rG$. Comparing coefficients gives
\[
 F^*F=LL^*,\qquad \operatorname{sym}(F^*G)=T^{-1}I_n,\qquad G^*G=S^{-1}.
\]
Then
\[
 \begin{gathered}
 F(LL^*)^{-1}LL^*=F,\qquad (F(LL^*)^{-1}L)^*F(LL^*)^{-1}L=L^*(LL^*)^{-1}L\preceq I_b,\\
 (GS^{\frac{1}{2}})^*GS^{\frac{1}{2}}=I_n .
 \end{gathered}
\]
Taking $K\deq T(F(LL^*)^{-1}L)^*GS^{\frac{1}{2}}$, we obtain
\begin{equation}\label{tri:K0}
 \|K\|_{\mathrm{op}}\le T,\qquad
 \operatorname{sym}(LKS^{-\frac{1}{2}})=T\operatorname{sym}(F^*G)=I_n .
\end{equation}

For any matrix $L$ of full row rank, define
\[
 \tau(L)\deq\max\limits_{\substack{\mathbf{v}\in\R^n\\ |\mathbf{v}|=1}}\big(|L^*\mathbf{v}|\,|S^{-\frac{1}{2}}\mathbf{v}|\big)^{-1}.
\]
Compactness of the unit sphere implies continuity of $\tau$. Fix a matrix $L_0$ of full row rank. Apply the construction in~\eqref{tri:K0} with $L=L_0$ and $T=\max\limits\{1,\tau(L_0)\}$, and denote the resulting matrix by $K_0$. Set $K_{L_0}(L)\deq L^*(LL^*)^{-1}L_0K_0$. Then
\[
LK_{L_0}(L)=L_0K_0,\quad K_{L_0}(L_0)=L_0^*(L_0L_0^*)^{-1}L_0K_0.
\]
Since $L_0^*(L_0L_0^*)^{-1}L_0$ is an orthogonal projection, $\|K_{L_0}(L_0)\|_{\mathrm{op}}\le\|K_0\|_{\mathrm{op}}\le\max\limits\{1,\tau(L_0)\}$. By continuity of $K_{L_0}$ and $\tau$, there is an open neighborhood $\mathcal O_{L_0}$ of $L_0$ on which
\begin{equation}\label{tri:Klocal}
 \|K_{L_0}(L)\|_{\mathrm{op}}\le2\max\limits\{1,\tau(L)\},\qquad L\in\mathcal O_{L_0}.
\end{equation}
By~\cite[pp.~63--64, Theorem~3-11]{Spivak}, on the open set of matrices of full row rank we may choose a smooth partition of unity $(\chi_i)_{i\in I}$ subordinate to the open cover $(\mathcal O_{L_0})_{\operatorname{rank}L_0=n}$. Choose $L_i$ and define $K$ so that
\[
 \supp\chi_i\subset\mathcal O_{L_i},\qquad K(L)\deq\sum\limits_{i\in I}\chi_i(L)K_{L_i}(L).
\]
By local finiteness and formulas~\eqref{tri:K0} and~\eqref{tri:Klocal}, $K$ is smooth and satisfies
\[
 \operatorname{sym}(LK(L)S^{-\frac{1}{2}})=I_n,\qquad
 \|K(L)\|_{\mathrm{op}}\le 2\max\limits\{1,\tau(L)\},
\]
and since $\tau(L)\le T$ by~\eqref{tri:test} and $T\ge1$, we obtain~\eqref{tri:alg}.
\end{proof}

\needspace{3.7\baselineskip}
\begin{prop}\label{tri:main}
For each real symmetric positive definite matrix $S$ of order $n$, there is a bounded Lipschitz matrix field $A:\R^n\to\R^{n\times n}$ such that, for all $\mathbf{y}\in\R^n$,
\begin{align}
 \operatorname{sym} A(\mathbf{y})&=I_n,\label{tri:identity}\\
 \E |H^{\frac{1}{2}} A S^{\frac{1}{2}}|_{\mathrm{HS}}^2+\E|\nabla(A S^{\frac{1}{2}})|_{\mathrm{HS}}^2
 &\le R e^{C\sqrt{\log(eR)}}\operatorname{tr} S,\label{tri:err}\\
 \E |S^{\frac{1}{2}}\mathfrak d A|^2&\le R e^{C\sqrt{\log(eR)}}\operatorname{tr} S .\label{tri:cost}
\end{align}
\end{prop}
\begin{proof}
\stepnum{1} Choose an orthonormal basis $(\mathbf{e}_i)_{i=1}^n$ of $\R^n$, as in~\cite[p.~171, Theorem~4.1.5]{HornJohnson}, such that $S\mathbf{e}_i=s_i \mathbf{e}_i$ and $s_1\ge\cdots\ge s_n>0$. Put $\Pi_0\deq0$ and $s_{n+1}\deq0$. For $1\le j\le n$, let $\Pi_j\deq\sum\limits_{i=1}^j \mathbf{e}_i \mathbf{e}_i^*$. Then
\[
 S=\sum\limits_{j=1}^{n} (s_j-s_{j+1})\Pi_j,\qquad
 \sum\limits_{j=1}^{n} j(s_j-s_{j+1})=\operatorname{tr}S .
\]
Apply Theorem~\ref{fld:main} with $k=j$ and $\mathsf P^*\mathsf P=\Pi_j$, and set $W_j\deq W\mathsf P$. The representation of $W$, the uniform bound on $V$ and estimates~\eqref{fld:energy} and~\eqref{fld:der} show that we can choose $T=e^{C_1\sqrt{\log(eR)}}$ such that
\begin{equation}\label{tri:Wj}
\begin{gathered}
 W_j=\Pi_j+(I_n-\Pi_j)W_j\Pi_j,\qquad \|W_j\|_{\mathrm{op}}\le T,\\
 \E|W_j|_{\mathrm{HS}}^2+\E|\nabla W_j|_{\mathrm{HS}}^2+
 R^{-1}\E|H^{\frac{1}{2}}W_j|_{\mathrm{HS}}^2\le 3j T^2 .
\end{gathered}
\end{equation}
Let $L\deq[\sqrt{s_1-s_2}W_1,\ldots,\sqrt{s_n-s_{n+1}}W_n]\in\R^{n\times n^2}$. Multiplying the second line of~\eqref{tri:Wj} by $s_j-s_{j+1}$ and summing over $j=1,\ldots,n$, we obtain
\begin{equation}\label{tri:joint}
 \E|L|_{\mathrm{HS}}^2+\E|\nabla L|_{\mathrm{HS}}^2+R^{-1}\E|H^{\frac{1}{2}}L|_{\mathrm{HS}}^2
 \le 3T^2\operatorname{tr}S .
\end{equation}

Fix $\mathbf{y}\in\R^n$ and a unit vector $\mathbf{v}$. Evaluate $L,W_i$ at $\mathbf{y}$ and set
\[
 j\deq\min\limits\left\{i:1\le i\le n,\ |(I_n-\Pi_i)\mathbf{v}|\le\frac{1}{4T}\right\}.
\]
Since $\Pi_n=I_n$, the index $j$ exists. Since $\Pi_0=0$ and $T\ge1$, the minimality of $j$ gives $|(I_n-\Pi_{j-1})\mathbf{v}|>\frac{1}{4T}$. For $j\le i\le n$, we deduce from~\eqref{tri:Wj} that
\[
 |W_i^*\mathbf{v}|\ge|\Pi_i \mathbf{v}|-T|(I_n-\Pi_i)\mathbf{v}|
 \ge 1-\frac{1}{4T}-\frac{1}{4}\ge\frac{1}{2}.
\]
Hence
\begin{equation}\label{tri:product}
 |L^*\mathbf{v}|^2\ge\frac{1}{4}\sum\limits_{i=j}^{n} (s_i-s_{i+1})=\frac{s_j}{4},\qquad
 |S^{-\frac{1}{2}}\mathbf{v}|^2\ge s_j^{-1}|(I_n-\Pi_{j-1})\mathbf{v}|^2\ge\frac{1}{16s_jT^2}.
\end{equation}
Multiplying the two inequalities in~\eqref{tri:product} and using homogeneity, we obtain $|\mathbf{v}|^2\le8T|L^*\mathbf{v}|\,|S^{-\frac{1}{2}}\mathbf{v}|$ for every $\mathbf{v}\in\R^n$. By Lemma~\ref{tri:lyap}, we can choose a bounded continuous matrix field $K:\R^n\to\R^{n^2\times n}$ such that
\[
 \operatorname{sym}(LKS^{-\frac{1}{2}})=I_n,\qquad \|K\|_{\mathrm{op}}\le CT .
\]

\stepnum{2} We now take $t=R$ in~\eqref{fd:obs}.
By~\cite[pp.~175--176, Lemma~8.16]{Kallenberg}, on an extended probability space we take $\mathbf{Y}'$ such that
\[
 \PP\big((\mathbf{Y},\mathbf{Y}')\in\cdot\mid\mathbf{N}_R\big)
 =\eta_{R,\mathbf{N}_R}\otimes\eta_{R,\mathbf{N}_R} .
\]
Set
\[
 F(\mathbf{N}_R)\deq\E[L(\mathbf{Y}')K(\mathbf{Y}')\mid \mathbf{N}_R],\qquad A(\mathbf{Y})\deq\E[F(\mathbf{N}_R)\mid \mathbf{Y}]S^{-\frac{1}{2}}.
\]
Since $F$ is bounded, Lemma~\ref{fd:average} gives a bounded Lipschitz representative of $A$. By linearity of $\operatorname{sym}$, we have almost surely
\begin{align*}
 \operatorname{sym}(F(\mathbf{N}_R)S^{-\frac{1}{2}})
 &=\E[\operatorname{sym}(L(\mathbf{Y}')K(\mathbf{Y}')S^{-\frac{1}{2}})\mid \mathbf{N}_R]=I_n,\\
 \operatorname{sym}A(\mathbf{Y})&=\E[\operatorname{sym}(F(\mathbf{N}_R)S^{-\frac{1}{2}})\mid \mathbf{Y}]=I_n.
\end{align*}
Since $e^{-U}>0$ and $A$ is continuous, \eqref{tri:identity} holds for every $\mathbf{y}$. By \eqref{fd:avgder},
\eqref{fd:bessel} and~\eqref{tri:joint},
\begin{equation}\label{tri:gradient}
 \E|\nabla(AS^{\frac{1}{2}})|_{\mathrm{HS}}^2
 \le R\E|F(\mathbf{N}_R)|_{\mathrm{HS}}^2
 \le CRT^2\E|L|_{\mathrm{HS}}^2\le CRT^4\operatorname{tr}S .
\end{equation}
By \eqref{fd:obs}, the potential of $\eta_{R,\mathbf{z}}$ satisfies
\[
 D_{\mathbf{y}}^2\left(U(\mathbf{y})+\frac{1}{2}|\mathbf{z}-\sqrt R\,\mathbf{y}|^2\right)=H(\mathbf{y})+RI_n\succeq RI_n.
\]
Using the conditional distribution of $\mathbf{Y},\mathbf{Y}'$ given $\mathbf{N}_R$ and applying~\eqref{br:bl} to each entry of $L$, we obtain
\begin{align*}
 \E|L(\mathbf{Y}')-L(\mathbf{Y})|_{\mathrm{HS}}^2
 &=2\E|L(\mathbf{Y})-\E[L(\mathbf{Y})\mid \mathbf{N}_R]|_{\mathrm{HS}}^2
 \le 2R^{-1}\E|\nabla L|_{\mathrm{HS}}^2 .
\end{align*}
By conditional independence,
\[
 \begin{aligned}
 \E[L(\mathbf{Y}')K(\mathbf{Y}')\mid \mathbf{Y},\mathbf{N}_R]&=F(\mathbf{N}_R),\\
 AS^{\frac{1}{2}}&=L(\mathbf{Y})\E[K(\mathbf{Y}')\mid \mathbf{Y}]\\
 &\quad+\E[(L(\mathbf{Y}')-L(\mathbf{Y}))K(\mathbf{Y}')\mid \mathbf{Y}].
 \end{aligned}
\]
Using $\|K(\mathbf{Y}')\|_{\mathrm{op}}\le CT$, \eqref{fd:hess}, \eqref{tri:joint} and conditional Jensen's inequality~\cite[p.~168, after (4)]{Kallenberg}, we obtain
\begin{align*}
 \E|H^{\frac{1}{2}}AS^{\frac{1}{2}}|_{\mathrm{HS}}^2
 &\le CT^2\big(\E|H^{\frac{1}{2}}L|_{\mathrm{HS}}^2+R^2\E|L(\mathbf{Y}')-L(\mathbf{Y})|_{\mathrm{HS}}^2\big)\\
 &\le CRT^4\operatorname{tr}S .
\end{align*}
Together with~\eqref{tri:gradient}, this proves~\eqref{tri:err}. Since $S$ is constant, $\mathfrak d(AS^{\frac{1}{2}})=S^{\frac{1}{2}}\mathfrak d A$. Applying~\eqref{drf:div} to the columns of $AS^{\frac{1}{2}}$ and summing gives
\[
 \E|S^{\frac{1}{2}}\mathfrak d A|^2
 \le \E|H^{\frac{1}{2}}AS^{\frac{1}{2}}|_{\mathrm{HS}}^2+\E|\nabla(AS^{\frac{1}{2}})|_{\mathrm{HS}}^2 ,
\]
which proves~\eqref{tri:cost}.
\end{proof}

\needspace{3.7\baselineskip}
\begin{cor}\label{tri:scalar}
There is a square-integrable $\R^n$-valued random vector $\mathbf{g}$, measurable with respect to $\mathbf{Y}$,
such that for every real-valued $u\in C^2(\R^n)$ with $u,\nabla u,D^2u$ bounded, we have
\begin{align}
 \E\Delta u(\mathbf{Y})&=\E\langle \mathbf{g},\nabla u(\mathbf{Y})\rangle,\label{tri:ibp}\\
 \|\E[\mathbf{g}\mathbf{g}^*]\|_{\mathrm{op}}&\le R\exp(C\sqrt{\log(eR)}) .\label{tri:minimax}
\end{align}
\end{cor}
\begin{proof}
Set
\[
 \mathcal G\deq\{(\mathfrak d A)(\mathbf{Y}): A:\R^n\to\R^{n\times n}
 \text{ bounded and Lipschitz},\ \operatorname{sym}A=I_n\}.
\]
By Lemma~\ref{br:divlemma}, $\mathcal G\subset L^2(\eta,\R^n)$ is a convex set and $(\mathfrak d I_n)(\mathbf{Y})\in\mathcal G$.
Fix $\mathbf{g}=(\mathfrak d A)(\mathbf{Y})\in\mathcal G$. Since $\partial_j u\in W^{1,2}(\eta)$ for $1\le j\le n$ and $D^2u$ is symmetric, \eqref{fd:divcols} yields
\[
 \E\langle \mathbf{g},\nabla u(\mathbf{Y})\rangle
 =\sum\limits_{i=1}^{n}\sum\limits_{j=1}^{n}\E[A_{ij}\partial_i\partial_j u]
 =\E\operatorname{tr}((\operatorname{sym} A)D^2u)=\E\Delta u(\mathbf{Y}).
\]

Write
\[
 \begin{aligned}\mathcal D&\deq\{S\in\R^{n\times n}:S=S^*,\ S\succeq0,\ \operatorname{tr}S=1\},\\\Phi(S,\mathbf{g})&\deq\E\langle S\mathbf{g},\mathbf{g}\rangle,\qquad S\in\mathcal D,\quad \mathbf{g}\in\mathcal G.\end{aligned}
\]
Given $\delta>0$, we apply Proposition~\ref{tri:main} to the positive definite matrix $S+\delta I_n$ to obtain
\[
 \inf\limits_{\mathbf{g}\in\mathcal G}\Phi(S,\mathbf{g})
 \le\inf\limits_{\mathbf{g}\in\mathcal G}\E\langle(S+\delta I_n)\mathbf{g},\mathbf{g}\rangle
 \le R e^{C\sqrt{\log(eR)}}(1+n\delta).
\]
Let $\delta\downarrow0$. Now fix $\mathbf{g}\in\mathcal G$. Let $\lambda_1$ be the largest eigenvalue of $\E[\mathbf{g}\mathbf{g}^*]$ and $\mathbf{v}$ a corresponding unit eigenvector. For $S\in\mathcal D$ we have
\[
 \Phi(S,\mathbf{g})=\operatorname{tr}(S\E[\mathbf{g}\mathbf{g}^*])
 \le\lambda_1\operatorname{tr}S=\lambda_1=\Phi(\mathbf{v}\mathbf{v}^*,\mathbf{g}).
\]
Since $\mathcal D$ is compact and convex, and $\Phi$ is continuous, linear in $S$ and convex in $\mathbf{g}$, it follows from~\cite[p.~174, corollary to Theorem~3.4]{Sion} that
\[
 \begin{aligned}
 \inf\limits_{\mathbf{g}\in\mathcal G}\|\E[\mathbf{g}\mathbf{g}^*]\|_{\mathrm{op}}
 &=\inf\limits_{\mathbf{g}\in\mathcal G}\sup\limits_{S\in\mathcal D}\Phi(S,\mathbf{g})\\
 &=\sup\limits_{S\in\mathcal D}\inf\limits_{\mathbf{g}\in\mathcal G}\Phi(S,\mathbf{g})\le R e^{C\sqrt{\log(eR)}} .
 \end{aligned}
\]
We can therefore choose $\mathbf{g}\in\mathcal G$ with $\|\E[\mathbf{g}\mathbf{g}^*]\|_{\mathrm{op}}<2R e^{C\sqrt{\log(eR)}}$. Increasing $C$ gives~\eqref{tri:minimax}.
\end{proof}

\needspace{9\baselineskip}

\subsection{Maximal inequalities and short \texorpdfstring{$2$}{2}-variation estimates}\label{ha:sec}

Let $\mu$ be a log-concave probability measure on $\R^n$. For a Borel function $f$, $t>0$, and $\mathbf{x}\in\R^n$, write
\begin{equation}\label{eq:av}
 A_t f(\mathbf{x})\deq\int\limits_{\R^n}f(\mathbf{x}+t\mathbf{y})\dd\mu(\mathbf{y}),\qquad
 M_\mu f(\mathbf{x})\deq\sup\limits_{t>0}A_t|f|(\mathbf{x}).
\end{equation}
We define $A_tf(\mathbf{x})$ wherever the integral converges absolutely, allowing the value $+\infty$ for nonnegative functions.

Let $I\subset\R$ contain at least two points. For $g:I\to\mathbb C$, put
\begin{equation}\label{eq:v2}
 V_I^2(g)\deq
 \sup\limits_{\substack{m\in\NN,\ t_0<\cdots<t_m\\ t_0,\ldots,t_m\in I}}
 \left(\sum\limits_{j=1}^m|g(t_j)-g(t_{j-1})|^2\right)^{\frac{1}{2}} .
\end{equation}
Fix $\mathbf{x}\in\R^n$. If the integral defining $A_tf(\mathbf{x})$ in~\eqref{eq:av} converges absolutely for every $t>0$, we define the short $2$-variation by
\begin{equation}\label{eq:short}
 S_2^\mu f(\mathbf{x})\deq
 \left(\sum\limits_{k\in\ZZ}
 \big(V_{[2^k,2^{k+1}]}^2(A_{\cdot}f(\mathbf{x}))\big)^2\right)^{\frac{1}{2}} .
\end{equation}

\needspace{8\baselineskip}
\begin{thm}\label{thm:logconcave}
Let $1<p<\infty$ and $n\in\NN$. If a log-concave probability measure $\mu$ on $\R^n$ satisfies
\[
 \int\limits_{\R^n}\mathbf{y}\dd\mu(\mathbf{y})=\mathbf{0},
\]
then for every $f\in L^p(\R^n)$,
\begin{align}
 \|M_\mu f\|_{L^p(\R^n)}&\le C_p\|f\|_{L^p(\R^n)},\label{main:max}\\
 \|S_2^\mu f\|_{L^p(\R^n)}&\le C_p\|f\|_{L^p(\R^n)} .\label{main:short}
\end{align}
The constant $C_p$ depends only on $p$. For $1<p\le2$, one may take $C_p=\exp\big(\frac{C}{p-1}\big)$ with an absolute constant $C$.
\end{thm}

\begin{lem}\label{lem:pre}
Let $1\le p<\infty$, let $f\in L^p(\R^n)$, and let $\mu$ be a log-concave probability measure with $\int\limits_{\R^n}\mathbf{y}\dd\mu(\mathbf{y})=\mathbf{0}$. For almost every $\mathbf{x}\in\R^n$, the integral defining $A_tf(\mathbf{x})$ converges absolutely for every $t>0$ and depends continuously on $t$.
If $f=\widetilde f$ almost everywhere, then $M_\mu f=M_\mu\widetilde f$ and $S_2^\mu f=S_2^\mu\widetilde f$ almost everywhere.
Let $T_\mu$ denote either $M_\mu$ or $S_2^\mu$. If, for all isotropic log-concave probability measures $\nu$ in all dimensions, $T_\nu$ satisfies a strong type $(p,p)$ estimate with constant $C\ge1$, or if all $T_\nu$ satisfy a weak type $(p,p)$ estimate with constant $C$, then $T_\mu$ satisfies the same estimate.
\end{lem}
\begin{proof}
Let $\mathbf{X}$ have law $\mu$ and let $F$ be the smallest affine subspace containing $\supp\mu$. Since $\E \mathbf{X}=\mathbf{0}\in F$, the space $F$ is linear.
Put $d\deq\dim F$. If $d=0$, then $\mu=\delta_{\mathbf{0}}$, $A_tf=f$, $M_\mu f=|f|$, and $S_2^\mu f=0$. Assume that $d\ge1$ and identify $F$ isometrically with $\R^d$.
By~\cite[p.~50, Theorem~2.7, and p.~68, Theorem~5.1]{SW}, $\mathbf{X}$ has a log-concave density $b_{\mathbf{X}}$ on $F$ satisfying $b_{\mathbf{X}}(\mathbf{y})\le C_{\mathbf{X}}e^{-c_{\mathbf{X}}|\mathbf{y}|}$. In particular, $\E|\mathbf{X}|^2<\infty$. For $\mathbf{v}\in F$,
\[
 \langle\Cov_F(\mathbf{X})\mathbf{v},\mathbf{v}\rangle=0
 \ \Longrightarrow\ \supp\mu\subset \mathbf{v}^\perp
 \ \Longrightarrow\ F\subset \mathbf{v}^\perp
 \ \Longrightarrow\ \mathbf{v}=\mathbf{0} .
\]
Thus the covariance operator of $\mathbf{X}$ on $F$ is positive definite. Set $D\deq\Cov_F(\mathbf{X})^{-\frac{1}{2}}$ and $\nu\deq D_\#\mu$. Then $\E(D\mathbf{X})=\mathbf{0}$ and $\Cov_F(D\mathbf{X})=D\Cov_F(\mathbf{X})D^*=I_d$. By~\cite[p.~57, Proposition~3.1]{SW} and a change of variables, $\nu$ has the bounded log-concave density $b_0(\mathbf{y})\deq\frac{b_{\mathbf{X}}(D^{-1}\mathbf{y})}{|\det D|}$. Put
\[
 b(\mathbf{y})\deq\begin{cases}
 \limsup\limits_{\operatorname{int}(\supp\nu)\ni \mathbf{z}\to \mathbf{y}}b_0(\mathbf{z}),&\mathbf{y}\in \supp\nu,\\
 0,&\mathbf{y}\notin \supp\nu .
 \end{cases}
\]
By the continuity of a convex function on the interior of its domain~\cite[p.~82, Theorem~10.1]{Rockafellar}, $-\log b_0$ is continuous on $\operatorname{int}(\supp\nu)$. Each ray from an interior point of $\supp\nu$ meets $\partial(\supp\nu)$ at most once, so integration in polar coordinates gives $|\partial(\supp\nu)|=0$. Thus $b$ is an upper semicontinuous density of $\nu$. Given $\mathbf{x},\mathbf{y}\in\supp\nu$, choose sequences of interior points of $\supp\nu$ such that
\[
\mathbf{x}_j\to \mathbf{x},\quad \mathbf{y}_j\to \mathbf{y},\qquad b_0(\mathbf{x}_j)\to b(\mathbf{x}),\quad b_0(\mathbf{y}_j)\to b(\mathbf{y}).
\]
For $0<\theta<1$ we have
\[
 \begin{aligned}
 b((1-\theta)\mathbf{x}+\theta \mathbf{y})
 &\ge\limsup\limits_{j\to\infty} b_0((1-\theta)\mathbf{x}_j+\theta \mathbf{y}_j)\\
 &\ge b(\mathbf{x})^{1-\theta}b(\mathbf{y})^\theta .
 \end{aligned}
\]
This proves that $b$ is log-concave. By~\cite[p.~2761, Theorem~2(a)]{haKS}, $b(\mathbf{y})\le C_d e^{-c_d|\mathbf{y}|}$, so $b\in L^{p'}(F)$. Fubini's theorem and a change of variables give
\begin{equation}\label{ha:slice}
 \int\limits_{F^\perp}\|f(\mathbf{z}+D^{-1}\,\cdot\,)\|_p^p\dd\mathbf{z}=|\det D|\,\|f\|_p^p.
\end{equation}
Fix $\mathbf{z}\in F^\perp$ such that $f(\mathbf{z}+D^{-1}\,\cdot\,)\in L^p(F)$. For all $\mathbf{u}\in F$ and $t>0$,
\begin{equation}\label{ha:sliceav}
 \begin{aligned}
 A_tf(\mathbf{z}+D^{-1}\mathbf{u})&=\int\limits_{F} f(\mathbf{z}+D^{-1}(\mathbf{u}+t\mathbf{y}))b(\mathbf{y})\dd\mathbf{y},\\
 A_t|f|(\mathbf{z}+D^{-1}\mathbf{u})&\le t^{-\frac{d}{p}}\|f(\mathbf{z}+D^{-1}\,\cdot\,)\|_p\|b\|_{p'} .
 \end{aligned}
\end{equation}
Let $t\to t_0>0$. For $h\in C_c(F)$, a change of variables and dominated convergence give
\[
 \begin{aligned}
 &\|f(\mathbf{z}+D^{-1}(\mathbf{u}+t\,\cdot))-f(\mathbf{z}+D^{-1}(\mathbf{u}+t_0\,\cdot))\|_p\\
 &\quad\le (t^{-\frac{d}{p}}+t_0^{-\frac{d}{p}})\|f(\mathbf{z}+D^{-1}\,\cdot\,)-h\|_p
 +\|h(\mathbf{u}+t\,\cdot)-h(\mathbf{u}+t_0\,\cdot)\|_p,\\
 &\|h(\mathbf{u}+t\,\cdot)-h(\mathbf{u}+t_0\,\cdot)\|_p\longrightarrow0 .
 \end{aligned}
\]
By the density of $C_c^\infty(F)$, \eqref{ha:sliceav}, and H\"older's inequality, $A_tf(\mathbf{z}+D^{-1}\mathbf{u})\to A_{t_0}f(\mathbf{z}+D^{-1}\mathbf{u})$.
If $f=\widetilde f$ almost everywhere, then \eqref{ha:slice} and~\eqref{ha:sliceav} give $A_t|f-\widetilde f|(\mathbf{z}+D^{-1}\mathbf{u})=0$ for almost every $\mathbf{z}\in F^\perp$ and all $\mathbf{u}\in F$ and $t>0$.
By continuity and~\eqref{eq:v2}, for almost every $\mathbf{x}$ and every $k\in\ZZ$,
\[
 \begin{aligned}
 M_\mu f(\mathbf{x})&=\sup\limits_{t\in\mathbb Q\cap(0,\infty)}A_t|f|(\mathbf{x}),\\
 V_{[2^k,2^{k+1}]}^2(A_\cdot f(\mathbf{x}))
 &=V_{[2^k,2^{k+1})\cap\mathbb Q}^2(A_\cdot f(\mathbf{x})) .
 \end{aligned}
\]
For each $t\in\mathbb Q\cap(0,\infty)$, setting $A_tf$ equal to zero where $A_t|f|=\infty$ gives a Borel function. Since there are only countably many finite strictly increasing sequences in $\mathbb Q\cap(0,\infty)$, it follows from~\eqref{eq:short} that $T_\mu f$ has a Borel representative and that $T_\mu f=T_\mu\widetilde f$ almost everywhere.

By \eqref{ha:sliceav}, for almost every $\mathbf{z}\in F^\perp$ and all $\mathbf{u}\in F$,
\[
 T_\mu f(\mathbf{z}+D^{-1}\mathbf{u})=T_\nu \big(f(\mathbf{z}+D^{-1}\,\cdot\,)\big)(\mathbf{u}).
\]
For every Borel function $\Psi:[0,+\infty]\to[0,+\infty]$,
\[
 \int\limits_{\R^n}\Psi(T_\mu f)\dd\mathbf{x}
 =\frac{1}{|\det D|}\int\limits_{F^\perp}\int\limits_{F} \Psi(T_\nu \big(f(\mathbf{z}+D^{-1}\,\cdot\,)\big)(\mathbf{u}))\dd\mathbf{u}\dd\mathbf{z} .
\]
Following the convention of~\cite[Ch.~I, p.~20, (17) and (18)]{Stein}, for a given $\lambda>0$ we take $\Psi(s)=s^p$ and $\Psi(s)=\ind_{\{s>\lambda\}}$ in turn. Applying the corresponding strong or weak type estimate to $T_\nu \big(f(\mathbf{z}+D^{-1}\,\cdot\,)\big)$ and using~\eqref{ha:slice}, we obtain, respectively,
\[
 \|T_\mu f\|_p^p\le C^p\|f\|_p^p,\qquad
 \lambda^p|\{\mathbf{x}:T_\mu f(\mathbf{x})>\lambda\}|\le C^p\|f\|_p^p .
\]
\end{proof}

\begin{rem}\label{rem:prior}
If $\mu$ in Theorem~\ref{thm:logconcave} has a density $b$, then by Lemma~\ref{lem:pre} and the linear invariance of the maximal operator norm~\cite[pp.~75--76]{DGM}, we may assume that $\int\limits_{\R^n}\mathbf{y}\mathbf{y}^*b(\mathbf{y})\dd\mathbf{y}=I_n$.
Taking $j=0,1$ in the Fourier estimates of~\cite[pp.~88--89, Lemma~5.11 and Remarks~5.12]{DGM}, we see that $b(-\,\cdot\,)$ satisfies (6.1.H) on p.~94 of that paper. For the centering hypothesis in Fradelizi's theorem, see Remarks~5.12 of that paper. By~\cite[p.~94, Proposition~6.3]{DGM} we obtain~\eqref{main:max} for $\frac{3}{2}<p\le2$, and Marcinkiewicz interpolation~\cite[Appendix~B.1, theorem on p.~272]{Stein} between the $L^2$ and $L^\infty$ estimates then gives the result for $p>2$.

For radial log-concave probability densities, Ciccone and Wr\'obel~\cite[p.~2, Theorem~1.1, (1.5)]{CW26} proved that for each $1<p<\infty$, the norm $\|M_\mu\|_{L^p\to L^p}$ converges as $n\to\infty$, uniformly over the densities, to a limit depending only on $p$. By~\cite[p.~1, (1.1) and the definition at the bottom of the page]{CW26}, $K^*f\deq\sup\limits_{t>0}|A_tf|$ satisfies $K^*f\le M_\mu f=K^*|f|$, so the two operators have the same $L^p$ norm.
\end{rem}

\begin{prop}\label{rem:one}
Let $\mu$ be as in Lemma~\ref{lem:pre}. The weak type $(1,1)$ constant of $M_\mu$ is at most a constant $B_n$ depending only on $n$.
$M_\mu$ is bounded on $L^1(\R^n)$ if and only if $\mu=\delta_{\mathbf{0}}$.
\end{prop}
\begin{proof}
We use the notation of~\eqref{ha:slice} and~\eqref{ha:sliceav}. If $d=0$, then $M_\mu f=|f|$. Suppose that $d>0$ and let $\mathcal M_d$ be the centered maximal operator over Euclidean balls. For $g\in L^1(F)$, $\mathbf{u}\in F$, and $t>0$, the bound $b(\mathbf{y})\le C_d e^{-c_d|\mathbf{y}|}$ and Tonelli's theorem give
\[
 \int\limits_{F} |g(\mathbf{u}+t\mathbf{y})|b(\mathbf{y})\dd\mathbf{y}
 \le C_d\int\limits_{0}^{\infty} c_de^{-c_dr}
       \int\limits_{\{\mathbf{y}\in F:\,|\mathbf{y}|<r\}}|g(\mathbf{u}+t\mathbf{y})|\dd\mathbf{y}\dd r
 \le C'_d \mathcal M_dg(\mathbf{u}) .
\]
By \eqref{ha:slice}, \eqref{ha:sliceav}, and the Hardy--Littlewood maximal theorem~\cite[Ch.~I, p.~4, (2), and p.~5, Theorem~1(b)]{Stein}, we may take
\[
 B_n\deq\max\limits\left\{1,\max\limits_{1\le d\le n} C'_d\|\mathcal M_d\|_{L^1(\R^d)\to L^{1,\infty}(\R^d)}\right\}.
\]
Since $d>0$, we have $\mu(\{\mathbf{0}\})=0$. Take $f\deq\ind_{\{|\mathbf{x}|<1\}}$. By dominated convergence, $A_tf(\mathbf{x})\to0$ as $t\to\infty$. If $M_\mu f\in L^1$, then $0\le A_tf\le M_\mu f$, so another application of dominated convergence and translation invariance give
\[
 0=\lim\limits_{t\to\infty}\int\limits_{\R^n} A_tf\dd\mathbf{x}
 =\lim\limits_{t\to\infty}\int\limits_{\R^n}\int\limits_{\R^n}f(\mathbf{x}+t\mathbf{y})\dd\mathbf{x}\dd\mu(\mathbf{y})=\|f\|_1>0 ,
\]
a contradiction.
\end{proof}

By Lemma~\ref{lem:pre}, we may assume that the law $\mu$ of $\mathbf{X}$ is isotropic and log-concave. Fix $1<p<\infty$ and a nonempty finite set $\mathcal J\subset\ZZ$. Put
\begin{equation}\label{ha:exponents}
\begin{aligned}
 s&\deq\min\limits\{p,p'\},\qquad q\deq2s',\qquad \alpha\deq s-1,\\
 M_{\mathcal J}f&\deq\sup\limits_{k\in\mathcal J,\,1\le t\le2} A_{2^kt}|f|,\qquad
 B\deq\|M_{\mathcal J}\|_{L^s(\R^n)\to L^s(\R^n)}.
\end{aligned}
\end{equation}
The inequality $\|M_\mu f\|_\infty\le\|f\|_\infty$, Proposition~\ref{rem:one}, and the Marcinkiewicz interpolation theorem~\cite[Ch.~I, p.~21, Theorem~5]{Stein} imply that $B<\infty$.
For $r>0$, Jensen's inequality and translation invariance give $\|A_rf\|_s\le\|f\|_s$. Fix $0\ne f\in L^s(\R^n)$. By continuity of translations and dominated convergence, as $a\to\infty$,
\[
 \begin{aligned}
 \|A_{\frac{r}{a}}f-f\|_s
 &\le \int\limits_{\R^n}\|f(\cdot+\frac{r}{a}\mathbf{y})-f\|_s\dd\mu(\mathbf{y})
 \longrightarrow0,\\
 \frac{\|A_r(f(\frac{\cdot}{a}))\|_s}{\|f(\frac{\cdot}{a})\|_s}
 &=\frac{\|A_{\frac{r}{a}}f\|_s}{\|f\|_s}\longrightarrow1.
 \end{aligned}
\]
Thus $\|A_r\|_{L^s(\R^n)\to L^s(\R^n)}=1$, whence $B\ge1$.
Set
\begin{equation}\label{ha:interp-exp}
 u\deq\begin{cases}q',&1<p\le2,\\ q,&2<p<\infty.\end{cases}
\end{equation}
It follows from \eqref{ha:exponents} and~\eqref{ha:interp-exp} that $(\frac{q}{2})'=s$ and $\frac{1}{p}=\frac{\alpha}{2}+\frac{1-\alpha}{u}$.
We equip the circle group $\mathbb T$ of period $2\pi$ with the measure $\dd\sigma(\theta)\deq\frac{\mathrm d\theta}{2\pi}$. For a Hilbert space $E$ and $1\le r<\infty$, we write $L^r(E)\deq L^r(\R^n,E)$, with strong measurability understood.

With the Fourier transform convention of~\eqref{pre:fourier}, define
\[
 \Lambda\deq(-\Delta)^{\frac{1}{2}},\qquad \widehat{\Lambda f}(\mathbf{\bm{\xi}})=|\mathbf{\bm{\xi}}|\widehat f(\mathbf{\bm{\xi}}),\qquad \mathcal R\deq\nabla\Lambda^{-1}.
\]
Let $v>0$ and $\mathbf{G}\sim\gamma_n$. With $P_a^G$ as in Lemma~\ref{br:transport}, write
\begin{equation}\label{ha2:heat}
\begin{aligned}
 H_v f(\mathbf{x})&\deq P_{2v}^G f(\mathbf{x})=\E f(\mathbf{x}+\sqrt{2v}\,\mathbf{G}),&
 H_*f&\deq\sup\limits_{v>0}H_v|f|,\\
 Q_v&\deq\sqrt v\,\Lambda H_{\frac{v}{4}},&
 W_v&\deq\int\limits_{\frac{1}{4}}^{\frac{5}{4}}\sqrt v\,\Lambda H_{av}\dd a .
\end{aligned}
\end{equation}

\begin{lem}\label{ha:reproduction}
With the notation of~\eqref{ha2:heat}, for $R>0$, $k\in\ZZ$, and each $f\in L^p(\R^n)$ we have
\begin{align}
 \|(W_{4^kR^{-2}} f)_{k\in\ZZ}\|_{L^p(\ell^2)}&\le Cs'\|f\|_p,\label{ha:win}\\
 \sum\limits_{j\in\ZZ} Q_{4^k3^{-j}}W_{4^k3^{-j}}f&= f\qquad\text{in }L^p.\label{ha:sum}
\end{align}
\end{lem}
\begin{proof}
By~\cite[p.~819, Corollary~3.4.4, (3.4.13)]{Ban}, for $1<r<\infty$ and real-valued $h\in C_c^\infty(\R^n)$,
\begin{equation}\label{ha:Rreal}
 \|\mathcal R h\|_{L^r(\R^n,\R^n)}\le 2(\max\limits\{r,r'\}-1)\|h\|_r .
\end{equation}
For $1\le j\le n$ and $\mathbf{\bm{\xi}}\ne\mathbf{0}$, take $\mathbf{\bm{\eta}}=-\frac{\mathbf{\bm{\xi}}}{2\pi}$ in~\cite[p.~812, (3.2.1) and the preceding multiplier formula]{Ban}. Denote the Riesz transform defined by that multiplier by $R_j$. See also~\cite[Ch.~II, p.~46, \S5.2, and Ch.~III, pp.~57--58, (5) and (8)]{Stein}. By \eqref{pre:fourier},
\[
 e^{2\pi\mathrm i\langle \mathbf{x},\mathbf{\bm{\eta}}\rangle}=e^{-\mathrm i\langle \mathbf{x},\mathbf{\bm{\xi}}\rangle},\qquad
 \frac{\mathrm i\eta_j}{|\mathbf{\bm{\eta}}|}=-\frac{\mathrm i\xi_j}{|\mathbf{\bm{\xi}}|}.
\]
Thus
\[
 \widehat{\mathcal R_j h}(\mathbf{\bm{\xi}})=-\widehat{R_j h}(\mathbf{\bm{\xi}})=\frac{\mathrm i\xi_j}{|\mathbf{\bm{\xi}}|}\widehat h(\mathbf{\bm{\xi}}).
\]
Hence $\mathcal R_j=-R_j$, so their norms agree. By \eqref{ha:Rreal} and density, we obtain, for $1<r<\infty$ and $h\in L^r(\R^n)$,
\[
 \|\mathcal R h\|_r\le\|\mathcal R(\operatorname{Re} h)\|_r+
 \|\mathcal R(\operatorname{Im} h)\|_r
 \le4(\max\limits\{r,r'\}-1)\|h\|_r .
\]
For a dimension-free estimate for the vector of Riesz transforms, see also~\cite[\S2, theorem on p.~71]{Stein83}.
For $v>0$, let $h_v(\mathbf{x})\deq(4\pi v)^{-\frac{n}{2}}e^{-\frac{|\mathbf{x}|^2}{4v}}$. Since $\Lambda=\mathcal R^*\nabla$, Young's inequality gives, for $\frac{1}{4}\le a\le\frac{5}{4}$,
\[
 \begin{aligned}
 \|\sqrt v\,\Lambda H_{av} f\|_p
 &\le C_p\sqrt v\,\|\nabla h_{av}\|_1\|f\|_p
 =C_p a^{-\frac{1}{2}}\|\nabla h_1\|_1\|f\|_p .
 \end{aligned}
\]
Thus $Q_v$ and $W_v$ in~\eqref{ha2:heat} are bounded on $L^p$.
For $a\ge0$, put
\[
w(a)\deq\frac{2}{\sqrt\pi}\left(\left(a-\frac{1}{4}\right)_+^{\frac{1}{2}}-\left(a-\frac{5}{4}\right)_+^{\frac{1}{2}}\right).
\]
Since $\int\limits_{0}^{\infty}a^{\frac{1}{2}}e^{-a}\dd a=\frac{\sqrt\pi}{2}$, for $\mathbf{\bm{\xi}}\ne\mathbf{0}$ the multiplier of $W_v$ is
\[
 \begin{aligned}
 &\int\limits_{\frac{1}{4}}^{\frac{5}{4}}\sqrt{v|\mathbf{\bm{\xi}}|^2}\,e^{-av|\mathbf{\bm{\xi}}|^2}\dd a
 \\&\quad=\frac{e^{-\frac{v|\mathbf{\bm{\xi}}|^2}{4}}-e^{-\frac{5v|\mathbf{\bm{\xi}}|^2}{4}}}{\sqrt{v|\mathbf{\bm{\xi}}|^2}}
 \\&\quad=|\mathbf{\bm{\xi}}|^2\int\limits_{0}^{\infty} w\left(\frac{t}{v}\right)e^{-t|\mathbf{\bm{\xi}}|^2}\dd t .
 \end{aligned}
\]
Fix $t>0$. Since $4^{k+1}R^{-2}=4\cdot4^kR^{-2}$, we have
\[
 \#\{k\in\ZZ:\frac{4^kR^{-2}}{4}\le t\le2\cdot4^kR^{-2}\}\le2 .
\]
The function $w$ is bounded, with $w(a)=0$ for $a\le\frac{1}{4}$ and $0\le w(a)\le\frac{C}{\sqrt a}$ for $a\ge2$. Hence
\[\begin{aligned}
 \sum\limits_{k\in\ZZ}\left|w\left(\frac{t}{4^kR^{-2}}\right)\right|
 &\le2\|w\|_\infty+C\sum\limits_{k:\,2\cdot4^kR^{-2}<t}\sqrt{\frac{4^kR^{-2}}{t}}\\ &\le 2\|w\|_\infty+\frac{C}{\sqrt2}\sum\limits_{j=0}^\infty 2^{-j}\le C .
\end{aligned}\]
First suppose that $n\ge2$. For real-valued $a\in L^\infty(0,\infty)$, take the matrix $a(t)I_n$ in~\cite[dimension convention on p.~829, (3.9.7) on p.~830, and (3.11.2) on p.~840]{Ban}. Since $4\pi^2|\mathbf{\bm{\eta}}|^2=|\mathbf{\bm{\xi}}|^2>0$ and $s'=\max\limits\{p,p'\}$, the resulting operator $T_a$ satisfies, for real-valued $f\in C_c^\infty(\R^n)$,
\[
 \begin{gathered}
 \widehat{T_af}(\mathbf{\bm{\xi}})=|\mathbf{\bm{\xi}}|^2\widehat f(\mathbf{\bm{\xi}})\int\limits_0^\infty a(t)e^{-t|\mathbf{\bm{\xi}}|^2}\dd t,\\
 \|T_af\|_p\le C(s'-1)\|a\|_\infty\|f\|_p .
 \end{gathered}
\]
We deduce the one-dimensional estimate from the two-dimensional one. Put
\[
 m(\lambda)\deq\lambda\int\limits_0^\infty a(t)e^{-t\lambda}\dd t\quad(\lambda>0),\qquad m(0)\deq0 .
\]
Then $|m|\le\|a\|_\infty$, and $m$ is continuous on $(0,\infty)$. We use the Fourier transform convention of~\eqref{pre:fourier}. For $j=1,2$, following~\cite[p.~40, the definition preceding (2.9) and (2.9)]{DGM}, we define the Fourier multiplier operator $T_a^{(j)}:L^2(\R^j)\to L^2(\R^j)$ by setting, for $g\in L^2(\R^j)$,
\[
 \widehat{T_a^{(j)}g}(\mathbf{\bm{\xi}})\deq m(|\mathbf{\bm{\xi}}|^2)\widehat g(\mathbf{\bm{\xi}})
 \qquad\text{for a.e. }\mathbf{\bm{\xi}}\in\R^j.
\]
By Plancherel's theorem, $\|T_a^{(j)}g\|_{L^2(\R^j)}\le\|a\|_\infty\|g\|_{L^2(\R^j)}$.
Take real-valued $f,h\in C_c^\infty(\R)$ with $h\ne0$. For $L>0$, since $f\otimes h(\frac{\cdot}{L})\in C_c^\infty(\R^2)$,
the change of variables $y=Lu$, the bound for $T_a$ in dimension $n=2$, and Fubini's theorem give
\[
 \begin{aligned}
 \big\|(T_a^{(2)}\big(f\otimes h(\frac{\cdot}{L})\big))(\cdot,L\,\cdot)\big\|_{L^p(\R^2)}
 &=L^{-\frac{1}{p}}\|T_a^{(2)}\big(f\otimes h(\frac{\cdot}{L})\big)\|_{L^p(\R^2)}\\
 &\le C(s'-1)\|a\|_\infty L^{-\frac{1}{p}}\|f\otimes h(\frac{\cdot}{L})\|_{L^p(\R^2)}\\
 &=C(s'-1)\|a\|_\infty\|f\|_{L^p(\R)}\|h\|_{L^p(\R)} .
 \end{aligned}
\]
On the other hand,
\[
 \widehat{(T_a^{(2)}\big(f\otimes h(\frac{\cdot}{L})\big))(\cdot,L\,\cdot)}(\xi,\eta)=m\Big(\xi^2+\frac{\eta^2}{L^2}\Big)\widehat f(\xi)\widehat h(\eta) .
\]
As $L\to\infty$, the right-hand side tends to $m(\xi^2)\widehat f(\xi)\widehat h(\eta)$ for $\xi\ne0$. By dominated convergence and Plancherel's theorem, $(T_a^{(2)}\big(f\otimes h(\frac{\cdot}{L})\big))(\cdot,L\,\cdot)\to(T_a^{(1)}f)\otimes h$ in $L^2(\R^2)$. Passing to an almost everywhere convergent subsequence, applying Fatou's lemma, and dividing by $\|h\|_p>0$ give the one-dimensional bound.
For any nonempty finite set $\mathcal K\subset\ZZ$ and signs $\epsilon_k\in\{-1,1\}$, take
\[
 a(t)\deq\sum\limits_{k\in\mathcal K}\epsilon_k w\left(\frac{t}{4^kR^{-2}}\right),\qquad
 \|a\|_\infty\le C,\qquad
 T_a f=\sum\limits_{k\in\mathcal K}\epsilon_k W_{4^kR^{-2}}f\quad\text{in }L^2.
\]
Estimating the real and imaginary parts of $f$ separately and using density, we obtain
\begin{equation}\label{ha:sign}
 \left\|\sum\limits_{k\in\mathcal K}\epsilon_k W_{4^kR^{-2}}f\right\|_p\le Cs'\|f\|_p .
\end{equation}
Let $(\epsilon_k)_{k\in\mathcal K}$ be independent symmetric random signs. By Khintchine's inequality~\cite[p.~26, (1.22.K)]{DGM}, Minkowski's integral inequality, and~\eqref{ha:sign},
\[
 \|(W_{4^kR^{-2}}f)_{k\in\mathcal K}\|_{L^p(\ell^2)}
 \le C\E\Big\|\sum\limits_{k\in\mathcal K}\epsilon_k W_{4^kR^{-2}}f\Big\|_p
 \le Cs'\|f\|_p .
\]
Letting $\mathcal K\uparrow\ZZ$ and applying monotone convergence yields~\eqref{ha:win}.

On $L^2$, the identities $H_s H_t=H_{s+t}$ and $\partial_t H_t=-\Lambda^2 H_t$ give
\begin{equation}\label{ha:heatdiff}
 Q_vW_v=\int\limits_{\frac{1}{4}}^{\frac{5}{4}}v\Lambda^2H_{\left(a+\frac{1}{4}\right)v}\dd a=H_{\frac{v}{2}}-H_{\frac{3v}{2}}.
\end{equation}
By boundedness on $L^p$ and density of $L^2\cap L^p$, \eqref{ha:heatdiff} holds on $L^p$ as well. For $l,m\in\NN$, telescoping gives
\begin{equation}\label{ha:telescoping}
 \sum\limits_{j=-l}^{m} Q_{4^k3^{-j}}W_{4^k3^{-j}}f
 = H_{\frac{4^k3^{-m}}{2}}f-H_{\frac{4^k3^{l+1}}{2}}f.
\end{equation}
By~\cite[p.~242, Theorem~8.14(a)]{Folland}, $\lim\limits_{t\downarrow0}\|H_tf-f\|_p=0$. For $h\in L^1\cap L^p$, Young's inequality gives
\[
 \begin{aligned}
 \|H_tf\|_p&\le\|f-h\|_p+C_{n,p}t^{-\frac{n}{2p'}}\|h\|_1,\\
 \limsup\limits_{t\to\infty}\|H_tf\|_p&\le
 \inf\limits_{h\in L^1\cap L^p}\|f-h\|_p=0 .
 \end{aligned}
\]
Letting $l,m\to\infty$ in~\eqref{ha:telescoping} proves~\eqref{ha:sum}.
\end{proof}

Fix $R>0$ and retain the notation of~\eqref{ha:exponents} and Lemma~\ref{ha:reproduction}.
Following~\cite[pp.~1472--1473]{BourgainL2}, \cite[p.~272, \S4]{Carbery}, and~\cite[p.~118, Remark~6.17]{DGM}, for $\mathbf{F}=(f_k)_{k\in\mathcal J}$, $k\in\mathcal J$, and $\theta\in\mathbb T$, we define
\begin{equation}\label{ha:U}
 t(\theta)\deq\frac{3+\cos\theta}{2},\qquad
 U_k(\theta)\deq(A_{2^kt(\theta)}-H_{4^k})Q_{4^kR^{-2}},\qquad
 \mathcal U \mathbf{F}\deq(U_k(\theta)f_k)_{k\in\mathcal J} .
\end{equation}
Suppress the index set $\mathcal J$ in $\ell^2(\mathcal J)$ and $\ell^2(\mathcal J,L^2(\mathbb T,\sigma))$.

\begin{lem}\label{ha:two}
Let $u\in\{q,q'\}$ and $m\in\NN$. For $\mathbf{F}\in L^u(\ell^2)$ and $\mathbf{F}\in L^2(\ell^2)$, respectively, we have
\begin{align}
 &\|\mathcal U \mathbf{F}\|_{L^u(\ell^2(L^2(\mathbb T,\sigma)))}\notag\\
 &\quad\le Cq^2 B^{\frac{1}{2}}(\max\limits\{1,R\})^{-\frac{1}{2}}e^{C\sqrt{\log(e\max\limits\{1,R\})}}\|\mathbf{F}\|_{L^u(\ell^2)},\label{ha:dual}\\
 &\|\mathcal U \mathbf{F}\|_{L^2(\ell^2(L^2(\mathbb T,\sigma)))}
 +(\max\limits\{1,R\})^{-m}\|\partial_\theta^m\mathcal U \mathbf{F}\|_{L^2(\ell^2(L^2(\mathbb T,\sigma)))}\notag\\
 &\quad\le (Cm)^{4m}\min\limits\{R^2,R^{-1}\}\|\mathbf{F}\|_{L^2(\ell^2)} .\label{ha:pl}
\end{align}
\end{lem}
\begin{proof}
\stepnum{1} For any Hilbert space $E$, any $1<r<\infty$, and any $\mathbf{F}\in L^r(E)$, we have
\begin{equation}\label{ha:dualnorm}
 \|\mathbf{F}\|_{L^r(E)}=\sup\limits_{\|\mathbf{G}\|_{L^{r'}(E)}\le1}\left|\int\limits_{\R^n}\langle \mathbf{F}(\mathbf{x}),\mathbf{G}(\mathbf{x})\rangle_E\dd\mathbf{x}\right|.
\end{equation}
If $\|\mathbf{F}\|_{L^r(E)}>0$, set
$
 \mathbf{G}(\mathbf{x})\deq\frac{\|\mathbf{F}(\mathbf{x})\|_E^{r-2}\mathbf{F}(\mathbf{x})}
 {\|\mathbf{F}\|_{L^r(E)}^{r-1}},
$
where $\mathbf{F}(\mathbf{x})\ne\mathbf{0}$, and set it equal to zero elsewhere. Then
\[
 \|\mathbf{G}\|_{L^{r'}(E)}=1,\qquad
 \int\limits_{\R^n}\langle\mathbf{F},\mathbf{G}\rangle_E\dd\mathbf{x}
 =\frac{\|\mathbf{F}\|_{L^r(E)}^r}{\|\mathbf{F}\|_{L^r(E)}^{r-1}}.
\]
Together with H\"older's inequality, this proves~\eqref{ha:dualnorm}.
Since $q'\le2$, we have $\max\limits\{q',q\}=q$.
Let $\mathcal I$ be a finite index set and let $f_i\in L^{q'}(\R^n)$ for $i\in\mathcal I$.
Take vectors $\mathbf{v}_i\in\mathbb C^n$ and independent symmetric random signs $\epsilon_i$, $i\in\mathcal I$. By Khintchine's inequality~\cite[p.~26, (1.22.K)]{DGM} and Minkowski's integral inequality,
\begin{equation}\label{ha:vecsign}
 \left(\sum\limits_{i\in\mathcal I}|\mathbf{v}_i|^2\right)^{\frac{1}{2}}
 \le C\left(\sum\limits_{j=1}^n\left(\E\left|\sum\limits_{i\in\mathcal I}\epsilon_i(\mathbf{v}_i)_j\right|\right)^2\right)^{\frac{1}{2}}
 \le C\E\left|\sum\limits_{i\in\mathcal I}\epsilon_i \mathbf{v}_i\right|.
\end{equation}
Taking $\mathbf{v}_i=\mathcal R f_i(\mathbf{x})$ and using \eqref{ha:vecsign}, \eqref{ha:Rreal} and its extension to complex-valued functions, Minkowski's integral inequality, and $q'\le2$, we get
\begin{align*}
 \|(\mathcal R f_i)_{i\in\mathcal I}\|_{L^{q'}(\ell^2(\mathcal I,\mathbb C^n))}
 &\le C\E\|\mathcal R\sum\limits_{i\in\mathcal I}\epsilon_i f_i\|_{q'}
 \le Cq\E\|\sum\limits_{i\in\mathcal I}\epsilon_i f_i\|_{q'}\\
 &\le Cq\left\|\left(\E|\sum\limits_{i\in\mathcal I}\epsilon_i f_i|^2\right)^{\frac{1}{2}}\right\|_{q'}
 =Cq\|(f_i)_{i\in\mathcal I}\|_{L^{q'}(\ell^2(\mathcal I))} .
\end{align*}
By \eqref{ha:dualnorm}, for $\mathbf{h}_i\in L^q(\R^n,\mathbb C^n)$, $i\in\mathcal I$, this gives
\begin{equation}\label{ha:riesz}
 \|(\mathcal R^*\mathbf{h}_i)_{i\in\mathcal I}\|_{L^q(\ell^2(\mathcal I))}
 \le Cq\|(\mathbf{h}_i)_{i\in\mathcal I}\|_{L^q(\ell^2(\mathcal I,\mathbb C^n))}.
\end{equation}

\stepnum{2} We first consider $u=q'$. In this step $\sigma$ may be any Borel probability measure on $\mathbb T$.
Since $G_{2v}=H_v$ in the notation of~\cite[p.~23, (1.19) and (1.20.G$^*$)]{DGM}, for every $1<r<\infty$ we have
\begin{equation}\label{ha:heatmax}
 \|H_*f\|_{L^r(\R^n)}
 =\left\|\sup\limits_{v>0} H_v|f|\right\|_{L^r(\R^n)}
 \le r'\|f\|_{L^r(\R^n)} .
\end{equation}
By \eqref{ha:U}, \eqref{ha:heatmax}, Proposition~\ref{rem:one}, and the Marcinkiewicz interpolation theorem~\cite[Ch.~I, p.~21, Theorem~5]{Stein},
\[
 \begin{aligned}
 \|\mathcal U\mathbf{F}\|_{L^{q'}(\ell^2(L^2(\mathbb T,\sigma)))}
 &\le\sum\limits_{k\in\mathcal J}
 \|M_\mu(Q_{4^kR^{-2}}f_k)+H_*(Q_{4^kR^{-2}}f_k)\|_{q'}\\
 &\le C_{n,q}\sum\limits_{k\in\mathcal J}\|Q_{4^kR^{-2}}f_k\|_{q'}
 \le C_{n,q,\mathcal J}\|\mathbf{F}\|_{L^{q'}(\ell^2)} .
 \end{aligned}
\]
Let $\mathcal D\deq\Span\{\ind_D(\theta)\psi(\mathbf{x}):D\subset\mathbb T\text{ Borel},\ \psi\in\mathcal S(\R^n)\}$. As in~\cite[Ch.~II, pp.~45--46, \S\S5.1--5.2]{Stein}, choose an orthonormal basis of the separable space $L^2(\mathbb T,\sigma)$. By Parseval's identity and dominated convergence, the orthogonal expansion of each component converges in $L^q(\R^n,L^2(\mathbb T,\sigma))$. In each finite sum we approximate the basis vectors in $L^2(\mathbb T,\sigma)$ by simple functions and the coefficients in $L^q(\R^n)$ by Schwartz functions. Since $\mathcal J$ is finite, it follows that
\[
 \overline{\mathcal D^{\mathcal J}}^{\,L^q(\ell^2(L^2(\mathbb T,\sigma)))}
 =L^q(\ell^2(L^2(\mathbb T,\sigma))).
\]
For $\mathbf{h}=(h_k)_{k\in\mathcal J}\in\mathcal D^{\mathcal J}$, Fubini's theorem and $Q_{4^kR^{-2}}^*=Q_{4^kR^{-2}}$ give
\begin{equation}\label{ha:adjoint}
 \begin{aligned}
 (\mathcal U^*\mathbf{h})_k
 &=\int\limits_{\mathbb T}Q_{4^kR^{-2}}
 (A_{2^kt(\theta)}^*-H_{4^k})h_k(\theta)\dd\sigma(\theta),\\
 A_r^*\psi(\mathbf{x})&=\E\psi(\mathbf{x}-r\mathbf{X})\quad\text{for }r>0 .
 \end{aligned}
\end{equation}
Let $\mathbf{G},\mathbf{G}_1\sim\gamma_n$ be independent of one another and of $\mathbf{X}$. For $k\in\mathcal J$ and $\theta\in\mathbb T$, we have
\[
 \begin{aligned}
 \E\psi(\mathbf{x}-2^kt(\theta)\mathbf{X})&=A_{2^kt(\theta)}^*\psi(\mathbf{x}),\\
 \E\psi(\mathbf{x}+2^k\sqrt2\,\mathbf{G}_1)&=H_{4^k}\psi(\mathbf{x}).
 \end{aligned}
\]
For $(\mathbf{Z},\tau)\in\{(-\mathbf{X},t(\theta)),(\mathbf{G}_1,\sqrt2)\}$, if $R<1$, take $\mathbf{g}_{\mathbf{Z}}\deq4R\mathbf{G}$. For each real-valued function $\psi\in C^2(\R^n)$ with $\psi,\nabla\psi,D^2\psi$ bounded and for fixed $\mathbf Z$, the function $\mathbf{g}\mapsto(\partial_j\psi)(\mathbf Z+\frac{\mathbf{g}}{4R})$ from $\R^n$ to $\R$ belongs to $W^{1,2}(\gamma_n)$. As in Section~\ref{sec:trace}, we first use~\eqref{pre:approx} to extend the Gaussian integration by parts formula~\cite[p.~107, (2.7.7)]{brBGL} to $W^{1,2}(\gamma_n)$. We then integrate by parts in $\mathbf G$ to obtain
\[
 \begin{aligned}
 \E\langle\mathbf{g}_{\mathbf{Z}},\nabla\psi\left(\mathbf{Z}+\frac{\mathbf{G}}{4R}\right)\rangle
 &=4R\sum\limits_{j=1}^n\E\partial_{G_j}\Big((\partial_j\psi)\left(\mathbf{Z}+\frac{\mathbf{G}}{4R}\right)\Big)
 \\&=\E\Delta\psi\left(\mathbf{Z}+\frac{\mathbf{G}}{4R}\right),\\
 \E[\mathbf{g}_{\mathbf{Z}}\mathbf{g}_{\mathbf{Z}}^*]&=16R^2I_n .
 \end{aligned}
\]
If $R\ge1$, apply Corollary~\ref{tri:scalar} with $\mathbf{Z},4R$ in place of $\mathbf{X},R$. Thus by \eqref{tri:ibp} and~\eqref{tri:minimax}, for every $R>0$ and each $\mathbf{Z}\in\{-\mathbf{X},\mathbf{G}_1\}$ we can choose a square-integrable random vector $\mathbf{g}_{\mathbf{Z}}$ such that for every $\psi$ satisfying these boundedness conditions,
\begin{equation}\label{ha:ibp}
\begin{aligned}
 &\E\Delta \psi\left(\mathbf{Z}+\frac{\mathbf{G}}{4R}\right)=\E\langle \mathbf{g}_{\mathbf{Z}},\nabla \psi\left(\mathbf{Z}+\frac{\mathbf{G}}{4R}\right)\rangle,\\
 &a_R\deq \max\limits_{\mathbf{Z}\in\{-\mathbf{X},\mathbf{G}_1\}}R^{-1}\|\E[\mathbf{g}_{\mathbf{Z}}\mathbf{g}_{\mathbf{Z}}^*]\|_{\mathrm{op}}^{\frac{1}{2}}
 \le C(\max\limits\{1,R\})^{-\frac{1}{2}}e^{C\sqrt{\log(e\max\limits\{1,R\})}}.
\end{aligned}
\end{equation}
Take a standard Gaussian vector $\mathbf{G}_2$ independent of $(\mathbf{g}_{\mathbf{Z}},\mathbf{Z},\mathbf{G})$ and put
\begin{equation}\label{ha:Zkt}
 \mathbf{Z}_{k,\theta}\deq 2^k\tau\left(\mathbf{Z}+\frac{\mathbf{G}}{4R}\right)+\sqrt{2\cdot4^kR^{-2}\left(\frac{1}{4}-\frac{\tau^2}{32}\right)}\,\mathbf{G}_2 .
\end{equation}
By \eqref{ha:Zkt} and $1\le\tau\le2$,
\[
 \begin{aligned}
 \frac{4^k\tau^2}{16R^2}+2\cdot4^kR^{-2}\left(\frac{1}{4}-\frac{\tau^2}{32}\right)&=\frac{4^kR^{-2}}{2},\\
 \E[e^{\mathrm i\langle\mathbf{Z}_{k,\theta},\mathbf{\bm{\xi}}\rangle}\mid\mathbf{Z}]
 &=e^{2^k\mathrm i\tau\langle\mathbf{Z},\mathbf{\bm{\xi}}\rangle-\frac{4^kR^{-2}}{4}|\mathbf{\bm{\xi}}|^2}.
 \end{aligned}
\]
Following~\cite[p.~306, (30)--(33)]{Mueller90} and~\cite[p.~280, (1.21)--(1.24)]{BourgainCube}, for $\mathbf{\bm{\xi}}\ne\mathbf{0}$ we apply~\eqref{ha:ibp} to the real and imaginary parts of $\psi(\mathbf{y})=e^{2^k\mathrm i\tau\langle\mathbf{y},\mathbf{\bm{\xi}}\rangle}$ to obtain
\begin{equation}\label{ha:ibp-exp}
 -4^k\tau^2|\mathbf{\bm{\xi}}|^2\E \psi\left(\mathbf{Z}+\frac{\mathbf{G}}{4R}\right)=2^k\mathrm i\tau\,\mathbf{\bm{\xi}}^*\E[\mathbf{g}_{\mathbf{Z}}\psi\left(\mathbf{Z}+\frac{\mathbf{G}}{4R}\right)].
\end{equation}
Let $f\in\mathcal S(\R^n)$. Using $\frac{\sqrt{4^kR^{-2}}}{2^k\tau}=\frac{1}{R\tau}$, \eqref{ha:ibp-exp}, and the independence of $\mathbf{G}_2$, we get
\begin{align*}
 &\sqrt{4^kR^{-2}}|\mathbf{\bm{\xi}}| e^{-\frac{4^kR^{-2}}{4}|\mathbf{\bm{\xi}}|^2}
 \E e^{2^k\mathrm i\tau\langle\mathbf{Z},\mathbf{\bm{\xi}}\rangle}\widehat f(\mathbf{\bm{\xi}})\\
 &\quad=\sqrt{4^kR^{-2}}|\mathbf{\bm{\xi}}|\,\E[\psi\left(\mathbf{Z}+\frac{\mathbf{G}}{4R}\right)]
 e^{-4^kR^{-2}(\frac{1}{4}-\frac{\tau^2}{32})|\mathbf{\bm{\xi}}|^2}\widehat f(\mathbf{\bm{\xi}})\\
 &\quad=-\frac{\mathrm i\mathbf{\bm{\xi}}^*}{|\mathbf{\bm{\xi}}|}
 \E\left[\frac{\mathbf{g}_{\mathbf{Z}}}{R\tau}
 e^{\mathrm i\langle\mathbf{Z}_{k,\theta},\mathbf{\bm{\xi}}\rangle}\right]\widehat f(\mathbf{\bm{\xi}}).
\end{align*}
By \eqref{pre:fourier} and Plancherel's theorem,
\begin{equation}\label{ha:rieszformula}
 \E (Q_{4^kR^{-2}}f)(\,\cdot\,+2^k\tau\mathbf{Z})
 =\mathcal R^*\E\left[\frac{\mathbf{g}_{\mathbf{Z}}}{R\tau}f(\,\cdot\,+\mathbf{Z}_{k,\theta})\right].
\end{equation}

Write $\mathbf{V}_k^{(1)}$ and $\mathbf{V}_k^{(2)}$ for the following expression with $(\mathbf{Z},\tau)$ equal to $(-\mathbf{X},t(\theta))$ and $(\mathbf{G}_1,\sqrt2)$, respectively,
\[
 \mathbf{V}_k\deq\int\limits_{\mathbb T}\E\left[\frac{\mathbf{g}_{\mathbf{Z}}}{R\tau}h_k(\theta,\,\cdot\,+\mathbf{Z}_{k,\theta})\right]\dd\sigma(\theta).
\]
By the Cauchy--Schwarz inequality, $\tau\ge1$, and~\eqref{ha:ibp},
\begin{equation}\label{ha:Vpoint}
 \begin{aligned}
 |\mathbf{V}_k(\mathbf{x})|^2
 &=\sup\limits_{\mathbf{d}\in\mathbb C^n,\,|\mathbf{d}|=1}
 |\mathbf{d}^*\mathbf{V}_k(\mathbf{x})|^2\\
 &\le\frac{\|\E[\mathbf{g}_{\mathbf{Z}}\mathbf{g}_{\mathbf{Z}}^*]\|_{\mathrm{op}}}{R^2}
 \int\limits_{\mathbb T}\E|h_k(\theta,\mathbf{x}+\mathbf{Z}_{k,\theta})|^2\dd\sigma(\theta)\\
 &\le a_R^2\int\limits_{\mathbb T}\E|h_k(\theta,\mathbf{x}+\mathbf{Z}_{k,\theta})|^2\dd\sigma(\theta).
 \end{aligned}
\end{equation}
Let $\varphi\in L^s(\R^n)$ be nonnegative. By \eqref{ha:Zkt},
\[
 \E\varphi(\mathbf{x}-\mathbf{Z}_{k,\theta})=
 \begin{cases}
 A_{2^kt(\theta)}H_{\frac{4^kR^{-2}}{4}}\varphi(\mathbf{x}),&\mathbf{Z}=-\mathbf{X},\\
 H_{4^k+\frac{4^kR^{-2}}{4}}\varphi(\mathbf{x}),&\mathbf{Z}=\mathbf{G}_1 .
 \end{cases}
\]
Using \eqref{ha:exponents}, \eqref{ha:heatmax}, and~\eqref{ha:Vpoint}, together with $(\frac{q}{2})'=s$, we obtain
\begin{align*}
 &\int\limits_{\R^n}\sum\limits_{k\in\mathcal J}|\mathbf{V}_k|^2\varphi\dd\mathbf{x}\\
 &\quad\le a_R^2\int\limits_{\R^n}\sum\limits_{k\in\mathcal J}
 \int\limits_{\mathbb T}|h_k(\theta,\mathbf{y})|^2
 \E\varphi(\mathbf{y}-\mathbf{Z}_{k,\theta})\dd\sigma(\theta)\dd\mathbf{y}\\
 &\quad\le a_R^2\|\mathbf{h}\|_{L^q(\ell^2(L^2(\mathbb T,\sigma)))}^2
 \|M_{\mathcal J}(H_*\varphi)+H_*\varphi\|_s\\
 &\quad\le 2a_R^2 Bs'\|\varphi\|_s\|\mathbf{h}\|_{L^q(\ell^2(L^2(\mathbb T,\sigma)))}^2 .
\end{align*}
By duality between $L^{\frac{q}{2}}$ and $L^s$ and by~\eqref{ha:riesz},
\[
 \|(\mathcal R^*\mathbf{V}_k)_{k\in\mathcal J}\|_{L^q(\ell^2)}
 \le Cq a_R\sqrt{Bs'}\,\|\mathbf{h}\|_{L^q(\ell^2(L^2(\mathbb T,\sigma)))}.
\]
It follows from \eqref{ha:adjoint} and~\eqref{ha:rieszformula} that
\[
 (\mathcal U^*\mathbf{h})_k
 =\mathcal R^*\big(\mathbf{V}_k^{(1)}-\mathbf{V}_k^{(2)}\big),\qquad
 \|\mathcal U^*\mathbf{h}\|_{L^q(\ell^2)}
 \le Cq a_R\sqrt{Bs'}\|\mathbf{h}\|_{L^q(\ell^2(L^2(\mathbb T,\sigma)))}.
\]
Using~\eqref{ha:ibp} and $s'=\frac{q}{2}$, we extend this estimate by the density argument above, passing to the limit in the vector-valued $L^q$ norm as in~\cite[Ch.~II, pp.~45--46, \S5.1]{Stein}. We obtain
\begin{equation}\label{ha:adjbound}
 \|\mathcal U^* \mathbf{h}\|_{L^q(\ell^2)}
 \le Cq^2 B^{\frac{1}{2}}(\max\limits\{1,R\})^{-\frac{1}{2}}e^{C\sqrt{\log(e\max\limits\{1,R\})}}\|\mathbf{h}\|_{L^q(\ell^2(L^2(\mathbb T,\sigma)))}.
\end{equation}
By \eqref{ha:dualnorm} and~\eqref{ha:adjbound},
\[
 \|\mathcal U\mathbf{F}\|_{L^{q'}(\ell^2(L^2(\mathbb T,\sigma)))}
 \le\|\mathbf{F}\|_{L^{q'}(\ell^2)}
 \sup\limits_{\|\mathbf{h}\|_{L^q(\ell^2(L^2(\mathbb T,\sigma)))}\le1}
 \|\mathcal U^*\mathbf{h}\|_{L^q(\ell^2)} .
\]
This proves~\eqref{ha:dual} for $u=q'$.

\stepnum{3} Now take $u=q$. Let $\mathcal I_0 f(\mathbf{x})\deq f(-\mathbf{x})$. For fixed $\theta\in\mathbb T$, take $\sigma=\delta_\theta$ in~\eqref{ha:adjbound}. Since
\[
 \mathcal I_0 A_r^*\mathcal I_0=A_r,\qquad
 \mathcal I_0 H_v\mathcal I_0=H_v,\qquad
 \mathcal I_0 Q_v\mathcal I_0=Q_v
 \quad\text{for }r,v>0,
\]
it follows from~\eqref{ha:U} that $U_k(\theta)=\mathcal I_0 U_k(\theta)^*\mathcal I_0$. Consequently,
\begin{equation}\label{ha:fixedtheta}
 \|(U_k(\theta)f_k)_{k\in\mathcal J}\|_{L^q(\ell^2)}
 \le Cq^2 B^{\frac{1}{2}}(\max\limits\{1,R\})^{-\frac{1}{2}}e^{C\sqrt{\log(e\max\limits\{1,R\})}}\|\mathbf{F}\|_{L^q(\ell^2)}.
\end{equation}
Take $\dd\sigma(\theta)=\frac{\mathrm d\theta}{2\pi}$. Since $\frac{q}{2}\ge1$, Minkowski's integral inequality gives
\begin{align*}
 \|\mathcal U\mathbf{F}\|_{L^q(\ell^2(L^2(\mathbb T,\sigma)))}^2
 &=\left\|\int\limits_{\mathbb T}\sum\limits_{k\in\mathcal J}|U_k(\theta)f_k|^2\dd\sigma(\theta)\right\|_{\frac{q}{2}}\\
 &\le\int\limits_{\mathbb T}\|(U_k(\theta)f_k)_{k\in\mathcal J}\|_{L^q(\ell^2)}^2\dd\sigma(\theta).
\end{align*}
Substitution of~\eqref{ha:fixedtheta} proves~\eqref{ha:dual}.

\stepnum{4} For $\mathbf{z}\in\R^n\setminus\{\mathbf{0}\}$, by~\cite[p.~57, Proposition~3.1]{SW} and the proof of Lemma~\ref{lem:pre}, $\frac{\langle\mathbf{X},\mathbf{z}\rangle}{|\mathbf{z}|}$ has a log-concave density $b$, and
\[
 \E \frac{\langle\mathbf{X},\mathbf{z}\rangle}{|\mathbf{z}|}=0,\qquad \E \left(\frac{\langle\mathbf{X},\mathbf{z}\rangle}{|\mathbf{z}|}\right)^2=1,\qquad b(u)\le Ce^{-c|u|}\quad\text{for }u\in\R.
\]
For $h\in BV(\R)$, denote its distributional derivative by $Dh$ as in~\cite[p.~117, Definition~3.1 and (3.1), and p.~120, Proposition~3.6]{AFP}, and write
\begin{equation}\label{ha:tv-def}
 \operatorname{TV}(h)\deq |Dh|(\R).
\end{equation}
Suppose that $h\ge0$ is bounded and integrable and that each set $\{h>s\}$, $s>0$, is either empty or an interval. For $\psi\in C_c^1(\R)$ with $\|\psi\|_\infty\le1$, Fubini's theorem gives
\[
 \left|\int\limits_\R h(u)\psi'(u)\dd u\right|
 =\left|\int\limits_0^{\|h\|_\infty}\int\limits_{\{h>s\}}\psi'(u)\dd u\dd s\right|
 \le 2\|h\|_\infty .
\]
Thus the variational characterization of total variation~\cite[p.~119, Definition~3.4, and p.~120, Proposition~3.6]{AFP} gives
\begin{equation}\label{ha:unimodal}
 \operatorname{TV}(h)\le2\|h\|_\infty .
\end{equation}
For each integer $j\ge0$, restrict $|u|^jb(u)$ to each half-line in turn and extend it by zero elsewhere. Both functions are log-concave, so~\eqref{ha:unimodal} gives
\begin{equation}\label{ha:variation}
 \begin{aligned}
 \|u^j b\|_1&\le2C\int\limits_0^\infty u^je^{-cu}\dd u=2Cj!c^{-j-1},\\
 \operatorname{TV}(u^jb)&\le4\|u^jb\|_\infty
 \le4C\sup\limits_{u\ge0}u^je^{-cu}\le(C(j+1))^{j+1}.
 \end{aligned}
\end{equation}
As in~\cite[pp.~88--89, Lemma~5.11 and Remarks~5.12]{DGM}, by dominated convergence we have, for $t>0$,
\[
 \partial_t^j\widehat\mu(-t\mathbf{z})=(\mathrm i|\mathbf{z}|)^j\int\limits_{\R} e^{\mathrm i t|\mathbf{z}|u}u^jb(u)\dd u .
\]
Take $\chi\in C_c^\infty(\R)$ equal to $1$ near the origin. For $t>0$, use $\chi(\frac{u}{L})e^{\mathrm i t|\mathbf{z}|u}$ as a test function in the integration by parts formula~\cite[p.~117, (3.1)]{AFP}. Since $u^jb\in L^1(\R)$ and $\operatorname{TV}(u^jb)<\infty$, letting $L\to\infty$ and using the triangle inequality gives
\[
 \left|\int\limits_{\R} e^{\mathrm i t|\mathbf{z}|u}u^jb(u)\dd u\right|
 \le\min\limits\left\{\|u^jb\|_1,\frac{\operatorname{TV}(u^jb)}{t|\mathbf{z}|}\right\}.
\]
Hence~\eqref{ha:variation} implies that for $1\le t\le2$,
\begin{equation}\label{ha:phider}
 |\partial_t^j\widehat\mu(-t\mathbf{z})|\le (C(j+1))^{j+1}\min\limits\{|\mathbf{z}|^j,|\mathbf{z}|^{j-1}\}.
\end{equation}
For $\mathbf{z}\in\R^n$ and $t>0$, since $\E \langle\mathbf{X},\mathbf{z}\rangle=0$ and $\E \langle\mathbf{X},\mathbf{z}\rangle^2=|\mathbf{z}|^2$, we have
\begin{equation}\label{ha:phiquad}
\begin{aligned}
 |\widehat\mu(-t\mathbf{z})-e^{-|\mathbf{z}|^2}|
 &\le\E|e^{\mathrm i t \langle\mathbf{X},\mathbf{z}\rangle}-1-\mathrm i t \langle\mathbf{X},\mathbf{z}\rangle|+|\mathbf{z}|^2
 \\&\le\left(\frac{t^2}{2}+1\right)|\mathbf{z}|^2,\\
 |\partial_t\widehat\mu(-t\mathbf{z})|
 &=\big|\E[\langle\mathbf{X},\mathbf{z}\rangle(e^{\mathrm i t \langle\mathbf{X},\mathbf{z}\rangle}-1)]\big|
 \le t|\mathbf{z}|^2 .
\end{aligned}
\end{equation}
For $k\in\mathcal J$ and $\mathbf{z}\in\R^n$, by \eqref{ha:U},
\[
 \begin{aligned}
 \widehat{U_k(\theta)f_k}(\mathbf{\bm{\xi}})
 &=M(t(\theta),2^k\mathbf{\bm{\xi}})\widehat f_k(\mathbf{\bm{\xi}}),\\
 M(t,\mathbf{z})&\deq\big(\widehat\mu(-t\mathbf{z})-e^{-|\mathbf{z}|^2}\big)\frac{|\mathbf{z}|}{R}e^{-\frac{|\mathbf{z}|^2}{4R^2}} .
 \end{aligned}
\]
For $1\le t\le2$ and integers $j\ge0$, \eqref{ha:phider}, \eqref{ha:phiquad}, and $|\mathbf{z}|e^{-|\mathbf{z}|^2}\le1$ give
\[
 |\partial_t^j M(t,\mathbf{z})|
 \le(C(j+1))^{j+1}e^{-\frac{|\mathbf{z}|^2}{4R^2}}
 \begin{cases}
 R^2\left(\frac{|\mathbf{z}|}{R}\right)^3,&0<R<1,\ j=0,1,\\
 R^j\left(\frac{|\mathbf{z}|}{R}\right)^{j+1},&0<R<1,\ j\ge2,\\
 R^{j-1}\left(\frac{|\mathbf{z}|}{R}\right)^j,&R\ge1 .
 \end{cases}
\]
Since $\sup\limits_{a\ge0}a^l e^{-\frac{a^2}{4}}\le(2l+1)^{\frac{l}{2}}$ for every integer $l\ge0$, we obtain
\[
 \begin{gathered}
 |M(t,\mathbf{z})|\le C\min\limits\{R^2,R^{-1}\},\\
 |\partial_t^j M(t,\mathbf{z})|\le(Cj)^{3j}\min\limits\{R^2,R^{-1}\}(\max\limits\{1,R\})^j\quad\text{for }j\in\NN .
 \end{gathered}
\]
Let $\Pi_m$ be the set of all partitions of $\{1,\ldots,m\}$. By the product rule,
\[
 \begin{aligned}
 \partial_\theta^m M(t(\theta),\mathbf{z})
 &=\sum\limits_{\pi\in\Pi_m}
 (\partial_t^{\#\pi}M)(t(\theta),\mathbf{z})
 \prod\limits_{D\in\pi} t^{(\#D)}(\theta),\\
 \#\Pi_{m+1}&=\sum\limits_{\pi\in\Pi_m}(1+\#\pi)\le(m+1)\#\Pi_m,\qquad \#\Pi_1=1 .
 \end{aligned}
\]
Since $|t^{(l)}(\theta)|\le\frac{1}{2}$ for every $l\in\NN$, we have
\[
 \begin{aligned}
 |\partial_\theta^m M(t(\theta),\mathbf{z})|
 &\le m!(Cm)^{3m}\min\limits\{R^2,R^{-1}\}(\max\limits\{1,R\})^m\\
 &\le(Cm)^{4m}\min\limits\{R^2,R^{-1}\}(\max\limits\{1,R\})^m .
 \end{aligned}
\]
For $k\in\mathcal J$ and $0\le l\le m$, the uniform bounds for the multipliers of each order and the dominated convergence theorem give
\[
 \partial_\theta^l(M(t(\theta),2^k\,\cdot)\widehat f_k)
 =\big(\partial_\theta^l M(t(\theta),2^k\,\cdot)\big)\widehat f_k\quad\text{in }L^2(\R^n).
\]
By Plancherel's theorem, for $l\in\{0,m\}$ we obtain
\begin{align*}
 \|\partial_\theta^l\mathcal U\mathbf{F}\|_{L^2(\ell^2(L^2(\mathbb T,\sigma)))}^2
 &=\frac{1}{(2\pi)^n}\sum\limits_{k\in\mathcal J}
 \int\limits_{\mathbb T}\int\limits_{\R^n}
 |\big(\partial_\theta^l M(t(\theta),2^k\mathbf{\bm{\xi}})\big)\widehat f_k(\mathbf{\bm{\xi}})|^2
 \dd\mathbf{\bm{\xi}}\dd\sigma(\theta)\\
 &\le(Cm)^{8m}(\min\limits\{R^2,R^{-1}\})^2(\max\limits\{1,R\})^{2l}\|\mathbf{F}\|_{L^2(\ell^2)}^2 .
\end{align*}
This proves~\eqref{ha:pl}.
\end{proof}

With the notation of~\eqref{eq:v2}, put
\begin{equation}\label{ha:vnorm}
 [g]_I\deq\sup\limits_{t\in I}|g(t)|+V_I^2(g).
\end{equation}
For finite $I$, this defines a norm $[\,\cdot\,]_I$ on $\mathbb C^I$.

\begin{prop}\label{ha:local}
Retain the notation of \eqref{ha:exponents} and~\eqref{ha:U}. Let $E\subset[0,\pi]$ be a finite set containing at least two points. Put
\[
\mathbf{F}\deq(f_k)_{k\in\mathcal J}\in L^p(\ell^2),\qquad b_p(R)\deq\begin{cases}R^{2\alpha},&0<R<1,\\ R^{-\frac{\alpha(1+\alpha)}{4}},&R\ge1.\end{cases}
\]
Then
\begin{equation}\label{ha:localbound}
 \left\|\left(\sum\limits_{k\in\mathcal J}
 [U_k(\cdot)f_k]_E^2\right)^{\frac{1}{2}}\right\|_p
 \le e^{\frac{C}{\alpha}} b_p(R) B^{\frac{1-\alpha}{2}}\|\mathbf{F}\|_{L^p(\ell^2)}.
\end{equation}
The constant $C$ is independent of $E$. If we replace $Q_{4^kR^{-2}}$ in~\eqref{ha:U} by $H_{\frac{4^kR^{-2}}{2}}-H_{\frac{3\cdot4^kR^{-2}}{2}}$, then~\eqref{ha:localbound} still holds.
\end{prop}
\begin{proof}
\stepnum{1} Let $g\in C^1(\mathbb T)$. Following the treatment of nonnegative real-valued functions in~\cite[pp.~93--94, proof of (A.1) in Lemma~A.1]{BMSW}, for $u,v\in\R$ we consider the cases $uv\ge0$ and $uv<0$ separately to obtain
\begin{equation}\label{ha:phi}
 |u-v|^2\le2\bigl\lvert u\,|u|-v\,|v|\bigr\rvert,\qquad \frac{\dd}{\dd u}(u|u|)=2|u| .
\end{equation}
Let $0\le a<b\le\pi$. Applying~\eqref{ha:phi} separately to the real and imaginary parts of $g$ and using the fundamental theorem of calculus and the Cauchy--Schwarz inequality, we get
\[
 \begin{aligned}
 |g(b)-g(a)|^2
 &\le4\int\limits_a^b
 \big(|\operatorname{Re}g|\,|\operatorname{Re}g'|+
      |\operatorname{Im}g|\,|\operatorname{Im}g'|\big)\dd\theta\\
 &\le4\int\limits_a^b|g(\theta)|\,|g'(\theta)|\dd\theta .
 \end{aligned}
\]
In~\eqref{eq:v2}, take $I=[0,\pi]$. Applying this estimate on each $[t_{j-1},t_j]$, summing over $1\le j\le m$, and taking the supremum, we obtain
\[
 \big(V_{[0,\pi]}^2(g)\big)^2
 \le4\int\limits_0^\pi|g(\theta)|\,|g'(\theta)|\dd\theta
 \le8\pi\|g\|_{L^2(\mathbb T,\sigma)}\|g'\|_{L^2(\mathbb T,\sigma)}.
\]
Since
\[
 \sup\limits_{0\le\theta\le\pi}|g(\theta)|
 \le \min\limits_{0\le\theta\le\pi}|g(\theta)|+V_{[0,\pi]}^2(g)
 \le\sqrt2\|g\|_{L^2(\mathbb T,\sigma)}+V_{[0,\pi]}^2(g)
\]
and $\max\limits\{1,R\}\ge1$, it follows that
\begin{equation}\label{ha:vder}
 [g]_E^2\le [g]_{[0,\pi]}^2
 \le C\max\limits\{1,R\}\left(\|g\|_{L^2(\mathbb T,\sigma)}^2+(\max\limits\{1,R\})^{-2}\|g'\|_{L^2(\mathbb T,\sigma)}^2\right).
\end{equation}

\stepnum{2} We use the notation of Lemma~\ref{ha:two} and take $u$ as in~\eqref{ha:interp-exp}.
Let $m\deq\lceil \frac{1}{\alpha}\rceil$. For $k\in\mathcal J$ and $l\in\ZZ$, put
\[
 w_l\deq\left(1+\left(\frac{|l|}{\max\limits\{1,R\}}\right)^{2m}\right)^{\frac{1}{2}},\qquad
 c_{kl}(\mathbf{x})\deq\int\limits_{\mathbb T} e^{-\mathrm i l\theta}U_k(\theta)f_k(\mathbf{x})\dd\sigma(\theta).
\]
First suppose that $f_k\in\mathcal S(\R^n)$ for every $k\in\mathcal J$. Since $\widehat{Q_{4^kR^{-2}}f_k}\in L^1(\R^n)\cap L^2(\R^n)$, by Plancherel's theorem~\cite[p.~252, Theorem~8.29]{Folland} we may take the inverse Fourier integral of $\widehat{Q_{4^kR^{-2}}f_k}$ as a continuous representative of $Q_{4^kR^{-2}}f_k$. The substitution $\mathbf{\bm{\eta}}=\frac{\mathbf{\bm{\xi}}}{2\pi}$ gives the normalization in~\eqref{pre:fourier}. Recalling also the proof of Lemma~\ref{lem:pre}, we have, for $j\in\NN$,
\[
 \|D^j Q_{4^kR^{-2}}f_k\|_\infty
 \le\frac{\sqrt{4^kR^{-2}}}{(2\pi)^n}\int\limits_{\R^n}
 |\mathbf{\bm{\xi}}|^{j+1}e^{-\frac{4^kR^{-2}}{4}|\mathbf{\bm{\xi}}|^2}
 |\widehat f_k(\mathbf{\bm{\xi}})|\dd\mathbf{\bm{\xi}}<\infty,\quad \E|\mathbf{X}|^j<\infty .
\]
Thus we may differentiate under the integral sign with respect to $\theta$ in~\eqref{ha:U}.
For $N\in\NN$, put $I_N\deq\{l\in\ZZ:|l|\le N\}$ and denote the coordinate vectors of $\ell^2(\mathcal J\times I_N)$ by $\mathbf{e}_{kl}$. For $0\le\operatorname{Re}z\le1$, set
\[
 T_z\mathbf{F}\deq\sum\limits_{k\in\mathcal J}\sum\limits_{l\in I_N}e^{z\log w_l}c_{kl} \mathbf{e}_{kl},\qquad
 |(T_z \mathbf{F})_{kl}|=|(T_{\operatorname{Re}z} \mathbf{F})_{kl}|.
\]
On the line $\operatorname{Re}z=0$, Parseval's identity on the circle group~\cite[p.~248, Theorem~8.20 and the subsequent identity]{Folland} and~\eqref{ha:dual} give
\[
 \|T_z\mathbf{F}\|_{L^u(\ell^2(\mathcal J\times I_N))}\le Cq^2B^{\frac{1}{2}}(\max\limits\{1,R\})^{-\frac{1}{2}}e^{C\sqrt{\log(e\max\limits\{1,R\})}}\|\mathbf{F}\|_{L^u(\ell^2(\mathcal J))}.
\]
On the line $\operatorname{Re}z=1$, Parseval's identity~\cite[p.~248, Theorem~8.20 and the subsequent identity]{Folland} gives
\begin{align*}
 &\|(T_z\mathbf{F})(\mathbf{x})\|_{\ell^2(\mathcal J\times I_N)}^2\\
 &\quad=\sum\limits_{k\in\mathcal J}\sum\limits_{l\in I_N}w_l^2|c_{kl}(\mathbf{x})|^2
 \le \sum\limits_{k\in\mathcal J}\sum\limits_{l\in\ZZ} w_l^2|c_{kl}(\mathbf{x})|^2\\
 &\quad=\sum\limits_{k\in\mathcal J}\int\limits_{\mathbb T}
 \left(|U_k(\theta)f_k(\mathbf{x})|^2+(\max\limits\{1,R\})^{-2m}|\partial_\theta^m(U_k(\theta)f_k(\mathbf{x}))|^2\right)\dd\sigma(\theta).
\end{align*}
Combining this with~\eqref{ha:pl}, we obtain
\[
 \|T_z \mathbf{F}\|_{L^2(\ell^2(\mathcal J\times I_N))}\le (Cm)^{4m}\min\limits\{R^2,R^{-1}\}\|\mathbf{F}\|_{L^2(\ell^2(\mathcal J))}.
\]
Write $c_{kl}$ as $c_{kl}(\mathbf{F})$. By \eqref{ha:dual} and~\eqref{ha:pl}, for $r\in\{u,2\}$ we have
\[
 \|c_{kl}(\mathbf{F})\|_r\le\|\mathcal U\mathbf{F}\|_{L^r(\ell^2(L^2(\mathbb T,\sigma)))}
 \le C_{r,B,R}\|\mathbf{F}\|_{L^r(\ell^2)} .
\]
If $\mathbf{F}\in L^u(\ell^2)\cap L^2(\ell^2)$, then by~\eqref{ha:U} the integral representations of $c_{kl}(\mathbf{F})$ in the two spaces agree. Thus $T_z$ is well defined on $L^u(\ell^2)+L^2(\ell^2)$.
Suppose that $p\ne2$ and fix measurable vector fields $\mathbf{a},\mathbf{b}$ satisfying
\[
\begin{gathered}
 \mathbf{a}:\R^n\to\ell^2(\mathcal J),\qquad \mathbf{b}:\R^n\to\ell^2(\mathcal J\times I_N),\\
 |\mathbf{a}(\mathbf{x})|\le1,\qquad |\mathbf{b}(\mathbf{x})|\le1 .
\end{gathered}
\]
For scalar simple functions $h,g$ supported on sets of finite measure,
\[
 \int\limits_{\R^n}\overline g\,\mathbf{b}^*T_z(\mathbf{a}h)\dd\mathbf{x}
 =\sum\limits_{k\in\mathcal J}\sum\limits_{l\in I_N}
 e^{z\log w_l}\int\limits_{\R^n}\overline{g b_{kl}}\,c_{kl}(\mathbf{a}h)\dd\mathbf{x} .
\]
The right-hand side is a finite linear combination of the functions $e^{z\log w_l}$, hence bounded and continuous on $0\le\operatorname{Re}z\le1$ and analytic in the interior. Since $|\mathbf{b}^*T_z(\mathbf{a}h)|\le|T_z(\mathbf{a}h)|$ and $|\mathbf{a}h|\le|h|$, we obtain from~\eqref{ha:interp-exp} and Stein's interpolation theorem~\cite[pp.~58--60, (3.23)--(3.26)]{DGM} that
\begin{equation}\label{ha:scalar-interp}
 \begin{aligned}
 \|\mathbf{b}^*T_\alpha(\mathbf{a}h)\|_p&\le
 \big(Cq^2B^{\frac{1}{2}}(\max\limits\{1,R\})^{-\frac{1}{2}}e^{C\sqrt{\log(e\max\limits\{1,R\})}}\big)^{1-\alpha}\\
 &\qquad{}\times\big((Cm)^{4m}\min\limits\{R^2,R^{-1}\}\big)^\alpha\|h\|_p .
 \end{aligned}
\end{equation}
Take $\mathbf{a}\deq\frac{\mathbf{F}}{|\mathbf{F}|}$ and $\mathbf{b}\deq\frac{T_\alpha\mathbf{F}}{|T_\alpha\mathbf{F}|}$, setting each vector equal to zero where its denominator vanishes. Choose simple functions $h_j$ supported on sets of finite measure such that $\|h_j-|\mathbf{F}|\|_2+\|h_j-|\mathbf{F}|\|_p\to0$. Then
\[
 \|\mathbf{b}^*T_\alpha(\mathbf{a}h_j)-|T_\alpha\mathbf{F}|\|_2
 \le \|T_\alpha\|_{L^2(\ell^2(\mathcal J))\to L^2(\ell^2(\mathcal J\times I_N))}\|h_j-|\mathbf{F}|\|_2\to0 .
\]
Passing to an almost everywhere convergent subsequence and applying Fatou's lemma and~\eqref{ha:scalar-interp}, we obtain the corresponding $L^p$ estimate.
When $p=2$, we have $\alpha=1$, and we use~\eqref{ha:pl} and Parseval's identity~\cite[p.~248, Theorem~8.20 and the subsequent identity]{Folland} directly. Letting $N\to\infty$ and applying monotone convergence, we obtain
\begin{equation}\label{ha:weighted}
\begin{aligned}
 &\|(w_l^\alpha c_{kl})_{k\in\mathcal J,\,l\in\ZZ}\|_{L^p(\ell^2(\mathcal J\times\ZZ))}\\
 &\quad\le \big(Cq^2 B^{\frac{1}{2}}(\max\limits\{1,R\})^{-\frac{1}{2}}e^{C\sqrt{\log(e\max\limits\{1,R\})}}\big)^{1-\alpha}\\
 &\qquad{}\times\big((Cm)^{4m}\min\limits\{R^2,R^{-1}\}\big)^\alpha\|\mathbf{F}\|_{L^p(\ell^2)} .
\end{aligned}
\end{equation}

\stepnum{3} Since $m\alpha\ge1$, for $l\in\ZZ$ we have
\[
 1+\frac{l^2}{(\max\limits\{1,R\})^2}
 \le2\max\limits\left\{1,\left(\frac{|l|}{\max\limits\{1,R\}}\right)^{2m\alpha}\right\}
 \le 2w_l^{2\alpha}.
\]
Taking $g(\theta)=U_k(\theta)f_k(\mathbf{x})$ in~\eqref{ha:vder} and using Parseval's identity~\cite[p.~248, Theorem~8.20 and the subsequent identity]{Folland}, we obtain
\begin{equation}\label{ha:cs}
 [U_k(\cdot)f_k]_E
 \le C(\max\limits\{1,R\})^{\frac{1}{2}}\left(\sum\limits_{l\in\ZZ} w_l^{2\alpha}|c_{kl}|^2\right)^{\frac{1}{2}}.
\end{equation}
Take the $L^p(\ell^2)$ norm in~\eqref{ha:cs} and apply~\eqref{ha:weighted}. Since $m=\lceil\frac{1}{\alpha}\rceil$, we have $m\alpha\le2$ and, by~\eqref{ha:exponents}, $q\le\frac{4}{\alpha}$.
If $R<1$, then $\max\limits\{1,R\}=1$ and $(\min\limits\{R^2,R^{-1}\})^\alpha=R^{2\alpha}$. If $R\ge1$, we have
\[
 \begin{aligned}
 &(\max\limits\{1,R\})^{\frac{1}{2}-\frac{1-\alpha}{2}}(\min\limits\{R^2,R^{-1}\})^\alpha e^{C(1-\alpha)\sqrt{\log(e\max\limits\{1,R\})}}\\
 &\quad=R^{-\frac{\alpha}{2}} e^{C(1-\alpha)\sqrt{\log(eR)}}\le e^{\frac{C'}{\alpha}}R^{-\frac{\alpha(1+\alpha)}{4}},
 \end{aligned}
\]
where we used $C\sqrt{1+\log R}\le\frac{C^\prime}{\alpha}+\frac{\alpha\log R}{4}$. This proves~\eqref{ha:localbound} for Schwartz functions.
For general $\mathbf{F}\in L^p(\ell^2)$, choose Schwartz functions $f_{k,j}\to f_k$ in $L^p$. Since $A_r,H_v$ are contractions on $L^p$, the proof of Lemma~\ref{ha:reproduction} gives, for each $k\in\mathcal J$ and $\theta\in E$,
\[
 \|U_k(\theta)(f_{k,j}-f_k)\|_p
 \le 2\|Q_{4^kR^{-2}}(f_{k,j}-f_k)\|_p\longrightarrow0 .
\]
Since $\mathcal J$ and $E$ are finite and $[g]_E\le3\sum\limits_{\theta\in E}|g(\theta)|$, letting $j\to\infty$ gives~\eqref{ha:localbound}.

\stepnum{4} By \eqref{ha:heatdiff}, $H_{\frac{v}{2}}-H_{\frac{3v}{2}}=Q_vW_v$. Let $\mathbf{\bm{\delta}}\deq(\delta_k)_{k\in\mathcal J}$ and $\mathbf{\bm{\epsilon}}\deq(\epsilon_k)_{k\in\mathcal J}$ consist of mutually independent symmetric random signs. For fixed $\mathbf{\bm{\delta}}$, the identity $\E_{\mathbf{\bm{\epsilon}}}\epsilon_i\epsilon_j=\ind_{\{i=j\}}$ and~\eqref{ha:sign} give
\begin{equation}\label{ha:random}
 \begin{aligned}
 \left\|\sum\limits_{k\in\mathcal J}\delta_k W_{4^kR^{-2}}f_k\right\|_p
 &=\left\|\E_{\mathbf{\bm{\epsilon}}}\left[\Big(\sum\limits_{i\in\mathcal J}\delta_i\epsilon_i W_{4^iR^{-2}}\Big)
              \Big(\sum\limits_{j\in\mathcal J}\epsilon_j f_j\Big)\right]\right\|_p\\
 &\le Cs'\E_{\mathbf{\bm{\epsilon}}}\left\|\sum\limits_{j\in\mathcal J}\epsilon_j f_j\right\|_p .
 \end{aligned}
\end{equation}
Given $\mathbf{c}=(c_j)_{j\in\mathcal J}\in\mathbb C^{\mathcal J}$, put
\[
 Z\deq\sum\limits_{j\in\mathcal J}\epsilon_j c_j .
\]
By independence and $\cosh s\le e^{\frac{s^2}{2}}$, for every $u\in\R$ we have
\[
 \E e^{u\operatorname{Re} Z}\le e^{\frac{u^2\|\mathbf{c}\|_{\ell^2}^2}{2}},\qquad \E e^{u\operatorname{Im} Z}\le e^{\frac{u^2\|\mathbf{c}\|_{\ell^2}^2}{2}}.
\]
If $\mathbf{c}\ne\mathbf{0}$, take $u=\frac{r}{\sqrt2\,\|\mathbf{c}\|_{\ell^2}^2}$ for $r>0$.
Markov's inequality~\cite[p.~193, inequality 6.17 with $p=1$]{Folland} gives
\[
 \PP\{|Z|>r\}\le
 \sum\limits_{V\in\{\pm\operatorname{Re} Z,\,\pm\operatorname{Im} Z\}}\PP\{V>\frac{r}{\sqrt2}\}
 \le4e^{-\frac{ur}{\sqrt2}+\frac{u^2\|\mathbf{c}\|_{\ell^2}^2}{2}}=4e^{-\frac{r^2}{4\|\mathbf{c}\|_{\ell^2}^2}} .
\]
For $p\ge2$, by~\cite[p.~198, Proposition~6.24]{Folland} and Stirling's formula~\cite[\S8.22]{Rudin},
\begin{equation}\label{ha:signmom}
 \E|Z|^p\le4(2\|\mathbf{c}\|_{\ell^2})^p\Gamma(1+\frac{p}{2})\le(C\sqrt p\,\|\mathbf{c}\|_{\ell^2})^p .
\end{equation}
For $1<p<2$, we have $\|Z\|_p\le\|Z\|_2=\|\mathbf{c}\|_{\ell^2}$. Take $c_j=f_j(\mathbf{x})$ for each $j\in\mathcal J$. Khintchine's inequality~\cite[p.~26, (1.22.K)]{DGM}, Minkowski's integral inequality, \eqref{ha:random}, and~\eqref{ha:signmom} yield
\begin{align*}
 \|(W_{4^kR^{-2}}f_k)_{k\in\mathcal J}\|_{L^p(\ell^2)}
 &\le C\E_{\mathbf{\bm{\delta}}}\left\|\sum\limits_{k\in\mathcal J}\delta_k W_{4^kR^{-2}}f_k\right\|_p\\
 &\le Cs'\left(\E_{\mathbf{\bm{\epsilon}}}
 \left\|\sum\limits_{j\in\mathcal J}\epsilon_j f_j\right\|_p^p\right)^{\frac{1}{p}}\\
 &\le Cs'\sqrt{\max\limits\{2,p\}}\|\mathbf{F}\|_{L^p(\ell^2)} .
\end{align*}
Since $p\le s'\le\frac{2}{\alpha}$, we have $Cs'\sqrt{\max\limits\{2,p\}}\le e^{\frac{C'}{\alpha}}$. Substituting $(W_{4^kR^{-2}}f_k)_{k\in\mathcal J}$ in~\eqref{ha:localbound} and increasing $C$ completes the proof.
\end{proof}

\begin{proof}[Proof of Theorem~\ref{thm:logconcave}]
Fix $f\in L^p(\R^n)$ and retain the notation of \eqref{ha:exponents} and~\eqref{ha2:heat}. Following~\cite[pp.~270--271, \S2, and p.~272, \S4]{Carbery} and~\cite[pp.~95--96, Definition~6.4 and (6.3)]{DGM}, for $j\in\ZZ$ and $k\in\mathcal J$ we take $R=3^{\frac{j}{2}}$ in~\eqref{ha:U}. Then
\[
 4^kR^{-2}=4^k3^{-j},\qquad \frac{\sqrt{4^kR^{-2}}}{2^k}=3^{-\frac{j}{2}}.
\]
Let $E\subset[0,\pi]$ be a finite set containing at least two points. Equip $\mathbb C^E$ with the norm in~\eqref{ha:vnorm} and put
\[
 \mathbf{F}_j\deq\Big(\big((A_{2^kt(\theta)}-H_{4^k})Q_{4^k3^{-j}}W_{4^k3^{-j}} f\big)_{\theta\in E}\Big)_{k\in\mathcal J}.
\]
Since $0<\alpha\le1$, we have
\[
 \begin{gathered}s'\le\frac{2}{\alpha},\qquad 3^\alpha-1\ge\alpha\log3,\\ 1-3^{-\frac{\alpha(1+\alpha)}{8}}\ge 1-3^{-\frac{\alpha}{8}}\ge\alpha(1-3^{-\frac{1}{8}}).\end{gathered}
\]
Thus Proposition~\ref{ha:local} and Lemma~\ref{ha:reproduction} give
\begin{align}
 &\sum\limits_{j\in\ZZ}\|\mathbf{F}_j\|_{L^p\big(\R^n,\ell^2(\mathcal J,\mathbb C^E)\big)}\notag\\
 &\quad\le e^{\frac{C}{\alpha}} B^{\frac{1-\alpha}{2}}
 \sum\limits_{j\in\ZZ} b_p(3^{\frac{j}{2}})\|(W_{4^k3^{-j}}f)_{k\in\mathcal J}\|_{L^p(\ell^2)}\notag\\
 &\quad\le Cs'e^{\frac{C}{\alpha}}B^{\frac{1-\alpha}{2}}
 \left(\frac{1}{3^\alpha-1}+\frac{1}{1-3^{-\frac{\alpha(1+\alpha)}{8}}}\right)\|f\|_p
 \le e^{\frac{C'}{\alpha}}B^{\frac{1-\alpha}{2}}\|f\|_p .\label{ha:Fseries}
\end{align}
By \eqref{ha:Fseries}, the series $\sum\limits_{j\in\ZZ}\mathbf{F}_j$ converges absolutely in $L^p\big(\R^n,\ell^2(\mathcal J,\mathbb C^E)\big)$. For each $k\in\mathcal J$ and $\theta\in E$, \eqref{ha:vnorm} gives
\[
 \begin{gathered}
 \|h_k(\theta)\|_p\le\|\mathbf{h}\|_{L^p\big(\R^n,\ell^2(\mathcal J,\mathbb C^E)\big)}\\
 \text{for every }\mathbf{h}=(h_k)_{k\in\mathcal J}\in L^p\big(\R^n,\ell^2(\mathcal J,\mathbb C^E)\big) .
 \end{gathered}
\]
Consequently, by \eqref{ha:U}, \eqref{ha:sum}, and the boundedness of $A_{2^kt(\theta)}-H_{4^k}$ on $L^p$,
\begin{equation}\label{ha:Fid}
 \begin{aligned}\Big(\sum\limits_{j\in\ZZ}\mathbf{F}_j\Big)_k(\theta)
 &=\sum\limits_{j\in\ZZ} (A_{2^kt(\theta)}-H_{4^k})Q_{4^k3^{-j}}W_{4^k3^{-j}}f\\
 &=(A_{2^kt(\theta)}-H_{4^k})f\quad\text{in }L^p.\end{aligned}
\end{equation}
By \eqref{ha:Fseries} and~\eqref{ha:Fid},
\[
 \begin{aligned}
 \left\|\left(\sum\limits_{k\in\mathcal J}[(A_{2^kt(\cdot)}-H_{4^k})f]_E^2\right)^{\frac{1}{2}}\right\|_p
 &=\Big\|\sum\limits_{j\in\ZZ}\mathbf{F}_j\Big\|_{L^p\big(\R^n,\ell^2(\mathcal J,\mathbb C^E)\big)}\\
 &\le e^{\frac{C}{\alpha}}B^{\frac{1-\alpha}{2}}\|f\|_p .
 \end{aligned}
\]
For $N\in\NN$, put $E_N\deq\{\frac{i\pi}{2^N}:i=0,\ldots,2^N\}$. For every finite strictly increasing sequence $t_0,\ldots,t_m$ in $[0,\pi]$ as in~\eqref{eq:v2}, we have, for all sufficiently large $N$,
\[
 \begin{gathered}
 \frac{\pi}{2^N}\left\lfloor\frac{2^Nt_0}{\pi}\right\rfloor<\cdots<\frac{\pi}{2^N}\left\lfloor\frac{2^Nt_m}{\pi}\right\rfloor,\\
 \max\limits_{0\le i\le m}\left|\frac{\pi}{2^N}\left\lfloor\frac{2^Nt_i}{\pi}\right\rfloor-t_i\right|\le\frac{\pi}{2^N}.
 \end{gathered}
\]
By Lemma~\ref{lem:pre} and the inclusion $E_N\subset E_{N+1}$, we have $[(A_{2^kt(\cdot)}-H_{4^k})f]_{E_N}\uparrow[(A_{2^kt(\cdot)}-H_{4^k})f]_{[0,\pi]}$ almost everywhere for each $k\in\mathcal J$. By monotone convergence,
\begin{equation}\label{ha:Sbound}
 \begin{gathered}
 \mathcal S_{\mathcal J}f\deq
 \left(\sum\limits_{k\in\mathcal J}[(A_{2^kt(\cdot)}-H_{4^k})f]_{[0,\pi]}^2\right)^{\frac{1}{2}},\\
 \|\mathcal S_{\mathcal J}f\|_p\le e^{\frac{C}{\alpha}}B^{\frac{1-\alpha}{2}}\|f\|_p .
 \end{gathered}
\end{equation}
As $\theta$ increases from $0$ to $\pi$, the function $2^kt(\theta)$ decreases strictly from $2^{k+1}$ to $2^k$. Since $H_{4^k}f$ is independent of $\theta$, reversing the order of the points in~\eqref{eq:v2} gives
\[
 V_{[0,\pi]}^2((A_{2^kt(\cdot)}-H_{4^k})f)=V_{[2^k,2^{k+1}]}^2(A_{\cdot}f).
\]
By \eqref{ha:vnorm},
\begin{equation}\label{ha:both}
 \begin{aligned}
 M_{\mathcal J} f&\le H_* f+\mathcal S_{\mathcal J}|f|,\\
 \left(\sum\limits_{k\in\mathcal J}\big(V_{[2^k,2^{k+1}]}^2(A_{\cdot}f)\big)^2\right)^{\frac{1}{2}}
 &\le\mathcal S_{\mathcal J}f .
 \end{aligned}
\end{equation}

By \eqref{ha:exponents}, $1<s=\min\limits\{p,p'\}\le2$, so replacing $p$ by $s$ leaves $\alpha,B$ unchanged. Following~\cite[pp.~270--271, proof of Theorem~2]{Carbery}, we use \eqref{ha:heatmax}, \eqref{ha:Sbound}, and the first inequality in~\eqref{ha:both} to obtain
\[
 B=\sup\limits_{\substack{f\ge0\\\|f\|_s=1}}\|M_{\mathcal J}f\|_s
 \le s'+e^{\frac{C}{\alpha}}B^{\frac{1-\alpha}{2}} .
\]
Since $B\ge1$, $1-\alpha\le1$, and $s'\le\frac{2}{\alpha}$, we obtain
\begin{equation}\label{ha:B}
 \sqrt B\le s'+e^{\frac{C}{\alpha}},\qquad B\le e^{\frac{C'}{\alpha}}.
\end{equation}
Substituting~\eqref{ha:B} into~\eqref{ha:Sbound} and using \eqref{ha:both}, \eqref{ha:heatmax}, and $p'\le s'$, we get
\[
 \|M_{\mathcal J} f\|_p+
 \left\|\left(\sum\limits_{k\in\mathcal J}\big(V_{[2^k,2^{k+1}]}^2(A_{\cdot}f)\big)^2\right)^{\frac{1}{2}}\right\|_p
 \le e^{\frac{C}{\alpha}}\|f\|_p .
\]
Letting $\mathcal J\uparrow\ZZ$ and using monotone convergence and~\eqref{eq:short}, we obtain \eqref{main:max} and~\eqref{main:short}. For $1<p\le2$, we have $\alpha=p-1$. Lemma~\ref{lem:pre} removes the isotropy assumption on $\mu$.
\end{proof}

\begin{proof}[Proof of Theorem~\ref{thm:A}]
Put $\dd\mu_K(\mathbf{y})\deq\frac{1}{|K|}\ind_K(\mathbf{y})\dd\mathbf{y}$. By convexity of $K$ and~\cite[p.~50, Theorem~2.7]{SW}, $\mu_K$ is a log-concave probability measure. The hypothesis on $K$ in Theorem~\ref{thm:A} and a change of variables give
\[
 \begin{gathered}
 \int\limits_{\R^n}\mathbf{y}\dd\mu_K(\mathbf{y})=\frac{1}{|K|}\int\limits_K\mathbf{y}\dd\mathbf{y}=\mathbf{0},\\
 \int\limits_{\R^n} f(\mathbf{x}+t\mathbf{y})\dd\mu_K(\mathbf{y})
 =\frac{1}{t^n|K|}\int\limits_{\mathbf{x}+tK} f(\mathbf{z})\dd\mathbf{z}=A_t^K f(\mathbf{x}).
 \end{gathered}
\]
Thus~\eqref{eq:body} follows from~\eqref{main:max} in Theorem~\ref{thm:logconcave}.
\end{proof}

\needspace{8\baselineskip}
\begin{cor}\label{cor:body-short}
Let $1<p<\infty$ and let $K\subset\R^n$ be a convex body satisfying the hypothesis of Theorem~\ref{thm:A}. Then for every $f\in L^p(\R^n)$,
\begin{equation}\label{eq:body-short}
 \left\|\left(\sum\limits_{k\in\ZZ}
 \big(V_{[2^k,2^{k+1}]}^2(A_{\cdot}^K f)\big)^2\right)^{\frac{1}{2}}\right\|_{L^p(\R^n)}
 \le C_p\|f\|_{L^p(\R^n)} ,
\end{equation}
where $C_p$ may be taken as in Theorem~\ref{thm:logconcave}.
\end{cor}
\begin{proof}
As in the proof of Theorem~\ref{thm:A}, take $\mu$ to be the uniform probability measure on $K$ in~\eqref{main:short}. The result follows from~\eqref{eq:short}.
\end{proof}

\needspace{10\baselineskip}
Let $I\subset(0,\infty)$ contain at least two points, and let $g:I\to\mathbb C$. For $2<r<\infty$ and $\lambda>0$, we define the $r$-variation and the jump counting function by
\[
 \begin{aligned}
 V_I^r(g)&\deq
 \sup\limits_{\substack{m\in\NN,\ t_0<\cdots<t_m\\ t_0,\ldots,t_m\in I}}
 \left(\sum\limits_{j=1}^m|g(t_j)-g(t_{j-1})|^r\right)^{\frac{1}{r}},\\
 N_{\lambda,I}(g)&\deq\sup\left\{m\in\NN:
 \begin{array}{l}
 \text{there exist }t_0<\cdots<t_m,\quad t_0,\ldots,t_m\in I,\\
 \min\limits_{1\le j\le m}|g(t_j)-g(t_{j-1})|>\lambda
 \end{array}\right\}.
 \end{aligned}
\]
If there is no such increasing sequence, set $N_{\lambda,I}(g)\deq0$. For a family $F=(F_t)_{t\in I}$ of measurable functions $F_t:\R^n\to\mathbb C$, we apply these definitions pointwise. If $I$ is countable and $1<p<\infty$, write
\[
 J_{2,I}^p(F)\deq\sup\limits_{\lambda>0}
 \left\|\lambda N_{\lambda,I}(F)^{\frac{1}{2}}\right\|_{L^p(\R^n)} .
\]
Let $N_{\lambda,I}^{\ge}$ denote the jump counting function defined using $\ge\lambda$ in~\cite[p.~798, (1.1) and (1.2)]{MSZKjump}. Since
\[
 N_{\lambda,I}\le N_{\lambda,I}^{\ge}\le N_{(1-\varepsilon)\lambda,I},
 \qquad 0<\varepsilon<1,
\]
changing variables to $(1-\varepsilon)\lambda$ on the right and letting $\varepsilon\downarrow0$ shows that the two conventions give the same $J_{2,I}^p$.

\needspace{12\baselineskip}
\begin{cor}\label{cor:jump-variation}
Let $1<p<\infty$, $2<r<\infty$, and $n\in\NN$. If a log-concave probability measure $\mu$ on $\R^n$ satisfies
\[
 \int\limits_{\R^n}\mathbf{y}\dd\mu(\mathbf{y})=\mathbf{0},
\]
then for every $f\in L^p(\R^n)$,
\begin{align}
 \sup\limits_{\lambda>0}
 \left\|\lambda N_{\lambda,(0,\infty)}(A_\cdot f)^{\frac{1}{2}}\right\|_{L^p(\R^n)}
 &\le C_p\|f\|_{L^p(\R^n)},\label{eq:full-jump}\\
 \left\|V_{(0,\infty)}^r(A_\cdot f)\right\|_{L^p(\R^n)}
 &\le C_{p,r}\|f\|_{L^p(\R^n)} .\label{eq:full-var}
\end{align}
Here $C_p$ depends only on $p$ and $C_{p,r}$ only on $p,r$.
\end{cor}
\begin{proof}
Fix a finite set $I\subset(0,\infty)$ with $\#I\ge2$. Assume first that $\mu$ is isotropic. Put
\[
 \mathcal J\deq\{k\in\ZZ:I\cap [2^k,2^{k+1})\ne\varnothing\},\quad
 R_t f\deq A_t f-H_{4^k}f,\quad t\in[2^k,2^{k+1}),\ k\in\ZZ .
\]
We use the notation from the proof of Theorem~\ref{thm:logconcave}. By \eqref{ha:U}, the map $\theta\mapsto2^kt(\theta)$ is a strictly decreasing bijection from $[0,\pi]$ onto $[2^k,2^{k+1}]$. Hence by~\eqref{ha:vnorm},
\[
 [R_\cdot f]_{[2^k,2^{k+1})}\le[(A_{2^kt(\cdot)}-H_{4^k})f]_{[0,\pi]},\qquad k\in\mathcal J .
\]
Take any $t_0<\cdots<t_m$ with $t_0,\ldots,t_m\in I$. Since $\lfloor\log_2t_0\rfloor\le\cdots\le \lfloor\log_2t_m\rfloor$, both $\lfloor\log_2t_{j-1}\rfloor$ and $\lfloor\log_2t_j\rfloor$ increase strictly as $j$ ranges over the indices for which $\lfloor\log_2t_{j-1}\rfloor<\lfloor\log_2t_j\rfloor$. Thus
\[
 \begin{aligned}
 &\sum\limits_{j=1}^m|R_{t_j}f-R_{t_{j-1}}f|^2\\
 &\quad\le\sum\limits_{k\in\mathcal J}\big(V_{[2^k,2^{k+1})}^2(R_\cdot f)\big)^2
 +2\sum\limits_{\substack{1\le j\le m\\ \lfloor\log_2t_{j-1}\rfloor<\lfloor\log_2t_j\rfloor}}
 \big(|R_{t_j}f|^2+|R_{t_{j-1}}f|^2\big)\\
 &\quad\le\sum\limits_{k\in\mathcal J}\left(\big(V_{[2^k,2^{k+1})}^2(R_\cdot f)\big)^2
 +4\sup\limits_{t\in [2^k,2^{k+1})}|R_t f|^2\right)\\
 &\quad\le4\sum\limits_{k\in\mathcal J}[(A_{2^kt(\cdot)}-H_{4^k})f]_{[0,\pi]}^2 .
 \end{aligned}
\]
Taking the supremum and using $\lambda N_{\lambda,I}(R_\cdot f)^{\frac{1}{2}}\le V_I^2(R_\cdot f)$, \eqref{ha:Sbound}, and~\eqref{ha:B}, we get
\[
 J_{2,I}^p(R_\cdot f)\le\|V_I^2(R_\cdot f)\|_p
 \le2\|\mathcal S_{\mathcal J}f\|_p\le C_p\|f\|_p .
\]

By \eqref{ha2:heat}, the convolution kernel of $H_{\frac{4^{\min\mathcal J}}{2}}$ is an even probability density, so
\[
 \begin{gathered}
 H_{\frac{4^{\min\mathcal J}}{2}}=H_{\frac{4^{\min\mathcal J}}{2}}^*,\qquad H_{\frac{4^{\min\mathcal J}}{2}}1=H_{\frac{4^{\min\mathcal J}}{2}}^*1=1,\\
 g\ge0\ \Longrightarrow\ H_{\frac{4^{\min\mathcal J}}{2}}g\ge0,\\
 \|H_{\frac{4^{\min\mathcal J}}{2}}g\|_{L^1(\R^n)}\le\|g\|_{L^1(\R^n)},\qquad
 \|H_{\frac{4^{\min\mathcal J}}{2}}g\|_{L^\infty(\R^n)}\le\|g\|_{L^\infty(\R^n)} .
 \end{gathered}
\]
For $t\in I$, the heat semigroup property gives
\[
 \begin{gathered}
 4^{\lfloor\log_2t\rfloor-\min\mathcal J}\in\NN,\\
 A_t f-R_t f=H_{4^{\lfloor\log_2t\rfloor}}f=(H_{\frac{4^{\min\mathcal J}}{2}}^*)^{4^{\lfloor\log_2t\rfloor-\min\mathcal J}}H_{\frac{4^{\min\mathcal J}}{2}}^{4^{\lfloor\log_2t\rfloor-\min\mathcal J}}f .
 \end{gathered}
\]
Since $4^{\lfloor\log_2t\rfloor-\min\mathcal J}$ is nondecreasing, the scalar case of~\cite[p.~799, Theorem~1.2, (1.4)]{MSZKjump} and~\cite[p.~805, Corollary~2.2]{MSZKjump} give
\[
 \begin{aligned}
 J_{2,I}^p(A_\cdot f-R_\cdot f)
 &\le J_{2,\NN}^p\big(((H_{\frac{4^{\min\mathcal J}}{2}}^*)^jH_{\frac{4^{\min\mathcal J}}{2}}^jf)_{j\in\NN}\big)\le C_p\|f\|_p,\\
 J_{2,I}^p(A_\cdot f)
 &\le C_p\big(J_{2,I}^p(A_\cdot f-R_\cdot f)+J_{2,I}^p(R_\cdot f)\big)
 \le C'_p\|f\|_p .
 \end{aligned}
\]
For every $1<q<\infty$ and every $f\in L^q(\R^n)$, we obtain from~\cite[p.~805, Lemma~2.3, (2.10)]{MSZKjump}, Chebyshev's inequality, and the preceding estimate that
\[
 \|V_I^r(A_\cdot f)\|_{L^{q,\infty}(\R^n)}
 \le C_{q,r}J_{2,I}^q(A_\cdot f)\le C'_{q,r}\|f\|_q .
\]
Taking $q=\frac{1+p}{2}$ and $q=2p$ in turn, we apply the Marcinkiewicz interpolation theorem~\cite[Appendix~B.1, theorem on p.~272]{Stein} to the sublinear operator $f\mapsto V_I^r(A_\cdot f)$ from $L^q(\R^n)$ to $L^{q,\infty}(\R^n)$ to obtain
\[
 \|V_I^r(A_\cdot f)\|_p\le C_{p,r}\|f\|_p .
\]
All these bounds are independent of $I$.

If $\mu=\delta_{\mathbf{0}}$, then $A_t f=f$ and both left-hand sides vanish. For all other $\mu$, let $F,D,\nu$ be as in the proof of Lemma~\ref{lem:pre}, and write $A_t^\nu$ for the average in~\eqref{eq:av} with $\mu=\nu$. Fix $\lambda>0$. By \eqref{ha:sliceav}, Fubini's theorem, and~\eqref{ha:slice},
\[
 \begin{aligned}
 \left\|\lambda N_{\lambda,I}(A_\cdot f)^{\frac{1}{2}}\right\|_p^p
 &=\frac{1}{|\det D|}\int\limits_{F^\perp}
 \left\|\lambda N_{\lambda,I}(A_\cdot^\nu \big(f(\mathbf{z}+D^{-1}\,\cdot\,)\big))^{\frac{1}{2}}\right\|_{L^p(F)}^p\dd\mathbf{z}\\
 &\le\frac{C_p^p}{|\det D|}\int\limits_{F^\perp}
 \|f(\mathbf{z}+D^{-1}\,\cdot\,)\|_{L^p(F)}^p\dd\mathbf{z}=C_p^p\|f\|_p^p,\\
 \|V_I^r(A_\cdot f)\|_p^p
 &=\frac{1}{|\det D|}\int\limits_{F^\perp}
 \|V_I^r(A_\cdot^\nu \big(f(\mathbf{z}+D^{-1}\,\cdot\,)\big))\|_{L^p(F)}^p\dd\mathbf{z}\\
 &\le C_{p,r}^p\|f\|_p^p .
 \end{aligned}
\]
Let $I$ increase through finite sets to $\mathbb Q\cap(0,\infty)$. By Lemma~\ref{lem:pre} and the strict inequality in the definition of the jump counting function, almost everywhere we have
\[
 N_{\lambda,I}(A_\cdot f)\uparrow N_{\lambda,(0,\infty)}(A_\cdot f),\qquad
 V_I^r(A_\cdot f)\uparrow V_{(0,\infty)}^r(A_\cdot f).
\]
Applying the monotone convergence theorem and then taking the supremum over $\lambda>0$, we obtain \eqref{eq:full-jump} and~\eqref{eq:full-var}.
\end{proof}

\needspace{8\baselineskip}
\begin{rem}
Taking $\dd\mu(\mathbf{y})\deq|K|^{-1}\ind_K(\mathbf{y})\dd\mathbf{y}$ in Corollary~\ref{cor:jump-variation} gives the $2$-jump and $r$-variation estimates for the averages $A_t^K$ of Theorem~\ref{thm:A}.

For convex bodies symmetric about the origin, Bourgain, Mirek, Stein, and Wr\'obel~\cite[p.~59, Theorems~1.1 and 1.2]{BMSW} and Mirek, Stein, and Zorin-Kranich~\cite[p.~530, Theorems~1.9 and 1.11, (1.10) and (1.13)]{MSZK} proved \eqref{eq:full-var} and~\eqref{eq:full-jump}, respectively. Both papers obtained the estimates for $\frac{3}{2}<p<4$ over all $t\in(0,\infty)$ and for $1<p<\infty$ over $t\in\{2^k:k\in\ZZ\}$. For each fixed $1\le q\le\infty$, both estimates for the unit ball of $\ell_n^q$ hold over all radii for $1<p<\infty$, with constants that may depend on $q$. See~\cite[p.~60, Theorem~1.3]{BMSW} and~\cite[p.~530, Theorem~1.14, (1.16)]{MSZK}, respectively.

For the two classes of convex bodies above, in the respective ranges of exponents for all radii, two proofs of~\eqref{eq:body-short} are given in~\cite[p.~80, (4.1), and pp.~85--91, \S\S4.1--4.2]{BMSW} and~\cite[p.~530, Theorem~1.11, (1.12), and Theorem~1.14, (1.15)]{MSZK}. For the unit ball of $\ell_n^q$, the constant may depend on $p,q$. By the continuity in Lemma~\ref{lem:pre}, the intervals $[2^k,2^{k+1})$ in (4.1) of~\cite{BMSW} may be replaced by $[2^k,2^{k+1}]$.

Corollary~\ref{cor:jump-variation} proves the conjecture in~\cite[p.~62, following (1.11)]{BMSW} that for every convex body symmetric about the origin, \eqref{eq:full-var} holds for $1<p<\infty$ and $2<r<\infty$ with a constant depending only on $p,r$.
\end{rem}

\needspace{12\baselineskip}

\section{Proofs of Theorems~\ref*{thm:B} and~\ref*{thm:C}}\label{sec:B}

\subsection{A local maximal inequality and the sufficiency of the spectral condition}\label{sec:applications}

\needspace{6\baselineskip}
\begin{lem}\label{mixed}
Let $m,d\in\NN$ and set $\nu\deq\mathcal L^d\otimes\gamma_m$.
Suppose that $1<p\le\frac{4}{3}$ and that $K\subset\R^{d+m}$ is a convex body symmetric about the origin. Then for every $f\in L^p(\nu)$,
\begin{equation}\label{eq:mix-goal}
 \left\|\sup\limits_{r>0}
 \frac{1}{\nu(\mathbf{z}_0+rK)}\int\limits_{\mathbf{z}_0+rK}|f|\dd\nu
 \right\|_{L^p_{\mathbf{z}_0}(\nu)}
 \le C_{m,p}\|f\|_{L^p(\nu)} .
\end{equation}
The constant $C_{m,p}$ is independent of $d,K$.
\end{lem}
\begin{proof}
Throughout the proof, $C,c>0$ depend only on $m,p$. Set
\begin{equation}\label{mix:exps}
 \alpha\deq1-\frac{1}{p},\qquad q\deq\left(1-\frac{\alpha}{4}\right)^{-1},\qquad
 \eta\deq\frac{3\alpha}{2-\alpha} .
\end{equation}
Then $0<\alpha\le\frac{1}{4}$, $1<q<p$, $0<\eta<1$, and
\[
 \frac{1}{p}=\frac{1-\eta}{q}+\frac{\eta}{2},\qquad
 \left(\frac{7}{8}\right)^2\eta\ge\frac{147}{128}\alpha>\alpha .
\]
We first assume that $0\le f\in C_c(\R^{d+m})$.

\stepnum{1}
Let $(\mathbf{Y},\mathbf{V})\in\R^d\times\R^m$ be uniformly distributed on $K$. Choose an orthogonal matrix $O$ as in~\cite[p.~171, Theorem~4.1.5]{HornJohnson} so that
\[
 \Cov(O\mathbf{V})=D^2,\qquad D\deq\operatorname{diag}(\tau_1,\ldots,\tau_m),\qquad
 \tau_1\ge\cdots\ge\tau_m>0 .
\]
Set $B_1\deq\Cov(\mathbf{Y},O\mathbf{V})D^{-2}$. Since $K$ has nonempty interior, $\Cov(\mathbf{Y}-B_1O\mathbf{V})$ is positive definite. Taking $A\deq\Cov(\mathbf{Y}-B_1O\mathbf{V})^{-\frac{1}{2}}$, we have
\[
 \begin{gathered}
 \Cov(\mathbf{Y}-B_1O\mathbf{V},O\mathbf{V})=\Cov(\mathbf{Y},O\mathbf{V})-B_1D^2=0,\\
 \Cov(A(\mathbf{Y}-B_1O\mathbf{V}),D^{-1}O\mathbf{V})=0 .
 \end{gathered}
\]
Define $\Psi(\mathbf{y},\mathbf{v})\deq(A(\mathbf{y}-B_1O\mathbf{v}),O\mathbf{v})$. Since $O_\#\gamma_m=\gamma_m$, for $\mathbf{z}_0\in\R^{d+m}$ and $r>0$ we have
\[
\begin{aligned}
 \Psi_\#\nu&=|\det A|^{-1}\nu,\qquad
 \|f\circ\Psi^{-1}\|_{L^p(\nu)}=|\det A|^{\frac{1}{p}}\|f\|_{L^p(\nu)},\\
 \frac{\displaystyle\int\limits_{\Psi\mathbf{z}_0+r\Psi K} f\circ\Psi^{-1}\dd\nu}
 {\nu(\Psi\mathbf{z}_0+r\Psi K)}
 &=\frac{\displaystyle\int\limits_{\mathbf{z}_0+rK} f\dd\nu}{\nu(\mathbf{z}_0+rK)} .
\end{aligned}
\]
Since $\Cov(A(\mathbf{Y}-B_1O\mathbf{V}),D^{-1}O\mathbf{V})=0$ and both components are isotropic, replacing $K,f$ by $\Psi K$ and $f\circ\Psi^{-1}$ allows us to assume that there is a convex body $B$ symmetric about the origin such that
\begin{equation}\label{mix:isotropic}
\begin{aligned}
 K&=\{(\mathbf{y},D\mathbf{z}):(\mathbf{y},\mathbf{z})\in B\},\qquad
 \dd\mu\deq\frac{\ind_B(\mathbf{y},\mathbf{z})}{|B|}\dd\mathbf{y}\dd\mathbf{z},\\
 \E_\mu(\mathbf{y},\mathbf{z})&=\mathbf{0},\qquad \Cov_\mu((\mathbf{y},\mathbf{z}))=I_{d+m}.
\end{aligned}
\end{equation}

Fix a unit vector $\mathbf{\bm{\vartheta}}\in\R^d$. By Fubini's theorem, the densities of $(\langle\mathbf{\bm{\vartheta}},\mathbf{y}\rangle,\mathbf{z})$ and $\mathbf{z}$ under $\mu$ are, respectively,
\begin{equation}\label{mix:marginals}
 g_{\mathbf{\bm{\vartheta}}}(t,\mathbf{z})\deq\frac{1}{|B|}\int\limits_{\mathbf{\bm{\vartheta}}^\perp}\ind_B(t\mathbf{\bm{\vartheta}}+\mathbf{y},\mathbf{z})\dd\mathbf{y},
 \qquad k(\mathbf{z})\deq\int\limits_{\R} g_{\mathbf{\bm{\vartheta}}}(t,\mathbf{z})\dd t .
\end{equation}
By~\cite[p.~374, Corollary~3.5]{BL}, $g_{\mathbf{\bm{\vartheta}}},k$ are log-concave. When $d=1$, we have $g_{\mathbf{\bm{\vartheta}}}(t,\mathbf{z})=|B|^{-1}\ind_B(t\mathbf{\bm{\vartheta}},\mathbf{z})$. For $g\in\{g_{\mathbf{\bm{\vartheta}}},k\}$, let $h$ be $m+1$ or $m$, respectively. For $\mathbf{u}\in\R^h$, the symmetry $B=-B$, \eqref{mix:isotropic}, and the reverse Fatou lemma give
\[
 \begin{gathered}
 g(-\mathbf{u})=g(\mathbf{u}),\qquad
 \limsup\limits_{\mathbf{v}\to\mathbf{u}}g(\mathbf{v})\le g(\mathbf{u}),\\
 \int\limits_{\R^h}\mathbf{u}\mathbf{u}^*g(\mathbf{u})\dd\mathbf{u}=I_h .
 \end{gathered}
\]
By~\cite[p.~2761, Theorem~2(a),(b)]{haKS},
\begin{equation}\label{mix:proj}
 g(\mathbf{u})\le C e^{-c|\mathbf{u}|},\qquad
 g(\mathbf{u})\ge c\quad\text{if }|\mathbf{u}|\le \frac{1}{9} .
\end{equation}
For $\mathbf{z}\in\R^m$, take $\beta=\frac{3}{4}$. For $t,v\in\R$ with $|v|\le \frac{1}{9}$, log-concavity of $g_{\mathbf{\bm{\vartheta}}}$ and \eqref{mix:proj} give
\[
 g_{\mathbf{\bm{\vartheta}}}(\beta t+(1-\beta)v,\beta \mathbf{z})\ge c^{1-\beta}g_{\mathbf{\bm{\vartheta}}}(t,\mathbf{z})^\beta.
\]
In the integral defining $k(\beta \mathbf{z})$, put $w=\beta t+(1-\beta)v$ and restrict the integration to $|v|\le \frac{1}{9}$. This gives
\[
 k(\beta \mathbf{z})\ge(1-\beta)\int\limits_{-\frac{1}{9}}^{\frac{1}{9}}
 g_{\mathbf{\bm{\vartheta}}}(\beta t+(1-\beta)v,\beta \mathbf{z})\dd v
 \ge \frac{2}{9}(1-\beta)c^{1-\beta}g_{\mathbf{\bm{\vartheta}}}(t,\mathbf{z})^\beta .
\]
Hence
\begin{equation}\label{mix:dom}
 g_{\mathbf{\bm{\vartheta}}}(t,\mathbf{z})\le C k(\beta\mathbf{z})^{\frac{1}{\beta}},\qquad \beta=\frac{3}{4}.
\end{equation}

\stepnum{2}
For $\mathbf{z}_0=(\mathbf{x},\mathbf{v})\in\R^d\times\R^m$ and $r>0$, set
\begin{equation}\label{mix:average}
 \mathcal A_r^{\nu,K} f(\mathbf{z}_0)\deq
 \frac{1}{\nu(\mathbf{z}_0+rK)}\int\limits_{\mathbf{z}_0+rK}f\dd\nu .
\end{equation}
Making the change of variables $(\mathbf{x}',\mathbf{v}')=(\mathbf{x}+r\mathbf{y},\mathbf{v}+rD\mathbf{z})$ in \eqref{mix:average} and using \eqref{mix:isotropic} and \eqref{mix:marginals}, we obtain
\begin{equation}\label{mix:weight}
\begin{aligned}
 &\varphi_m(\mathbf{v})^{\frac{1}{p}}\mathcal A_r^{\nu,K} f(\mathbf{x},\mathbf{v})\\
 &\quad=\int\limits_B \varphi_m(\mathbf{v}+rD\mathbf{z})^{\frac{1}{p}}f(\mathbf{x}+r\mathbf{y},\mathbf{v}+rD\mathbf{z})W_r(\mathbf{v},\mathbf{z})\dd\mu(\mathbf{y},\mathbf{z}),\\
 &W_r(\mathbf{v},\mathbf{z})\deq\frac{\varphi_m(\mathbf{v})^{\frac{1}{p}}\varphi_m(\mathbf{v}+rD\mathbf{z})^\alpha}{\displaystyle\int\limits_{\R^m} k(\mathbf{z}')\varphi_m(\mathbf{v}+rD\mathbf{z}')\dd\mathbf{z}'}.
\end{aligned}
\end{equation}
Fix $\mathbf{z}\in\R^m$ with $k(\mathbf{z})>0$.
For $1\le i\le m$, choose $\epsilon_i\in\{-1,1\}$ so that $\epsilon_i v_i\le0$ and write
\begin{equation}\label{mix:box}
\begin{aligned}
 I&\deq\prod\limits_{i=1}^m
 \epsilon_i\left[0,\frac{1}{9\sqrt m(1+r\tau_i)}\right],\qquad \mathbf{u}\in I,\\
 \mathbf{z}'&\deq\alpha\mathbf{z}+(1-2\alpha)\mathbf{u}=\alpha \mathbf{z}+(1-\alpha)\frac{1-2\alpha}{1-\alpha}\mathbf{u} .
\end{aligned}
\end{equation}
By \eqref{mix:box} and the choice of $\epsilon_i$,
\[
 \begin{gathered}
 \langle \mathbf{v},rD\left(\frac{1-2\alpha}{1-\alpha}\mathbf{u}\right)\rangle\le0,\qquad |rD\left(\frac{1-2\alpha}{1-\alpha}\mathbf{u}\right)|\le \frac{1}{9},\\
 |rD\left(\mathbf{z}-\frac{1-2\alpha}{1-\alpha}\mathbf{u}\right)|^2\ge\frac{|rD\mathbf{z}|^2}{2}-|rD\left(\frac{1-2\alpha}{1-\alpha}\mathbf{u}\right)|^2.
 \end{gathered}
\]
Since $|\mathbf{u}|\le \frac{1}{9}$, \eqref{mix:proj} and log-concavity of $k$ give
\begin{align*}
 k(\mathbf{z}')&\ge k\left(\frac{\mathbf{z}}{2}\right)^{2\alpha} k(\mathbf{u})^{1-2\alpha}\ge c^{1-2\alpha} k\left(\frac{\mathbf{z}}{2}\right)^{2\alpha},\\
 \varphi_m(\mathbf{v}+rD\mathbf{z}')
 &=\varphi_m(\mathbf{v}+rD\mathbf{z})^\alpha\varphi_m(\mathbf{v}+rD\left(\frac{1-2\alpha}{1-\alpha}\mathbf{u}\right))^{1-\alpha}
 \\
 &\quad{}\times\exp\left(\frac{\alpha(1-\alpha)}{2}|rD\left(\mathbf{z}-\frac{1-2\alpha}{1-\alpha}\mathbf{u}\right)|^2\right)\\
 &\ge c\varphi_m(\mathbf{v}+rD\mathbf{z})^\alpha\varphi_m(\mathbf{v})^{1-\alpha}e^{c|rD\mathbf{z}|^2} .
\end{align*}

Since $\dd\mathbf{z}'=(1-2\alpha)^m\dd\mathbf{u}$ and $1-2\alpha\ge\frac{1}{2}$, integration over $\mathbf{u}\in I$ yields
\[
 \begin{aligned}
 &\int\limits_{\R^m} k(\mathbf{z}')\varphi_m(\mathbf{v}+rD\mathbf{z}')\dd\mathbf{z}'\\
 &\ge c\,|I| k\left(\frac{\mathbf{z}}{2}\right)^{2\alpha}\varphi_m(\mathbf{v}+rD\mathbf{z})^\alpha\varphi_m(\mathbf{v})^{1-\alpha}e^{c|rD\mathbf{z}|^2}.
 \end{aligned}
\]
Combining \eqref{mix:weight} with $|I|=(\frac{1}{9\sqrt m})^m\prod\limits_{i=1}^m(1+r\tau_i)^{-1}$, we find that
\begin{equation}\label{mix:w}
 W_r(\mathbf{v},\mathbf{z})\le C k\left(\frac{\mathbf{z}}{2}\right)^{-2\alpha}
 \prod\limits_{i=1}^{m}(1+r\tau_i)\exp(-c|rD\mathbf{z}|^2) .
\end{equation}

For $0\le G\in C_c(\R^{d+m})$, $(\mathbf{x},\mathbf{a})\in\R^d\times\R^m$, $L\ge1$, and $r>0$, write
\begin{equation}\label{mix:SL}
 \begin{aligned}
 S_{L,r}G(\mathbf{x},\mathbf{a})&\deq\prod\limits_{i=1}^{m}(1+r\tau_i)
 \int\limits_{\substack{(\mathbf{y},\mathbf{z})\in B\\ |rD\mathbf{z}|_\infty\le L}}
 k\left(\frac{\mathbf{z}}{2}\right)^{-2\alpha}|G(\mathbf{x}+r\mathbf{y},\mathbf{a}+r\mathbf{z})|\dd\mu(\mathbf{y},\mathbf{z}),\\
 S_LG(\mathbf{x},\mathbf{a})&\deq\sup\limits_{r>0}S_{L,r}G(\mathbf{x},\mathbf{a}).
 \end{aligned}
\end{equation}
For $(\mathbf{y},\mathbf{z})\in B$ and $0<\beta<1$, convexity gives
\begin{equation}\label{mix:inner}
\begin{aligned}
 (\beta \mathbf{y},\beta \mathbf{z})+(1-\beta)B&\subset B,\\
 \beta \mathbf{y}+(1-\beta)\{\mathbf{y}':(\mathbf{y}',\mathbf{0})\in B\}
 &\subset\{\mathbf{y}':(\mathbf{y}',\beta \mathbf{z})\in B\},\\
 k(\beta \mathbf{z})&\ge(1-\beta)^d k(\mathbf{0})>0 .
\end{aligned}
\end{equation}
It follows from \eqref{mix:inner} that for $(\mathbf{y},\mathbf{z})\in B$,
\[
 k\left(\frac{\mathbf{z}}{2}\right)^2\ge 2^{-2d}k(\mathbf{0})^2>0 .
\]
Since $\mu\{|rD\mathbf{z}|_\infty=L\}=0$ and $G\in C_c(\R^{d+m})$, dominated convergence shows that $S_{L,r}G(\mathbf{x},\mathbf{a})$ is continuous in $r>0$.
Split the integral in \eqref{mix:weight} according to $l\le |rD\mathbf{z}|_\infty<l+1$, where $l=0,1,\ldots$. Putting $\mathbf{v}=D\mathbf{a}$ and using \eqref{mix:w} and \eqref{mix:SL}, we obtain
\begin{equation}\label{mix:sum}
 \begin{aligned}
 &\left\|\sup\limits_{r>0}\mathcal A_r^{\nu,K} f\right\|_{L^p(\nu)}\\
 &\quad\le C|\det D|^{\frac{1}{p}}\sum\limits_{l=0}^{\infty} e^{-cl^2}\left\|S_{l+1}\left[(\mathbf{x},\mathbf{a})\mapsto\varphi_m(D\mathbf{a})^{\frac{1}{p}}f(\mathbf{x},D\mathbf{a})\right]\right\|_p .
 \end{aligned}
\end{equation}

\stepnum{3}
Let $n\in\NN$ and let $\lambda$ be a finite signed measure on $\R^n$ with a bounded, compactly supported density $\psi$. For $G\in L^1_{\loc}(\R^n)$ and $r>0$, write
\begin{equation}\label{mix:operator}
 T_r^\lambda G(\mathbf{x})\deq\int\limits_{\R^n}G(\mathbf{x}+r\mathbf{y})\dd\lambda(\mathbf{y}),\qquad
 T_*^\lambda G\deq\sup\limits_{r>0}|T_r^\lambda G|.
\end{equation}
We use the notation of \eqref{ha:tv-def}. Let $A\ge0$ and suppose that in every unit direction $\mathbf{e}$ the one-dimensional marginal density $a_{\mathbf{e}}$ of $\lambda$ satisfies
\begin{equation}\label{mix:bv}
 \int\limits_{\R}(1+|t|)|a_{\mathbf{e}}(t)|\dd t+
 \operatorname{TV}(a_{\mathbf{e}})+\operatorname{TV}(t a_{\mathbf{e}})\le A .
\end{equation}
By \eqref{pre:fourier}, $\|\widehat\lambda\|_\infty\le A$. Let $G\in L^2(\R^n)$ and write
$b(\mathbf{\bm{\xi}})\deq\widehat\lambda(-\mathbf{\bm{\xi}})-\lambda(\R^n)e^{-|\mathbf{\bm{\xi}}|^2}$.
Let $|\mathbf{e}|=1$ and $R>0$. Since $\psi$ has compact support, we may take $a_{\mathbf{e}}$ to have compact support. Choose $\chi\in C_c^\infty(\R)$ equal to $1$ on a neighborhood of $\supp a_{\mathbf{e}}$. By \eqref{mix:bv}, differentiation under the integral sign, and integration by parts with the test function $\chi(t)e^{\mathrm i Rt}$ as in~\cite[p.~117, (3.1)]{AFP}, we have
\[
 \begin{aligned}
 \widehat\lambda(-R\mathbf{e})-\lambda(\R^n)
 &=\int\limits_{\R}(e^{\mathrm iRt}-1)a_{\mathbf{e}}(t)\dd t,\\
 \partial_R\widehat\lambda(-R\mathbf{e})
 &=\mathrm i\int\limits_{\R}e^{\mathrm iRt}t a_{\mathbf{e}}(t)\dd t,\\
 R\left|\int\limits_{\R}e^{\mathrm iRt}h(t)\dd t\right|
 &=\left|\int\limits_{\R}e^{\mathrm iRt}\dd Dh(t)\right|\le\operatorname{TV}(h)
 \end{aligned}
\]
for $h(t)=a_{\mathbf{e}}(t)$ or $h(t)=t a_{\mathbf{e}}(t)$. Together with $|e^{\mathrm iRt}-1|\le R|t|$, this gives
\begin{equation}\label{mix:radial}
 \begin{aligned}
 |\widehat\lambda(-R\mathbf{e})-\lambda(\R^n)|+|R\partial_R\widehat\lambda(-R\mathbf{e})|&\le2AR,
 &&0<R\le1,\\
 R|\widehat\lambda(-R\mathbf{e})|+|R\partial_R\widehat\lambda(-R\mathbf{e})|&\le A,
 &&R>1 .
 \end{aligned}
\end{equation}
For each $j\in\ZZ$, set
\[
 \alpha_j\deq\sup\limits_{2^{j-1}\le|\mathbf{\bm{\xi}}|\le2^{j+1}} |b(\mathbf{\bm{\xi}})|,\qquad \beta_j\deq\sup\limits_{2^{j-1}\le|\mathbf{\bm{\xi}}|\le2^{j+1}} |\mathbf{\bm{\xi}}\cdot\nabla b(\mathbf{\bm{\xi}})|.
\]
By $|\lambda(\R^n)|\le \|\widehat\lambda\|_\infty$ and \eqref{mix:radial},
\[
 \begin{aligned}
  \alpha_j&\le C\min\limits\{\|\widehat\lambda\|_\infty,A2^{-|j|}\}
  \le C \|\widehat\lambda\|_\infty^{\frac{1}{4}}A^{\frac{3}{4}}2^{-\frac{3|j|}{4}},\\
  \beta_j&\le CA .
  \end{aligned}
\]
Put
\[
 \kappa(\mathbf{x})\deq\psi(-\mathbf{x})-\lambda(\R^n)(4\pi)^{-\frac{n}{2}}e^{-\frac{|\mathbf{x}|^2}{4}},\qquad
 \kappa_r(\mathbf{x})\deq r^{-n}\kappa(\frac{\mathbf{x}}{r}).
\]
By \eqref{pre:fourier} and \eqref{ha2:heat},
\[
 \kappa\in L^1(\R^n)\cap L^2(\R^n),\qquad \widehat\kappa=b,\qquad \kappa_r*G=T_r^\lambda G-\lambda(\R^n)H_{r^2}G.
\]
Since $\psi$ has compact support, $\widehat\kappa$ is smooth. With the Fourier transform convention of~\cite[p.~35]{DGM}, we have
\[
 \begin{gathered}
 \int\limits_{\R^n}e^{-2\pi\mathrm i\langle \mathbf{x},\mathbf{\bm{\xi}}\rangle}(2\pi)^n\kappa(2\pi \mathbf{x})\dd\mathbf{x}=b(\mathbf{\bm{\xi}}),\\
 r^{-n}(2\pi)^n\kappa\left(\frac{2\pi\mathbf{x}}{r}\right)=\kappa_{\frac{r}{2\pi}}(\mathbf{x}).
 \end{gathered}
\]
Applying~\cite[p.~89, Lemma~5.14]{DGM} to $(2\pi)^n\kappa(2\pi\,\cdot)$ (see also~\cite[pp.~1470--1471, Lemma~3]{BourgainL2} for $G\in\mathcal S(\R^n)$), we obtain
\begin{align*}
 \left\|\sup\limits_{r>0}|T_r^\lambda G-\lambda(\R^n)H_{r^2}G|\right\|_2
 &\le C\sum\limits_{j\in\ZZ}\sqrt{\alpha_j(\alpha_j+\beta_j)}\,\|G\|_2\\
 &\le C A^{\frac{7}{8}}\|\widehat\lambda\|_\infty^{\frac{1}{8}}\sum\limits_{j\in\ZZ}2^{-\frac{3|j|}{8}}\|G\|_2 .
\end{align*}
By the density of $C_c^\infty(\R^n)$ and a change of variables, for $1\le a<\infty$ and $h\in L^a(\R^n)$ the map from $(0,\infty)$ to $L^a(\R^n)$ given by $r\mapsto r^{-n}h(\frac{\cdot}{r})$ is continuous in the $L^a$ norm. Thus, as $r'\to r>0$,
\[
 |(\kappa_r*G)(\mathbf{x})-(\kappa_{r'}*G)(\mathbf{x})|\le\|\kappa_r-\kappa_{r'}\|_2\|G\|_2\to0.
\]
Combining \eqref{ha:heatmax} with $|\lambda(\R^n)|\le \|\widehat\lambda\|_\infty\le A^{\frac{7}{8}}\|\widehat\lambda\|_\infty^{\frac{1}{8}}$, we get
\begin{equation}\label{mix:grid}
 \|T_*^\lambda G\|_2\le C A^{\frac{7}{8}}\|\widehat\lambda\|_\infty^{\frac{1}{8}}\|G\|_2 .
\end{equation}
Alternatively, for $A>0$ and $\mathbf{\bm{\xi}}\ne\mathbf{0}$, \eqref{mix:radial} gives
\[
 |b(\mathbf{\bm{\xi}})|\le CA\min\limits\{|\mathbf{\bm{\xi}}|,|\mathbf{\bm{\xi}}|^{-1}\},\qquad
 |\langle\mathbf{\bm{\xi}},\nabla b(\mathbf{\bm{\xi}})\rangle|\le CA.
\]
We also have $\|b\|_\infty\le 2\|\widehat\lambda\|_\infty$. Taking $a=\frac{b}{A}$ and $\sigma=1$ in~\cite[p.~4, Theorem~1.8, (1.16)--(1.18), and p.~8, \S1.3, items (3) and (8)]{CW26}, we obtain the convolution kernel $\frac{(2\pi)^n\kappa(2\pi\,\cdot)}{A}$, and $J$ may be taken to be an absolute constant. Hence
\[
 \left\|\sup\limits_{r>0}|\kappa_r*G|\right\|_2\le C A^{\frac{3}{4}}\|\widehat\lambda\|_\infty^{\frac{1}{4}}\|G\|_2
 \le C A^{\frac{7}{8}}\|\widehat\lambda\|_\infty^{\frac{1}{8}}\|G\|_2 .
\]

\stepnum{4}
For each integer $0\le b\le m$, write
\[
 \mathbf{z}=(\mathbf{u},\mathbf{s})\in\R^b\times\R^{m-b},\qquad H_b(\mathbf{s})\deq k(\mathbf{0},\frac{2}{3}\mathbf{s})^{\frac{3}{2}}.
\]
If $|\mathbf{u}|_\infty\le\frac{1}{54\sqrt m}$, the identities
\[
 \left(\frac{\mathbf{u}}{2},\frac{\mathbf{s}}{2}\right)=\frac{3}{4}\left(\mathbf{0},\frac{2\mathbf{s}}{3}\right)+\frac{1}{4}(2\mathbf{u},\mathbf{0}),\qquad
 \left(\mathbf{0},\frac{2\mathbf{s}}{3}\right)=\frac{8}{9}\left(\frac{3\mathbf{u}}{4},\frac{3\mathbf{s}}{4}\right)+\frac{1}{9}(-6\mathbf{u},\mathbf{0}),
\]
and log-concavity of $k$ give
\[
 k\left(\frac{\mathbf{u}}{2},\frac{\mathbf{s}}{2}\right)^2\ge H_b(\mathbf{s})k(2\mathbf{u},\mathbf{0})^{\frac{1}{2}},\qquad
 H_b(\mathbf{s})\ge k\left(\frac{3\mathbf{u}}{4},\frac{3\mathbf{s}}{4}\right)^{\frac{4}{3}}k(-6\mathbf{u},\mathbf{0})^{\frac{1}{6}}.
\]
Together with \eqref{mix:proj} and \eqref{mix:dom}, this yields
\begin{equation}\label{mix:comp}
 k\left(\frac{\mathbf{u}}{2},\frac{\mathbf{s}}{2}\right)^2\ge cH_b(\mathbf{s}),\qquad
 g_{\mathbf{\bm{\vartheta}}}(t,\mathbf{u},\mathbf{s})\le Ck\left(\frac{3\mathbf{u}}{4},\frac{3\mathbf{s}}{4}\right)^{\frac{4}{3}}\le C'H_b(\mathbf{s}).
\end{equation}
If also $(\mathbf{y},\mathbf{u},\mathbf{s})\in B$, then \eqref{mix:inner} gives $k(\frac{3}{4}\mathbf{u},\frac{3}{4}\mathbf{s})\ge4^{-d}k(\mathbf{0})>0$, so $H_b(\mathbf{s})>0$.

By \eqref{mix:proj}, we may choose $B_0\ge1$ depending only on $m$ such that $\sup\limits_{0\le b\le m}\|H_b\|_\infty\le B_0$. For integers $j\ge0$, let $E_j\deq\{\mathbf{s}:B_0 e^{-j-1}<H_b(\mathbf{s})\le B_0e^{-j}\}$.
For $1\le i\le b$ take $0\le\delta_i\le\frac{1}{54\sqrt m}$ and set
\[
 \Delta\deq\operatorname{diag}(\delta_1,\ldots,\delta_b),\qquad \|\Delta\|_{\mathrm{op}}\le\frac{1}{54\sqrt m}.
\]
When $b=0$, we set $\|\Delta\|_{\mathrm{op}}\deq0$. Define measures on $\R^{d+m}$ and $\R^{d+m-b}$, respectively, by
\begin{equation}\label{mix:measures}
\begin{aligned}
 \dd\lambda_{\Delta,j}(\mathbf{y},\mathbf{w},\mathbf{s})
 &\deq|B|^{-1}\ind_B(\mathbf{y},\Delta \mathbf{w},\mathbf{s})\ind_{\{|\mathbf{w}|_\infty\le1\}}\ind_{E_j}(\mathbf{s})\dd\mathbf{y}\dd\mathbf{w}\dd\mathbf{s},\\
 \dd\sigma_j(\mathbf{y},\mathbf{s})&\deq|B|^{-1}\ind_B(\mathbf{y},\mathbf{0},\mathbf{s})\ind_{E_j}(\mathbf{s})\dd\mathbf{y}\dd\mathbf{s} .
\end{aligned}
\end{equation}
When $\Delta=0$, $\lambda_{0,j}$ is the product of $\sigma_j$ and Lebesgue measure on $[-1,1]^b$.

For a unit vector $\mathbf{\bm{\vartheta}}\in\R^d$ write $t\deq\langle\mathbf{\bm{\vartheta}},\mathbf{y}\rangle$. By \eqref{mix:marginals} and \eqref{mix:measures}, the marginal densities of $\lambda_{\Delta,j}$ and $\sigma_j$ in the variables $(t,\mathbf{w},\mathbf{s})$ and $(t,\mathbf{s})$ are, respectively,
\begin{equation}\label{mix:projected}
 g_{\mathbf{\bm{\vartheta}}}(t,\Delta \mathbf{w},\mathbf{s})\ind_{\{|\mathbf{w}|_\infty\le1\}}\ind_{E_j}(\mathbf{s}),\qquad
 g_{\mathbf{\bm{\vartheta}}}(t,\mathbf{0},\mathbf{s})\ind_{E_j}(\mathbf{s}).
\end{equation}
Let $a(\mathbf{\bm{\zeta}})$ denote either density in \eqref{mix:projected}, with $\mathbf{\bm{\zeta}}$ given by $(t,\mathbf{w},\mathbf{s})\in\R^{1+m}$ or $(t,\mathbf{s})\in\R^{1+m-b}$, respectively.
By \eqref{mix:proj}, \eqref{mix:comp}, and the bound $|\mathbf{w}|\le\sqrt m$, we have
\begin{equation}\label{mix:decay}
 a(\mathbf{\bm{\zeta}})\le C\min\limits\{e^{-j},e^{-c|\mathbf{\bm{\zeta}}|}\}
 \le Ce^{-\frac{7}{8} j}e^{-c(1-\frac{7}{8})|\mathbf{\bm{\zeta}}|}.
\end{equation}
For $\lambda_{\Delta,j}$ and $\sigma_j$, take a unit vector $\mathbf{\bm{\omega}}=(\mathbf{\bm{\omega}}_{\mathbf{y}},\mathbf{\bm{\omega}}')$ in $\R^d\times\R^m$ and $\R^d\times\R^{m-b}$, respectively. Choose a unit vector $\mathbf{\bm{\vartheta}}\in\R^d$ such that $\mathbf{\bm{\omega}}_{\mathbf{y}}=|\mathbf{\bm{\omega}}_{\mathbf{y}}|\mathbf{\bm{\vartheta}}$. Set $\mathbf{e}\deq(|\mathbf{\bm{\omega}}_{\mathbf{y}}|,\mathbf{\bm{\omega}}')$. Then $\mathbf{e}$ is a unit vector in $\R^{1+m}$ or $\R^{1+m-b}$, respectively, and $\dim \mathbf{e}^\perp\le m$. The coordinate of the projection in the direction $\mathbf{\bm{\omega}}$ is $\langle \mathbf{e},\mathbf{\bm{\zeta}}\rangle$. For $\mathbf{v}\in \mathbf{e}^\perp$ and $t\in\R$, put
\[
 a_{\mathbf{e}}(t)\deq\int\limits_{\mathbf{e}^\perp}a(\mathbf{v}+t\mathbf{e})\dd\mathbf{v}.
\]
By the definition of $E_j$,
\[
 E_j=\{H_b>B_0e^{-j-1}\}\setminus\{H_b>B_0e^{-j}\}.
\]
Since $H_b$ and $g_{\mathbf{\bm{\vartheta}}}$ are log-concave, \eqref{mix:projected} shows that $\{t\in\R:a(\mathbf{v}+t\mathbf{e})>0\}$ is a union of at most two intervals. Split each interval at the origin and denote the resulting nonempty intervals by $\mathcal J_{\mathbf{v}}$. For $I\in\mathcal J_{\mathbf{v}}$, both $t\mapsto a(\mathbf{v}+t\mathbf{e})$ and $t\mapsto |t|a(\mathbf{v}+t\mathbf{e})$ are log-concave on $I$. Extending their restrictions to $I$ by zero, we obtain from \eqref{ha:unimodal} and \eqref{mix:decay} that
\[
 \begin{aligned}
 &\operatorname{TV}(t\mapsto a(\mathbf{v}+t\mathbf{e}))+\operatorname{TV}(t\mapsto ta(\mathbf{v}+t\mathbf{e}))\\
 &\quad\le2\sum\limits_{I\in\mathcal J_{\mathbf{v}}}
 \left(\sup\limits_{t\in I}a(\mathbf{v}+t\mathbf{e})+\sup\limits_{t\in I}|t|a(\mathbf{v}+t\mathbf{e})\right)\\
 &\quad\le16\sup\limits_{t\in\R}(1+|t|)a(\mathbf{v}+t\mathbf{e})
 \le C e^{-\frac{7}{8} j}e^{-c'|\mathbf{v}|}.
 \end{aligned}
\]
By the variational characterization of total variation~\cite[p.~119, Definition~3.4, and p.~120, Proposition~3.6]{AFP}, Fubini's theorem, and \eqref{mix:decay},
\[
\begin{aligned}
 &\int\limits_\R(1+|t|)a_{\mathbf{e}}(t)\dd t+
 \operatorname{TV}(a_{\mathbf{e}})+\operatorname{TV}(ta_{\mathbf{e}})\\
 &\quad\le \int\limits_{\mathbf{e}^\perp}
 \bigg(\int\limits_\R (1+|t|)a(\mathbf{v}+t\mathbf{e})\dd t\\
 &\qquad{}+\operatorname{TV}(t\mapsto a(\mathbf{v}+t\mathbf{e}))+\operatorname{TV}(t\mapsto ta(\mathbf{v}+t\mathbf{e}))\bigg)\dd\mathbf{v}\\
 &\quad\le Ce^{-\frac{7}{8} j}\int\limits_{\mathbf{e}^\perp}e^{-c'|\mathbf{v}|}\dd\mathbf{v}\le C_m e^{-\frac{7}{8} j}.
\end{aligned}
\]
By the triangle inequality, $\lambda_{\Delta,j}-\lambda_{0,j}$ also satisfies \eqref{mix:bv} with $A=Ce^{-\frac{7}{8} j}$.

Fix a unit vector $\mathbf{\bm{\vartheta}}\in\R^d$. For $\mathbf{u}\in\R^b$ with $0<|\mathbf{u}|\le\frac{1}{54}$, by log-concavity of $g_{\mathbf{\bm{\vartheta}}}$ and \eqref{mix:proj}, we have
\begin{align*}
 g_{\mathbf{\bm{\vartheta}}}(t,\mathbf{u},\mathbf{s})&\ge g_{\mathbf{\bm{\vartheta}}}\left(\frac{t}{1-9|\mathbf{u}|},\mathbf{0},\frac{\mathbf{s}}{1-9|\mathbf{u}|}\right)^{1-9|\mathbf{u}|}
 g_{\mathbf{\bm{\vartheta}}}\left(0,\frac{\mathbf{u}}{9|\mathbf{u}|},\mathbf{0}\right)^{9|\mathbf{u}|}\\
 &\ge e^{-9C|\mathbf{u}|}g_{\mathbf{\bm{\vartheta}}}\left(\frac{t}{1-9|\mathbf{u}|},\mathbf{0},\frac{\mathbf{s}}{1-9|\mathbf{u}|}\right).
\end{align*}
Let $F_{\mathbf{\bm{\vartheta}}}(\mathbf{u})\deq\int\limits_{\R^{1+m-b}}g_{\mathbf{\bm{\vartheta}}}(t,\mathbf{u},\mathbf{s})\dd t\dd\mathbf{s}$. Since $g_{\mathbf{\bm{\vartheta}}}$ is even and log-concave, so is $g_{\mathbf{\bm{\vartheta}}}(\cdot,\mathbf{0},\cdot)$. A change of variables and~\cite[p.~374, Corollary~3.5]{BL} show that $F_{\mathbf{\bm{\vartheta}}}$ is also even and log-concave. Any such function $f$ satisfies, for $\mathbf{v}$ in its domain and $0\le r<1$,
\[
 f(r\mathbf{v})\ge f(\mathbf{v})^{\frac{1+r}{2}}f(-\mathbf{v})^{\frac{1-r}{2}}=f(\mathbf{v}).
\]
Together with \eqref{mix:proj}, this gives
\begin{equation}\label{mix:min}
\begin{aligned}
 &\min\limits\{g_{\mathbf{\bm{\vartheta}}}(t,\mathbf{u},\mathbf{s}),g_{\mathbf{\bm{\vartheta}}}(t,\mathbf{0},\mathbf{s})\}\\
 &\quad\ge e^{-9C|\mathbf{u}|}g_{\mathbf{\bm{\vartheta}}}\left(\frac{t}{1-9|\mathbf{u}|},\mathbf{0},\frac{\mathbf{s}}{1-9|\mathbf{u}|}\right),\\
 &F_{\mathbf{\bm{\vartheta}}}(\mathbf{u})=\sqrt{F_{\mathbf{\bm{\vartheta}}}(\mathbf{u})F_{\mathbf{\bm{\vartheta}}}(-\mathbf{u})}\le F_{\mathbf{\bm{\vartheta}}}(\mathbf{0})\le C,
\end{aligned}
\end{equation}
Integrating the lower bound for $\min\limits\{g_{\mathbf{\bm{\vartheta}}}(\cdot,\mathbf{u},\cdot),g_{\mathbf{\bm{\vartheta}}}(\cdot,\mathbf{0},\cdot)\}$ in \eqref{mix:min}, we obtain
\begin{equation}\label{mix:section-l1}
 \begin{aligned}
 &\|g_{\mathbf{\bm{\vartheta}}}(\cdot,\mathbf{u},\cdot)-g_{\mathbf{\bm{\vartheta}}}(\cdot,\mathbf{0},\cdot)\|_{L^1(\R^{1+m-b})}\\
 &\quad=\int\limits_{\R^{1+m-b}}\big(g_{\mathbf{\bm{\vartheta}}}(t,\mathbf{u},\mathbf{s})+g_{\mathbf{\bm{\vartheta}}}(t,\mathbf{0},\mathbf{s})\\
 &\qquad{}-2\min\limits\{g_{\mathbf{\bm{\vartheta}}}(t,\mathbf{u},\mathbf{s}),g_{\mathbf{\bm{\vartheta}}}(t,\mathbf{0},\mathbf{s})\}\big)\dd t\dd\mathbf{s}\\
 &\quad\le 2\big(1-e^{-9C|\mathbf{u}|}(1-9|\mathbf{u}|)^{1+m-b}\big)\int\limits_{\R^{1+m-b}}g_{\mathbf{\bm{\vartheta}}}(t,\mathbf{0},\mathbf{s})\dd t\dd\mathbf{s}
 \le C'|\mathbf{u}|.
 \end{aligned}
\end{equation}
Estimate \eqref{mix:section-l1} holds also for $\mathbf{u}=\mathbf{0}$, and $C'$ is independent of $\mathbf{\bm{\vartheta}}$.
Given $\mathbf{\bm{\xi}}=(\mathbf{\bm{\xi}}_{\mathbf{y}},\mathbf{\bm{\xi}}_{\mathbf{w}},\mathbf{\bm{\xi}}_{\mathbf{s}})\in\R^d\times\R^b\times\R^{m-b}$, choose a unit vector $\mathbf{\bm{\vartheta}}\in\R^d$ such that $\mathbf{\bm{\xi}}_{\mathbf{y}}=|\mathbf{\bm{\xi}}_{\mathbf{y}}|\mathbf{\bm{\vartheta}}$.
By \eqref{mix:measures}, \eqref{mix:projected}, and Fubini's theorem,
\[
 \begin{aligned}
 &\widehat{\lambda_{\Delta,j}-\lambda_{0,j}}(\mathbf{\bm{\xi}})\\
 &\quad=
 \int\limits_{[-1,1]^b}\int\limits_{E_j}\int\limits_{\R}
 e^{-\mathrm i(|\mathbf{\bm{\xi}}_{\mathbf{y}}|t+\langle\mathbf{\bm{\xi}}_{\mathbf{w}},\mathbf{w}\rangle+\langle\mathbf{\bm{\xi}}_{\mathbf{s}},\mathbf{s}\rangle)}\\
 &\quad{}\times \big(g_{\mathbf{\bm{\vartheta}}}(t,\Delta \mathbf{w},\mathbf{s})-g_{\mathbf{\bm{\vartheta}}}(t,\mathbf{0},\mathbf{s})\big)\dd t\dd\mathbf{s}\dd\mathbf{w} .
 \end{aligned}
\]
For $\mathbf{w}\in[-1,1]^b$ we have $|\Delta \mathbf{w}|\le\|\Delta\|_{\mathrm{op}}|\mathbf{w}|\le\frac{1}{54}$. Taking $\mathbf{u}=\Delta \mathbf{w}$ in \eqref{mix:section-l1} gives
\[
 \begin{aligned}
 &|\widehat{\lambda_{\Delta,j}-\lambda_{0,j}}(\mathbf{\bm{\xi}})|\\
 &\quad\le\int\limits_{[-1,1]^b}\|g_{\mathbf{\bm{\vartheta}}}(\cdot,\Delta \mathbf{w},\cdot)-g_{\mathbf{\bm{\vartheta}}}(\cdot,\mathbf{0},\cdot)\|_{L^1(\R^{1+m-b})}\dd\mathbf{w}\\
 &\quad\le C\int\limits_{[-1,1]^b}|\Delta \mathbf{w}|\dd\mathbf{w}
 \le C\,2^b\sqrt b\,\|\Delta\|_{\mathrm{op}} .
 \end{aligned}
\]
Since $b\le m$, we obtain from the preceding estimate and \eqref{mix:bv} that
\[
 \|\widehat{\lambda_{\Delta,j}-\lambda_{0,j}}\|_\infty\le C_m\|\Delta\|_{\mathrm{op}},\qquad \|\widehat{\sigma_j}\|_\infty\le Ce^{-\frac{7}{8} j},
\]
where $C_m$ is independent of $d$. Applying \eqref{mix:grid}, we find
\[
\begin{aligned}
 \|T_*^{\sigma_j}\|_{L^2(\R^{d+m-b})\to L^2(\R^{d+m-b})}&\le Ce^{-\frac{7}{8} j},\\
 \|T_*^{\lambda_{\Delta,j}-\lambda_{0,j}}\|_{L^2(\R^{d+m})\to L^2(\R^{d+m})}&\le C\|\Delta\|_{\mathrm{op}}^{\frac{1}{8}}e^{-\left(\frac{7}{8}\right)^2j}.
\end{aligned}
\]
In \eqref{mix:measures}, replace $\ind_{E_j}$ by $1$ and denote the resulting measures by $\widetilde\lambda_\Delta,\widetilde\sigma$. Let
\[
 \begin{aligned}
 K_\Delta&\deq\{(\mathbf{y},\mathbf{w},\mathbf{s}):(\mathbf{y},\Delta \mathbf{w},\mathbf{s})\in B,\ |\mathbf{w}|_\infty\le1\},\\
 K'&\deq\{(\mathbf{y},\mathbf{s}):(\mathbf{y},\mathbf{0},\mathbf{s})\in B\}.
 \end{aligned}
\]
Then $K_\Delta,K'$ are convex bodies symmetric about the origin, and
\[
 \dd\widetilde\lambda_\Delta=\frac{\ind_{K_\Delta}}{|B|}\dd\mathcal L^{d+m},\qquad
 \dd\widetilde\sigma=\frac{\ind_{K'}}{|B|}\dd\mathcal L^{d+m-b}.
\]
By \eqref{mix:proj},
 \[
\begin{aligned}
  \widetilde\lambda_\Delta(\R^{d+m})
  &=\int\limits_{|\mathbf{w}|_\infty\le1}\int\limits_{\R^{m-b}} k(\Delta \mathbf{w},\mathbf{s})\dd\mathbf{s}\dd\mathbf{w}\le C,\\
  \widetilde\sigma(\R^{d+m-b})&=\int\limits_{\R^{m-b}} k(\mathbf{0},\mathbf{s})\dd\mathbf{s}\le C.
  \end{aligned}
\]
Since $\sigma_j\le\widetilde\sigma$ and $|\lambda_{\Delta,j}-\lambda_{0,j}|\le\widetilde\lambda_\Delta+\widetilde\lambda_0$, Theorem~\ref{thm:A} gives
\[
 \|T_*^{\sigma_j}\|_{L^q(\R^{d+m-b})\to L^q(\R^{d+m-b})}+\|T_*^{\lambda_{\Delta,j}-\lambda_{0,j}}\|_{L^q(\R^{d+m})\to L^q(\R^{d+m})}\le C.
\]

Take $\lambda\in\{\sigma_j,\lambda_{\Delta,j}-\lambda_{0,j}\}$, with $n$ equal to $d+m-b$ or $d+m$, respectively. Given $M\in\NN$, $r_1,\ldots,r_M>0$, and a measurable partition $(F_i)_{i=1}^M$ of $\R^n$, set
\[
 T\deq\sum\limits_{i=1}^M\ind_{F_i}T_{r_i}^\lambda,\qquad
 |TG|\le T_*^\lambda G .
\]
By \eqref{mix:exps} and the Riesz--Thorin interpolation theorem~\cite[p.~200, Theorem~6.27]{Folland} (see also~\cite[p.~60, (3.26), with a constant family of operators]{DGM}), we obtain
\[
\begin{aligned}
 \|T\|_{L^p(\R^n)\to L^p(\R^n)}
 &\le\|T_*^\lambda\|_{L^q(\R^n)\to L^q(\R^n)}^{1-\eta}
       \|T_*^\lambda\|_{L^2(\R^n)\to L^2(\R^n)}^{\eta}\\
 &\le\begin{cases}
 Ce^{-\frac{7}{8}\eta j},&\lambda=\sigma_j,\\
 C\|\Delta\|_{\mathrm{op}}^{\frac{\eta}{8}}e^{-\left(\frac{7}{8}\right)^2\eta j},&\lambda=\lambda_{\Delta,j}-\lambda_{0,j} .
 \end{cases}
\end{aligned}
\]
Given $G\in L^p(\R^n)$, for $1\le i\le M$ put
\[
 F_i\deq\{\mathbf{x}:i=\min\limits\operatorname*{arg\,max}\limits_{1\le h\le M}
 |T_{r_h}^\lambda G(\mathbf{x})|\},\qquad |TG|=\max\limits_{1\le i\le M}|T_{r_i}^\lambda G|.
\]
Let $\psi$ be the density of $\lambda$. Since $\psi\in L^{p'}(\R^n)$, the continuity of dilations proved in Step~3 gives, as $r'\to r>0$,
\[
 |T^\lambda_rG(\mathbf{x})-T^\lambda_{r'}G(\mathbf{x})|\le
 \left\|r^{-n}\psi\left(\frac{\cdot}{r}\right)-(r')^{-n}\psi\left(\frac{\cdot}{r'}\right)\right\|_{p'}\|G\|_p\longrightarrow0.
\]
Letting $\{r_1,\ldots,r_M\}$ increase to the set of positive rationals, we obtain from \eqref{mix:operator} and monotone convergence that
\begin{equation}\label{mix:both}
\begin{aligned}
 \|T_*^{\sigma_j}\|_{L^p(\R^{d+m-b})\to L^p(\R^{d+m-b})}
 &\le Ce^{-\frac{7}{8}\eta j},\\
 \|T_*^{\lambda_{\Delta,j}-\lambda_{0,j}}\|_{L^p(\R^{d+m})\to L^p(\R^{d+m})}
 &\le C\|\Delta\|_{\mathrm{op}}^{\frac{\eta}{8}}e^{-\left(\frac{7}{8}\right)^2\eta j}.
\end{aligned}
\end{equation}

\stepnum{5}
With the notation of \eqref{mix:SL}, for $r>0$ and integers $0\le b\le m$ put
\[
 b(r)\deq\#\{1\le i\le m:r\tau_i\ge 54\sqrt m\,L\},\qquad
 S_L^{(b)}G\deq\sup\limits_{\{r>0:\,b(r)=b\}} S_{L,r}G ,
\]
where the supremum of the empty set is taken to be zero. When $b(r)=0$, we have $\prod\limits_{i=1}^{m}(1+r\tau_i)\le CL^m$. By \eqref{mix:comp}, \eqref{mix:measures}, \eqref{mix:both}, and the inequality $\frac{7}{8}\eta>\alpha$,
\[
\begin{aligned}
 S_L^{(0)}G&\le CL^m\sum\limits_{j=0}^\infty e^{\alpha j}T_*^{\sigma_j}G,\\
 \|S_L^{(0)}G\|_p&\le CL^m\sum\limits_{j=0}^\infty e^{(\alpha-\frac{7}{8}\eta)j}\|G\|_p
 \le C'L^m\|G\|_p .
\end{aligned}
\]

Fix $1\le b\le m$. If $b(r)=b$, then $r\ge\frac{54\sqrt m\,L}{\tau_b}$. For $l=0,1,\ldots$, when $\frac{54\sqrt m\,2^lL}{\tau_b}\le r<2\cdot\frac{54\sqrt m\,2^lL}{\tau_b}$, set $\Delta_l\deq\operatorname{diag}\left(\frac{\tau_b}{54\sqrt m\,2^l\tau_1},\ldots,\frac{1}{54\sqrt m\,2^l}\right)$. Then $\|\Delta_l\|_{\mathrm{op}}=\frac{1}{54\sqrt m}2^{-l}$.
If $|rD\mathbf{z}|_\infty\le L$, then for $1\le i\le b$ we have $|u_i|\le\frac{L}{r\tau_i}\le\frac{\tau_b}{54\sqrt m\,2^l\tau_i}$, and
\[
 \prod\limits_{i=1}^{m}(1+r\tau_i)\det\Delta_l
 \le(3L)^b\left(1+54\sqrt m\,L\right)^{m-b}\le CL^m .
\]
Write $\mathbf{a}=(\mathbf{a}_1,\mathbf{a}_2)\in\R^b\times\R^{m-b}$. Define $J_{\Delta_l}:\R^{d+m}\to\R^{d+m}$ by $J_{\Delta_l}(\mathbf{y},\mathbf{w},\mathbf{s})\deq(\mathbf{y},\Delta_l \mathbf{w},\mathbf{s})$.
In \eqref{mix:SL} put $\mathbf{u}=\Delta_l\mathbf{w}$. By \eqref{mix:comp}, for $j\ge0$ we have
\[
 \begin{aligned}
 |rD\mathbf{z}|_\infty\le L &\ \Longrightarrow\ |\mathbf{w}|_\infty\le1,\\
 |\mathbf{w}|_\infty\le1,\ \mathbf{s}\in E_j &\ \Longrightarrow\
 k\left(\frac{\Delta_l\mathbf{w}}{2},\frac{\mathbf{s}}{2}\right)^{-2\alpha}\le C H_b(\mathbf{s})^{-\alpha}\le C'e^{\alpha j}.
 \end{aligned}
\]
Since
\[
 (G\circ J_{\Delta_l})(J_{\Delta_l}^{-1}(\mathbf{x},\mathbf{a}_1,\mathbf{a}_2)+r(\mathbf{y},\mathbf{w},\mathbf{s}))
 =G(\mathbf{x}+r\mathbf{y},\mathbf{a}_1+r\Delta_l \mathbf{w},\mathbf{a}_2+r\mathbf{s})
\]
we deduce from \eqref{mix:measures} that
\begin{equation}\label{mix:split}
 \begin{aligned}
 S_{L,r}G(\mathbf{x},\mathbf{a}_1,\mathbf{a}_2)&\le CL^m\sum\limits_{j=0}^{\infty} e^{\alpha j}
 T_r^{\lambda_{\Delta_l,j}}(G\circ J_{\Delta_l})(J_{\Delta_l}^{-1}(\mathbf{x},\mathbf{a}_1,\mathbf{a}_2))\\
 &\le CL^m\sum\limits_{j=0}^{\infty} e^{\alpha j}
 \big[(T_r^{\lambda_{0,j}}+T_*^{\lambda_{\Delta_l,j}-\lambda_{0,j}})
 (G\circ J_{\Delta_l})\big](J_{\Delta_l}^{-1}(\mathbf{x},\mathbf{a}_1,\mathbf{a}_2)).
 \end{aligned}
\end{equation}
Set
\[
 D_{l,j}G\deq\big[T_*^{\lambda_{\Delta_l,j}-\lambda_{0,j}}(G\circ J_{\Delta_l})\big]\circ J_{\Delta_l}^{-1}.
\]
A change of variables gives $\|G\circ J_{\Delta_l}\|_p=(\det\Delta_l)^{-\frac{1}{p}}\|G\|_p$. Combining this with \eqref{mix:both}, we obtain
\[
 \begin{aligned}
 \|D_{l,j}G\|_p&=(\det\Delta_l)^{\frac{1}{p}}\|T_*^{\lambda_{\Delta_l,j}-\lambda_{0,j}}(G\circ J_{\Delta_l})\|_p\\
 &\le C2^{-\frac{l\eta}{8}}e^{-\left(\frac{7}{8}\right)^2\eta j}\|G\|_p .
 \end{aligned}
\]
Since $\left(\frac{7}{8}\right)^2\eta>\alpha$, it follows that
\[
 \begin{aligned}
 \left\|L^m\sum\limits_{l=0}^{\infty}\sum\limits_{j=0}^{\infty}e^{\alpha j}D_{l,j}G\right\|_p
 &\le CL^m\|G\|_p\sum\limits_{l=0}^{\infty} 2^{-\frac{l\eta}{8}}\sum\limits_{j=0}^{\infty} e^{(\alpha-\left(\frac{7}{8}\right)^2\eta)j}\\
 &\le C'L^m\|G\|_p .
 \end{aligned}
\]
For $1\le i\le b$ let $\mathbf{e}_i$ be the $i$th standard basis vector of $\R^b$. In the direction $\mathbf{e}_i$ take the one-dimensional centered maximal operator~\cite[Ch.~I, p.~4, (2)]{Stein} and write
\[
 \begin{aligned}
  \mathcal M_1^{(i)}G(\mathbf{x},\mathbf{a}_1,\mathbf{a}_2)
    &\deq\sup\limits_{t>0}\frac{1}{2t}\int\limits_{-t}^t |G(\mathbf{x},\mathbf{a}_1+u \mathbf{e}_i,\mathbf{a}_2)|\dd u,\\
  \mathcal P_b&\deq\mathcal M_1^{(1)}\cdots\mathcal M_1^{(b)}.
 \end{aligned}
\]
Since
\[
 \int\limits_{|\mathbf{w}|_\infty\le1}G(\mathbf{x}+r\mathbf{y},\mathbf{a}_1+r\Delta_l \mathbf{w},\mathbf{a}_2+r\mathbf{s})\dd\mathbf{w}
 \le2^b(\mathcal P_bG)(\mathbf{x}+r\mathbf{y},\mathbf{a}_1,\mathbf{a}_2+r\mathbf{s}),
\]
it follows from \eqref{mix:measures} that, for $j\ge0$ and for $r$ such that $b(r)=b$,
\[
 T_r^{\lambda_{0,j}}(G\circ J_{\Delta_l})(J_{\Delta_l}^{-1}(\mathbf{x},\mathbf{a}_1,\mathbf{a}_2))
 \le2^b T_*^{\sigma_j}(\mathcal P_bG)(\mathbf{x},\mathbf{a}_1,\mathbf{a}_2),
\]
where $T_*^{\sigma_j}$ acts only on the variables $(\mathbf{x},\mathbf{a}_2)$. By \eqref{mix:both}, Fubini's theorem, and the one-dimensional case of \eqref{eq:body},
\[
 \left\|L^m\sum\limits_{j=0}^{\infty}e^{\alpha j}T_*^{\sigma_j}(\mathcal P_bG)\right\|_p
 \le CL^m\sum\limits_{j=0}^{\infty}e^{(\alpha-\frac{7}{8}\eta)j}\|\mathcal P_bG\|_p
 \le C'L^m\|G\|_p .
\]
Combining \eqref{mix:split} with $S_LG\le\sum\limits_{b=0}^{m}S_L^{(b)}G$ gives $\|S_LG\|_p\le CL^m\|G\|_p$. Since
\[
 \begin{gathered}
 |\det D|^{\frac{1}{p}}\left\|(\mathbf{x},\mathbf{a})\mapsto\varphi_m(D\mathbf{a})^{\frac{1}{p}}f(\mathbf{x},D\mathbf{a})\right\|_p=\|f\|_{L^p(\nu)},\\
 \sum\limits_{l=0}^\infty e^{-cl^2}(l+1)^m<\infty ,
 \end{gathered}
\]
substitution in \eqref{mix:sum} proves \eqref{eq:mix-goal} for $0\le f\in C_c(\R^{d+m})$.
For general $f\in L^p(\nu)$, choose $0\le f_i\in C_c(\R^{d+m})$ with $\|f_i-|f|\|_{L^p(\nu)}\to0$ by density. By H\"older's inequality, for every $\mathbf{z}_0\in\R^{d+m}$ and $r>0$ we have
\[
 \big|\mathcal A_r^{\nu,K}f_i(\mathbf{z}_0)-\mathcal A_r^{\nu,K}|f|(\mathbf{z}_0)\big|
 \le \nu(\mathbf{z}_0+rK)^{-\frac{1}{p}}\|f_i-|f|\|_{L^p(\nu)}\longrightarrow0 .
\]
Since $\nu(\partial(\mathbf{z}_0+rK))=0$, dominated convergence shows that $\mathcal A_r^{\nu,K}|f|(\mathbf{z}_0)$ is continuous in $r>0$. Thus
\[
 \sup\limits_{r>0}\mathcal A_r^{\nu,K}|f|=
 \sup\limits_{r\in\mathbb Q,\,r>0}\mathcal A_r^{\nu,K}|f|
 \le \liminf\limits_{i\to\infty}\sup\limits_{r>0}\mathcal A_r^{\nu,K} f_i .
\]
In particular, $\sup\limits_{r>0}\mathcal A_r^{\nu,K}|f|$ is measurable. Fatou's lemma now gives \eqref{eq:mix-goal}.
\end{proof}

\needspace{6\baselineskip}
\begin{lem}\label{lem:local}
Assume \eqref{eq:root-spec} and fix $N\in\mathcal N$ and $1<p\le\frac{4}{3}$.
There exist an increasing sequence $(G_b)_{b\ge2}$ of measurable subsets of $H$ and a sequence $(R_b)_{b\ge2}$ of positive numbers such that $P(G_b)\to1$ and, for all sufficiently large $b$ and every $F\in L^p(H,P)$,
\begin{equation}\label{eq:local}
 \left\|\ind_{G_b}\sup\limits_{0<r\le R_b} A_r^N|F|\right\|_{L^p(H,P)}
 \le C\|F\|_{L^p(H,P)} .
\end{equation}
The constant $C$ may depend on $p,N,Q$ and is independent of $b$ and $F$.
\end{lem}
\begin{proof}
\stepnum{1}
Choose $\kappa\ge1$ so that $\kappa^{-1}\|\cdot\|_H\le N\le\kappa\|\cdot\|_H$. Let $L,D$ be as in \eqref{eq:root-spec} and set $r_1\deq a_1$. For $n\ge2$, put
\begin{equation}\label{local:scales}
 r_n\deq\frac{a_n}{n},\quad s_n\deq\frac{r_n}{n},\quad I_n\deq[r_n,r_{n-1}],\quad
 D_n\deq n+5L,\quad m\deq5L+1 .
\end{equation}
In this proof, $C,c>0$ may depend on $p,\kappa,L,D$.
Write $\mathbf{z}=(\mathbf{z}',\mathbf{z}'')\in\R^{n-1}\times\R^m$ and let $H_n\deq\Span\{\mathbf{e}_1,\ldots,\mathbf{e}_{D_n}\}^\perp$. Define $J_n:\R^{D_n}\to H_n^\perp$, $\mathbf{Z}_n:H\to\R^{D_n}$, and $\mathbf{Y}_n:H\to H_n$ by
\begin{equation}\label{local:proj}
 J_n\mathbf{z}\deq\sum\limits_{j=1}^{D_n}a_j z_j \mathbf{e}_j,\qquad
 \mathbf{Z}_n(\mathbf{x})\deq(\frac{x_j}{a_j})_{1\le j\le D_n},\qquad
 \mathbf{Y}_n(\mathbf{x})\deq\mathbf{x}-J_n \mathbf{Z}_n(\mathbf{x}).
\end{equation}
Let $\eta_n\deq(\mathbf{Y}_n)_\#P$. By \eqref{eq:gaussian} and~\cite[p.~8, Theorem~1.9]{LeGall}, under $P$ we have
\begin{equation}\label{local:gaussian}
 \left(\frac{x_j}{a_j}\right)_{j\in\NN}\sim\bigotimes\limits_{j\in\NN}\gamma_1 .
\end{equation}
Thus \eqref{local:proj} gives $(\mathbf{Z}_n,\mathbf{Y}_n)_\#P=\gamma_{D_n}\otimes\eta_n$. Iterating \eqref{eq:root-spec} five times yields
\[
 a_{D_n+1}\le a_{n+5L}\le
 a_n\prod\limits_{j=0}^4\frac{D}{n+jL}\le D^5n^{-5}a_n.
\]
When $n\ge 2D$ and $j\ge D_n+1$, we have $a_{j+L}\le\frac{a_j}{2}$, so
\[
 \sum\limits_{j=D_n+1}^{\infty} a_j^2
 \le L\sum\limits_{q=0}^{\infty} a_{D_n+1+qL}^2
 \le L a_{D_n+1}^2\sum\limits_{q=0}^{\infty} 4^{-q}
 =\frac{4L}{3}a_{D_n+1}^2 .
\]
We continue to assume $n\ge 2D$. For $0\le t\le\frac{1}{2}$ we have $-\log(1-t)\le 2t$. By monotone convergence and \eqref{local:gaussian},
\begin{equation}\label{local:exp-moment}
 \E\exp\left(\frac{\|\mathbf{Y}_n\|_H^2}{4a_{D_n+1}^2}\right)
 =\prod\limits_{j=D_n+1}^{\infty} \left(1-\frac{a_j^2}{2a_{D_n+1}^2}\right)^{-\frac{1}{2}}
 \le \exp\left(\frac{\sum\limits_{j=D_n+1}^{\infty} a_j^2}{2a_{D_n+1}^2}\right)\le e^{\frac{2L}{3}}.
\end{equation}
Since $\frac{s_n}{a_{D_n+1}}\ge\frac{n^3}{D^5}$, Markov's inequality~\cite[p.~193, (6.17) with $p=1$]{Folland} applied to the exponential in \eqref{local:exp-moment} gives
\begin{equation}\label{local:tail}
 \eta_n\{\mathbf{v}:N(\mathbf{v})>\frac{s_n}{4}\}
 \le\exp\left(\frac{2L}{3}-\frac{s_n^2}{64\kappa^2a_{D_n+1}^2}\right)\le C\exp(-c n^6).
\end{equation}
For $A>0$ and $\mathbf{v}\in H_n$, the estimate
\[
 \frac{AN(\mathbf{v})}{s_n}\le\frac{A\kappa\|\mathbf{v}\|_H}{s_n}\le \frac{\|\mathbf{v}\|_H^2}{4a_{D_n+1}^2}+\frac{A^2\kappa^2a_{D_n+1}^2}{s_n^2},
\]
together with \eqref{local:exp-moment} yields
\begin{equation}\label{local:moment}
 \int\limits_{H_n}\exp\left(A\frac{N(\mathbf{v})}{s_n}\right)\dd\eta_n(\mathbf{v})\le C_A .
\end{equation}
Write $U_n\deq\{\mathbf{z}\in\R^{D_n}:|\mathbf{z}|\le 2\sqrt{D_n}\}$. For integers $b\ge2$, put
\begin{equation}\label{local:centres}
 R_b\deq r_{b-1},\qquad
 G_b\deq\bigcap\limits_{n=b}^{\infty}\left\{\mathbf{Z}_n\in U_n,\ N(\mathbf{Y}_n)\le\frac{s_n}{4}\right\}.
\end{equation}
When $b\ge 2D$, using \eqref{local:tail} and applying Markov's inequality to $e^{\frac{|\mathbf{z}|^2}{4}}$ as in~\cite[p.~193, (6.17) with $p=1$]{Folland}, we obtain
\[
 \begin{aligned}
 \gamma_{D_n}(U_n^c)&\le e^{-D_n}\int\limits_{\R^{D_n}}
 e^{\frac{|\mathbf{z}|^2}{4}}\dd\gamma_{D_n}(\mathbf{z})=2^{\frac{D_n}{2}}e^{-D_n},\\
 P(H\setminus G_b)&\le\sum\limits_{n=b}^\infty
 \left(2^{\frac{D_n}{2}}e^{-D_n}+Ce^{-cn^6}\right)\longrightarrow0.
 \end{aligned}
\]

\stepnum{2}
Following~\cite[pp.~197--198, Estimate~2]{PT82}, set
\begin{equation}\label{local:prod}
 \begin{aligned}
  \nu_n&\deq\mathcal L^{n-1}\otimes\gamma_m,\qquad
  \dd\gamma_{D_n}(\mathbf{w})=\varphi_{n-1}(\mathbf{w}')\dd\nu_n(\mathbf{w}),\\
  K_n&\deq\{\mathbf{w}:N(J_n \mathbf{w})\le1\}.
 \end{aligned}
\end{equation}
Since $\nu_n$ is absolutely continuous with respect to Lebesgue measure, for $r>0$ we have $\nu_n(\partial(\mathbf{z}+rK_n))=0$. Fix $b\ge2$ sufficiently large. For $n\ge b$, $\mathbf{z}\in U_n$, $\ell\ge1$, and $\mathbf{u}\in rK_n$, the identity and bound
\[
 \frac{|\mathbf{z}''+\mathbf{u}''|^2-|\mathbf{z}''+\ell \mathbf{u}''|^2}{2}
 =\frac{\ell-1}{2(\ell+1)}|\mathbf{z}''|^2-
 \frac{\ell^2-1}{2}\left|\mathbf{u}''+\frac{\mathbf{z}''}{\ell+1}\right|^2
 \le (\ell-1)D_n
\]
together with \eqref{local:prod} imply
\begin{equation}\label{local:vol}
 \begin{aligned}
 \nu_n(\mathbf{z}+\ell rK_n)
 &=\ell^{D_n}\int\limits_{rK_n}\varphi_m(\mathbf{z}''+\ell\mathbf{u}'')\dd\mathbf{u}\\
 &\le\ell^{D_n}e^{(\ell-1)D_n}\nu_n(\mathbf{z}+rK_n)
 \le e^{2D_n(\ell-1)}\nu_n(\mathbf{z}+rK_n).
 \end{aligned}
\end{equation}
Fix $r\in I_n$ and $\mathbf{x}\in G_b$. Write $\mathbf{y}=J_n\mathbf{w}+\mathbf{v}$, with $\mathbf{v}\in H_n$. Suppose that $t\ge0$. If $N(\mathbf{x}-\mathbf{y})<r+ts_n$, then orthogonality and the triangle inequality give
\begin{align*}
 a_{n-1}|\mathbf{w}'-[\mathbf{Z}_n(\mathbf{x})]'|&\le\|J_n(\mathbf{w}-\mathbf{Z}_n(\mathbf{x}))\|_H
 \le\|\mathbf{y}-\mathbf{x}\|_H<\kappa(r+ts_n),\\
 |\mathbf{w}'-[\mathbf{Z}_n(\mathbf{x})]'|&\le\frac{\kappa(r+ts_n)}{a_{n-1}}\le\frac{\kappa(1+t)}{n-1},\\
 N(J_n(\mathbf{w}-\mathbf{Z}_n(\mathbf{x})))&<r+(t+1)s_n+N(\mathbf{v}).
\end{align*}
Hence
\begin{equation}\label{local:density-ratio}
 \log\left(\frac{\varphi_{n-1}(\mathbf{w}')}{\varphi_{n-1}([\mathbf{Z}_n(\mathbf{x})]')}\right)\le |[\mathbf{Z}_n(\mathbf{x})]'||\mathbf{w}'-[\mathbf{Z}_n(\mathbf{x})]'|\le C(1+t).
\end{equation}
Applying \eqref{local:vol} and using $\frac{D_ns_n}{r}\le\frac{D_n}{n}\le C$, we obtain
\begin{equation}\label{local:volume-ratio}
 \begin{aligned}
 &\nu_n(\mathbf{Z}_n(\mathbf{x})+(r+(t+1)s_n+N(\mathbf{v}))K_n)\\
 &\quad\le\exp\left(C\left(1+t+\frac{N(\mathbf{v})}{s_n}\right)\right)\nu_n(\mathbf{Z}_n(\mathbf{x})+rK_n).
 \end{aligned}
\end{equation}
Conversely, if $N(J_n(\mathbf{w}-\mathbf{Z}_n(\mathbf{x})))<r-\frac{s_n}{2}$ and $N(\mathbf{v})\le\frac{s_n}{4}$, then
\[
 \begin{aligned}
 N(\mathbf{x}-\mathbf{y})&<r-\frac{s_n}{2}+N(\mathbf{Y}_n(\mathbf{x}))+N(\mathbf{v})\le r,\\
 \log\frac{\varphi_{n-1}(\mathbf{w}')}{\varphi_{n-1}([\mathbf{Z}_n(\mathbf{x})]')}&\ge-|[\mathbf{Z}_n(\mathbf{x})]'||\mathbf{w}'-[\mathbf{Z}_n(\mathbf{x})]'|-\frac{|\mathbf{w}'-[\mathbf{Z}_n(\mathbf{x})]'|^2}{2}\\
 &\ge-\frac{2\kappa\sqrt{D_n}}{n-1}-\frac{\kappa^2}{2(n-1)^2}\ge -C .
 \end{aligned}
\]

Since $r\ge r_n$, we have $\frac{r}{r-\frac{s_n}{2}}\le1+\frac{1}{n}$. Together with \eqref{local:tail} and \eqref{local:vol}, this gives
\begin{equation}\label{local:denominator}
 \begin{aligned}
 P(B_N(\mathbf{x},r))&\ge c\varphi_{n-1}([\mathbf{Z}_n(\mathbf{x})]')\nu_n\left(\mathbf{Z}_n(\mathbf{x})+\left(r-\frac{s_n}{2}\right)K_n\right)\\
 &\ge c'\varphi_{n-1}([\mathbf{Z}_n(\mathbf{x})]')\nu_n(\mathbf{Z}_n(\mathbf{x})+rK_n).
 \end{aligned}
\end{equation}

Compare~\cite[pp.~657--659, Lemmas~2--4, pp.~661--662, Lemma~6(b) and~(d), and p.~664]{Tiser}. In \eqref{mix:average} take $\nu=\nu_n$ and $K=K_n$. For $0\le F\in L^p(H,P)$ and $\mathbf{v}\in H_n$, put
\[
 M_n g(\mathbf{z})\deq\sup\limits_{r>0}\mathcal A_r^{\nu_n,K_n}|g|(\mathbf{z}),\qquad
 F_{\mathbf{v}}(\mathbf{w})\deq\varphi_{n-1}(\mathbf{w}')^{\frac{1}{p}}F(J_n\mathbf{w}+\mathbf{v}).
\]
By \eqref{local:prod} and Fubini's theorem,
\begin{equation}\label{local:slicep}
 \begin{aligned}
 \int\limits_{H_n}\|F_{\mathbf{v}}\|_{L^p(\nu_n)}^p\dd\eta_n(\mathbf{v})
 &=\int\limits_{H_n}\int\limits_{\R^{D_n}}
 F(J_n\mathbf{w}+\mathbf{v})^p\dd\gamma_{D_n}(\mathbf{w})\dd\eta_n(\mathbf{v})=\|F\|_{L^p(H,P)}^p .
 \end{aligned}
\end{equation}
If $\|F_{\mathbf{v}}\|_{L^p(\nu_n)}=\infty$, redefine $F_{\mathbf{v}}\deq0$. By the proof of Lemma~\ref{mixed} and \eqref{mix:average},
\[
 M_nF_{\mathbf{v}}(\mathbf{z})
 =\sup\limits_{r\in\mathbb Q,\,r>0}
 \frac{\displaystyle\int\limits_{\R^{D_n}}\ind_{\mathbf{z}+rK_n}(\mathbf{w})F_{\mathbf{v}}(\mathbf{w})\dd\nu_n(\mathbf{w})}{\nu_n(\mathbf{z}+rK_n)} ,
\]
so the map from $H_n\times\R^{D_n}$ to $[0,+\infty]$ given by $(\mathbf{v},\mathbf{z})\mapsto M_nF_{\mathbf{v}}(\mathbf{z})$ is measurable.
For $\eta_n$-almost every $\mathbf{v}$, whenever $N(\mathbf{x}-\mathbf{y})<r+ts_n$, \eqref{local:density-ratio} gives
\[
 \begin{aligned}
 \varphi_{n-1}([\mathbf{Z}_n(\mathbf{x})]')^{\frac{1}{p}-1}\varphi_{n-1}(\mathbf{w}')F(J_n \mathbf{w}+\mathbf{v})
 &=\left(\frac{\varphi_{n-1}(\mathbf{w}')}{\varphi_{n-1}([\mathbf{Z}_n(\mathbf{x})]')}\right)^{1-\frac{1}{p}}F_{\mathbf{v}}(\mathbf{w})\\
 &\le e^{C(1+t)}F_{\mathbf{v}}(\mathbf{w}).
 \end{aligned}
\]
Enlarging the domain of integration in $\mathbf{w}$ to $\mathbf{Z}_n(\mathbf{x})+(r+(t+1)s_n+N(\mathbf{v}))K_n$ and using \eqref{local:denominator} and \eqref{local:volume-ratio}, we get
\begin{equation}\label{local:integral}
\begin{aligned}
 &\varphi_{n-1}([\mathbf{Z}_n(\mathbf{x})]')^{\frac{1}{p}}\frac{\displaystyle\int\limits_{B_N(\mathbf{x},r+ts_n)} F\dd P}
 {P(B_N(\mathbf{x},r))}\\
 &\quad\le Ce^{Ct}\int\limits_{H_n}\frac{\nu_n(\mathbf{Z}_n(\mathbf{x})+(r+(t+1)s_n+N(\mathbf{v}))K_n)}{\nu_n(\mathbf{Z}_n(\mathbf{x})+rK_n)}\\
 &\qquad{}\times M_nF_{\mathbf{v}}(\mathbf{Z}_n(\mathbf{x}))\dd\eta_n(\mathbf{v})\\
 &\quad\le C e^{C_0t}\int\limits_{H_n}e^{\frac{C_0N(\mathbf{v})}{s_n}}M_nF_{\mathbf{v}}(\mathbf{Z}_n(\mathbf{x}))\dd\eta_n(\mathbf{v}).
\end{aligned}
\end{equation}
Write
\[
 B_nF(\mathbf{z})\deq\int\limits_{H_n} e^{\frac{C_0N(\mathbf{v})}{s_n}} M_nF_{\mathbf{v}}(\mathbf{z})\dd\eta_n(\mathbf{v}).
\]
Applying Minkowski's integral inequality, Lemma~\ref{mixed}, and H\"older's inequality in turn, and using \eqref{local:moment} and \eqref{local:slicep}, we obtain
\begin{equation}\label{local:integral-norm}
 \begin{aligned}
 \|B_nF\|_{L^p(\nu_n)}
 &\le\int\limits_{H_n} e^{\frac{C_0N(\mathbf{v})}{s_n}}\|M_nF_{\mathbf{v}}\|_{L^p(\nu_n)}\dd\eta_n(\mathbf{v})\\
 &\le C\left(\int\limits_{H_n} e^{\frac{p'C_0N(\mathbf{v})}{s_n}}\dd\eta_n(\mathbf{v})\right)^{\frac{1}{p'}}
 \left(\int\limits_{H_n}\|F_{\mathbf{v}}\|_{L^p(\nu_n)}^p\dd\eta_n(\mathbf{v})\right)^{\frac{1}{p}}\\
 &\le C'\|F\|_{L^p(H,P)}.
 \end{aligned}
\end{equation}
Put $D_{\mathbf{v}}\deq\{\mathbf{w}\in\R^{D_n}:J_n\mathbf{w}+\mathbf{v}\in B_N(\mathbf{x},r+ts_n)\}$. Since $D_{\mathbf{v}}\subset \mathbf{Z}_n(\mathbf{x})+(r+(t+1)s_n+N(\mathbf{v}))K_n$, \eqref{local:density-ratio} gives
\[
 \begin{aligned}
 \gamma_{D_n}(D_{\mathbf{v}})&=\int\limits_{D_{\mathbf{v}}}\varphi_{n-1}(\mathbf{w}')\dd\nu_n(\mathbf{w})\\
 &\le e^{C(1+t)}\varphi_{n-1}([\mathbf{Z}_n(\mathbf{x})]')\\
 &\quad{}\times\nu_n(\mathbf{Z}_n(\mathbf{x})+(r+(t+1)s_n+N(\mathbf{v}))K_n).
 \end{aligned}
\]
Integrating with respect to $\eta_n$ and using \eqref{local:denominator}, \eqref{local:volume-ratio}, and \eqref{local:moment}, we obtain, after increasing $C_0$ in \eqref{local:integral} if necessary,
\begin{equation}\label{local:ball-ratio}
 \frac{P(B_N(\mathbf{x},r+ts_n))}{P(B_N(\mathbf{x},r))}\le Ce^{C_0t}.
\end{equation}

\stepnum{3}
For $F\in L^p(H,P)$ and $a\in\{\frac{2C_0+1}{2},2C_0+1\}$, put
\begin{equation}\label{local:operator}
 L_{n,r}^aF(\mathbf{x})\deq\frac{\displaystyle\int\limits_{H}
 e^{-\frac{a(N(\mathbf{x}-\mathbf{y})-r)_+}{s_n}}F(\mathbf{y})\dd P(\mathbf{y})}
 {P(B_N(\mathbf{x},r))}.
\end{equation}
Suppose that $F\ge0$. The identity
\[
 e^{-\frac{a(N(\mathbf{x}-\mathbf{y})-r)_+}{s_n}}=\int\limits_0^\infty ae^{-at}\ind_{B_N(\mathbf{x},r+ts_n)}(\mathbf{y})\dd t,
\]
and Tonelli's theorem give, for $\mathbf{x}\in G_b$ and $r\in I_n$,
\[
 L_{n,r}^aF(\mathbf{x})=\int\limits_0^\infty ae^{-at}
 \frac{\displaystyle\int\limits_{B_N(\mathbf{x},r+ts_n)}F\dd P}{P(B_N(\mathbf{x},r))}\dd t .
\]
Since $a>C_0$, we have $\int\limits_0^\infty ae^{-(a-C_0)t}\dd t=\frac{a}{a-C_0}$. Thus \eqref{local:integral} and \eqref{local:ball-ratio} yield
\begin{align*}
  \varphi_{n-1}([\mathbf{Z}_n(\mathbf{x})]')^{\frac{1}{p}}L_{n,r}^aF(\mathbf{x})&\le\frac{Ca}{a-C_0}B_nF(\mathbf{Z}_n(\mathbf{x})),\\
  L_{n,r}^a\ind_H(\mathbf{x})&\le\frac{Ca}{a-C_0}.
\end{align*}
By \eqref{local:prod} and \eqref{local:integral-norm},
\begin{equation}\label{local:window}
 \begin{aligned}
 \left\|\ind_{G_b}\sup\limits_{r\in I_n}L_{n,r}^aF\right\|_{L^p(H,P)}^p
 &\le C\int\limits_{\R^{D_n}}\frac{B_nF(\mathbf{z})^p}{\varphi_{n-1}(\mathbf{z}')}\dd\gamma_{D_n}(\mathbf{z})\\
 &=C\|B_nF\|_{L^p(\nu_n)}^p\le C'\|F\|_{L^p(H,P)}^p,\\
 \ind_{G_b}\sup\limits_{r\in I_n}L_{n,r}^a\ind_H&\le C.
 \end{aligned}
\end{equation}
By dominated convergence and Lemma~\ref{pre:sphere}, for $r\in I_n$ we have
\[
 \lim\limits_{r'\to r}L_{n,r'}^aF=L_{n,r}^aF,\qquad
 \sup\limits_{r\in I_n}L_{n,r}^aF=\sup\limits_{r\in I_n\cap\mathbb Q}L_{n,r}^aF .
\]

Group the indices $n\ge b$ by their residue classes modulo $5L+1$. By \eqref{eq:root-spec} and \eqref{local:scales}, for all sufficiently large $b$ and any two indices $b\le i<n$ in the same class,
\begin{equation}\label{local:sep}
 \begin{aligned}
 r_{n-1}&\le r_{i+5L}\le D^5i^{-5}r_i\le s_i,\\
 (p'-1)s_n&\le \frac{(p'-1)r_{n-1}}{n}\le \frac{(p'-1)s_i}{n}\le \frac{s_i}{2}.
 \end{aligned}
\end{equation}
Take a nonempty finite set $\mathcal I$ in one residue class. For each $n\in\mathcal I$ choose a nonempty finite set $\mathcal R_n\subset I_n$ and put $\mathcal R\deq\bigcup\limits_{n\in\mathcal I}\mathcal R_n$. For $\mathbf{x}\in G_b$, let
\[
 r(\mathbf{x})\deq\min\limits\left\{r\in\mathcal R:A_r^NF(\mathbf{x})=\max\limits_{t\in\mathcal R}A_t^NF(\mathbf{x})\right\}.
\]
For $t\in\mathcal R$ we have
\[
 \{r(\mathbf{x})=t\}=G_b\cap
 \bigcap\limits_{\substack{v\in\mathcal R\\v<t}}\{A_t^NF>A_v^NF\}\cap
 \bigcap\limits_{\substack{v\in\mathcal R\\v>t}}\{A_t^NF\ge A_v^NF\}.
\]
Hence $r$ is measurable. By \eqref{local:sep}, the intervals $I_n$ in a given residue class are pairwise disjoint. For $n\in\mathcal I$, set
\[
 E_n\deq\{\mathbf{x}\in G_b:r(\mathbf{x})\in I_n\},\qquad
 G_b=\bigsqcup\limits_{n\in\mathcal I}E_n,\qquad
 L_nf\deq\ind_{E_n} L_{n,r(\cdot)}^{2C_0+1} f ,
\]
where $L_nf$ is defined to be zero off $E_n$. By \eqref{local:operator} and \eqref{local:window}, $L_n:L^p(H,P)\to L^p(H,P)$ is a positive linear operator, and
\[
 \begin{aligned}
 \|L_nf\|_{L^p(H,P)}&\le\|L_n|f|\|_{L^p(H,P)}\le C\|f\|_{L^p(H,P)},\\
 \ind_{G_b}\max\limits_{r\in\mathcal R}A_r^N F
 &=\sum\limits_{n\in\mathcal I}\ind_{E_n}A_{r(\cdot)}^N F
 \le\sum\limits_{n\in\mathcal I} L_n F .
 \end{aligned}
\]

Fix $0\le g\in L^{p'}(H,P)$ with $\|g\|_{L^{p'}(H,P)}=1$. For $i\in\mathcal I$ let $L_i^*$ be the adjoint with respect to $P$. For $n\in\mathcal I$ write
\[
 S_n\deq\sum\limits_{\substack{i\in\mathcal I\\i<n}}L_i^*g,\qquad
 S\deq\sum\limits_{i\in\mathcal I}L_i^*g .
\]
By \eqref{local:window},
\[
 \begin{gathered}
 L_i^*g=L_i^*(\ind_{E_i}g),\\
 \sum\limits_{i\in\mathcal I}\|L_i^*g\|_{L^{p'}(H,P)}^{p'}\le C^{p'}\sum\limits_{i\in\mathcal I}\|\ind_{E_i}g\|_{L^{p'}(H,P)}^{p'}\le C^{p'}.
 \end{gathered}
\]

By Tonelli's theorem, we may represent $L_i^*g$ by
\begin{equation}\label{local:adjoint-integral}
 (L_i^*g)(\mathbf{y})=\int\limits_{E_i}
 \frac{e^{-\frac{(2C_0+1)(N(\mathbf{z}-\mathbf{y})-r(\mathbf{z}))_+}{s_i}}}
 {P(B_N(\mathbf{z},r(\mathbf{z})))}g(\mathbf{z})\dd P(\mathbf{z}).
\end{equation}
For $\mathbf{z}\in E_i$ the triangle inequality gives
\[
 (N(\mathbf{z}-\mathbf{y})-r(\mathbf{z}))_+\ge(N(\mathbf{z}-\mathbf{x})-r(\mathbf{z}))_+-N(\mathbf{x}-\mathbf{y}).
\]
Substitution in \eqref{local:adjoint-integral} yields
\begin{equation}\label{local:adjoint}
 (L_i^*g)(\mathbf{y})\le e^{\frac{(2C_0+1) N(\mathbf{x}-\mathbf{y})}{s_i}}(L_i^*g)(\mathbf{x}).
\end{equation}
Let $i,n\in\mathcal I$ with $i<n$. For $\mathbf{x}\in E_n$, \eqref{local:sep} gives
\[
 \begin{aligned}
 \frac{(p'-1)N(\mathbf{x}-\mathbf{y})}{s_i}
 &\le\frac{(p'-1)r(\mathbf{x})}{s_i}+\frac{(p'-1)(N(\mathbf{x}-\mathbf{y})-r(\mathbf{x}))_+}{s_i}\\
 &\le p'-1+\frac{(N(\mathbf{x}-\mathbf{y})-r(\mathbf{x}))_+}{2s_n}.
 \end{aligned}
\]
It follows from \eqref{local:adjoint} that
\[
 (L_i^*g)(\mathbf{y})\le\exp\left(2C_0+1+\frac{(2C_0+1)(N(\mathbf{x}-\mathbf{y})-r(\mathbf{x}))_+}{2s_n(p'-1)}\right)(L_i^*g)(\mathbf{x}).
\]
Summing over $i\in\mathcal I$ with $i<n$ and raising to the power $p'-1$, we deduce from \eqref{local:operator} and \eqref{local:window} that
\[
 L_n(S_n^{p'-1})(\mathbf{x})\le e^{(2C_0+1)(p'-1)}S(\mathbf{x})^{p'-1}
 L_{n,r(\mathbf{x})}^{\frac{2C_0+1}{2}}\ind_H(\mathbf{x})\le CS(\mathbf{x})^{p'-1}.
\]
Since $(p'-1)p=p'$, we have $S_n^{p'-1}\in L^p(H,P)$. By disjointness of the sets $E_n$ and H\"older's inequality,
\[
 \sum\limits_{n\in\mathcal I}\int\limits_{E_n}gS^{p'-1}\dd P
 \le\|g\|_{L^{p'}(H,P)}\|S\|_{L^{p'}(H,P)}^{p'-1}.
\]

For $a,t\ge0$ we have $(a+t)^{p'}-a^{p'}\le C_{p'}(t^{p'}+ta^{p'-1})$. Taking $a=S_n$ and $t=L_n^*g$ and using duality, we obtain
\begin{align*}
 \|S\|_{L^{p'}(H,P)}^{p'}
 &=\sum\limits_{n\in\mathcal I}\int\limits_{H} ((S_n+L_n^*g)^{p'}-S_n^{p'})\dd P\\
 &\le C_{p'}\sum\limits_{n\in\mathcal I}\left(\|L_n^*g\|_{L^{p'}(H,P)}^{p'}+\int\limits_{E_n}gL_n(S_n^{p'-1})\dd P\right)\\
 &\le C'(1+\|S\|_{L^{p'}(H,P)}^{p'-1}).
\end{align*}
Thus $\|S\|_{L^{p'}(H,P)}\le\max\limits\{1,2C'\}$. By $L^p$ duality,
\[
 \begin{aligned}
 \left\|\ind_{G_b}\max\limits_{r\in\mathcal R}A_r^NF\right\|_{L^p(H,P)}
 &\le\left\|\sum\limits_{n\in\mathcal I} L_n F\right\|_{L^p(H,P)}
 =\sup\limits_{\substack{g\ge0\\\|g\|_{L^{p'}(H,P)}=1}}\int\limits_H FS\dd P\\
 &\le C\|F\|_{L^p(H,P)},
 \end{aligned}
\]
where $C$ is independent of $\mathcal I$ and $\mathcal R$.
For $h=0,\ldots,5L$, let
\[
 \mathcal I_h\deq\{n\ge b:n\equiv h\pmod{5L+1}\},\qquad
 \mathcal I\uparrow\mathcal I_h,\quad
 \mathcal R_n\uparrow(I_n\cap\mathbb Q)\cup\{r_n,r_{n-1}\}.
\]
Since $\bigcup\limits_{n\ge b}I_n=(0,R_b]$, we have
\[
 \ind_{G_b}\sup\limits_{0<r\le R_b}A_r^NF
 \le\sum\limits_{h=0}^{5L}\ind_{G_b}\sup\limits_{n\in\mathcal I_h}\sup\limits_{r\in I_n}A_r^NF .
\]

By \eqref{eq:radial-continuity} and monotone convergence, summing the bounds for the residue classes gives \eqref{eq:local}.
\end{proof}

\needspace{4\baselineskip}
\begin{proof}[Proof of the sufficiency of the spectral condition in Theorem~\ref{thm:B}]\leavevmode\par\nobreak\noindent
Assume condition~\ref{cond:spec} of Theorem~\ref{thm:B}. Fix $1<p\le\infty$, $N\in\mathcal N$, and $f\in L^p(H,P)$.
Since $P(H)=1$, we have
\[
 \|f\|_{L^{\min\limits\{p,\frac{4}{3}\}}(H,P)}\le\|f\|_{L^p(H,P)}.
\]
For $\mathbf{h}\in H$ consider the function $\mathbf{x}\mapsto e^{\mathrm i\langle\mathbf{x},\mathbf{h}\rangle_H}$ from $H$ to $\mathbb C$. By~\cite[p.~375, Corollary~A.3.13]{Bog},
\[
 \overline{\Span_{\mathbb C}\{e^{\mathrm i\langle\,\cdot\,,\mathbf{h}\rangle_H}:\mathbf{h}\in H\}}^{\,L^{\min\limits\{p,\frac{4}{3}\}}(H,P,\mathbb C)}
 =L^{\min\limits\{p,\frac{4}{3}\}}(H,P,\mathbb C).
\]
Choose $f_j\in C_b(H)$ with $\|f-f_j\|_{L^{\min\limits\{p,\frac{4}{3}\}}(H,P)}\to0$, taking real parts in the real-valued case.
By \eqref{eq:averages}, for every $\mathbf{x}\in H$ we have
\[
 \Omega_r^N f_j(\mathbf{x})
 \le\sup\limits_{\mathbf{y}\in B_N(\mathbf{x},r)}|f_j(\mathbf{y})-f_j(\mathbf{x})|\longrightarrow0,\qquad r\downarrow0.
\]
For sufficiently large $b$, take the set $G_b$ and the radius $R_b$ of Lemma~\ref{lem:local}, as defined in \eqref{local:centres}. By the triangle inequality,
\[
 \limsup\limits_{r\downarrow0}\Omega_r^N f(\mathbf{x})
 \le\sup\limits_{0<r\le R_b}A_r^N|f-f_j|(\mathbf{x})+|f(\mathbf{x})-f_j(\mathbf{x})|.
\]
By \eqref{eq:radial-continuity},
\[
 \limsup\limits_{r\downarrow0}\Omega_r^N f=\limsup\limits_{\substack{r\downarrow0\\r\in\mathbb Q}}\Omega_r^N f.
\]
Thus $\limsup\limits_{r\downarrow0}\Omega_r^N f$ is measurable. By \eqref{eq:local},
\[
 \left\|\ind_{G_b}\limsup\limits_{r\downarrow0}\Omega_r^N f\right\|_{L^{\min\limits\{p,\frac{4}{3}\}}(H,P)}
 \le (C+1)\|f-f_j\|_{L^{\min\limits\{p,\frac{4}{3}\}}(H,P)}\xrightarrow[j\to\infty]{}0 .
\]
Since the sets $G_b$ increase and $P(G_b)\to1$, this proves \eqref{eq:diff}.
\end{proof}

\needspace{9\baselineskip}
\subsection{Necessity of the spectral condition}\label{sec:counter}

For $N\in\mathcal N$, $\mathbf{x}\in H$, $s>0$, and $f\in L^1(H,P)$, set
\begin{equation}\label{nec:kernel}
\begin{aligned}
 Z_s^N(\mathbf{x})&\deq \int\limits_H e^{-sN(\mathbf{x}-\mathbf{z})}\dd P(\mathbf{z}),\\
 T_s(\mathbf{x},\dd\mathbf{y})&\deq
 \frac{e^{-sN(\mathbf{x}-\mathbf{y})}}{Z_s^N(\mathbf{x})}\dd P(\mathbf{y}),\\
 T_sf(\mathbf{x})&\deq\int\limits_H f(\mathbf{y})\,T_s(\mathbf{x},\dd\mathbf{y}).
\end{aligned}
\end{equation}
For a Borel function $g:H\to\R$ with $0\le g\le B<\infty$ and for $\delta>0$, Tonelli's theorem gives
\begin{equation}\label{nec:layer}
\setlength{\jot}{6pt}
\begin{aligned}
 e^{-sN(\mathbf{x}-\mathbf{y})}
 &=\int\limits_0^\infty se^{-sr}\ind_{B_N(\mathbf{x},r)}(\mathbf{y})\dd r,\\
 Z_s^N(\mathbf{x})T_sg(\mathbf{x})
 &=\int\limits_0^\infty se^{-sr}P(B_N(\mathbf{x},r))A_r^Ng(\mathbf{x})\dd r,\\
 Z_s^N(\mathbf{x})&=\int\limits_0^\infty se^{-sr}P(B_N(\mathbf{x},r))\dd r\\
 &\ge e^{-\frac{s\delta}{2}}P\left(B_N\left(\mathbf{x},\frac{\delta}{2}\right)\right).
\end{aligned}
\end{equation}
It follows from \eqref{nec:layer} that
\[
 Z_s^N(\mathbf{x})T_sg(\mathbf{x})
 \le Z_s^N(\mathbf{x})\sup\limits_{0<r<\delta}A_r^Ng(\mathbf{x})
 +B\int\limits_\delta^\infty se^{-sr}\dd r .
\]
Using the lower bound for $Z_s^N$ in \eqref{nec:layer}, we obtain
\begin{equation}\label{nec:small}
 T_sg(\mathbf{x})\le \sup\limits_{0<r<\delta} A_r^Ng(\mathbf{x})+
 \frac{Be^{-\frac{s\delta}{2}}}{P(B_N(\mathbf{x},\frac{\delta}{2}))}.
\end{equation}

\begin{lem}\label{lem:radial}
Let $I_0\subset\NN$ and $H_0\deq\overline{\Span\{\mathbf{e}_j:j\in I_0\}}$, and let $\eta$ be the image of $P$ under orthogonal projection onto $H_0$. Suppose that $M\in\mathcal N$ and $M\le\kappa\|\cdot\|_H$. For $s>0$ and $\mathbf{z}\in H$, put
\begin{equation}\label{ep:pi}
 \dd\pi_{\mathbf{z}}(\mathbf{y})\deq
 \frac{e^{-sM(\mathbf{z}-\mathbf{y})}\dd\eta(\mathbf{y})}
 {\int\limits_{H_0} e^{-sM(\mathbf{z}-\mathbf{w})}\dd\eta(\mathbf{w})} .
\end{equation}
If $H_0$ contains $n\ge2$ distinct basis vectors for which $sa_j\ge1$, then
\begin{equation}\label{ep:negative}
 \sup\limits_{\mathbf{z}\in H}\int\limits_{H_0}\frac{\dd\pi_{\mathbf{z}}(\mathbf{y})}
 {s\|\mathbf{z}-\mathbf{y}\|_H}\le\frac{C_\kappa}{\sqrt n}.
\end{equation}
\end{lem}
\begin{proof}
Choose $I\subset I_0$ with $\#I=n$ and $\min\limits_{j\in I}sa_j\ge1$. Fix $\mathbf{z}\in H$ and write
\begin{align*}
 R_I\mathbf{y}&\deq\mathbf{y}-\sum\limits_{j\in I}y_j\mathbf{e}_j,
 &\nu_{\mathbf{z}}&\deq(R_I)_\#\pi_{\mathbf{z}},\\
 h(\mathbf{y})&\deq\big(s(y_j-z_j)\big)_{j\in I},
 &\mathbf{b}&\deq\left(-\frac{z_j}{sa_j^2}\right)_{j\in I}.
\end{align*}
For $\mathbf{w}\in R_IH_0$ and $\mathbf{h}\in\R^I$, put
\begin{align*}
 D_{\mathbf{w}}^{\,I}(\mathbf{h})&\deq sM\left(\mathbf{z}-\left(\mathbf{w}+\sum\limits_{j\in I}\left(z_j+\frac{h_j}{s}\right)\mathbf{e}_j\right)\right),\\
 q_{\mathbf{w}}(\mathbf{h})&\deq\exp\left(D_{\mathbf{w}}^{\,I}(\mathbf{0})-D_{\mathbf{w}}^{\,I}(\mathbf{h})
 -\sum\limits_{j\in I}\frac{h_j^2}{2s^2a_j^2}+\langle \mathbf{b},\mathbf{h}\rangle\right).
\end{align*}
By \eqref{local:gaussian}, under $\eta$ the coordinates $(y_j)_{j\in I}$ are independent of $R_I\mathbf{y}$. Using \eqref{ep:pi} and the identity
\[
\begin{aligned}
 &e^{-D_{\mathbf{w}}^{\,I}(\mathbf{h})}\prod\limits_{j\in I}
 \frac{1}{sa_j}\varphi_1\left(\frac{z_j+\frac{h_j}{s}}{a_j}\right)\\
 &\qquad=e^{-D_{\mathbf{w}}^{\,I}(\mathbf{0})}q_{\mathbf{w}}(\mathbf{h})
 \prod\limits_{j\in I}\frac{1}{sa_j}\varphi_1\left(\frac{z_j}{a_j}\right),
\end{aligned}
\]
together with~\cite[p.~168, Theorem~8.5 and (3)]{Kallenberg}, we see that under $\pi_{\mathbf{z}}$, given $R_I\mathbf{y}=\mathbf{w}$, the conditional density of $h(\mathbf{y})$ may be taken to be
\[
 \frac{q_{\mathbf{w}}(\mathbf{h})}{Z_{\mathbf{w}}},\qquad 0<Z_{\mathbf{w}}\deq\int\limits_{\R^I}q_{\mathbf{w}}(\mathbf{h})\dd\mathbf{h}<\infty.
\]
By $M\le\kappa\|\cdot\|_H$ and the choice of $I$,
\[
 |D_{\mathbf{w}}^{\,I}(\mathbf{h})-D_{\mathbf{w}}^{\,I}(\mathbf{0})|\le\kappa|\mathbf{h}|,\qquad
 \sum\limits_{j\in I}\frac{h_j^2}{2s^2a_j^2}\le\frac{|\mathbf{h}|^2}{2}.
\]
For $t>0$, put
\[
 J(t)\deq\int\limits_{|\mathbf{h}|<t}e^{\langle \mathbf{b},\mathbf{h}\rangle}\dd\mathbf{h}.
\]
When $0<t\le v$,
\begin{align*}
 \int\limits_{|\mathbf{h}|<t}q_{\mathbf{w}}(\mathbf{h})\dd\mathbf{h} &\le e^{\kappa t}J(t),\\
 Z_{\mathbf{w}}\ge\int\limits_{|\mathbf{h}|<v}q_{\mathbf{w}}(\mathbf{h})\dd\mathbf{h}
 &\ge e^{-\kappa v-\frac{v^2}{2}}J(v).
\end{align*}
By symmetry and orthogonality,
\[
 \frac{J(t)}{t^n}=\int\limits_{|\mathbf{u}|<1}\cosh(t\langle \mathbf{b},\mathbf{u}\rangle)\dd\mathbf{u}
 \le\frac{J(v)}{v^n},\qquad |h(\mathbf{y})|\le s\|\mathbf{z}-\mathbf{y}\|_H,
\]
so integration with respect to $\nu_{\mathbf{z}}$ gives
\begin{equation}\label{nec:radial}
\begin{aligned}
 &\pi_{\mathbf{z}}\{\mathbf{y}\in H_0:s\|\mathbf{z}-\mathbf{y}\|_H<t\}\\
 &\quad\le\int\limits_{R_IH_0}\frac{1}{Z_{\mathbf{w}}}
 \int\limits_{|\mathbf{h}|<t}q_{\mathbf{w}}(\mathbf{h})\dd\mathbf{h}\dd\nu_{\mathbf{z}}(\mathbf{w})\\
 &\quad\le e^{\kappa(t+v)+\frac{v^2}{2}}\left(\frac{t}{v}\right)^n .
\end{aligned}
\end{equation}
In \eqref{nec:radial} take $v=\sqrt n$. For $0<t\le \sqrt n\,e^{-2\kappa-1}$ we have
\[
 \pi_{\mathbf{z}}\{\mathbf{y}\in H_0:s\|\mathbf{z}-\mathbf{y}\|_H<t\}
 \le e^{2\kappa\sqrt n+\frac{n}{2}}\left(\frac{t}{\sqrt n}\right)^n
 \le \left(\frac{t}{\sqrt n\,e^{-2\kappa-1}}\right)^n.
\]
By Tonelli's theorem,
\begin{align*}
 &\int\limits_{H_0}\frac{\dd\pi_{\mathbf{z}}(\mathbf{y})}{s\|\mathbf{z}-\mathbf{y}\|_H}\\
 &\quad=\int\limits_0^\infty t^{-2}\pi_{\mathbf{z}}\{\mathbf{y}\in H_0:s\|\mathbf{z}-\mathbf{y}\|_H<t\}\dd t\\
 &\quad\le\int\limits_{0}^{\sqrt n\,e^{-2\kappa-1}}\left(\frac{t}{\sqrt n\,e^{-2\kappa-1}}\right)^nt^{-2}\dd t+
 \int\limits_{\sqrt n\,e^{-2\kappa-1}}^{\infty}t^{-2}\dd t\\
 &\quad=\frac{1}{(n-1)\sqrt n\,e^{-2\kappa-1}}+\frac{1}{\sqrt n\,e^{-2\kappa-1}}\le\frac{2e^{2\kappa+1}}{\sqrt n}.
\end{align*}
Taking the supremum over $\mathbf{z}\in H$ proves \eqref{ep:negative}.
\end{proof}

\begin{proof}[Proof of the necessity of the spectral condition in Theorem~\ref{thm:B}]\leavevmode\par\nobreak\noindent
Suppose that condition~\ref{cond:spec} of Theorem~\ref{thm:B} fails. Thus for every $L\in\NN$ we have $\sup\limits_{n\ge1}\frac{n a_{n+L}}{a_n}=+\infty$. Fix $0<\varepsilon<1$.
\stepnum{1}
Fix $m\in\NN$. If for some integer $n_0\ge2$ and all $n\ge n_0$ we had $a_{n+m}<n^{-\frac{1}{8}}a_n$, then
\[
 a_{n+8m}\le a_n\prod\limits_{j=0}^{7}(n+jm)^{-\frac{1}{8}}\le\frac{a_n}{n}.
\]
This would give $\sup\limits_{n\ge1}\frac{n a_{n+8m}}{a_n}\le\max\limits\{1,\max\limits_{1\le n<n_0}\frac{na_{n+8m}}{a_n}\}<\infty$, a contradiction. Hence
\[
 \sup\limits\left\{n\in\NN:\frac{a_n}{a_{n+m}}\le n^{\frac{1}{8}}\right\}=+\infty .
\]
For $k\in\NN$ set $m_k\deq k^2$ and $d_k\deq\frac{2^k\sqrt{m_k}}{\varepsilon}$. For $m=m_k$ choose $n_k\ge2$ successively so that
\begin{equation}\label{nec:choice}
 n_{k+1}>n_k+m_k,\qquad \frac{a_{n_k}}{a_{n_k+m_k}}\le n_k^{\frac{1}{8}},\qquad d_k^2m_k^2n_k^{-\frac{1}{4}}\le k^{-1}.
\end{equation}
The sets $I_k\deq\{n_k+1,\ldots,n_k+m_k\}$ are then pairwise disjoint. Define
\begin{equation}\label{nec:norm}
 N(\mathbf{x})\deq\|\mathbf{x}\|_H+\sum\limits_{k=1}^{\infty} \frac{a_{n_k+m_k}}{d_k}
                    \sum\limits_{i\in I_k}\frac{|x_i|}{a_i}.
\end{equation}
Since $a_i\ge a_{n_k+m_k}$ for $i\in I_k$, the Cauchy--Schwarz inequality gives
\[
 \frac{a_{n_k+m_k}}{d_k}\sum\limits_{i\in I_k}\frac{|x_i|}{a_i}
 \le\frac{\sqrt{m_k}}{d_k}\left(\sum\limits_{i\in I_k}|x_i|^2\right)^{\frac{1}{2}}
 \le 2^{-k}\varepsilon\|\mathbf{x}\|_H .
\]
Each summand in the series is a seminorm (see~\cite[pp.~151--152, definition of a seminorm in \S5.1]{Folland}). Thus $N$ is a norm and
\[
 \|\mathbf{x}\|_H\le N(\mathbf{x})
 \le\left(1+\varepsilon\sum\limits_{k=1}^\infty 2^{-k}\right)\|\mathbf{x}\|_H
 =(1+\varepsilon)\|\mathbf{x}\|_H .
\]

Put $s_k\deq\frac{d_k}{a_{n_k+m_k}}\to\infty$. Fix $k$. Listing the indices in $I_k$ in increasing order, write
\begin{equation}\label{nec:block}
 \begin{gathered}
 \mathbf{u}_k(\mathbf{x})\deq(\frac{x_i}{a_i})_{i\in I_k},\\
 J\mathbf{v}\deq\sum\limits_{j=1}^{m_k} a_{n_k+j}v_j \mathbf{e}_{n_k+j},\\
 \mathbf{x}_0\deq\mathbf{x}-J\mathbf{u}_k(\mathbf{x}),\qquad\mathbf{y}_0\deq\mathbf{y}-J\mathbf{u}_k(\mathbf{y}) .
 \end{gathered}
\end{equation}
By \eqref{local:gaussian}, under $P$ the vector $\mathbf{u}_k(\mathbf{y})$ has law $\gamma_{m_k}$ and is independent of $\mathbf{y}_0$. Let $H_0\deq(J\R^{m_k})^\perp$ and let $\eta$ be the law of $\mathbf{y}_0$ on $H_0$.
By \eqref{nec:norm}, \eqref{nec:block}, and orthogonality,
\begin{equation}\label{nec:split}
\begin{aligned}
 &s_kN(\mathbf{x}-\mathbf{y})=s_kN(\mathbf{x}_0-\mathbf{y}_0)\\
 &\quad+\sum\limits_{j=1}^{m_k}|[\mathbf{u}_k(\mathbf{x})]_j-[\mathbf{u}_k(\mathbf{y})]_j|\\
 &\quad+\sqrt{\left(s_k\|\mathbf{x}_0-\mathbf{y}_0\|_H\right)^2+s_k^2\|J(\mathbf{u}_k(\mathbf{x})-\mathbf{u}_k(\mathbf{y}))\|_H^2}-s_k\|\mathbf{x}_0-\mathbf{y}_0\|_H .
\end{aligned}
\end{equation}

\stepnum{2}
For $t\in\R$ define
\begin{equation}\label{nec:transition}
 Z(t)\deq\int\limits_{\R} e^{-|t-w|}\dd\gamma_1(w),\qquad
 K(t,\dd w)\deq Z(t)^{-1}e^{-|t-w|}\dd\gamma_1(w).
\end{equation}
Let $(U_j,V_j)_{j=1}^{m_k}$ be i.i.d. random vectors with law $\dd\gamma_1(t)K(t,\dd w)$. Set
\[
 \mathbf{U}\deq(U_j)_{j=1}^{m_k},\qquad
 \mathbf{V}\deq(V_j)_{j=1}^{m_k}.
\]
By dominated convergence, $Z\in C_b(\R)$ and $0=\lim\limits_{|t|\to\infty}Z(t)<Z(0)$. By symmetry,
\begin{align*}
 \Delta&\deq\E Z(V_1)-\E Z(U_1)\\
 &=\int\limits_{\R^2}e^{-|t-w|}\left(\frac{Z(w)}{Z(t)}-1\right)\dd\gamma_1(t)\dd\gamma_1(w)\\
 &=\frac{1}{2}\int\limits_{\R^2}e^{-|t-w|}\frac{(Z(t)-Z(w))^2}{Z(t)Z(w)}
 \dd\gamma_1(t)\dd\gamma_1(w)>0 .
\end{align*}
The triangle inequality gives
\begin{align*}
 Z(t)&\ge e^{-|t|}Z(0),\qquad
 K(t,\dd w)\le\frac{e^{|w|}}{Z(0)}\dd\gamma_1(w),\\
 \E|\mathbf{U}-\mathbf{V}|^2&\le2m_k\left(1+\frac{1}{Z(0)}\int\limits_\R w^2e^{|w|}\dd\gamma_1(w)\right)\le Cm_k .
\end{align*}
Let $D(\mathbf{v})\deq\frac{1}{m_k}\sum\limits_{j=1}^{m_k} Z(v_j)$. Following~\cite[p.~189]{Preiss81}, set
\[
 D_k\deq\{\mathbf{v}\in\R^{m_k}:D(\mathbf{v})>\E Z(U_1)+\frac{\Delta}{2}\},\qquad
 E_k\deq\{\mathbf{y}:\mathbf{u}_k(\mathbf{y})\in D_k\}.
\]
By independence and the bounds $0<Z\le1$,
\[
 \begin{gathered}
 \E D(\mathbf{U})=\E Z(U_1),\quad \E D(\mathbf{V})=\E Z(U_1)+\Delta,\\
 \max\limits\{\Var D(\mathbf{U}),\Var D(\mathbf{V})\}\le\frac{1}{m_k}.
 \end{gathered}
\]
Chebyshev's inequality gives
\begin{equation}\label{nec:events}
 P(E_k)=\PP\{\mathbf{U}\in D_k\}\le\frac{4}{m_k\Delta^2},\qquad
 \PP\{\mathbf{V}\notin D_k\}\le\frac{4}{m_k\Delta^2}.
\end{equation}

\stepnum{3}
With the notation of \eqref{nec:block} and \eqref{nec:transition}, take $s=s_k$, $M=N$, and $\mathbf{z}=\mathbf{x}_0$ in \eqref{ep:pi} and, for $\mathbf{v}\in\R^{m_k}$, put
\begin{equation}\label{nec:product}
 \begin{gathered}
 \sigma_{\mathbf{u}_k(\mathbf{x})}\deq\bigotimes\limits_{j=1}^{m_k} K([\mathbf{u}_k(\mathbf{x})]_j,\cdot),\\
 B\deq\sqrt{\left(s_k\|\mathbf{x}_0-\mathbf{y}_0\|_H\right)^2+s_k^2\|J(\mathbf{u}_k(\mathbf{x})-\mathbf{v})\|_H^2}-s_k\|\mathbf{x}_0-\mathbf{y}_0\|_H .
 \end{gathered}
\end{equation}
By \eqref{nec:kernel} and \eqref{nec:split}, for every bounded Borel function $f:H\to\R$,
\[
 T_{s_k}f(\mathbf{x})=
 \frac{\int\limits_{H_0\times\R^{m_k}} f(\mathbf{y}_0+J\mathbf{v})e^{-B}\dd(\pi_{\mathbf{x}_0}\otimes\sigma_{\mathbf{u}_k(\mathbf{x})})(\mathbf{y}_0,\mathbf{v})}
 {\int\limits_{H_0\times\R^{m_k}} e^{-B}\dd(\pi_{\mathbf{x}_0}\otimes\sigma_{\mathbf{u}_k(\mathbf{x})})(\mathbf{y}_0,\mathbf{v})} .
\]
For $1\le j\le n_k$ we have $\mathbf{e}_j\in H_0$ and $s_ka_j\ge s_ka_{n_k}\ge1$. Lemma~\ref{lem:radial} gives
\[
 \begin{gathered}
 \int\limits_{H_0}\frac{1}{s_k\|\mathbf{x}_0-\mathbf{y}_0\|_H}\dd\pi_{\mathbf{x}_0}\le\frac{C}{\sqrt{n_k}},
 \\ \pi_{\mathbf{x}_0}\{s_k\|\mathbf{x}_0-\mathbf{y}_0\|_H=0\}=0.
 \end{gathered}
\]
When $s_k\|\mathbf{x}_0-\mathbf{y}_0\|_H>0$, \eqref{nec:product} yields
\[
 \begin{aligned}
 B&=\frac{s_k^2\|J(\mathbf{u}_k(\mathbf{x})-\mathbf{v})\|_H^2}{2s_k\|\mathbf{x}_0-\mathbf{y}_0\|_H+B}\\
 &\le\frac{s_k^2a_{n_k}^2|\mathbf{u}_k(\mathbf{x})-\mathbf{v}|^2}{s_k\|\mathbf{x}_0-\mathbf{y}_0\|_H}.
 \end{aligned}
\]
Integrating with respect to $\pi_{\mathbf{x}_0}$ and using \eqref{nec:choice}, we get
\[
 \int\limits_{H_0}B\dd\pi_{\mathbf{x}_0}
 \le Cs_k^2a_{n_k}^2n_k^{-\frac{1}{2}}|\mathbf{u}_k(\mathbf{x})-\mathbf{v}|^2\le Cd_k^2n_k^{-\frac{1}{4}}|\mathbf{u}_k(\mathbf{x})-\mathbf{v}|^2.
\]
Since $0<\int\limits_{H_0\times\R^{m_k}} e^{-B}\dd(\pi_{\mathbf{x}_0}\otimes\sigma_{\mathbf{u}_k(\mathbf{x})})\le1$ and $e^{-B}\ge1-B$, we have
\begin{align*}
 T_{s_k}\ind_{E_k}(\mathbf{x})&\ge\int\limits_{H_0\times\R^{m_k}}(\ind_{D_k}(\mathbf{v})-B)\dd(\pi_{\mathbf{x}_0}\otimes\sigma_{\mathbf{u}_k(\mathbf{x})})\\
 &\ge\int\limits_{\R^{m_k}}
 \left(\ind_{D_k}(\mathbf{v})-Cd_k^2n_k^{-\frac{1}{4}}|\mathbf{u}_k(\mathbf{x})-\mathbf{v}|^2\right)\dd\sigma_{\mathbf{u}_k(\mathbf{x})}(\mathbf{v}).
\end{align*}
Under $\dd P(\mathbf{x})\dd\sigma_{\mathbf{u}_k(\mathbf{x})}(\mathbf{v})$, the pair $(\mathbf{u}_k(\mathbf{x}),\mathbf{v})$ has the same law as $(\mathbf{U},\mathbf{V})$. Using $\E|\mathbf{U}-\mathbf{V}|^2\le Cm_k$, \eqref{nec:choice}, and \eqref{nec:events}, we obtain
\begin{equation}\label{nec:summable}
\begin{aligned}
 \int\limits_H (1-T_{s_k}\ind_{E_k})\dd P
 &\le\PP\{\mathbf{V}\notin D_k\}+Cd_k^2 n_k^{-\frac{1}{4}}\E|\mathbf{U}-\mathbf{V}|^2\\
 &\le\frac{4}{m_k\Delta^2}+\frac{C'}{km_k}.
\end{aligned}
\end{equation}
Since $m_k=k^2$, we may use \eqref{nec:events} to choose $k_0$ so that
\[
 E\deq\bigcup\limits_{k=k_0}^{\infty}E_k,\qquad
 P(E)\le\sum\limits_{k=k_0}^{\infty}\frac{4}{k^2\Delta^2}<\varepsilon.
\]
Tonelli's theorem and \eqref{nec:summable} give
\[
 \int\limits_H\sum\limits_{k=k_0}^{\infty}(1-T_{s_k}\ind_E)\dd P
 \le\sum\limits_{k=k_0}^{\infty}\left(\frac{4}{k^2\Delta^2}+\frac{C'}{k^3}\right)<\infty .
\]
Thus $T_{s_k}\ind_E\to1$ holds $P$-almost everywhere on $H$. Fix any point $\mathbf{x}$ of convergence. By \eqref{nec:small}, for every $\delta>0$,
\[
 1=\lim\limits_{k\to\infty}T_{s_k}\ind_E(\mathbf{x})
 \le\sup\limits_{0<r<\delta} A_r^N\ind_E(\mathbf{x})\le1 .
\]
Let $\delta\downarrow0$. By \eqref{eq:averages}, on $H\setminus E$ we have $P$-almost everywhere
\[
 \limsup\limits_{r\downarrow0}\Omega_r^N\ind_E
 =\limsup\limits_{r\downarrow0}A_r^N\ind_E=1.
\]
Since $P(H\setminus E)>0$, this proves that~\ref{cond:ind} implies~\ref{cond:spec}. Together with Section~\ref{sec:applications} and the inclusion $\ind_E\in L^\infty(H,P)\subseteq L^p(H,P)$, we obtain
\[
 \text{\ref{cond:spec}}\ \Longrightarrow\ \text{\ref{cond:osc}}\
 \Longrightarrow\ \text{\ref{cond:some}}\ \Longrightarrow\ \text{\ref{cond:ind}}\
 \Longrightarrow\ \text{\ref{cond:spec}} .
\]
\end{proof}

\needspace{10\baselineskip}
\subsection{Equivalent norms for which \texorpdfstring{$L^1$}{L¹} differentiation fails}\label{sec:endpoint}

\begin{lem}\label{ep:law}
Fix $\ell\in\NN$ and a nonempty open set $\mathcal V$ in $(\mathcal N,d)$. Define $\mathbf{u}:H\to\R^\ell$ by $\mathbf{u}(\mathbf{x})\deq(\frac{x_i}{a_i})_{i=1}^\ell$. There exist $N\in\mathcal V$ and $\tau>0$ such that, under the probability kernel $T_s(\mathbf{x},\dd\mathbf{y})$ in \eqref{nec:kernel}, the random vector $s\tau(\mathbf{u}(\mathbf{y})-\mathbf{u}(\mathbf{x}))$ has a density $p_{s,\mathbf{x}}$ satisfying
\begin{equation}\label{ep:l1}
 \int\limits_{\R^\ell}\left|p_{s,\mathbf{x}}(\mathbf{v})-p_\ell(\mathbf{v})\right|\dd\mathbf{v}
 \xrightarrow[s\to\infty]{\text{in }P\text{-probability}}0,\qquad
 p_\ell(\mathbf{v})\deq\frac{e^{-|\mathbf{v}|_\infty}}{2^\ell\ell!}.
\end{equation}
\end{lem}

\begin{proof}
\stepnum{1}
Choose $N_0\in\mathcal V$. For $\mathbf{w}\in\R^\ell$, $\mathbf{z}\in H$, and $c,\tau>0$, define
\begin{equation}\label{ep:norm}
\begin{aligned}
 J\mathbf{w}&\deq\sum\limits_{i=1}^{\ell}a_iw_i\mathbf{e}_i,\qquad
 F_{\mathbf{z}}(\mathbf{w})\deq N_0(\mathbf{z}-J\mathbf{w})^2+c^{-2}|\mathbf{w}|^2,\\
 M(\mathbf{z})&\deq\left(\min\limits_{\mathbf{w}\in\R^\ell}F_{\mathbf{z}}(\mathbf{w})\right)^{\frac{1}{2}},\qquad
 N(\mathbf{z})\deq M(\mathbf{z})+\tau|\mathbf{u}(\mathbf{z})|_\infty .
\end{aligned}
\end{equation}
Fix $\mathbf{z}_1,\mathbf{z}_2\in H$. Since $F_{\mathbf{z}}$ is continuous and $F_{\mathbf{z}}(\mathbf{w})\ge c^{-2}|\mathbf{w}|^2$, for $i=1,2$ we may choose $\mathbf{w}_i$ such that $F_{\mathbf{z}_i}(\mathbf{w}_i)=M(\mathbf{z}_i)^2$. The triangle inequality gives
\begin{align*}
 M(\mathbf{z}_1+\mathbf{z}_2)&\le F_{\mathbf{z}_1+\mathbf{z}_2}(\mathbf{w}_1+\mathbf{w}_2)^{\frac{1}{2}}\\
 &\le\left|\sum\limits_{i=1}^2\left(N_0(\mathbf{z}_i-J\mathbf{w}_i),c^{-1}|\mathbf{w}_i|\right)\right|\\
 &\le M(\mathbf{z}_1)+M(\mathbf{z}_2).
\end{align*}
By \eqref{ep:norm}, $M(\mathbf{0})=0$. Since $F_{\lambda\mathbf{z}}(\lambda \mathbf{w})=\lambda^2F_{\mathbf{z}}(\mathbf{w})$, for $\lambda\in\R\setminus\{0\}$ we have
\[
 M(\lambda\mathbf{z})^2=\min\limits_{\mathbf{w}\in\R^\ell}F_{\lambda\mathbf{z}}(\lambda \mathbf{w})
 =\lambda^2 M(\mathbf{z})^2.
\]
Set
\[
 b\deq\max\limits_{|\mathbf{w}|=1}N_0(J\mathbf{w}),\qquad b'\deq\sup\limits_{N_0(\mathbf{z})=1}|\mathbf{u}(\mathbf{z})|_\infty<\infty.
\]
By the Cauchy--Schwarz inequality,
\[
 N_0(\mathbf{z})\le N_0(\mathbf{z}-J\mathbf{w})+b|\mathbf{w}|
 \le(1+c^2b^2)^{\frac{1}{2}}F_{\mathbf{z}}(\mathbf{w})^{\frac{1}{2}}.
\]
Minimizing over $\mathbf{w}$ and using $M(\mathbf{z})^2\le F_{\mathbf{z}}(\mathbf{0})$, we obtain
\[
 (1+c^2b^2)^{-\frac{1}{2}}N_0\le M\le N\le(1+\tau b')N_0.
\]
Thus $M,N\in\mathcal N$. By \eqref{eq:metric},
\[
 d(N,N_0)\le\max\limits\left\{\frac{1}{2}\log(1+c^2b^2),\log(1+\tau b')\right\}
 \longrightarrow0,\qquad c,\tau\downarrow0.
\]
Fix $c,\tau>0$ so that $N\in\mathcal V$.

\stepnum{2}
Let $\mathbf{x}_0\deq\mathbf{x}-J\mathbf{u}(\mathbf{x})$ and $H_0\deq\ker \mathbf{u}$, and let $\eta$ be the image of $P$ under orthogonal projection onto $H_0$. By \eqref{local:gaussian}, $(\mathbf{x}_0,\mathbf{u}(\mathbf{x}))$ has law $\eta\otimes\gamma_\ell$.
Choose $\kappa\ge1$ such that
\[
 \kappa^{-1}\|\cdot\|_H\le M\le\kappa\|\cdot\|_H.
\]
Let $n(s)\deq\#\{j\in\NN:j>\ell,\ sa_j\ge1\}$. Then as $s\to\infty$ we have $n(s)\to\infty$. In \eqref{ep:pi} use $M$ from \eqref{ep:norm} and the measure $\eta$ just defined. Since $\eta$ is nonatomic, we have $\pi_{\mathbf{z}}$-almost everywhere
\[
 sM(\mathbf{z}-\mathbf{y})\ge\kappa^{-1}s\|\mathbf{z}-\mathbf{y}\|_H>0.
\]
When $n(s)\ge2$, Lemma~\ref{lem:radial} yields
\begin{equation}\label{ep:potential-moment}
 0<\delta_s\deq\sup\limits_{\mathbf{z}\in H}\int\limits_{H_0}\frac{\dd\pi_{\mathbf{z}}(\mathbf{y})}{sM(\mathbf{z}-\mathbf{y})}
 \le\frac{\kappa C_\kappa}{\sqrt{n(s)}}\longrightarrow0,\qquad s\to\infty.
\end{equation}
For $k\in\NN$, $\mathbf{h}\in\R^k$, and $\mathbf{y}\in H_0$, put
\[
 J_k\mathbf{h}\deq\sum\limits_{i=1}^{k} a_{\ell+i}h_i\mathbf{e}_{\ell+i},\qquad
 \mathbf{u}_k^0(\mathbf{y})\deq\left(\frac{y_{\ell+i}}{a_{\ell+i}}\right)_{i=1}^k .
\]
For $\mathbf{\bm{\xi}}\in H_0$ and $\mathbf{t}\in\R^\ell$, define
\begin{equation}\label{ep:potential}
 W_s(\mathbf{\bm{\xi}},\mathbf{t})\deq-\log\int\limits_{H_0}
 \exp\left(-sM\left(\mathbf{\bm{\xi}}-\mathbf{y}+\frac{J\mathbf{t}}{s\tau}\right)\right)\dd\eta(\mathbf{y}).
\end{equation}
Replacing $\mathbf{y}$ in \eqref{ep:potential} by $J_k\mathbf{u}_k^0(\mathbf{y})$ gives a function that we denote by $W_{s,k}$. By \eqref{local:gaussian}, $(\mathbf{u}_k^0)_\#\eta=\gamma_k$, so
\[
 e^{-W_{s,k}(\mathbf{\bm{\xi}},\mathbf{t})}
 =\int\limits_{\R^k}\exp\left(-sM\left(\mathbf{\bm{\xi}}-J_k \mathbf{h}+\frac{J\mathbf{t}}{s\tau}\right)\right)\varphi_k(\mathbf{h})\dd\mathbf{h} .
\]
Fix $(\mathbf{\bm{\xi}}_i,\mathbf{t}_i)\in H_0\times\R^\ell$ for $i=0,1$. For $0<\theta<1$, the concavity of the function from $\R\times\R^k$ to $\R$ given by
\[
 (a,\mathbf{h})\longmapsto -sM\left((1-a)\mathbf{\bm{\xi}}_0+a\mathbf{\bm{\xi}}_1+\frac{J((1-a)\mathbf{t}_0+a\mathbf{t}_1)}{s\tau}-J_k\mathbf{h}\right)-\frac{|\mathbf{h}|^2}{2}
\]
together with~\cite[p.~374, Corollary~3.5]{BL} gives
\[
 \begin{aligned}
 &W_{s,k}\big((1-\theta)(\mathbf{\bm{\xi}}_0,\mathbf{t}_0)+\theta(\mathbf{\bm{\xi}}_1,\mathbf{t}_1)\big)\\
 &\quad\le (1-\theta)W_{s,k}(\mathbf{\bm{\xi}}_0,\mathbf{t}_0)+\theta W_{s,k}(\mathbf{\bm{\xi}}_1,\mathbf{t}_1).
 \end{aligned}
\]
Since $J_k\mathbf{u}_k^0(\mathbf{y})\to\mathbf{y}$, dominated convergence gives $W_{s,k}\to W_s$ pointwise. Hence $W_s$ is convex. By the triangle inequality and the symmetry of $\eta$, for $\mathbf{\bm{\zeta}}\in H_0$ and $\mathbf{v}\in\R^\ell$ we have
\begin{equation}\label{ep:symmetry}
\begin{aligned}
 |W_s(\mathbf{\bm{\xi}},\mathbf{t})-W_s(\mathbf{\bm{\zeta}},\mathbf{v})|
 &\le sM\left(\mathbf{\bm{\xi}}-\mathbf{\bm{\zeta}}+\frac{J(\mathbf{t}-\mathbf{v})}{s\tau}\right),\\
 W_s(-\mathbf{\bm{\xi}},-\mathbf{t})&=W_s(\mathbf{\bm{\xi}},\mathbf{t}).
\end{aligned}
\end{equation}
Write
\[
 \Delta_{\mathbf{b}}^2F(\mathbf{a})\deq F(\mathbf{a}+\mathbf{b})+F(\mathbf{a}-\mathbf{b})-2F(\mathbf{a}).
\]
Assume $n(s)\ge2$. Fix $\mathbf{v}\in\R^\ell$ and $\mathbf{h}\in\R^k$.
Given $\mathbf{w}\in H\setminus\{\mathbf{0}\}$, choose $\mathbf{w}_*\in\R^\ell$ with $F_{\mathbf{w}}(\mathbf{w}_*)=M(\mathbf{w})^2$. Substituting $\mathbf{w}_*\pm\frac{\mathbf{v}}{s\tau}$ in \eqref{ep:norm}, we obtain
\begin{equation}\label{ep:squares}
 M\left(\mathbf{w}+\frac{J\mathbf{v}}{s\tau}\right)^2+
 M\left(\mathbf{w}-\frac{J\mathbf{v}}{s\tau}\right)^2
 \le 2M(\mathbf{w})^2+\frac{2|\mathbf{v}|^2}{c^2s^2\tau^2}.
\end{equation}
For $a\ge0$ and $b>0$ we have
\begin{equation}\label{ep:tangent}
 \sqrt a\le\sqrt b+\frac{a-b}{2\sqrt b}.
\end{equation}
By \eqref{ep:tangent} and \eqref{ep:squares},
\begin{equation}\label{ep:second-difference}
 s\Delta_{\frac{J\mathbf{v}}{s\tau}}^2M(\mathbf{w})
 \le\frac{s}{2M(\mathbf{w})}\Delta_{\frac{J\mathbf{v}}{s\tau}}^2(M^2)(\mathbf{w})
 \le\frac{|\mathbf{v}|^2}{c^2\tau^2sM(\mathbf{w})}.
\end{equation}
In \eqref{ep:pi} take $\mathbf{z}=\mathbf{\bm{\xi}}+\frac{J\mathbf{t}}{s\tau}$. By \eqref{ep:potential} and Jensen's inequality,
\begin{equation}\label{ep:jensen}
\begin{aligned}
 &W_s(\mathbf{\bm{\xi}},\mathbf{t}+\mathbf{v})-W_s(\mathbf{\bm{\xi}},\mathbf{t})\\
 &\quad=-\log\int\limits_{H_0}e^{sM(\mathbf{z}-\mathbf{y})-sM\left(\mathbf{z}+\frac{J\mathbf{v}}{s\tau}-\mathbf{y}\right)}
 \dd\pi_{\mathbf{z}}(\mathbf{y})\\
 &\quad\le\int\limits_{H_0}\left(sM\left(\mathbf{z}+\frac{J\mathbf{v}}{s\tau}-\mathbf{y}\right)-sM(\mathbf{z}-\mathbf{y})\right)\dd\pi_{\mathbf{z}}(\mathbf{y}).
\end{aligned}
\end{equation}
Applying \eqref{ep:jensen} to $\mathbf{v}$ and $-\mathbf{v}$ and adding, we obtain from \eqref{ep:second-difference} and \eqref{ep:potential-moment} that
\begin{equation}\label{ep:t}
 \Delta_{(\mathbf{0},\mathbf{v})}^2 W_s(\mathbf{\bm{\xi}},\mathbf{t})
 \le\int\limits_{H_0} s\Delta_{\frac{J\mathbf{v}}{s\tau}}^2 M(\mathbf{z}-\mathbf{y})\dd\pi_{\mathbf{z}}(\mathbf{y})
 \le\frac{\delta_s}{c^2\tau^2}|\mathbf{v}|^2 .
\end{equation}
In \eqref{ep:potential} substitute $\mathbf{y}\pm J_k\mathbf{h}$ for $\mathbf{y}$. Using \eqref{local:gaussian} and $\varphi_k(\mathbf{a}\pm \mathbf{h})=\varphi_k(\mathbf{a})e^{\mp\langle \mathbf{a},\mathbf{h}\rangle-\frac{|\mathbf{h}|^2}{2}}$, we obtain
\begin{equation}\label{ep:shift}
 e^{W_s(\mathbf{\bm{\xi}},\mathbf{t})-W_s(\mathbf{\bm{\xi}}\pm J_k\mathbf{h},\mathbf{t})}
 =e^{-\frac{|\mathbf{h}|^2}{2}}\int\limits_{H_0}e^{\mp\langle \mathbf{h},\mathbf{u}_k^0(\mathbf{y})\rangle}\dd\pi_{\mathbf{z}}(\mathbf{y}).
\end{equation}
By \eqref{ep:shift} and the Cauchy--Schwarz inequality,
\[
 \begin{aligned}
 e^{|\mathbf{h}|^2-\Delta_{(J_k\mathbf{h},\mathbf{0})}^2W_s(\mathbf{\bm{\xi}},\mathbf{t})}
 &=\prod\limits_{\epsilon\in\{-1,1\}}\int\limits_{H_0}e^{\epsilon\langle \mathbf{h},\mathbf{u}_k^0(\mathbf{y})\rangle}\dd\pi_{\mathbf{z}}(\mathbf{y})\\
 &\ge\left(\int\limits_{H_0}1\dd\pi_{\mathbf{z}}\right)^2=1.
 \end{aligned}
\]
Taking logarithms gives
\begin{equation}\label{ep:x}
 \Delta_{(J_k\mathbf{h},\mathbf{0})}^2 W_s(\mathbf{\bm{\xi}},\mathbf{t})\le |\mathbf{h}|^2 .
\end{equation}

Since $W_s(\mathbf{\bm{\xi}},\cdot)$ is a finite convex function on $\R^\ell$, we may choose $\mathbf{g}_s(\mathbf{\bm{\xi}})\in\partial_{\mathbf{t}} W_s(\mathbf{\bm{\xi}},\mathbf{0})$ by~\cite[pp.~214--215, definition of a subgradient, and p.~217, Theorem~23.4]{Rockafellar}. Write
\[
 R(\mathbf{v})\deq W_s(\mathbf{\bm{\xi}},\mathbf{v})-W_s(\mathbf{\bm{\xi}},\mathbf{0})-\langle \mathbf{g}_s(\mathbf{\bm{\xi}}),\mathbf{v}\rangle.
\]
By the subgradient inequality and \eqref{ep:t},
\begin{equation}\label{ep:remainder}
 0\le R(\mathbf{v})\le R(\mathbf{v})+R(-\mathbf{v})=\Delta_{(\mathbf{0},\mathbf{v})}^2W_s(\mathbf{\bm{\xi}},\mathbf{0})\le\frac{\delta_s}{c^2\tau^2}|\mathbf{v}|^2.
\end{equation}
Taking $\mathbf{v}=t\mathbf{e}$ with $|\mathbf{e}|=1$ and $t>0$, we get
\[
 \sup\limits_{\mathbf{\bm{\xi}}\in H_0}\left|
 \frac{W_s(\mathbf{\bm{\xi}},t\mathbf{e})-W_s(\mathbf{\bm{\xi}},\mathbf{0})}{t}
 -\langle \mathbf{g}_s(\mathbf{\bm{\xi}}),\mathbf{e}\rangle\right|\le\frac{\delta_s}{c^2\tau^2} t\longrightarrow0,\qquad t\downarrow0.
\]
Thus $\mathbf{g}_s$ is unique. By \eqref{ep:symmetry} and uniform convergence, $\mathbf{g}_s:H_0\to\R^\ell$ is continuous and odd. Joint convexity and \eqref{ep:x} give
\begin{align*}
 W_s(\mathbf{\bm{\xi}},\mathbf{v})+W_s(\mathbf{\bm{\xi}}+J_k\mathbf{h},-\mathbf{v})
 &\ge2W_s\left(\frac{\mathbf{\bm{\xi}}+(\mathbf{\bm{\xi}}+J_k\mathbf{h})}{2},\mathbf{0}\right)\\
 &\ge W_s(\mathbf{\bm{\xi}},\mathbf{0})+W_s(\mathbf{\bm{\xi}}+J_k\mathbf{h},\mathbf{0})-\frac{|\mathbf{h}|^2}{4}.
\end{align*}
By \eqref{ep:remainder}, $\langle \mathbf{g}_s(\mathbf{\bm{\xi}}+J_k\mathbf{h})-\mathbf{g}_s(\mathbf{\bm{\xi}}),\mathbf{v}\rangle\le\frac{|\mathbf{h}|^2}{4}+2\frac{\delta_s}{c^2\tau^2}|\mathbf{v}|^2$. Since $\frac{\delta_s}{c^2\tau^2}>0$, taking $\mathbf{v}=\frac{\mathbf{g}_s(\mathbf{\bm{\xi}}+J_k\mathbf{h})-\mathbf{g}_s(\mathbf{\bm{\xi}})}{4\frac{\delta_s}{c^2\tau^2}}$ gives
\[
 \begin{gathered}
 \frac{|\mathbf{g}_s(\mathbf{\bm{\xi}}+J_k\mathbf{h})-\mathbf{g}_s(\mathbf{\bm{\xi}})|^2}{8\frac{\delta_s}{c^2\tau^2}}\le\frac{|\mathbf{h}|^2}{4},\\
 |\mathbf{g}_s(\mathbf{\bm{\xi}}+J_k\mathbf{h})-\mathbf{g}_s(\mathbf{\bm{\xi}})|^2\le 2\frac{\delta_s}{c^2\tau^2}|\mathbf{h}|^2 .
 \end{gathered}
\]
Let $\mathbf{y}\sim\eta$. Then for $1\le i\le\ell$ we have
\[
 \mathbf{u}_k^0(\mathbf{y})\sim\gamma_k,\qquad
 J_k\mathbf{u}_k^0(\mathbf{y})\to\mathbf{y}\ \text{a.s.},\qquad
 \operatorname{Lip}([\mathbf{g}_s\circ J_k]_i)\le\sqrt{2\frac{\delta_s}{c^2\tau^2}}.
\]
Applying Rademacher's theorem~\cite[p.~46, Proposition~2.13, and p.~47, Theorem~2.14]{AFP} on each open ball $\{|\mathbf{h}|<j\}$, $j\in\NN$, and using the oddness of $[\mathbf{g}_s\circ J_k]_i$, we obtain
\[
 \begin{gathered}
 |[\mathbf{g}_s(J_k\mathbf{h})]_i|\le\sqrt{2\frac{\delta_s}{c^2\tau^2}}|\mathbf{h}|,\\
 \int\limits_{\R^k}[\mathbf{g}_s\circ J_k]_i\dd\gamma_k=0,\qquad
 \|\nabla [\mathbf{g}_s\circ J_k]_i\|_\infty\le\sqrt{2\frac{\delta_s}{c^2\tau^2}}.
 \end{gathered}
\]
Thus $[\mathbf{g}_s\circ J_k]_i\in W^{1,2}(\gamma_k)$. Using \eqref{pre:approx} and the Gaussian Poincar\'e inequality~\cite[p.~180, Proposition~4.1.1]{brBGL}, we get
\[
 \begin{aligned}
 \E|\mathbf{g}_s(J_k\mathbf{u}_k^0(\mathbf{y}))|^2&=\sum\limits_{i=1}^{\ell}\Var_{\gamma_k}[\mathbf{g}_s\circ J_k]_i\\
 &\le\sum\limits_{i=1}^{\ell}\int\limits_{\R^k}|\nabla [\mathbf{g}_s\circ J_k]_i|^2\dd\gamma_k
 \le2\ell\frac{\delta_s}{c^2\tau^2} .
 \end{aligned}
\]
By the continuity of $\mathbf{g}_s$ and Fatou's lemma,
\begin{equation}\label{ep:gradient}
 \int\limits_{H_0}|\mathbf{g}_s|^2\dd\eta
 \le\liminf\limits_{k\to\infty}\E|\mathbf{g}_s(J_k\mathbf{u}_k^0(\mathbf{y}))|^2\le2\ell\frac{\delta_s}{c^2\tau^2} .
\end{equation}

\stepnum{3}
Fix $\mathbf{x}\in H$ and, under $T_s(\mathbf{x},\dd\mathbf{y})$, put $\mathbf{v}\deq s\tau(\mathbf{u}(\mathbf{y})-\mathbf{u}(\mathbf{x}))$. The product law $\eta\otimes\gamma_\ell$ and \eqref{nec:kernel}, \eqref{ep:norm}, and \eqref{ep:potential} give
\begin{align*}
 \mathbf{x}-\mathbf{y}&=\mathbf{x}_0-(\mathbf{y}-J\mathbf{u}(\mathbf{y}))-\frac{J\mathbf{v}}{s\tau},\\
 p_{s,\mathbf{x}}(\mathbf{v})&=\frac{e^{-|\mathbf{v}|_\infty-W_s(\mathbf{x}_0,-\mathbf{v})}}{(s\tau)^\ell Z_s^N(\mathbf{x})}
 \varphi_\ell\left(\mathbf{u}(\mathbf{x})+\frac{\mathbf{v}}{s\tau}\right).
\end{align*}
Expanding the square and canceling factors independent of $\mathbf{v}$, we obtain
\begin{align*}
 p_{s,\mathbf{x}}(\mathbf{v})&=\frac{q_{s,\mathbf{x}}(\mathbf{v})}{\|q_{s,\mathbf{x}}\|_1},\qquad
 q_{s,\mathbf{x}}(\mathbf{v})\deq e^{-|\mathbf{v}|_\infty+R_{s,\mathbf{x}}(\mathbf{v})},\\
 R_{s,\mathbf{x}}(\mathbf{v})&\deq W_s(\mathbf{x}_0,\mathbf{0})-W_s(\mathbf{x}_0,-\mathbf{v})
 -\frac{\langle \mathbf{u}(\mathbf{x}),\mathbf{v}\rangle}{s\tau}-\frac{|\mathbf{v}|^2}{2s^2\tau^2}.
\end{align*}
Write $b_s(\mathbf{x})\deq|\mathbf{g}_s(\mathbf{x}_0)|+\frac{|\mathbf{u}(\mathbf{x})|}{s\tau}$. By \eqref{ep:potential-moment}, \eqref{ep:t}, and \eqref{ep:gradient},
\[
 0<\frac{\sqrt\ell}{s\tau}\le\|b_s\|_{L^2(H,P)}
 \le\sqrt{2\ell\frac{\delta_s}{c^2\tau^2}}+\frac{\sqrt\ell}{s\tau}\longrightarrow0.
\]
By \eqref{ep:remainder},
\[
 -b_s(\mathbf{x})|\mathbf{v}|-\frac{1}{2}(2\frac{\delta_s}{c^2\tau^2}+s^{-2}\tau^{-2})|\mathbf{v}|^2
 \le R_{s,\mathbf{x}}(\mathbf{v})\le b_s(\mathbf{x})|\mathbf{v}|.
\]
Set $B_s\deq\{\mathbf{x}:b_s(\mathbf{x})\le\|b_s\|_{L^2(H,P)}^{\frac{1}{2}}\}$. Applying Markov's inequality to $b_s^2$ as in~\cite[p.~193, (6.17) with $p=1$]{Folland} and using \eqref{ep:remainder}, we obtain, for $A>0$,
\begin{align*}
 P(H\setminus B_s)&\le\frac{\|b_s\|_{L^2(H,P)}^2}{\left(\|b_s\|_{L^2(H,P)}^{\frac{1}{2}}\right)^2}=\left(\|b_s\|_{L^2(H,P)}^{\frac{1}{2}}\right)^2\longrightarrow0,\\
 \sup\limits_{\mathbf{x}\in B_s,\,|\mathbf{v}|\le A}|R_{s,\mathbf{x}}(\mathbf{v})|
 &\le \|b_s\|_{L^2(H,P)}^{\frac{1}{2}} A+\left(\frac{\delta_s}{c^2\tau^2}+\frac{1}{2s^2\tau^2}\right)A^2\longrightarrow0 .
\end{align*}
When $\sqrt\ell\,\|b_s\|_{L^2(H,P)}^{\frac{1}{2}}\le\frac{1}{2}$ and $\mathbf{x}\in B_s$,
\[
 q_{s,\mathbf{x}}(\mathbf{v})\le e^{-(1-\sqrt\ell\,\|b_s\|_{L^2(H,P)}^{\frac{1}{2}})|\mathbf{v}|_\infty}\le e^{-\frac{|\mathbf{v}|_\infty}{2}}.
\]
By uniform convergence on $|\mathbf{v}|\le A$,
\[
 \limsup\limits_{s\to\infty}\sup\limits_{\mathbf{x}\in B_s}\|q_{s,\mathbf{x}}-e^{-|\cdot|_\infty}\|_1
 \le 2\int\limits_{|\mathbf{v}|>A}e^{-\frac{|\mathbf{v}|_\infty}{2}}\dd\mathbf{v}\longrightarrow0,\qquad A\to\infty.
\]
Tonelli's theorem gives $\|e^{-|\cdot|_\infty}\|_1=\int\limits_0^\infty(2r)^\ell e^{-r}\dd r=2^\ell\ell!$. Hence
\begin{equation}\label{ep:uniform}
\begin{aligned}
 \sup\limits_{\mathbf{x}\in B_s}\|p_{s,\mathbf{x}}-p_\ell\|_1
 &\le\sup\limits_{\mathbf{x}\in B_s}
 \frac{|\|q_{s,\mathbf{x}}\|_1-\|e^{-|\cdot|_\infty}\|_1|+\|q_{s,\mathbf{x}}-e^{-|\cdot|_\infty}\|_1}{\|e^{-|\cdot|_\infty}\|_1}\\
 &\le\frac{2}{\|e^{-|\cdot|_\infty}\|_1}\sup\limits_{\mathbf{x}\in B_s}\|q_{s,\mathbf{x}}-e^{-|\cdot|_\infty}\|_1\longrightarrow0.
\end{aligned}
\end{equation}
Combining \eqref{ep:uniform} with $P(H\setminus B_s)\to0$ proves \eqref{ep:l1}.
\end{proof}

\needspace{5\baselineskip}
\begin{lem}\label{ep:finite}
For every nonempty open set $\mathcal V\subset\mathcal N$ and every $0<\varepsilon<\frac{1}{2}$, there exist $N\in\mathcal V$ and a nonnegative function $f\in C_b(H)$ such that
\begin{equation}\label{ep:witness}
 \int\limits_{H} f\dd P<\varepsilon,\qquad
 P\left\{\mathbf{x}:\sup\limits_{0<t<\varepsilon}A_t^Nf(\mathbf{x})>1\right\}>1-\varepsilon .
\end{equation}
\end{lem}
\begin{proof}
\stepnum{1}
For $d\in\NN$, a nonnegative function $F\in L^1_{\loc}(\R^d)$, $r>0$, and a nonempty finite set $\Lambda\subset(0,\infty)$, write
\[
 \begin{aligned}
 \mathcal C_r F(\mathbf{z})&\deq\frac{1}{2^d}\int\limits_{[-1,1]^d}F(\mathbf{z}+r\mathbf{w})\dd\mathbf{w}
 =\frac{1}{(2r)^d}\int\limits_{\mathbf{z}+r[-1,1]^d}F(\mathbf{w})\dd\mathbf{w},\\
 \mathcal C_\Lambda F&\deq\max\limits_{r\in\Lambda}\mathcal C_r F,\qquad
 \mathcal C_*F\deq\sup\limits_{r>0}\mathcal C_rF .
 \end{aligned}
\]
By~\cite[p.~1013, (1), (2), and the theorem that follows]{Aldaz}, we may choose $d\in\NN$, a nonnegative function $F_0\in L^1(\R^d)$, and $\lambda>0$ such that
\[
 2\lambda|\{\mathcal C_*F_0\ge 2\lambda\}|
 >\frac{16(1+\log\frac{8}{\varepsilon})}{\varepsilon}\|F_0\|_1 .
\]
Then
\[
 |\{\mathcal C_*\left(\frac{4}{\lambda}F_0\right)>4\}|=|\{\mathcal C_*F_0>\lambda\}|
 \ge|\{\mathcal C_*F_0\ge2\lambda\}|>\frac{2(1+\log\frac{8}{\varepsilon})}{\varepsilon}\left\|\frac{4}{\lambda}F_0\right\|_1 .
\]
Choose nonempty finite sets $\Lambda_j\uparrow\mathbb Q\cap(0,\infty)$. Since $|\partial(\mathbf{z}+r[-1,1]^d)|=0$, dominated convergence gives
\[
 \lim\limits_{r'\to r}\mathcal C_{r'}\left(\frac{4}{\lambda}F_0\right)(\mathbf{z})=\mathcal C_r \left(\frac{4}{\lambda}F_0\right)(\mathbf{z}),\qquad
 \mathcal C_{\Lambda_j}\left(\frac{4}{\lambda}F_0\right)\uparrow\mathcal C_*\left(\frac{4}{\lambda}F_0\right) .
\]
We can therefore take $\Lambda=\Lambda_j$ so that
\[
 |\{\mathcal C_\Lambda \left(\frac{4}{\lambda}F_0\right)>4\}|>\frac{2(1+\log\frac{8}{\varepsilon})}{\varepsilon}\left\|\frac{4}{\lambda}F_0\right\|_1.
\]
By density, choose $0\le F_i\in C_c(\R^d)$, $i\ge2$, with $\left\|F_i-\frac{4}{\lambda}F_0\right\|_1\to0$. Since $\Lambda$ is finite,
\[
 \|\mathcal C_\Lambda F_i-\mathcal C_\Lambda \left(\frac{4}{\lambda}F_0\right)\|_\infty
 \le \frac{\left\|F_i-\frac{4}{\lambda}F_0\right\|_1}{(2\min\limits\Lambda)^d}\to0 ,
\]
and Fatou's lemma gives
\[
 \liminf\limits_{i\to\infty}|\{\mathcal C_\Lambda F_i>4\}|
 \ge |\{\mathcal C_\Lambda \left(\frac{4}{\lambda}F_0\right)>4\}|
 > \lim\limits_{i\to\infty}\frac{2(1+\log\frac{8}{\varepsilon})}{\varepsilon}\|F_i\|_1 .
\]
Fix a sufficiently large $i$. By compactness of $\supp F_i$,
\begin{equation}\label{ep:aldaz}
\begin{aligned}
 E&\deq\{\mathbf{z}:\mathcal C_\Lambda F_i(\mathbf{z})>4\}\\
 &\subset\bigcup\limits_{r\in\Lambda}(\supp F_i+r[-1,1]^d)
 \subset\supp F_i+(\max\limits\Lambda)[-1,1]^d,\\
 0&\le\frac{2(1+\log\frac{8}{\varepsilon})}{\varepsilon}\|F_i\|_1<|E|<\infty .
\end{aligned}
\end{equation}

Choose $b>0$ so that $E\cup\supp F_i\subset(-\frac{b}{2},\frac{b}{2})^d$. Let $\mathbb T_b^d$ denote the torus obtained by taking $\R^d$ modulo $b\ZZ^d$ and let $m$ be its Haar probability measure~\cite[pp.~238--239, definition of measure on the torus, and p.~341, Proposition~11.4(d)]{Folland}. Identify each element of $\mathbb T_b^d$ with its unique representative in $[-\frac{b}{2},\frac{b}{2})^d$. Set
\[
 \widetilde F(\mathbf{z})\deq\sum\limits_{\mathbf{n}\in\ZZ^d}F_i(\mathbf{z}+b\mathbf{n}),\qquad
 m(E)=\frac{|E|}{b^d},\qquad
 k\deq\left\lceil\frac{\log\frac{8}{\varepsilon}}{m(E)}\right\rceil.
\]
Following the random translation argument in~\cite[pp.~146--147, \S7, proof of Lemma~1]{Stein61}, take $\mathbf{\bm{\theta}}=(\mathbf{\bm{\theta}}_1,\ldots,\mathbf{\bm{\theta}}_k)$ with law $m^{\otimes k}$ and set
\[
 G_{\mathbf{\bm{\theta}}}(\mathbf{z})\deq\max\limits_{1\le j\le k}\widetilde F(\mathbf{z}-\mathbf{\bm{\theta}}_j) .
\]
If $1\le j\le k$, $\mathbf{w}\in E$, and $\mathbf{z}-\mathbf{\bm{\theta}}_j-\mathbf{w}\in b\ZZ^d$, then \eqref{ep:aldaz} gives
\[
 \mathcal C_\Lambda G_{\mathbf{\bm{\theta}}}(\mathbf{z})
 \ge\mathcal C_\Lambda\widetilde F(\mathbf{w})
 \ge\mathcal C_\Lambda F_i(\mathbf{w})>4 .
\]
Since $\log\frac{8}{\varepsilon}\le km(E)\le \log\frac{8}{\varepsilon}+1$, translation invariance and independence give, for $\mathbf{z}\in\R^d$,
\begin{align*}
 \E_{\mathbf{\bm{\theta}}} G_{\mathbf{\bm{\theta}}}(\mathbf{z})&\le k\int\limits_{\mathbb T_b^d}\widetilde F\dd m
 =\frac{k}{b^d}\|F_i\|_1
 <\frac{km(E)\varepsilon}{2(1+\log\frac{8}{\varepsilon})}\le\frac{\varepsilon}{2},\\
 \PP_{\mathbf{\bm{\theta}}}\{\mathcal C_\Lambda G_{\mathbf{\bm{\theta}}}(\mathbf{z})\le4\}
 &\le (1-m(E))^k\le e^{-km(E)}\le\frac{\varepsilon}{8}.
\end{align*}
For any Borel map $\mathbf{z}:H\to\R^d$ put
\[
 X(\mathbf{\bm{\theta}})\deq\int\limits_H G_{\mathbf{\bm{\theta}}}\circ \mathbf{z}\dd P,\qquad
 Y(\mathbf{\bm{\theta}})\deq P\{(\mathcal C_\Lambda G_{\mathbf{\bm{\theta}}})\circ \mathbf{z}\le4\}.
\]
By Fubini's theorem and Markov's inequality~\cite[p.~193, (6.17) with $p=1$]{Folland},
\[
 \PP_{\mathbf{\bm{\theta}}}\left\{X\ge\varepsilon\right\}
 +\PP_{\mathbf{\bm{\theta}}}\left\{Y\ge\frac{\varepsilon}{3}\right\}
 \le\frac{\E_{\mathbf{\bm{\theta}}} X+3\E_{\mathbf{\bm{\theta}}} Y}{\varepsilon}
 \le\frac{1}{2}+\frac{3}{8}<1 .
\]
We can therefore choose $\mathbf{\bm{\theta}}$ such that
\begin{equation}\label{ep:period}
 \int\limits_H G_{\mathbf{\bm{\theta}}}\circ \mathbf{z}\dd P<\varepsilon,\qquad
 P\{(\mathcal C_\Lambda G_{\mathbf{\bm{\theta}}})\circ \mathbf{z}\le4\}<\frac{\varepsilon}{3}.
\end{equation}

\stepnum{2}
Since $\widetilde F$ is continuous and periodic, for all $\mathbf{\bm{\theta}}$ and $\mathbf{z},\mathbf{w}\in\R^d$ we have
\[
 \begin{aligned}
  0\le G_{\mathbf{\bm{\theta}}}&\le \|\widetilde F\|_\infty,\qquad
  |G_{\mathbf{\bm{\theta}}}(\mathbf{z})-G_{\mathbf{\bm{\theta}}}(\mathbf{w})|\le\omega(|\mathbf{z}-\mathbf{w}|),\\
  \omega(\delta)&\deq\sup\limits_{\substack{\mathbf{z},\mathbf{w}\in\R^d\\ |\mathbf{z}-\mathbf{w}|\le\delta}}
  |\widetilde F(\mathbf{z})-\widetilde F(\mathbf{w})|\xrightarrow[\delta\downarrow0]{}0 .
 \end{aligned}
\]
For an integer $\ell\ge d$, let $\mathbf{V}$ be uniformly distributed on $[-1,1]^\ell$. Let $R$ be independent of $\mathbf{V}$ with density $\frac{r^\ell e^{-r}}{\ell!}\ind_{\{r>0\}}$. Then $R\mathbf{V}$ has density
\[
 \int\limits_{|\mathbf{v}|_\infty}^{\infty}
 \frac{1}{(2r)^\ell}\frac{r^\ell e^{-r}}{\ell!}\dd r
 =\frac{e^{-|\mathbf{v}|_\infty}}{2^\ell\ell!}=p_\ell(\mathbf{v}).
\]
Let $\Pi:\R^\ell\to\R^d$ be the projection onto the first $d$ coordinates. Then $\Pi \mathbf{V}$ is uniformly distributed on $[-1,1]^d$. For $j=1,2$ we have
\[
 \E R^j=\frac{(\ell+j)!}{\ell!},\qquad
 \E\left(\frac{R}{\ell}-1\right)^2=\frac{\ell+2}{\ell^2}.
\]
Given $\mathbf{z}\in\R^d$, $r\in\Lambda$, and $\delta>0$, we apply Markov's inequality to $(\frac{R}{\ell}-1)^2$ as in~\cite[p.~193, (6.17) with $p=1$]{Folland} to get
\[
 \begin{aligned}
 &\left|\E G_{\mathbf{\bm{\theta}}}\left(\mathbf{z}+\frac{rR}{\ell}\Pi \mathbf{V}\right)-\mathcal C_rG_{\mathbf{\bm{\theta}}}(\mathbf{z})\right|\\
 &\quad\le \E\omega\left(\sqrt d\,(\max\limits\Lambda)\left|\frac{R}{\ell}-1\right|\right)
 \le\omega(\delta)+2\|\widetilde F\|_\infty\frac{d(\max\limits\Lambda)^2(\ell+2)}{\delta^2\ell^2}.
 \end{aligned}
\]
First choose $\delta$ so that $\omega(\delta)<\frac{1}{2}$. Then, independently of $\mathbf{\bm{\theta}}$, choose $\ell$ sufficiently large that
\begin{equation}\label{ep:mixture}
 \sup\limits_{\substack{\mathbf{\bm{\theta}}\in(\mathbb T_b^d)^k\\ \mathbf{z}\in\R^d,\, r\in\Lambda}}
 \left|\int\limits_{\R^\ell}G_{\mathbf{\bm{\theta}}}\left(\mathbf{z}+\frac{r}{\ell}\Pi \mathbf{v}\right)p_\ell(\mathbf{v})\dd\mathbf{v}
 -\mathcal C_rG_{\mathbf{\bm{\theta}}}(\mathbf{z})\right|<1 .
\end{equation}

\stepnum{3}
Fix $\ell$ satisfying \eqref{ep:mixture}. By Lemma~\ref{ep:law}, choose $N\in\mathcal V$ and $\tau>0$ so that \eqref{ep:l1} holds. For $h>0$, take $\mathbf{z}=\frac{\Pi\mathbf{u}}{h}$ in \eqref{ep:period}. Denote the resulting vector by $\mathbf{\bm{\theta}}(h)$.
Then $G_{\mathbf{\bm{\theta}}(h)}\circ\frac{\Pi\mathbf{u}}{h}\in C_b(H)$, $0\le G_{\mathbf{\bm{\theta}}(h)}\circ\frac{\Pi\mathbf{u}}{h}\le \|\widetilde F\|_\infty$, and $\int\limits_H \left(G_{\mathbf{\bm{\theta}}(h)}\circ\frac{\Pi\mathbf{u}}{h}\right)\dd P<\varepsilon$. For $r\in\Lambda$, setting $\mathbf{v}\deq \frac{\ell}{\tau hr}\tau(\mathbf{u}(\mathbf{y})-\mathbf{u}(\mathbf{x}))$ and using \eqref{nec:kernel} and Lemma~\ref{ep:law}, we obtain
\[
 \begin{aligned}
 &\frac{\Pi\mathbf{u}(\mathbf{y})}{h}-\frac{\Pi\mathbf{u}(\mathbf{x})}{h}=\frac{\Pi \mathbf{v}}{h\frac{\ell}{\tau hr}\tau}=\frac{r}{\ell}\Pi \mathbf{v},\\
 &T_{\frac{\ell}{\tau hr}}\left(G_{\mathbf{\bm{\theta}}(h)}\circ\frac{\Pi\mathbf{u}}{h}\right)(\mathbf{x})\\
 &\quad=\int\limits_{\R^\ell}
 G_{\mathbf{\bm{\theta}}(h)}\left(\frac{\Pi\mathbf{u}(\mathbf{x})}{h}+\frac{r}{\ell}\Pi \mathbf{v}\right)p_{\frac{\ell}{\tau hr},\mathbf{x}}(\mathbf{v})\dd\mathbf{v} .
 \end{aligned}
\]
Write
\[
 \rho_h(\mathbf{x})\deq \|\widetilde F\|_\infty\max\limits_{r\in\Lambda}
 \|p_{\frac{\ell}{\tau hr},\mathbf{x}}-p_\ell\|_1 .
\]
By \eqref{ep:l1}, \eqref{ep:mixture}, and the finiteness of $\Lambda$,
\[
 \begin{aligned}
 &P\{\rho_h\ge1\}
 \le\sum\limits_{r\in\Lambda}P\{\|\widetilde F\|_\infty\|p_{\frac{\ell}{\tau hr},\mathbf{x}}-p_\ell\|_1\ge1\}
 \xrightarrow[h\downarrow0]{}0,\\
 &\left|\max\limits_{r\in\Lambda}T_{\frac{\ell}{\tau hr}} \left(G_{\mathbf{\bm{\theta}}(h)}\circ\frac{\Pi\mathbf{u}}{h}\right)-(\mathcal C_\Lambda G_{\mathbf{\bm{\theta}}(h)})\circ \frac{\Pi\mathbf{u}}{h}\right|\le\rho_h+1 .
 \end{aligned}
\]
Hence by \eqref{ep:period}, for all sufficiently small $h$,
\[
 \begin{aligned}
 &P\left\{\max\limits_{r\in\Lambda}T_{\frac{\ell}{\tau hr}} \left(G_{\mathbf{\bm{\theta}}(h)}\circ\frac{\Pi\mathbf{u}}{h}\right)\le2\right\}\\
 &\quad\le P\{\rho_h\ge1\}+P\left\{(\mathcal C_\Lambda G_{\mathbf{\bm{\theta}}(h)})\circ \frac{\Pi\mathbf{u}}{h}\le4\right\}
 <\frac{2\varepsilon}{3}.
 \end{aligned}
\]
Taking $s=\frac{\ell}{\tau hr}$, $\delta=\varepsilon$, and $g=G_{\mathbf{\bm{\theta}}(h)}\circ\frac{\Pi\mathbf{u}}{h}$ in \eqref{nec:small} gives
\begin{equation}\label{ep:small}
 \begin{aligned}
  &\max\limits_{r\in\Lambda}T_{\frac{\ell}{\tau hr}} \left(G_{\mathbf{\bm{\theta}}(h)}\circ\frac{\Pi\mathbf{u}}{h}\right)(\mathbf{x})\\
  &\quad\le\sup\limits_{0<t<\varepsilon} A_t^N \left(G_{\mathbf{\bm{\theta}}(h)}\circ\frac{\Pi\mathbf{u}}{h}\right)(\mathbf{x})+D_h(\mathbf{x}),\\
  &D_h(\mathbf{x})\deq\frac{\|\widetilde F\|_\infty\exp\left(-\frac{\varepsilon\ell}{2\tau h\max\limits\Lambda}\right)}
  {P(B_N(\mathbf{x},\frac{\varepsilon}{2}))}\xrightarrow[h\downarrow0]{}0 .
 \end{aligned}
\end{equation}
Since $\supp P=H$, the denominator in \eqref{ep:small} is positive everywhere. By dominated convergence, we may choose $h>0$ sufficiently small that $P\{D_h\ge1\}<\frac{\varepsilon}{3}$. Thus
\[
 \begin{aligned}
 &P\left\{\sup\limits_{0<t<\varepsilon} A_t^N \left(G_{\mathbf{\bm{\theta}}(h)}\circ\frac{\Pi\mathbf{u}}{h}\right)>1\right\}\\
 &\quad\ge1-P\left\{\max\limits_{r\in\Lambda}T_{\frac{\ell}{\tau hr}} \left(G_{\mathbf{\bm{\theta}}(h)}\circ\frac{\Pi\mathbf{u}}{h}\right)\le2\right\}-P\{D_h\ge1\}>1-\varepsilon .
 \end{aligned}
\]
Taking $f=G_{\mathbf{\bm{\theta}}(h)}\circ\frac{\Pi\mathbf{u}}{h}$ proves \eqref{ep:witness}.
\end{proof}

\needspace{6\baselineskip}
\begin{lem}\label{lem:complete}
The metric \eqref{eq:metric} makes $\mathcal N$ a complete metric space.
\end{lem}
\begin{proof}
Let $S_H\deq\{\mathbf{u}\in H:\|\mathbf{u}\|_H=1\}$ and $\Phi(N)\deq(\log N)|_{S_H}$. For $N,M\in\mathcal N$ and $\mathbf{x}\ne\mathbf{0}$ we have
\[
 0<\inf\limits_{\mathbf{v}\in S_H}N(\mathbf{v})\le\sup\limits_{\mathbf{v}\in S_H}N(\mathbf{v})<\infty,\qquad
 \frac{N(\mathbf{x})}{M(\mathbf{x})}=\frac{N(\frac{\mathbf{x}}{\|\mathbf{x}\|_H})}{M(\frac{\mathbf{x}}{\|\mathbf{x}\|_H})}.
\]
Thus \eqref{eq:metric} gives $d(N,M)=\|\Phi(N)-\Phi(M)\|_\infty$, so $\Phi:\mathcal N\to\Phi(\mathcal N)\subset C_b(S_H)$ is an isometry.
Let $(N_i)_{i\in\NN}$ be a Cauchy sequence in $\mathcal N$. By completeness of $C_b(S_H)$ in the uniform norm~\cite[p.~152, example following the proof of Theorem~5.1]{Folland}, $\Phi(N_i)$ converges uniformly to some $h\in C_b(S_H)$. Set $N(\mathbf{0})\deq0$. For $\mathbf{x}\ne\mathbf{0}$ define
\[
 N(\mathbf{x})\deq\|\mathbf{x}\|_H\exp h\left(\frac{\mathbf{x}}{\|\mathbf{x}\|_H}\right)
 =\lim\limits_{i\to\infty}N_i(\mathbf{x}).
\]
Then for $\mathbf{x},\mathbf{y}\in H$ and $a\in\R$,
\[
 \begin{aligned}
 e^{-\|h\|_\infty}\|\mathbf{x}\|_H&\le N(\mathbf{x})\le e^{\|h\|_\infty}\|\mathbf{x}\|_H,\\
 N(a\mathbf{x})&=\lim\limits_{i\to\infty}|a|N_i(\mathbf{x})=|a|N(\mathbf{x}),\\
 N(\mathbf{x}+\mathbf{y})&\le\lim\limits_{i\to\infty}\big(N_i(\mathbf{x})+N_i(\mathbf{y})\big)
 =N(\mathbf{x})+N(\mathbf{y}).
 \end{aligned}
\]
Hence $N\in\mathcal N$ and $d(N_i,N)=\|\Phi(N_i)-h\|_\infty\to0$.
\end{proof}

\begin{proof}[Proof of Theorem~\ref{thm:C}]
For each integer $j\ge2$, let $N\in\mathcal U_j$ mean that $N\in\mathcal N$ and there is a function $0\le f_j\in C_b(H)$ such that
\begin{equation}\label{ep:sets}
 j\|f_j\|_{L^1(H,P)}<2^{-j},\qquad
 P\left\{\mathbf{x}:\sup\limits_{0<t<2^{-j}}A_t^N f_j(\mathbf{x})>1\right\}>1-2^{-j}.
\end{equation}
Given any nonempty open set $\mathcal V\subset\mathcal N$, take $\varepsilon=\frac{2^{-j}}{j}$ in Lemma~\ref{ep:finite}. Since $\varepsilon<2^{-j}$, \eqref{ep:witness} gives $\mathcal V\cap\mathcal U_j\ne\varnothing$. Thus $\mathcal U_j$ is dense.

Suppose that $d(N_i,N)\to0$ and $0\le g\in C_b(H)$. By \eqref{eq:radial-continuity} in Lemma~\ref{pre:sphere},
\[
 \begin{aligned}
 E_{j,g}(N)&\deq\left\{\mathbf{x}:\sup\limits_{0<t<2^{-j}}A_t^Ng(\mathbf{x})>1\right\}\\
 &=\bigcup\limits_{\substack{t\in\mathbb Q\\0<t<2^{-j}}}\{\mathbf{x}:A_t^Ng(\mathbf{x})>1\}\in\mathcal B(H),\\
 \ind_{E_{j,g}(N)}&\le\liminf\limits_{i\to\infty}\ind_{E_{j,g}(N_i)} .
 \end{aligned}
\]
Fatou's lemma gives $P(E_{j,g}(N))\le\liminf\limits_{i\to\infty}P(E_{j,g}(N_i))$. Hence by \eqref{ep:sets} the set
\[
 \mathcal U_j=
 \bigcup\limits_{\substack{g\in C_b(H),\,g\ge0\\j\|g\|_{L^1(H,P)}<2^{-j}}}
 \{N\in\mathcal N:P(E_{j,g}(N))>1-2^{-j}\}
\]
is open. By Lemma~\ref{lem:complete} and the Baire category theorem, $\mathcal G\deq\bigcap\limits_{j=2}^{\infty}\mathcal U_j$ is a dense $G_\delta$ set.

Fix $N\in\mathcal G$. For each $j\ge2$ choose $f_j$ satisfying \eqref{ep:sets}. Put $F\deq\sum\limits_{j=2}^\infty jf_j$. By Tonelli's theorem and \eqref{ep:sets},
\[
 \begin{aligned}
  \int\limits_H F\dd P
  &=\sum\limits_{j=2}^\infty j\|f_j\|_{L^1(H,P)}
  \le\sum\limits_{j=2}^\infty 2^{-j}<\infty,\\
  \sum\limits_{j=2}^\infty P(H\setminus E_{j,f_j}(N))
  &\le\sum\limits_{j=2}^\infty 2^{-j}<\infty .
 \end{aligned}
\]
Let $f\deq F$ on $\{F<\infty\}$ and $f\deq0$ on the null set $\{F=\infty\}$. Then $0\le f\in L^1(H,P)$ and, by \eqref{eq:averages}, for $\mathbf{x}\in H$, $t>0$, and every integer $j\ge2$,
\[
 A_t^N f(\mathbf{x})=\sum\limits_{i=2}^{\infty} i A_t^N f_i(\mathbf{x})\ge j A_t^N f_j(\mathbf{x}).
\]
By the Borel--Cantelli lemma, for $P$-almost every $\mathbf{x}$ and all sufficiently large $j$ we have $\mathbf{x}\in E_{j,f_j}(N)$. Hence
\[
 \sup\limits_{0<t<2^{-j}}A_t^N f(\mathbf{x})
 \ge j\sup\limits_{0<t<2^{-j}}A_t^N f_j(\mathbf{x})>j .
\]
Letting $j\to\infty$ proves \eqref{eq:end}. By \eqref{eq:averages}, we also have, $P$-almost everywhere,
\[
 \limsup\limits_{t\downarrow0}\Omega_t^N f(\mathbf{x})
 \ge\limsup\limits_{t\downarrow0} A_t^N f(\mathbf{x})-|f(\mathbf{x})|=+\infty.
\]
\end{proof}

\section*{AI use declaration}
This paper grew out of the author's work with collaborators on infinite-dimensional analysis over a number of years. The author used AI tools to discuss some ideas for proofs, check derivations, search the literature, and polish the language of the manuscript. The overall research strategies in this work were developed independently by the author, who takes responsibility for the mathematical arguments, conclusions, and references.

\end{document}